\UseRawInputEncoding
\documentclass[12pt]{article}
\usepackage[colorlinks=true,linkcolor=blue,urlcolor=blue,citecolor=blue]{hyperref}
\usepackage{pgfplots}
\usepackage{amssymb}
\usepackage{amsmath}
\usepackage{amsfonts}
\usepackage{amstext}
\usepackage{amsthm}
\usepackage{tikz}
\usepackage{graphicx}
\usepackage{subfig}
\usepackage{color}
\usepackage{indentfirst,latexsym,bm}
\usepackage{cite}
\usepackage[all]{xy}
\usepackage{newlfont}
\usepackage{enumerate}
\usepackage{array,longtable}
\usetikzlibrary{arrows}
\numberwithin{equation}{section}
\theoremstyle{remark}\newtheorem*{remark*}{Remark}\theoremstyle{plain}
\newtheorem*{corollary*}{Corollary}
\newtheorem*{lemma*}{Lemma}
\newtheorem*{proposition*}{Proposition}
\newtheorem*{theorem*}{Theorem}
\allowdisplaybreaks[2]
\newtheorem{theorem}{Theorem}[section]
\newtheorem{lemma}[theorem]{Lemma}
\newtheorem{proposition}[theorem]{Proposition}

\theoremstyle{remark}
\newcommand{\dd}{\,\mathrm{d}}
\newcommand{\lam}{\lambda_1}

\DeclareMathOperator{\Per}{Per}

\makeatletter
\renewcommand\paragraph{\@startsection{paragraph}{4}{\parindent}%
  {3.25ex \@plus 1ex \@minus .2ex}{-1em}{\normalfont\normalsize\bfseries}}
\makeatother
\begin{document}
\title{The sharp planar threshold in Bareket's conjecture
\thanks{Research supported by NNSF of China (No. 12371110 and No. 12301133).}}

\author{Guowei Dai\thanks{Corresponding author. School of Mathematical Sciences,
Dalian University of Technology, Dalian 116024, P.R. China.
E-mail: daiguowei@dlut.edu.cn.}
\and Yingxin Sun\thanks{School of Mathematical Sciences,
Dalian University of Technology, Dalian 116024, P.R. China.
E-mail: sunyingxin2023@mail.dlut.edu.cn.}
\and Yong Zhang\thanks{School of Mathematical Sciences,
Jiangsu University, Zhenjiang 212013, P.R. China.
E-mail: zhangyong@ujs.edu.cn.}}
\date{}

\maketitle
\renewcommand{\abstractname}{Abstract}
\begin{abstract}
We determine the range of attractive Robin parameters for which the
disk maximizes the first eigenvalue among bounded planar
Lipschitz domains of prescribed area. With area \(\pi\) and boundary
condition \(\partial_\nu u=\beta u\), the disk is the unique maximizer
up to translation for \(0<\beta<\beta_c\), where
\(\beta_c\approx4.111530371727139\). At \(\beta_c\), a unique
annulus, up to translation, ties the disk. That same annulus has a
larger first eigenvalue than the disk for every \(\beta>\beta_c\).
The threshold is the first disk--annulus crossing. To prove the
sharp comparison over all domains up to that crossing, we combine
parallel coordinates, inequalities on levels of the logarithmic
gradient, circular-layer trial functions, and certified bounds
computed by rational interval arithmetic.
\end{abstract}



\section{Introduction}

Attractive Robin boundary conditions make the boundary an active part
of a spectral optimization problem. Increasing the boundary length strengthens
the attractive term, but also changes where the ground state
concentrates. Under an area constraint, these effects can favour
different shapes as the Robin parameter varies.

Let
\(\Omega\subset\mathbb R^2\) be a bounded Lipschitz domain. For the
Robin parameter \(\beta>0\), we consider
\[
 -\Delta u=\lambda u\quad\hbox{in }\Omega,
 \qquad \partial_\nu u=\beta u\quad\hbox{on }\partial\Omega,
\]
where \(\Delta\) is the Laplacian, \(\nu\) is the outward unit normal,
and \(\partial_\nu\) denotes normal differentiation. The lowest
eigenvalue is given by the Rayleigh quotient
\begin{equation}\label{eq:rayleigh}
 \lam\left(\Omega,\beta\right)=
 \inf_{\substack{u\in H^1(\Omega)\\u\not\equiv0}}
 \frac{\displaystyle\int_\Omega|\nabla u|^2\dd x
             -\beta\int_{\partial\Omega}|u|^2\dd s}
      {\displaystyle\int_\Omega|u|^2\dd x}.
\end{equation}

Here \(H^1\left(\Omega\right)\) consists of square-integrable functions with
square-integrable weak first derivatives. The boundary values are
understood as Sobolev traces. The measures \(\dd x\) and \(\dd s\)
are planar area and boundary arclength. We write \(|E|\) for the area
of a measurable set and \(\Per\left(E\right)\) for the boundary length of \(E\), when defined. In the convention \(\partial_\nu u+\alpha u=0\), our
parameter is \(\alpha=-\beta\). The first eigenvalue is simple and
has a positive eigenfunction, called the ground state
\cite{FreitasKrejcirik2015,AntunesFreitasKrejcirik2017}.

For a homogeneous membrane with a fixed edge and uniform tension,
the fundamental frequency is proportional to the square root of the first Dirichlet eigenvalue. Rayleigh conjectured that the disk gives
the lowest fundamental frequency at fixed area, tension and density
\cite[Section~210]{Rayleigh1894}. Faber and Krahn proved the planar
inequality independently \cite{Faber1923,Krahn1925}.
Daners \cite{Daners2011} revisited Krahn's proof by integrating over the
levels of a first eigenfunction. Brasco, De Philippis and Velichkov
\cite{BrascoDePhilippisVelichkov2015} proved a sharp quantitative form
in terms of the area of the symmetric difference from the closest
disk of equal area.

When \(\alpha>0\), the disk still minimizes the first eigenvalue under
an area constraint. Bossel proved the inequality for bounded
smooth planar domains, and Daners extended it to bounded
Lipschitz domains in every dimension \(d\ge2\)
\cite{Bossel1986,Daners2006}. Bucur, Ferone, Nitsch and Trombetti
\cite{BucurFeroneNitschTrombetti2018} obtained the corresponding
quantitative estimate for positive Robin parameters.

If \(D_A\) is a disk of area \(A=|\Omega|\), the fixed-area
disk comparison associated with Bareket's $1977$ conjecture
\cite{Bareket1977} is
\[
 \lam\left(\Omega,\beta\right)\le\lam\left(D_A,\beta\right),\qquad \beta>0.
\]
In the introduction of \cite[p.~281]{Bareket1977}, the conjecture is
stated as follows:
\begin{quote}
``For all domains \(D\) of a given area \(A(D)\) the circle yields
the maximum value of \(\lambda_1\) of (1).''
\end{quote}
Here ($1$) is the attractive Robin problem with the boundary sign
used above. We determine precisely the Robin parameters for which
the comparison holds on bounded planar Lipschitz domains.

The sign of the boundary term explains why a maximization problem
arises. For each fixed domain, perturbation of the constant Neumann
ground state \cite[Corollary~7.2]{Daners2013} gives
\[
 \lam\left(\Omega,\beta\right)
 =-\beta\frac{\Per\left(\Omega\right)}{|\Omega|}+o(\beta)
 \qquad(\beta\downarrow0).
\]
The disk has the smallest perimeter at fixed area, so the first-order
term favours the disk. For \(\beta>0\) the boundary values of
the ground state enter the Rayleigh quotient, and perimeter alone
no longer settles the comparison. A sharp interval requires estimates uniform over all domains of
the prescribed area.

The attractive boundary law also arises in acoustics. In the
elastic-tube model of Bareket and Rulf \cite{BareketRulf1975}, the
cross-sectional eigenproblem has the boundary condition
\(\partial_\nu u=\beta u\), \(\beta>0\). Its negative first eigenvalue
corresponds to a mode whose phase speed lies below the speed of sound.
In the quantum-mechanical interpretation, \(\lam\) is the lowest
energy. Variation of that eigenvalue measures how shape changes boundary binding
\cite{GavitoneKrejcirikPaoli2026}. In the heat equation with the same
boundary law, an eigenmode evolves as \(e^{-t\lambda}u\), so raising
the lowest eigenvalue reduces the fastest modal growth rate.

Vibration also leads to Kac's inverse question of whether the full
Dirichlet spectrum determines the shape of a planar drum \cite{Kac1966}.
Gordon, Webb and Wolpert constructed noncongruent planar domains with
the same Dirichlet spectrum \cite{GordonWebbWolpert1992}. Experiments
on such pairs measured matching frequencies in thin microwave cavities
and in vibrating liquid-crystal films
\cite{SridharKudrolli1994,EvenPieranski1999}. The Robin spectrum
can likewise agree on nonisometric manifolds for every value of the
Robin parameter \cite{GordonHerbrichWebb2021}. Here the question is how
large a single eigenvalue can be when the area and the boundary
parameter are prescribed.

At fixed total perimeter, Antunes, Freitas and Krej\v{c}i\v{r}\'{\i}k
\cite[Theorem~2]{AntunesFreitasKrejcirik2017} showed that the disk
maximizes the first eigenvalue among bounded planar \(C^2\) domains for
every \(\beta>0\). Bucur, Ferone, Nitsch and Trombetti
\cite{BucurFeroneNitschTrombetti2019} proved the fixed-perimeter
inequality among bounded convex domains in all dimensions.
In the convex setting, Cito and La Manna
\cite{CitoLaManna2021} bounded the Hausdorff distance from a ball
in terms of the eigenvalue deficit when the deficit is small.

At fixed volume, Ferone, Nitsch and Trombetti
\cite[Corollary~1.1]{FeroneNitschTrombetti2015} proved local ball
optimality for every \(\beta>0\). Their comparison applies to bounded
Lipschitz domains between two concentric balls whose radii are
sufficiently close to that of the ball of prescribed volume. The
required closeness depends on the Robin parameter.

Bucur and Cito
\cite{BucurCito2020} proved
existence of maximizers for individual eigenvalues in a relaxed
variational formulation on measurable sets of prescribed volume.
Gavitone, Krej\v{c}i\v{r}\'{\i}k and Paoli
\cite{GavitoneKrejcirikPaoli2026} proved that the ball maximizes the
first eigenvalue at sufficiently weak attraction among convex
domains of prescribed volume in all dimensions.

Parallel coordinates give the starting point for our fixed-area
comparison. Payne and Weinberger \cite{PayneWeinberger1961} used
distance from the outer boundary to compare membranes with a fixed
outer edge and free inner edges to an annulus of the same area and
outer perimeter. Freitas and Krej\v{c}i\v{r}\'{\i}k
\cite{FreitasKrejcirik2015} adapted this
approach to attractive Robin conditions using Sz.-Nagy's
inner-parallel-set estimate \cite{Nagy1959}.

The circular model has
a Robin outer circle and a Neumann inner circle. For this mixed
problem, Paoli, Piscitelli and Trani \cite{PaoliPiscitelliTrani2020}
proved shell optimality at fixed volume and fixed outer perimeter
when the outer region is convex. The annuli that compete with the
disk in our main result carry the Robin law on both boundary circles.

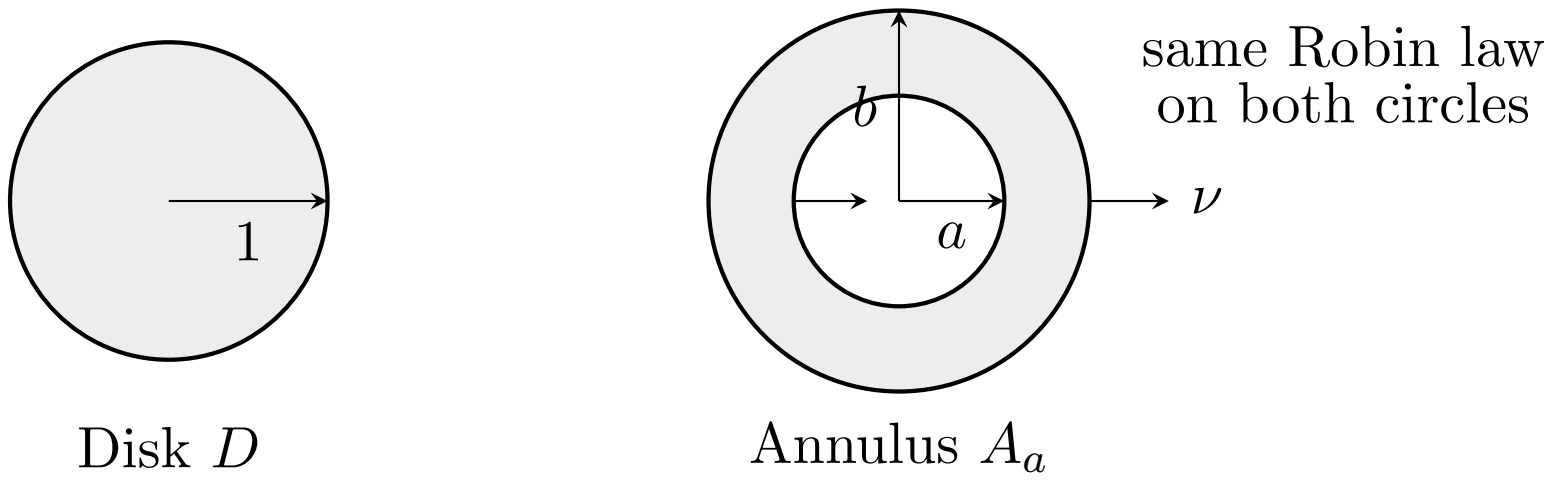
\begin{figure}[tb]
\centering
\begin{tikzpicture}[scale=1.05,>=stealth,font=\small]
\fill[black!7] (0,0) circle (1);
\draw[thick] (0,0) circle (1);
\draw[->] (0,0)--(1,0) node[midway,below] {$1$};
\node at (0,-1.55) {Disk $D$};
\begin{scope}[xshift=4.6cm]
\fill[black!7,even odd rule] (0,0) circle (1.2) (0,0) circle (0.6633);
\draw[thick] (0,0) circle (1.2); \draw[thick] (0,0) circle (0.6633);
\draw[->] (0,0)--(0.6633,0) node[midway,below] {$a$};
\draw[->] (0,0)--(0,1.2) node[midway,left] {$b$};
\draw[->] (1.2,0)--(1.7,0) node[right] {$\nu$};
\draw[->] (-0.6633,0)--(-0.20,0);
\node at (0,-1.55) {Annulus $A_a$};
\node at (2.8,0.8) {\shortstack{same Robin law\\on both circles}};
\end{scope}
\end{tikzpicture}
\caption{The disk $D$ and the annulus $A_a$ both have area $\pi$,
so $b^2-a^2=1$. The outward normal on the inner circle points into
the hole, explaining the opposite signs of the radial derivatives.}
\label{fig:geometries}
\end{figure}

Normalize the area to \(\pi\). We write \(B_R=\left\{x:|x|<R\right\}\),
\(D=B_1\), and
\[
 A_a=\left\{x\in\mathbb R^2:a<|x|<\sqrt{1+a^2}\right\},\qquad a>0.
\]
Both boundary circles of \(A_a\) carry the same Robin condition with
respect to the outward normal of the annulus. Consequently a radial
function satisfies \(u'\left(a\right)=-\beta u\left(a\right)\) on the inner circle and
\(u'\left(b\right)=\beta u\left(b\right)\) on the outer circle, where
\(b=\sqrt{1+a^2}\), as shown in Figure~\ref{fig:geometries}.

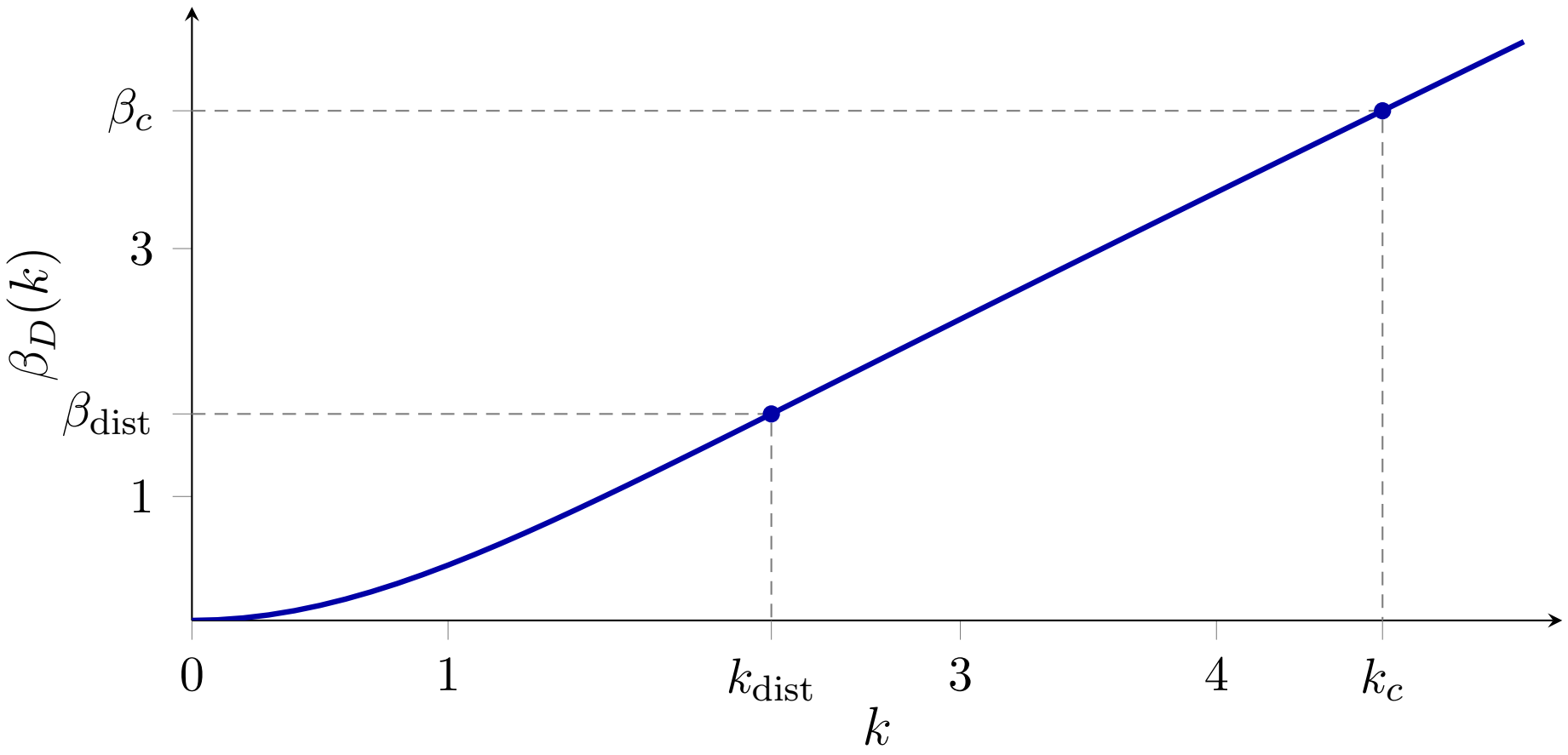
\begin{figure}[tb]
\centering
\begin{tikzpicture}
\begin{axis}[
  width=0.77\linewidth,height=0.40\linewidth,
  axis lines=left,xmin=0,xmax=5.35,ymin=0,ymax=4.95,
  xlabel={$k$},ylabel={$\beta_D(k)$},
  xtick={0,1,3,4},ytick={1,3},
  extra x ticks={2.2621424959,4.6482578625},
  extra x tick labels={$k_{\mathrm{dist}}$,$k_c$},
  extra y ticks={1.6659601178,4.1115303717},
  extra y tick labels={$\beta_{\mathrm{dist}}$,$\beta_c$},
  tick label style={font=\small},
  tick align=outside,
]
\addplot[gray,densely dashed,forget plot] coordinates {
  (0,1.6659601178)
  (2.2621424959,1.6659601178)
  (2.2621424959,0)
};
\addplot[gray,densely dashed,forget plot] coordinates {
  (0,4.1115303717)
  (4.6482578625,4.1115303717)
  (4.6482578625,0)
};
\addplot[blue!65!black,very thick,no marks] coordinates {
  (0.0,0.0000000000) (0.1,0.0049937604) (0.2,0.0199006621) (0.3,0.0445012281) (0.4,0.0784415249)
  (0.5,0.1212498063) (0.6,0.1723576891) (0.7,0.2311241027) (0.8,0.2968601904) (0.9,0.3688534831)
  (1.0,0.4463899659) (1.1,0.5287730492) (1.2,0.6153388727) (1.3,0.7054677549) (1.4,0.7985919192)
  (1.5,0.8941998582) (1.6,0.9918378391) (1.7,1.0911091158) (1.8,1.1916714155) (1.9,1.2932332230)
  (2.0,1.3955493159) (2.1,1.4984159251) (2.2,1.6016658089) (2.3,1.7051634554) (2.4,1.8088005599)
  (2.5,1.9124918690) (2.6,2.0161714405) (2.7,2.1197893357) (2.8,2.2233087362) (2.9,2.3267034658)
  (3.0,2.4299558819) (3.1,2.5330551028) (3.2,2.6359955313) (3.3,2.7387756360) (3.4,2.8413969551)
  (3.5,2.9438632897) (3.6,3.0461800562) (3.7,3.1483537723) (3.8,3.2503916527) (3.9,3.3523012958)
  (4.0,3.4540904441) (4.1,3.5557668043) (4.2,3.6573379153) (4.3,3.7588110540) (4.4,3.8601931714)
  (4.5,3.9614908522) (4.6,4.0627102917) (4.7,4.1638572871) (4.8,4.2649372388) (4.9,4.3659551589)
  (5.0,4.4669156852) (5.1,4.5678230988) (5.2,4.6686813433)
};
\addplot[blue!65!black,only marks,mark=*,mark size=1.7pt] coordinates {
  (2.2621424959,1.6659601178)
  (4.6482578625,4.1115303717)
};
\end{axis}
\end{tikzpicture}
\caption{The Robin parameter \(\beta_D(k)\) of the unit disk at
eigenvalue \(-k^2\), plotted from the modified Bessel series.
The marked values are the endpoint of the mixed-annulus comparison
in Theorem~\ref{thm:distance} and the first Robin annular contact
in Proposition~\ref{prop:critical-annulus}.}
\label{fig:disk-parameter}
\end{figure}

Let \(I_\nu\) and \(K_\nu\) denote the modified Bessel functions of
the first and second kinds, respectively. They are the standard
solutions of \(z^2v''+zv'-\left(z^2+\nu^2\right)v=0\).
The defining series and differentiation identities are given in
\cite[Sections~10.25 and~10.29]{DLMF}. A regular radial disk
eigenfunction at eigenvalue \(-k^2\), \(k>0\), solves
\[
 (ru')'=k^2ru,\qquad u'(0)=0.
\]
The solution with boundary value \(1\) is
\(\phi_k(r)=I_0(kr)/I_0(k)\), \(0\le r\le1\). Since \(I_0'=I_1\),
the Robin boundary law of this solution gives
\begin{equation}\label{eq:disk-robin-parameter}
 \beta_D(k)=\phi_k'(1)=\frac{kI_1(k)}{I_0(k)},\qquad
 \lam(D,\beta_D(k))=-k^2,\qquad k>0.
\end{equation}
Throughout the paper \(k\) is the spectral parameter. The identities
\(I_0'=I_1\) and \(I_1'=I_0-I_1/k\) give
\begin{equation}\label{eq:disk-robin-derivative}
 \beta_D'(k)=k\left(1-\frac{I_1^2(k)}{I_0^2(k)}\right)
 =k-\frac{\beta_D(k)^2}{k}>0 .
\end{equation}
Indeed, the positive series gives \(I_1(k)>0\), and the integral
representations in \cite[formulas~10.32.1 and~10.32.3]{DLMF} give
\[
 I_0(k)-I_1(k)=\frac1\pi\int_0^\pi
 e^{k\cos\theta}(1-\cos\theta)\dd\theta>0 .
\]
The series at \(0\) and the large-argument expansions
\cite[Sections~10.25 and~10.40]{DLMF} yield
\[
 \beta_D(k)=\frac{k^2}{2}+O(k^4)\quad(k\downarrow0),\qquad
 \beta_D(k)=k-\frac12+O(k^{-1})\quad(k\to+\infty).
\]
Thus \(\beta_D\) maps \((0,+\infty)\) increasingly onto
\((0,+\infty)\), as shown in Figure~\ref{fig:disk-parameter}.
Given \(\beta>0\), the disk target is \(-k^2\) at the unique
\(k=\beta_D^{-1}(\beta)\).

\begin{samepage}
The following theorem gives the sharp fixed-area comparison.
\begin{theorem}\label{thm:main}
For bounded planar Lipschitz domains \(\Omega\) of area \(\pi\),
there are a critical parameter \(\beta_c\approx4.111530371727139\) and
a critical inner radius \(a_c\approx0.1253890622106204206\) with the following properties.
\begin{enumerate}
\item If \(0<\beta<\beta_c\), then
  \(\lam\left(\Omega,\beta\right)\le\lam\left(D,\beta\right)\). Equality holds precisely
  for the disk.
\item If \(\beta=\beta_c\), the same upper bound holds, with equality precisely for \(D\) and \(A_{a_c}\).
\item If \(\beta>\beta_c\), the fixed annulus \(A_{a_c}\) satisfies
  \(\lam\left(A_{a_c},\beta\right)>\lam\left(D,\beta\right)\).
\end{enumerate}
For domains of area \(A\), the Robin parameter at the
transition is \(\beta_c\sqrt{\pi/A}\).
\end{theorem}
\end{samepage}

The equality cases in Theorem~\ref{thm:main} are understood up to translation.

At \(\beta=0\) the first eigenvalue is \(0\) on every domain. We therefore consider \(\beta>0\).
Under the dilation \(X=\ell x\) with \(\ell>0\), the Dirichlet,
boundary and mass integrals in \eqref{eq:rayleigh} acquire factors
\(1,\ell,\ell^2\), respectively. Hence
\begin{equation}\label{eq:robin-scaling}
 \lam(\ell\Omega,\beta)=\ell^{-2}\lam(\Omega,\ell\beta).
\end{equation}
Consequently the Robin parameter on rescaling an area-\(A\) domain
to area \(\pi\) is \(\beta\sqrt{A/\pi}\).
For an unbounded domain of finite area with locally
Lipschitz boundary, the infimum of the Robin quotient over ambient
compactly supported test functions equals \(-\infty\) for every
\(\beta>0\). See \eqref{eq:unbounded-robin-infimum}.

Freitas and Krej\v{c}i\v{r}\'{\i}k
\cite[Theorems~1 and~2]{FreitasKrejcirik2015} proved the disk
comparison for bounded planar \(C^2\) domains at sufficiently small
positive \(\beta\), with a bound depending only on the area.
They also showed that, in every dimension \(d\ge2\), a fixed spherical
shell has a larger first eigenvalue than the ball of equal volume
for sufficiently large \(\beta\).

The computations of Antunes,
Freitas and Krej\v{c}i\v{r}\'{\i}k
\cite[Section~5.1]{AntunesFreitasKrejcirik2017} placed the planar
disk--annulus crossing near \(\alpha=-7.2875\) at unit area.
Theorem~\ref{thm:main} resolves the planar comparison in Bareket's
conjecture by determining exactly when the disk is optimal and which
domains attain equality in that range.
The corresponding unit-area threshold in the \(\alpha\) convention
is \(-\beta_c\sqrt{\pi}\approx-7.28749784048\).

Proposition~\ref{prop:critical-annulus} locates the first crossing
among annuli. A disk--annulus crossing bounds the possible universal interval,
but leaves open whether a noncircular domain crosses earlier.
Moreover, the derivative of the normalized mixed-annulus slope at the disk endpoint changes sign
at \(\beta_{\mathrm{dist}}\approx1.66596\), well before
\(\beta_c\approx4.11153\). The distance trial in \eqref{eq:distance-shift} has an upper
energy bound with a positive prefactor times
$R_k(z)/\sqrt{1+z}-\beta_D(k)$, where $z$ is the squared
inner radius of the comparison layer. By
\eqref{eq:distance-local-sign}, when $q(k)>0$,
\[
 \frac{R_k(z)}{\sqrt{1+z}}-\beta_D(k)=\frac{q(k)}2z+o(z)>0
 \qquad\text{for sufficiently small }z>0 .
\]
The upper bound then has the wrong sign for the distance trial
to settle the comparison. A stronger estimate is needed to reach
the first disk--annulus contact.

At the contact itself, even a small uncontrolled error could change
the sign or obscure an equality case. An endpoint proof must retain
both geometric information and quantitative error bounds.

The additional geometric information comes from levels of
\(\nabla\log u\) on the domain obtained by filling the holes.
The divergence theorem gives their flux, the degree gives their
total rotation, and the signed-area estimate in
Lemma~\ref{lem:gradient-area} controls the loss from circular
geometry.

An obstacle solution with \(u\ge1\) adds a second
constraint. The contact set \(\{u=1\}\) must be large enough to accommodate the holes. The perimeter and area therefore enter the same
differential comparison, which extends the argument beyond the range
covered by parallel coordinates.

The proof then addresses the possible geometries separately.
Near circular filled domains, radial layers and Fourier estimates
give a strict gain in the perimeter deficit. A torsion correction
retains that gain when the holes are very small. Away from this
regime, the gradient-level equations give contact-area bounds that
exclude a competitor.

Exact rational bounds and outward interval
rounding are applied to the remaining compact parameter ranges.
The interval checks concern whole parameter boxes. In the gradient
argument a box is excluded by a strict area or perimeter margin. In
the trial-function argument it is excluded by a strict energy or layer
comparison. The numerical tables record these margins and the
coverings on which they hold.

Section~\ref{sec:radial-comparisons} proves the comparison for small
Robin parameters and isolates the first disk--annulus contact.
Section~\ref{sec:gradient-core} develops the gradient-level inequalities
and the interval recurrences used to evaluate them.
Section~\ref{sec:critical-band} constructs the circular-layer and torsion
trial functions. Section~\ref{sec:contact-comparisons} treats the remaining
geometric cases by contact-area estimates.
Section~\ref{sec:completion} assembles the comparison, passes to Lipschitz
domains, and proves Theorem~\ref{thm:main}.
The appendix lists the inputs for the small-hole trials.

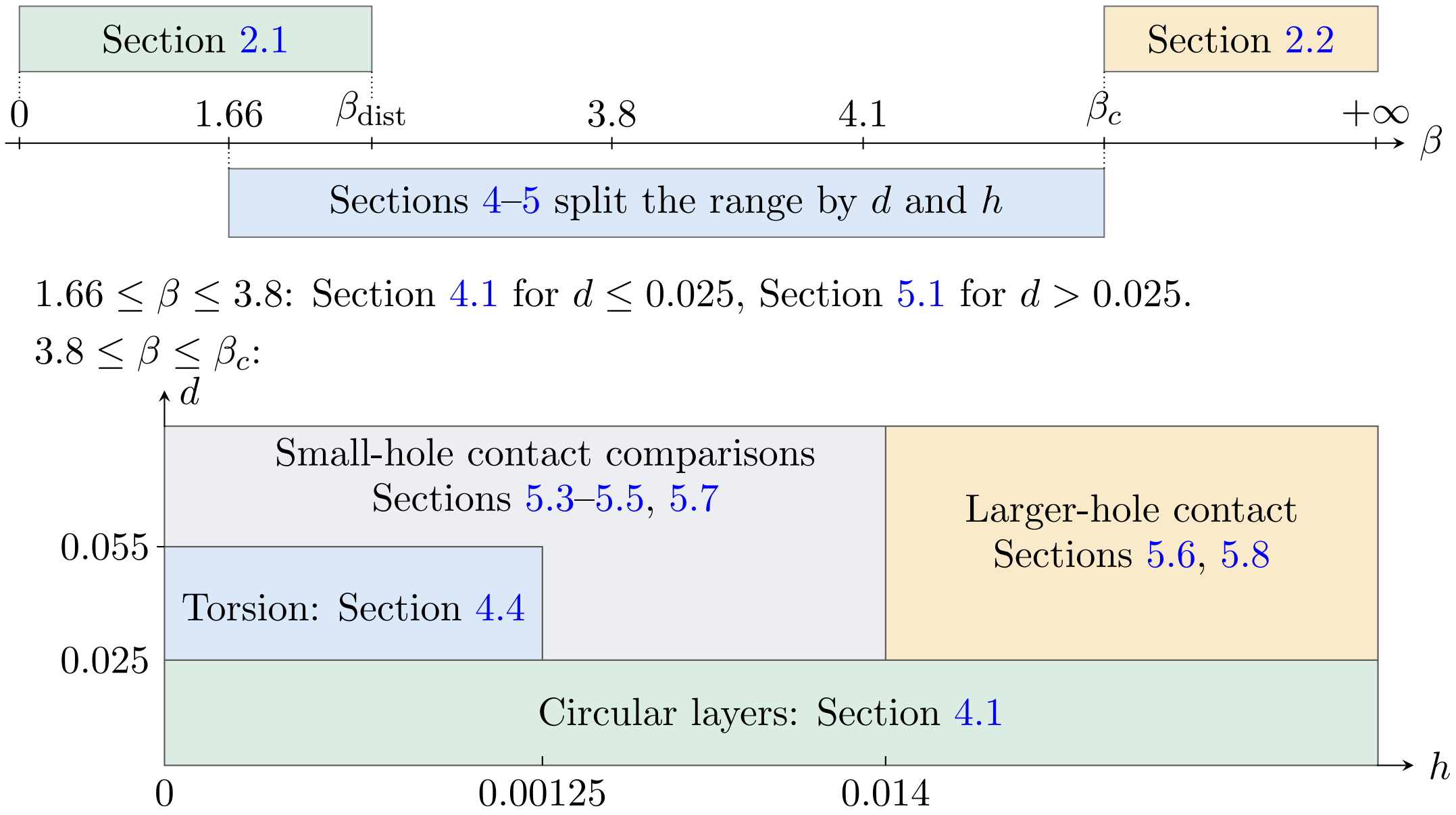
\begin{figure}[!htbp]
\centering
\begin{tikzpicture}[>=stealth,font=\small,x=1cm,y=1cm]
 \definecolor{rangeblue}{RGB}{218,232,248}
 \definecolor{rangegreen}{RGB}{219,237,226}
 \definecolor{rangeyellow}{RGB}{249,234,202}
 \definecolor{rangegray}{RGB}{236,238,241}
 \filldraw[fill=rangegreen,draw=black!55] (0,4.34) rectangle (3.45,4.98);
 \node at (1.725,4.66) {Section~\ref{sec:distance}};
 \filldraw[fill=rangeyellow,draw=black!55] (10.62,4.34) rectangle (13.3,4.98);
 \node at (11.96,4.66) {Section~\ref{sec:annuli}};
 \draw[->] (-0.14,3.64)--(13.56,3.64) node[right] {$\beta$};
 \foreach \pos/\lab in {0/0,2.05/1.66,5.8/3.8,8.26/4.1,10.62/\beta_c,13.28/{+\infty}}
    {\draw (\pos,3.58)--(\pos,3.7); \node[above] at (\pos,3.66) {$\lab$};}
 \draw (3.45,3.58)--(3.45,3.7);
 \node[above] at (3.45,3.66) {$\beta_{\mathrm{dist}}$};
 \draw[densely dotted] (0,4.34)--(0,4.08) (3.45,4.34)--(3.45,4.08)
                       (10.62,4.34)--(10.62,4.08);
 \filldraw[fill=rangeblue,draw=black!55] (2.05,2.72) rectangle (10.62,3.39);
 \node at (6.335,3.055) {Sections~\ref{sec:critical-band}--\ref{sec:contact-comparisons} split the range by $d$ and $h$};
 \draw[densely dotted] (2.05,3.39)--(2.05,3.59);
 \draw[densely dotted] (10.62,3.39)--(10.62,3.59);
 \node[anchor=west] at (0,2.14)
  {$1.66\le\beta\le3.8$: Section~\ref{sec:critical-near} for $d\le0.025$, Section~\ref{sec:middle-uniform-contact} for $d>0.025$.};
 \node[anchor=west] at (0,1.58) {$3.8\le\beta\le\beta_c$:};
 \begin{scope}[shift={(1.42,-2.45)}]
  \fill[rangegreen] (0,0) rectangle (11.88,1.03);
  \fill[rangegray] (0,1.03) rectangle (7.06,3.32);
  \fill[rangeblue] (0,1.03) rectangle (3.7,2.14);
  \fill[rangeyellow] (7.06,1.03) rectangle (11.88,3.32);
  \draw[black!65] (0,0) rectangle (11.88,3.32);
  \draw[black!65] (0,1.03)--(11.88,1.03) (7.06,1.03)--(7.06,3.32);
  \draw[black!65] (0,2.14)--(3.7,2.14)--(3.7,1.03);
  \draw[->] (0,3.31)--(0,3.67) node[right] {$d$};
  \draw[->] (11.87,0)--(12.23,0) node[right] {$h$};
  \node[left] at (0,1.03) {$0.025$};
  \node[left] at (0,2.14) {$0.055$};
  \draw (0,2.14)--(-0.075,2.14);
  \node[below] at (0,0) {$0$};
  \node[below] at (3.7,0) {$0.00125$};
  \node[below] at (7.06,0) {$0.014$};
  \draw (3.7,0)--(3.7,0.09) (7.06,0)--(7.06,0.09);
  \node at (5.94,0.49) {Circular layers: Section~\ref{sec:critical-near}};
  \node at (1.85,1.55) {Torsion: Section~\ref{sec:micro-shell}};
  \node at (3.73,2.81) {\shortstack{Small-hole contact comparisons\\Sections~\ref{sec:band-38-micro}--\ref{sec:band-38-other}, \ref{sec:critical-contact}}};
  \node at (9.47,2.26) {\shortstack{Larger-hole contact\\Sections~\ref{sec:band-38-large}, \ref{sec:critical-deriv}}};
 \end{scope}
\end{tikzpicture}
\caption{Coverage of the proof for domains of area $\pi$.
The horizontal Robin-parameter intervals are schematic.
Section~\ref{sec:distance} covers $0<\beta\le\beta_{\mathrm{dist}}$
and overlaps the range starting at $1.66$.
For $\beta>\beta_c$, the critical annulus from
Section~\ref{sec:annuli} has larger eigenvalue than the disk.
The lower diagram splits the high-parameter range into
$0\le d\le0.025$, the small-hole region
$0.025<d\le0.055$, $h\le0.00125$, and the remaining contact
regions. Section~\ref{sec:terminal-screen} first bounds $h$
for candidates. Section~\ref{sec:continuation-map} specifies
the contact estimate in each parameter band and records the
shared endpoints.}
\label{fig:proof-ranges}
\end{figure}

To see the parameter split, normalize the area to $\pi$.
Let $O$ be the domain with the holes filled. Write
\[
 h=\frac{|O|-\pi}{\pi},\qquad
 d=\frac{1}{1+h}\left(\frac{\Per(O)}{2\pi}\right)^2-1 .
\]
Thus $\pi h$ is the area of the holes and $d$ is the isoperimetric
deficit of the outer boundary. Figure~\ref{fig:proof-ranges} shows
where each comparison applies. Section~\ref{sec:gradient-core}
provides the estimates used in the contact regions.

\section{Radial comparisons}\label{sec:radial-comparisons}

We first obtain a uniform comparison for small Robin parameters from a
mixed-boundary annulus. We then follow the disk--Robin-annulus crossing
and certify the first disk--annulus contact.

\subsection{Comparison for small Robin parameters}\label{sec:distance}

We first obtain a uniform disk comparison from a mixed-boundary annulus.
The filling of holes and the parallel-coordinate construction follow
Payne--Weinberger \cite{PayneWeinberger1961} and
Freitas--Krej\v{c}i\v{r}\'{\i}k \cite[Section~4, Theorem~4]{FreitasKrejcirik2015},
using Sz.-Nagy's parallel-set estimate \cite{Nagy1959}.
We recall the geometry to specify the area constraint and boundary signs.
The quantitative argument below locates the endpoint of this distance
comparison and includes Lipschitz boundaries.

\begin{theorem}\label{thm:distance}
There is exactly one positive number \(k_{\mathrm{dist}}\) satisfying
\[
 k^2-\beta_D(k)^2-\beta_D(k)-\frac{k^2}{I_0(k)^2}=0.
\]
Set \(\beta_{\mathrm{dist}}=\beta_D(k_{\mathrm{dist}})\).
For \(0<\beta\le\beta_{\mathrm{dist}}\) and any bounded
Lipschitz domain \(\Omega\) of area \(\pi\), one has
\(\lam(\Omega,\beta)\le\lam(D,\beta)\), with equality only for
translates of \(D\).
\end{theorem}

\begin{proof}
Use the disk target \(-k^2\) from \eqref{eq:disk-robin-parameter} and define
\begin{equation}
 q(k)=k^2-\beta_D(k)^2-\beta_D(k)-\frac{k^2}{I_0(k)^2}.
 \label{eq:distance-threshold-function}
\end{equation}
The first two steps reduce the geometric comparison to a boundary slope.
The remaining steps determine precisely when that slope has the required sign, establish the positive zero of \(q\), and return to
the domain comparison.

\paragraph{Step 1. The filled domain and parallel strips.}
Let \(O\) be the interior enclosed by the outer boundary of \(\Omega\):
we fill the holes of \(\Omega\) while keeping the outer boundary fixed. A bounded planar
Lipschitz domain has finitely many disjoint Jordan boundary components,
since the boundary of \(\Omega\) is a compact one-dimensional manifold. Thus
\(\Omega\subset O\), \(|O|\ge\pi\), and \(\Per(O)\) is the length of
only the outer boundary of \(\Omega\). Filling makes the complement of
\(O\) connected, as required by the inner-parallel estimate below.
It will also allow a nonnegative bulk integrand to be estimated on the
larger set \(O\), while the hole Robin terms have a favorable sign.

Put \(s=\Per(O)/(2\pi)\). The isoperimetric inequality gives
\[
 s^2=\frac{\Per(O)^2}{4\pi^2}\ge\frac{|O|}{\pi}\ge1.
\]
We leave \(s=1\) to the equality case at the end. For \(s>1\), set
\(a=\sqrt{s^2-1}\) and introduce
\[
 A_{\mathrm{mix}}(s)=\{X\in\mathbb R^2:a<|X|<s\}.
\]
This auxiliary annulus satisfies
\begin{equation}\label{eq:distance-annulus-geometry}
 |A_{\mathrm{mix}}(s)|=\pi(s^2-a^2)=\pi=|\Omega|,
 \qquad 2\pi s=\Per(O).
\end{equation}
It matches the material area of \(\Omega\) and the outer perimeter,
whereas \(|O|\) may be larger. Its inner circle carries a Neumann
condition. We compare the logarithmic slope at the outer circle with \(\beta\).
Figure~\ref{fig:distance-mixed-annulus} separates these three objects.

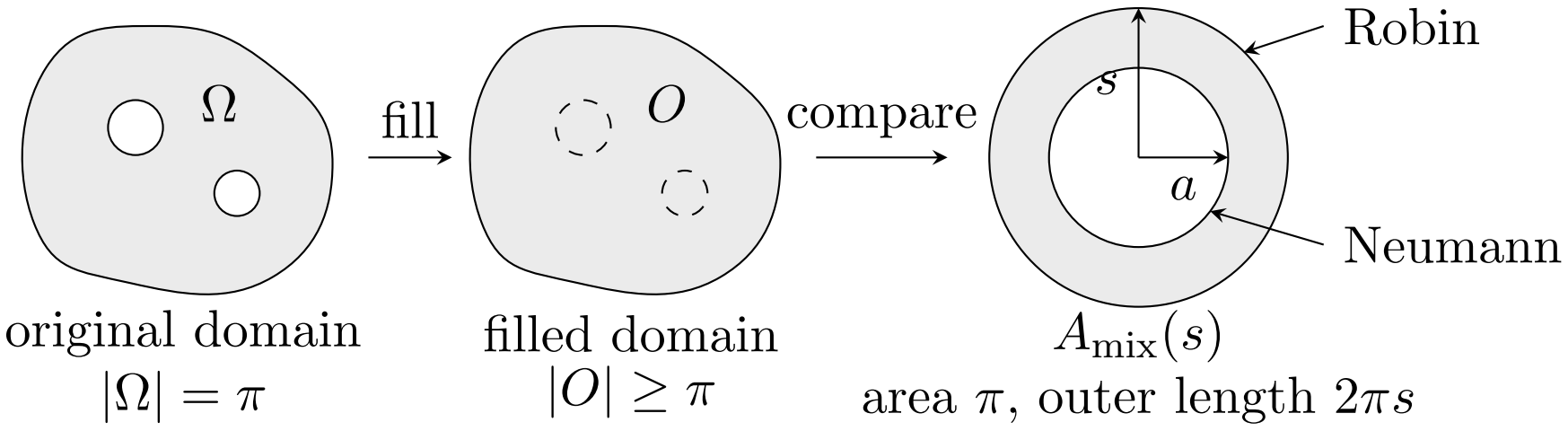
\begin{figure}[tb]
\centering
\begin{tikzpicture}[scale=0.88,>=stealth,font=\small]
 \begin{scope}
  \path[draw,fill=black!8] plot[smooth cycle,tension=0.8] coordinates
   {(-1.25,-0.55) (-1.15,0.75) (-0.20,1.10) (0.75,0.75)
    (1.25,-0.05) (0.75,-1.00) (-0.45,-1.05)};
  \draw[fill=white] (-0.40,0.25) circle (0.23);
  \draw[fill=white] (0.45,-0.30) circle (0.19);
  \node at (0.30,0.45) {$\Omega$};
  \node at (0,-1.75) {\shortstack{original domain\\$|\Omega|=\pi$}};
 \end{scope}
 \draw[->] (1.55,0)--(2.25,0) node[midway,above] {fill};
 \begin{scope}[xshift=3.75cm]
  \path[draw,fill=black!8] plot[smooth cycle,tension=0.8] coordinates
   {(-1.25,-0.55) (-1.15,0.75) (-0.20,1.10) (0.75,0.75)
    (1.25,-0.05) (0.75,-1.00) (-0.45,-1.05)};
  \draw[dashed] (-0.40,0.25) circle (0.23);
  \draw[dashed] (0.45,-0.30) circle (0.19);
  \node at (0.30,0.45) {$O$};
  \node at (0,-1.75) {\shortstack{filled domain\\$|O|\ge\pi$}};
 \end{scope}
 \draw[->] (5.30,0)--(6.40,0) node[midway,above] {compare};
 \begin{scope}[xshift=8.0cm]
  \draw[fill=black!8] (0,0) circle (1.25);
  \draw[fill=white] (0,0) circle (0.75);
  \draw[->] (0,0)--(0.75,0) node[midway,below] {$a$};
  \draw[->] (0,0)--(0,1.25) node[midway,left] {$s$};
  \draw[<-] (0.88,0.88)--(1.55,1.10) node[right] {Robin};
  \draw[<-] (0.60,-0.45)--(1.55,-0.73) node[right] {Neumann};
  \node at (0,-1.75)
   {\shortstack{$A_{\mathrm{mix}}(s)$\\area $\pi$, outer length $2\pi s$}};
 \end{scope}
\end{tikzpicture}
\caption{The original domain, the filled region, and the mixed comparison annulus
(schematic). Filling preserves the outer perimeter, while the annulus
has the material area of the original domain. The inner circle of the comparison annulus has a Neumann condition.}
\label{fig:distance-mixed-annulus}
\end{figure}

For fixed \(k>0\), solve
\[
 (rU_{\mathrm{mix}}')'=k^2rU_{\mathrm{mix}},\qquad
 U_{\mathrm{mix}}(a)=1,\quad U_{\mathrm{mix}}'(a)=0.
\]
Integration gives
\[
 rU_{\mathrm{mix}}'(r)=k^2\int_a^r tU_{\mathrm{mix}}(t)\dd t.
\]
On an interval starting at \(a\) where the solution is positive, this
identity gives \(U_{\mathrm{mix}}'(r)>0\) for \(r>a\) and
\(U_{\mathrm{mix}}(r)\ge1\). A first zero would therefore contradict
continuity. Hence \(U_{\mathrm{mix}}\ge1\) on \([a,s]\), with a
strictly positive derivative on \((a,s]\).

Define \(\delta_O(X)=\operatorname{dist}(X,\partial O)\) for \(X\in O\)
and the distance trial on the entire filled domain by
\[
 v(X)=
 \begin{cases}
 U_{\mathrm{mix}}(s-\delta_O(X)),&0\le\delta_O(X)<s-a,\\
 1,&\delta_O(X)\ge s-a.
 \end{cases}
\]
The two values agree at \(\delta_O=s-a\), and
\(U_{\mathrm{mix}}'(a)=0\). Since the distance is Lipschitz and the
profile has bounded derivative, \(v\) is Lipschitz on \(O\), with
\(v\ge1\). Its restriction to \(\Omega\) is our trial. Its outer trace
is \(U_{\mathrm{mix}}(s)\). The integrand
\(|\nabla v|^2+k^2(v^2-1)\) is nonnegative and vanishes almost
everywhere where \(\delta_O\ge s-a\). Its integral over \(\Omega\)
is at most the integral of the same density over \(O\). Every hole boundary contributes
\(-\beta\int v^2\dd s\le0\) to the original Robin form, so omitting
those terms gives an upper bound.

For almost every \(t>0\) with a nonempty inner parallel set,
Sz.-Nagy's estimate \cite[Satz~\(2'\)]{Nagy1959} gives
\[
 L(t):=\mathcal H^1(\{X\in O:\delta_O(X)=t\})
 \le\Per(O)-2\pi t=2\pi(s-t).
\]
Here \(\mathcal H^1\) is length on rectifiable curves. After the inner
parallel set becomes empty, \(L(t)=0\) for almost every larger \(t\).
We use the coarea and area formulae in
\cite[Chapter~3]{EvansGariepy2015}.

For Lipschitz boundaries, we verify explicitly that the area of the
inner boundary strip, divided by the strip width, tends to \(\Per(O)\).
Work in a boundary chart \(\Gamma=\{(x,f(x)):x\in I\}\), where \(I\)
is a bounded interval, \(f\) is Lipschitz with constant \(L_f\), and
the interior is above the graph. At a
point of differentiability set \(m=f'(x)\) and
\(d_h(x)=\operatorname{dist}((x,f(x)+h),\Gamma)\), \(h>0\).
The graph point with the same horizontal coordinate gives \(d_h\le h\).
In taking the distance, horizontal shifts \(t\) with \(|t|>h\) can
therefore be omitted. Setting \(t=h\eta\) in the squared distance gives
\[
 \frac{d_h(x)}h=\min_{|\eta|\le1}
  \sqrt{\eta^2+\left(\frac{f(x+h\eta)-f(x)}h-1\right)^2}.
\]
Differentiability gives
\[
 \frac{f(x+h\eta)-f(x)}h=m\eta+o(1)
 \quad\hbox{uniformly for }|\eta|\le1.
\]
The Euclidean norm is \(1\)-Lipschitz in its second argument, so
the functions minimized over \(|\eta|\le1\) converge uniformly. Therefore
\[
 \lim_{h\downarrow0}\frac{d_h(x)}h
 =\min_{|\eta|\le1}\sqrt{\eta^2+(m\eta-1)^2}
 =\frac1{\sqrt{1+m^2}}.
\]
Indeed,
\[
 \eta^2+(m\eta-1)^2
 =(1+m^2)\left(\eta-\frac{m}{1+m^2}\right)^2
   +\frac1{1+m^2},
\]
and the minimizer \(m/(1+m^2)\) lies in \([-1,1]\).

There is also the uniform estimate
\[
 \frac h{\sqrt{1+L_f^2}}\le d_h(x)\le h.
\]
To prove the lower bound, write \(\Delta f=f(x+t)-f(x)\). For every
horizontal shift \(t\), the Lipschitz inequality and Cauchy--Schwarz give
\[
 h\le |h-\Delta f|+L_f|t|
 \le\sqrt{1+L_f^2}\sqrt{|h-\Delta f|^2+t^2}.
\]
Taking the infimum over \(t\) proves the claim. We work on compact
subsets of each chart, so other parts of the boundary are irrelevant
for sufficiently small \(h\).

Let \(\chi\) be a continuous cutoff supported in such a chart and
put \(h=\varepsilon\zeta\). Only
\(0<\zeta<\sqrt{1+L_f^2}\) can satisfy \(d_h<\varepsilon\).
For almost every \(x\), and almost every \(\zeta\) in this interval,
\[
 \mathbf1_{\{d_{\varepsilon\zeta}(x)<\varepsilon\}}
 \longrightarrow
 \mathbf1_{\{0<\zeta<\sqrt{1+f'(x)^2}\}}.
\]
The exceptional \(\zeta\) is the single threshold on the right.
The vertical coordinates \((x,h)\mapsto(x,f(x)+h)\) have Jacobian
\(1\), and \(\dd h=\varepsilon\dd\zeta\). On the support of \(\chi\)
and for sufficiently small \(\varepsilon\), the rescaled integral is
\[
 \int_I\int_0^{\sqrt{1+L_f^2}}
 \chi(x,f(x)+\varepsilon\zeta)
 \mathbf1_{\{d_{\varepsilon\zeta}(x)<\varepsilon\}}\dd\zeta\,\dd x .
\]
The integrand is bounded by \(\|\chi\|_\infty\) on this fixed
rectangle. In the limit, the inner integral is
\(\chi(x,f(x))\int_0^{\sqrt{1+f'(x)^2}}\dd\zeta\). Dominated
convergence and the graph arclength formula give
\[
 \lim_{\varepsilon\downarrow0}\frac1\varepsilon
 \int_{\substack{(x,f(x)+h)\in O\\d_h(x)<\varepsilon}}
       \chi(x,f(x)+h)\dd x\dd h
 =\int\chi(x,f(x))\sqrt{1+f'(x)^2}\dd x
 =\int_\Gamma\chi\dd s.
\]

Choose finitely many charts covering \(\partial O\) and
nonnegative cutoffs \(\chi_i\) subordinate to them with
\(\sum_i\chi_i=1\) in a neighborhood of the boundary. The strip
\(S_\varepsilon=\{X\in O:\delta_O(X)<\varepsilon\}\) lies in that
neighborhood for small \(\varepsilon\). Hence
\[
 \frac{|S_\varepsilon|}{\varepsilon}
 =\sum_i\frac{1}{\varepsilon}\int_{S_\varepsilon}\chi_i\dd X
 \longrightarrow\sum_i\int_{\partial O}\chi_i\dd s
 =\int_{\partial O}1\dd s.
\]
In particular,
\begin{equation}\label{eq:distance-strip-area}
 \lim_{\varepsilon\downarrow0}
 \frac{|\{X\in O:\delta_O(X)<\varepsilon\}|}{\varepsilon}
 =\Per(O).
\end{equation}
Thus the geometric coefficient in the parallel-strip comparison is the
actual Lipschitz perimeter.

\paragraph{Step 2. The shifted Robin form.}
We shift the form by the disk spectral value in order to test directly
whether a trial improves on \(-k^2\). Define
\[
 \mathcal Q_{\Omega,\beta,k}(w)
 =\int_\Omega(|\nabla w|^2+k^2w^2)\dd X
       -\beta\int_{\partial\Omega}w^2\dd s.
\]
For \(w\in H^1(\Omega)\) with \(w\not\equiv0\), the Robin Rayleigh quotient equals
\[
 -k^2+\frac{\mathcal Q_{\Omega,\beta,k}(w)}{\|w\|_{L^2(\Omega)}^2}.
\]
At \(\beta=\beta_D(k)\), a negative shifted form therefore proves a
strict comparison with the disk. We estimate it on the distance trial
\(v\) constructed above.

Separate the constant bulk term \(k^2|\Omega|=k^2\pi\), enlarge the
nonnegative excess integral to \(O\), and discard the nonpositive hole
boundary terms. The coarea formula and \(|\nabla\delta_O|=1\) almost
everywhere give
\[
 \mathcal Q_{\Omega,\beta,k}(v)
 \le k^2\pi+\int_0^{s-a}L(t)
 \left(U_{\mathrm{mix}}'(s-t)^2
       +k^2(U_{\mathrm{mix}}(s-t)^2-1)\right)\dd t
 -\beta\Per(O)U_{\mathrm{mix}}(s)^2.
\]
The bracket is nonnegative, so substituting the upper bound for
\(L(t)\), then setting \(r=s-t\), yields
\[
 \mathcal Q_{\Omega,\beta,k}(v)
 \le k^2\pi+2\pi\int_a^s
 r\left(U_{\mathrm{mix}}'^2+k^2(U_{\mathrm{mix}}^2-1)\right)\dd r
 -2\pi s\beta U_{\mathrm{mix}}(s)^2.
\]
Multiplication of the radial equation by \(U_{\mathrm{mix}}\) gives
\[
 (rU_{\mathrm{mix}}U_{\mathrm{mix}}')'
 =r(U_{\mathrm{mix}}'^2+k^2U_{\mathrm{mix}}^2).
\]
Since \(U_{\mathrm{mix}}'(a)=0\) and \(s^2-a^2=1\),
\[
 \int_a^s r\left(U_{\mathrm{mix}}'^2+k^2(U_{\mathrm{mix}}^2-1)\right)\dd r
 =sU_{\mathrm{mix}}(s)U_{\mathrm{mix}}'(s)-\frac{k^2}{2}.
\]
The resulting \(-\pi k^2\) cancels the separated \(k^2\pi\), giving
\begin{equation}\label{eq:distance-shift}
 \mathcal Q_{\Omega,\beta,k}(v)
 \le2\pi sU_{\mathrm{mix}}(s)^2
 \left(\frac{U_{\mathrm{mix}}'(s)}{U_{\mathrm{mix}}(s)}-\beta\right).
\end{equation}
The prefactor is positive. It remains to compare the mixed-annulus
outer slope with \(\beta_D(k)\), which is the next step.

\paragraph{Step 3. A fixed-interval variational formula.}
For fixed \(k>0\), write \(z=a^2\), set \(\ell=1/2\), and make
the change of variables \(\xi=(r^2-a^2)/2\). Then
\(\dd \xi=r\dd r\), \(r^2=z+2\xi\), and \(a<r<s\) corresponds to
\(0<\xi<\ell\). The normalized solution
\[
 g_z\left(\xi\right)=\frac{U_{\mathrm{mix}}\left(\sqrt{z+2\xi}\right)}{U_{\mathrm{mix}}\left(s\right)}
\]
satisfies
\[
 \left(\left(z+2\xi\right)g_z'\right)'=k^2g_z,\qquad
 g_z\left(\ell\right)=1,\qquad g_z'\left(0\right)=0.
\]
Put
\(E_z(g;k)=\int_0^\ell((z+2\xi)|g'|^2+k^2|g|^2)\dd\xi\),
and suppress the fixed argument \(k\) until Step $6$. Real functions suffice:
the imaginary part has zero right trace and adds nonnegative energy.
For any \(h\in H^1\left(0,\ell\right)\) with \(h\left(\ell\right)=0\),
integration by parts gives
\[
 \int_0^\ell\left(\left(z+2\xi\right)g_z'h'+k^2g_zh\right)\dd \xi=0,
 \qquad E_z\left(g_z+h\right)=E_z\left(g_z\right)+E_z\left(h\right).
\]
Hence \(g_z\) is the unique minimizer with right trace \(1\).
Another integration by parts gives
\[
 E_z\left(g_z\right)
 =\left[\left(z+2\xi\right)g_zg_z'\right]_0^\ell
 =\left(1+z\right)g_z'\left(\ell\right)
 =sU_{\mathrm{mix}}'\left(s\right)/U_{\mathrm{mix}}\left(s\right).
\]
Thus, with \(R_k\left(z\right)=sU_{\mathrm{mix}}'\left(s\right)/U_{\mathrm{mix}}\left(s\right)\),
\begin{equation}
 R_k\left(z\right)=
 \min_{\substack{g\in H^1\left(0,1/2\right)\\g\left(1/2\right)=1}}
 \int_0^{1/2}\left(\left(z+2\xi\right)|g'|^2+k^2|g|^2\right)\dd \xi .
 \label{eq:distance-dtn}
\end{equation}

Since \(s=\sqrt{1+z}\), the physical Robin slope of this mixed
annulus is \(R_k(z)/\sqrt{1+z}=U_{\mathrm{mix}}'(s)/U_{\mathrm{mix}}(s)\). This quotient,
rather than \(R_k(z)\) alone, is the quantity to compare with
\(\beta_D(k)\) in \eqref{eq:distance-shift}.

At \(z=0\), define
\[
 g_0\left(\xi\right)=\frac{I_0\left(k\sqrt{2\xi}\right)}{I_0(k)}.
\]
Its power series shows that \(g_0\) is smooth up to \(\xi=0\).
The modified Bessel equation gives
\[
 \left(2\xi g_0'\right)'=k^2g_0,\quad
 g_0\left(\ell\right)=1,\quad
 \lim_{\xi\downarrow0}2\xi g_0'\left(\xi\right)=0,\quad
 g_0'\left(\ell\right)=\beta_D(k).
\]
For any admissible \(g\), put \(h=g/g_0\). Then \(h\in H^1\)
and \(h(\ell)=1\), since \(g_0\) is smooth and bounded away from zero.
The left condition above is zero weighted flux, not \(g_0'(0)=0\).
Expanding \(g'=g_0'h+g_0h'\) gives
\[
\begin{aligned}
 2\xi|g'|^2+k^2g^2
 &=\bigl(2\xi g_0'^2+k^2g_0^2\bigr)h^2
       +4\xi g_0g_0'hh'+2\xi g_0^2|h'|^2\\
 &=\bigl(2\xi g_0g_0'\bigr)'h^2
       +2\xi g_0g_0'(h^2)'+2\xi g_0^2|h'|^2\\
 &=\bigl(2\xi g_0g_0'h^2\bigr)'+2\xi g_0^2|h'|^2.
\end{aligned}
\]
Integrate over \([\epsilon,\ell]\) and let \(\epsilon\downarrow0\).
The lower term vanishes: \(g_0,g_0'\) and the \(H^1\) function \(h\)
are bounded, while the term contains \(2\epsilon\). The upper term is
\(g_0'(\ell)=\beta_D(k)\). Hence
\begin{equation}\label{eq:distance-disk-factorization}
 E_0(g;k)=\beta_D(k)+\int_0^\ell2\xi g_0^2|h'|^2\dd\xi.
\end{equation}
Thus \eqref{eq:distance-dtn} holds at \(z=0\), with
\(R_k(0)=\beta_D(k)\). Equality forces \(h'=0\) almost everywhere,
then \(h=1\), so the minimizer is uniquely \(g_0\).

\paragraph{Step 4. The derivative at the disk endpoint.}
Primes on \(R_k\) in this step and Step $5$ mean derivatives in \(z\).
We claim
\begin{equation}
 R_k'\left(0+\right)=\int_0^{1/2}|g_0'|^2\dd \xi
 =\frac12\left(k^2-\beta_D^2\left(k\right)-\frac{k^2}{I_0(k)^2}\right).
 \label{eq:distance-initial-derivative}
\end{equation}
Write \(J_{\mathrm{grad}}\left(g\right)=\int_0^\ell|g'|^2\dd \xi\).
First, minimality at \(z=0\) and the identity \(E_z=E_0+zJ_{\mathrm{grad}}\) imply
\[
 \beta_D(k)+zJ_{\mathrm{grad}}\left(g_z\right)
 \le E_0\left(g_z\right)+zJ_{\mathrm{grad}}\left(g_z\right)=R_k\left(z\right).
\]
Second, using \(g_0\) as a competitor at \(z>0\) gives
\[
 R_k\left(z\right)\le E_z\left(g_0\right)
 =\beta_D(k)+zJ_{\mathrm{grad}}\left(g_0\right).
\]
Dividing these inequalities by \(z\) yields
\[
 J_{\mathrm{grad}}\left(g_z\right)
 \le\frac{R_k\left(z\right)-\beta_D(k)}{z}
 \le J_{\mathrm{grad}}\left(g_0\right).
\]
In particular, \(J_{\mathrm{grad}}\left(g_z\right)\le J_{\mathrm{grad}}\left(g_0\right)\).
Since \(g_z\left(\ell\right)=1\), the identity
\(g_z\left(\xi\right)=1-\int_\xi^\ell g_z'\left(t\right)\dd t\)
also bounds \(g_z\) in \(L^2\). Thus this family is bounded in \(H^1\).
From any sequence \(z_j\downarrow0\), extract a subsequence with
\(g_{z_j}\rightharpoonup g_*\) in \(H^1\). Its right trace is \(1\), and
\[
 \beta_D(k)\le E_0\left(g_*\right)
 \le\liminf_jE_0\left(g_{z_j}\right)
 \le\limsup_jR_k\left(z_j\right)=\beta_D(k).
\]
Uniqueness of the \(E_0\) minimizer gives \(g_*=g_0\).
Weak lower semicontinuity now gives the missing lower bound:
\[
\begin{aligned}
 J_{\mathrm{grad}}(g_0)
 &\le\liminf_j J_{\mathrm{grad}}(g_{z_j})
 \le\liminf_j\frac{R_k(z_j)-\beta_D(k)}{z_j}\\
 &\le\limsup_j\frac{R_k(z_j)-\beta_D(k)}{z_j}
 \le J_{\mathrm{grad}}(g_0).
\end{aligned}
\]
This proves the first equality in
\eqref{eq:distance-initial-derivative}, as well as
\(J_{\mathrm{grad}}\left(g_z\right)\to J_{\mathrm{grad}}\left(g_0\right)\).

For the Bessel evaluation of \(J_{\mathrm{grad}}(g_0)\), put \(r=\sqrt{2\xi}\). The derivative formula
for \(I_0\) gives
\[
 J_{\mathrm{grad}}\left(g_0\right)
 =\frac{k^2}{I_0(k)^2}\int_0^1
      \frac{I_1^2\left(k\,r\right)}{r}\dd r.
\]
The identities \(I_0'=I_1\) and \(I_1'(t)=I_0(t)-I_1(t)/t\) imply
\[
 \frac{\mathrm d}{\mathrm{d}r}
 \left(I_0^2\left(k\,r\right)-I_1^2\left(k\,r\right)\right)
 =\frac{2}{r}I_1^2\left(k\,r\right).
\]
Integration from \(0\) to \(1\), using \(I_0\left(0\right)=1\) and
\(I_1\left(0\right)=0\), gives
\[
 J_{\mathrm{grad}}\left(g_0\right)
 =\frac{k^2}{2I_0(k)^2}
       \left(I_0(k)^2-I_1^2\left(k\right)-1\right)
 =\frac12\left(k^2-\beta_D^2\left(k\right)-\frac{k^2}{I_0(k)^2}\right).
\]
Applying \eqref{eq:distance-initial-derivative} and
\(R_k\left(0\right)=\beta_D(k)\) to the product rule gives
\begin{equation}
 \left.\frac{\mathrm d}{\mathrm{d}z}
       \frac{R_k\left(z\right)}{\sqrt{1+z}}\right|_{z=0+}
 =R_k'\left(0+\right)-\frac12\beta_D(k)
 =\frac12q(k).
 \label{eq:distance-local-sign}
\end{equation}

Equation~\eqref{eq:distance-local-sign} identifies \(q(k)\) as twice
the right derivative of the mixed-annulus slope with respect to
\(z=a^2\) at \(z=0\). Its sign concerns this
distance comparison, not an eigenvalue crossing for an annulus
with Robin conditions on both circles.

\paragraph{Step 5. Monotonicity for every positive hole radius.}
Consider the Hilbert space
\[
 \mathcal H=\{h\in H^1\left(0,\ell\right):h\left(\ell\right)=0\},
 \qquad \langle h,\psi\rangle_{\mathcal H}=\int_0^\ell h'\psi'\dd \xi.
\]
The mixed Wirtinger inequality used here is
\[
 \int_0^{1/2}|h|^2\dd \xi
 \le\frac{1}{\pi^2}\int_0^{1/2}|h'|^2\dd \xi,
 \qquad h\in\mathcal H.
\]
Indeed, the even extension \(H\left(t\right)=h\left(|t|\right)\)
belongs to \(H_0^1\left(-1/2,1/2\right)\). Apply the Dirichlet
Wirtinger inequality on this interval of length \(1\),
\(\int_{-1/2}^{1/2}|H|^2\le\pi^{-2}\int_{-1/2}^{1/2}|H'|^2\),
and divide both sides by \(2\)
\cite[Section~7.7]{HardyLittlewoodPolya1952}. Equality is attained
by \(h\left(\xi\right)=\cos\left(\pi \xi\right)\), so the constant is sharp.

Let \(T\) be the bounded self-adjoint operator on \(\mathcal H\)
defined by
\[
 \langle Th,\psi\rangle_{\mathcal H}
 =\int_0^\ell\left(2\xi h'\psi'+k^2h\psi\right)\dd \xi.
\]
The Riesz representative \(e\) of
\(h\mapsto\int_0^\ell h\dd\xi\) solves
\(-e''=1\), \(e'(0)=0\), \(e(\ell)=0\). Integration gives
\[
 e'(\xi)=-\xi,\qquad e(\xi)=\frac{\ell^2-\xi^2}{2}
                           =\frac18-\frac{\xi^2}{2}.
\]
Indeed, for \(h\in\mathcal H\),
\[
 \langle e,h\rangle_{\mathcal H}
 =[e'h]_0^\ell-\int_0^\ell e''h\dd\xi=\int_0^\ell h\dd\xi.
\]
The upper trace of \(h\) and lower trace of \(e'\) remove both endpoint
terms. In particular, \(e\ne0\).

Since \(0\le2\xi\le1\), the preceding
Wirtinger inequality gives
\[
 0\le\langle Th,h\rangle_{\mathcal H}
 \le\left(1+\frac{k^2}{\pi^2}\right)\|h\|_{\mathcal H}^2,
 \qquad 0\le T\le MI,\qquad M=1+k^2/\pi^2.
\]
For \(z>0\), set \(A_z=zI+T\), which satisfies
\(zI\le A_z\le(z+M)I\). Writing an admissible trial as \(g=1+h\),
we have
\[
 E_z\left(1+h\right)
 =\frac{k^2}{2}+\langle A_zh,h\rangle_{\mathcal H}
       +2k^2\langle e,h\rangle_{\mathcal H}.
\]
Completing the square gives
\[
 \langle A_zh,h\rangle_{\mathcal H}+2k^2\langle e,h\rangle_{\mathcal H}
 =\langle A_z(h+k^2A_z^{-1}e),h+k^2A_z^{-1}e\rangle_{\mathcal H}
       -k^4\langle A_z^{-1}e,e\rangle_{\mathcal H}.
\]
The minimum is attained at \(h=-k^2A_z^{-1}e\), so
\[
 R_k\left(z\right)=\frac{k^2}{2}
       -k^4\left\langle\left(zI+T\right)^{-1}e,e\right\rangle_{\mathcal H}.
\]

Differentiate \(A_zA_z^{-1}=I\), with \(\partial_zA_z=I\):
\[
 A_z^{-1}+A_z\partial_z(A_z^{-1})=0,\qquad
 \partial_z(A_z^{-1})=-A_z^{-2}.
\]
The inverse powers commute, so \(\partial_z(A_z^{-2})=-2A_z^{-3}\).
Consequently
\[
 R_k'\left(z\right)=k^4\langle A_z^{-2}e,e\rangle_{\mathcal H}
       =k^4\|A_z^{-1}e\|_{\mathcal H}^2>0,
 \qquad
 R_k''\left(z\right)=-2k^4\langle A_z^{-3}e,e\rangle_{\mathcal H}.
\]
The bound \(A_z\le(z+M)I\) implies
\(A_z^{-1}\ge(z+M)^{-1}I\). Applying it to \(A_z^{-1}e\) yields
\[
 \langle A_z^{-3}e,e\rangle_{\mathcal H}
 =\langle A_z^{-1}(A_z^{-1}e),A_z^{-1}e\rangle_{\mathcal H}
 \ge\frac{\|A_z^{-1}e\|_{\mathcal H}^2}{z+M},
 \qquad
 R_k''\left(z\right)\le-\frac{2R_k'\left(z\right)}{z+M}.
\]
Define
\[
 N_k\left(z\right)=2\left(1+z\right)R_k'\left(z\right)-R_k\left(z\right).
\]
Then
\[
 \begin{aligned}
 N_k'\left(z\right)
 &=R_k'\left(z\right)+2\left(1+z\right)R_k''\left(z\right)\\
 &\le\left(1-\frac{4\left(1+z\right)}{z+M}\right)R_k'\left(z\right)
 =\frac{M-4-3z}{z+M}R_k'\left(z\right)<0,
 \end{aligned}
 \qquad 0<k^2\le3\pi^2,\quad z>0.
\]
Here \(M\le4\) and \(z>0\) make the last coefficient strictly
negative. Since \(g_z=1-k^2A_z^{-1}e\), the derivative formula above gives
\[
 R_k'\left(z\right)=k^4\|A_z^{-1}e\|_{\mathcal H}^2
       =J_{\mathrm{grad}}\left(g_z\right).
\]
The convergence proved above therefore implies
\[
 N_k\left(0+\right)=2J_{\mathrm{grad}}\left(g_0\right)-\beta_D(k)=q(k),
 \qquad
 \frac{\mathrm d}{\mathrm{d}z}\frac{R_k\left(z\right)}{\sqrt{1+z}}
 =\frac{N_k\left(z\right)}{2\left(1+z\right)^{3/2}}.
\]
Consequently, if \(k^2\le3\pi^2\) and \(q(k)\le0\), then
\(N_k\left(z\right)<q(k)\le0\) for every \(z>0\).
Thus \(R_k\left(z\right)/\sqrt{1+z}\) is strictly decreasing on
\((0,+\infty)\).

\paragraph{Step 6. The sign and unique positive zero of \(q(k)\).}
Here primes on \(\beta_D\) and \(q\) denote derivatives in \(k\).
We use the same disk minimizer as in Step $3$, now writing the dependence on \(k\):
\(g_0(\xi;k)=I_0(k\sqrt{2\xi})/I_0(k)\). At \(k=0\), take
\(g_0(\xi;0)=1\) and \(\beta_D(0)=0\).

The variational formula is strictly concave in the squared wavenumber.
For \(0\le k_1<k_2\), \(0<\theta<1\), put
\(k_\theta=\sqrt{\theta k_1^2+(1-\theta)k_2^2}\). Then
\[
\begin{aligned}
 \beta_D(k_\theta)
 &=\theta E_0(g_0(\cdot;k_\theta);k_1)
 +(1-\theta)E_0(g_0(\cdot;k_\theta);k_2)\\
 &\ge\theta\beta_D(k_1)+(1-\theta)\beta_D(k_2).
\end{aligned}
\]
Equality would make the same minimizer solve both
\(-(2\xi g_0')'+k_1^2g_0=0\) and \(-(2\xi g_0')'+k_2^2g_0=0\).
Subtracting forces \(g_0=0\), contradicting \(g_0(1/2)=1\).

Differentiate \(\beta_D(k)=E_0(g_0(\cdot;k);k)\). The terms involving
\(\partial_kg_0\) vanish by the Euler equation for \(g_0\), zero weighted flux at
zero, and \(\partial_kg_0(\ell;k)=0\). Therefore
\[
 \beta_D'(k)=2k\int_0^{1/2}g_0(\xi;k)^2\dd\xi,\qquad
 \beta_D(k)-\frac{k}{2}\beta_D'(k)
 =\int_0^{1/2}2\xi|g_0'(\xi;k)|^2\dd\xi>0.
\]
The last integral cannot vanish: it would make \(g_0=1\), whose
Euler equation gives \(k=0\). The Bessel identities also give
\[
 k\beta_D'(k)=k^2-\beta_D(k)^2,\qquad
 kI_0'(k)/I_0(k)=\beta_D(k).
\]
Differentiating \eqref{eq:distance-threshold-function} yields
\[
 q'(k)=2k-(2\beta_D(k)+1)\beta_D'(k)
       +\frac{2k(\beta_D(k)-1)}{I_0(k)^2}.
\]
At a positive zero of \(q\), the equation \(q(k)=0\) gives
\(k^2/I_0(k)^2=k^2-\beta_D(k)^2-\beta_D(k)\).
Use this identity and \(k\beta_D'(k)=k^2-\beta_D(k)^2\)
in \(kq'(k)\). Writing \(\beta_D=\beta_D(k)\) in this calculation,
\[
\begin{aligned}
 kq'(k)
 &=2k^2-(2\beta_D+1)(k^2-\beta_D^2)
     +2(\beta_D-1)(k^2-\beta_D^2-\beta_D)\\
 &=2k^2-3(k^2-\beta_D^2)-2\beta_D(\beta_D-1)\\
 &=\beta_D^2+2\beta_D-k^2 .
\end{aligned}
\]
The strict disk energy inequality above gives
\(k^2-\beta_D^2=k\beta_D'(k)<2\beta_D\). Thus every positive zero
satisfies
\begin{equation}\label{eq:distance-zero-crossing}
 q'(k)=\frac{\beta_D(k)^2+2\beta_D(k)-k^2}{k}>0.
\end{equation}

The positive Bessel series gives
\[
\begin{aligned}
 I_0(k)&=1+\frac{k^2}{4}+\frac{k^4}{64}+O(k^6),\\
 \beta_D(k)I_0(k)=kI_1(k)&=\frac{k^2}{2}+\frac{k^4}{16}+O(k^6).
\end{aligned}
\]
Division and reciprocal-square expansion give
\[
 \beta_D(k)=\frac{k^2}{2}-\frac{k^4}{16}+O(k^6),\qquad
 I_0(k)^{-2}=1-\frac{k^2}{2}+\frac{5k^4}{32}+O(k^6).
\]
Hence
\[
 q(k)=-\frac{k^2}{2}+\frac{5k^4}{16}+O(k^6)<0
 \quad\hbox{for all sufficiently small }k>0.
\]

We next verify \(q(5/2)>0\) by finite rational bounds. The finite
arithmetic checks in this paragraph and the endpoint checks below
were carried out using exact rational computation. We give their
inputs and remainder bounds explicitly, so that the comparisons
can also be checked by integer cross-multiplication.
Set \(X=25/16\) and \(t_n=X^n/(n!)^2\). Then
\[
 I_0(5/2)=\sum_{n=0}^{+\infty}t_n,\qquad
 \beta_D(5/2)I_0(5/2)=\sum_{n=1}^{+\infty}2nt_n.
\]
For \(n\ge6\), the ratio of consecutive terms in the second series is
\[
 \frac{2(n+1)t_{n+1}}{2nt_n}
 =\frac{X}{n(n+1)}\le\frac{X}{42}<1.
\]
The omitted terms starting at \(n=6\) thus sum to at most
\(12t_6/(1-X/42)\). The two required rational comparisons are
\[
\begin{aligned}
 \sum_{n=0}^4t_n-\frac{82}{25}
 &=\frac{8647673}{943718400}>0,\\
 \frac{63}{10}
 -\left(\sum_{n=1}^5 2nt_n+\frac{12t_6}{1-X/42}\right)
 &=\frac{4009966067}{488468643840}>0.
\end{aligned}
\]
It follows that
\[
 I_0(5/2)>\frac{82}{25},\qquad
 \beta_D(5/2)<\frac{63/10}{82/25}=\frac{315}{164}<\frac{193}{100}.
\]
Since \(\beta_D(5/2)>0\), these bounds imply
\[
\begin{aligned}
 q(5/2)
 &>\frac{25}{4}-\left(\frac{193}{100}\right)^2
       -\frac{193}{100}-\frac{25}{4}\left(\frac{25}{82}\right)^2\\
 &=\frac{119003}{8405000}>0.
\end{aligned}
\]

The intermediate value theorem gives a positive zero. We claim that
it is unique. Indeed, two positive zeros with positive derivatives
would supply \(u<v\) with \(q(u)>0\) and \(q(v)<0\). Then
\[
 r=\inf\{t\in[u,v]:q(t)\le0\}
\]
satisfies \(q(r)=0\) and \(q(t)>0\) for \(u\le t<r\).
The left derivative at \(r\) would be nonpositive, contradicting
\(q'(r)>0\). Hence the positive zero is unique, and
\[
 0<k_{\mathrm{dist}}<5/2<\sqrt3\,\pi,
 \qquad q(k)\le0\quad(0<k\le k_{\mathrm{dist}}).
\]

\paragraph{Step 7. Certified endpoints and the domain comparison.}
Rational evaluation gives the tighter bounds
\begin{equation}\label{eq:distance-endpoint-enclosures}
 2.2621424958<k_{\mathrm{dist}}<2.2621424959,\qquad
 1.6659601177<\beta_{\mathrm{dist}}<1.6659601179.
\end{equation}
Let \(k_-=22621424958/10^{10}\),
\(k_+=22621424959/10^{10}\), and, at either value of \(k\), set
\[
 X=\frac{k^2}{4},\quad t_n=\frac{X^n}{(n!)^2},\quad
 P_{12}=\sum_{n=0}^{12}t_n,\quad
 J_{12}=\sum_{n=1}^{12}2nt_n.
\]
For \(n\ge13\),
\[
 \frac{t_{n+1}}{t_n}=\frac{X}{(n+1)^2}\le\frac{X}{196},
 \qquad
 \frac{2(n+1)t_{n+1}}{2nt_n}
     =\frac{X}{n(n+1)}\le\frac{X}{182}.
\]
Both upper bounds are less than $1$. Therefore the explicit bounds
on the two omitted tails are
\[
\begin{aligned}
 \underline I&=P_{12},&
 \overline I&=P_{12}+\frac{t_{13}}{1-X/196},\\
 \underline G&=J_{12},&
 \overline G&=J_{12}+\frac{26t_{13}}{1-X/182},
\end{aligned}
\]
where \(\underline I\le I_0(k)\le\overline I\) and
\(\underline G\le \beta_D(k)I_0(k)\le\overline G\).
Put
\[
 \underline{\beta_D}=\frac{\underline G}{\overline I},\qquad
 \overline{\beta_D}=\frac{\overline G}{\underline I}.
\]
Monotonicity in the positive variables \(\beta_D,I_0\) in the formula for
\(q\) gives the rational enclosure
\[
 k^2-\overline{\beta_D}^{\,2}-\overline{\beta_D}-\frac{k^2}{\underline I^{\,2}}
 \le q(k)\le
 k^2-\underline{\beta_D}^{\,2}-\underline{\beta_D}-\frac{k^2}{\overline I^{\,2}}.
\]
Substitution of the two rational endpoints yields
\[
 -13<10^{12}q(k_-)<-12,\qquad
 30<10^{12}q(k_+)<31,
\]
and
\[
\begin{aligned}
 1.665960117713&<\beta_D(k_-)<1.665960117714,\\
 1.665960117816&<\beta_D(k_+)<1.665960117817.
\end{aligned}
\]
All endpoints in these displays are terminating rationals. The
signs, uniqueness of the zero, and strict increase of \(\beta_D\) prove
the stated enclosures for \(k_{\mathrm{dist}}\) and
\(\beta_{\mathrm{dist}}\).

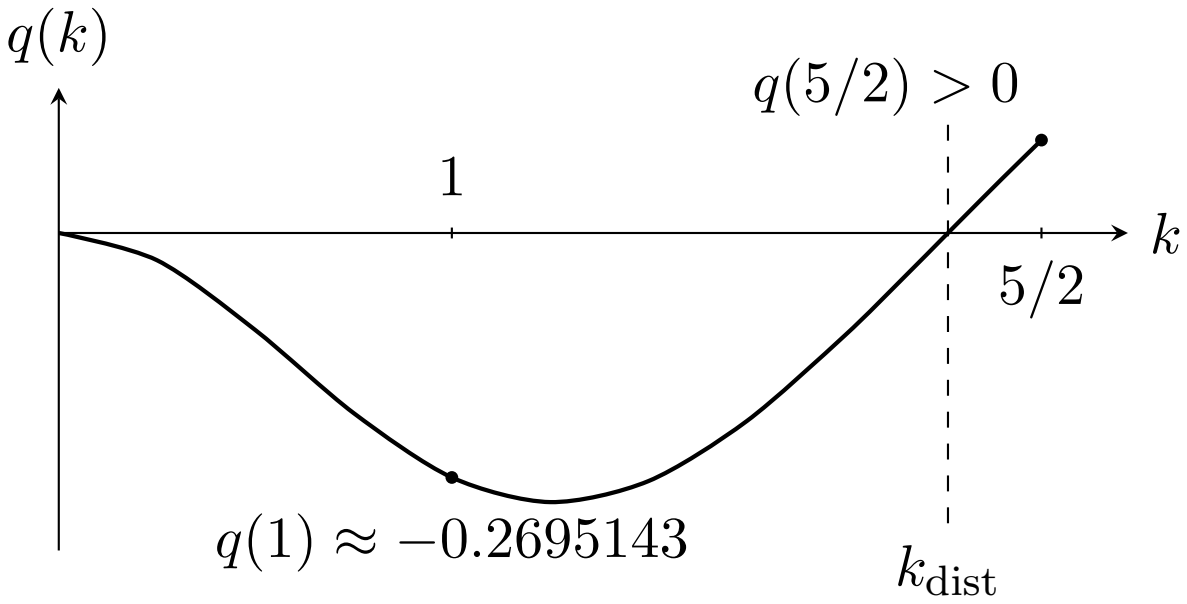
\begin{figure}[tb]
\centering
\begin{tikzpicture}[x=2.6cm,y=6cm,>=stealth,font=\small]
\draw[->] (0,0)--(2.72,0) node[right] {$k$};
\draw[->] (0,-0.35)--(0,0.16) node[above] {$q(k)$};
\draw[thick] plot[smooth] coordinates {
 (0,0) (0.25,-0.030054316150) (0.5,-0.106995256114)
 (0.75,-0.198490392517) (1,-0.269514327982)
 (1.25,-0.296683092572) (1.5,-0.273531884845)
 (1.75,-0.207425622391) (2,-0.112854723082)
 (2.15,-0.048983041434) (2.25,-0.005314926072)
 (2.30,0.016554816033) (2.4,0.059949658667) (2.5,0.102411303238)};
\draw[dashed] (2.26214249585,-0.32)--(2.26214249585,0.12);
\node[below] at (2.26214249585,-0.32) {$k_{\mathrm{dist}}$};
\fill (1,-0.269514327982) circle (1.2pt);
\node[below] at (1,-0.285) {$q(1)\approx-0.2695143$};
\fill (2.5,0.102411303238) circle (1.2pt);
\node[above left] at (2.5,0.105) {$q(5/2)>0$};
\draw (1,0.006)--(1,-0.006) node[above=4pt] {$1$};
\draw (2.5,0.006)--(2.5,-0.006) node[below] {$5/2$};
\end{tikzpicture}
\caption{Numerical guide to \(q(k)\), using values evaluated from the
positive Bessel series. The dashed line schematically locates the
certified interval in \eqref{eq:distance-endpoint-enclosures}. The dashed line marks the zero on the plot's scale. The proof uses the rational endpoint signs.}
\label{fig:distance-q-sign}
\end{figure}

Finally, let \(0<\beta\le\beta_{\mathrm{dist}}\) and choose the
unique \(k>0\) with \(\beta_D(k)=\beta\). Then
\(k\le k_{\mathrm{dist}}<\sqrt3\,\pi\) and \(q(k)\le0\), so the
monotonicity of \(R_k(z)/\sqrt{1+z}\) proved above gives, for \(s>1\),
\[
 \frac{R_k(s^2-1)}{s}<R_k(0)=\beta_D(k)=\beta.
\]
Equation~\eqref{eq:distance-shift} now gives
\(\mathcal Q_{\Omega,\beta,k}(v)<0\). The trial satisfies \(v\ge1\)
on \(\Omega\), so \(v\not\equiv0\). The Rayleigh quotient at \(v\) gives
\[
 \lam(\Omega,\beta)
 \le -k^2+\frac{\mathcal Q_{\Omega,\beta,k}(v)}
                  {\|v\|_{L^2(\Omega)}^2}
 <-k^2=\lam(D,\beta).
\]
When \(s=1\), isoperimetric equality gives a unit disk as \(O\).
Since \(|\Omega|=|O|=\pi\), every hole would have area $0$.
A nonempty hole of a Lipschitz domain has nonempty interior and
positive area, so there are no holes. Thus \(\Omega\) is a
translate of \(D\), proving the comparison and classifying equality.
\end{proof}

\subsection{The first disk--annulus crossing}\label{sec:annuli}

Both boundary circles now carry the same Robin condition. We first prove
that each annulus has one positive crossing, then isolate the earliest
one among all radii.

\begin{theorem}\label{thm:annulus}
For every \(a>0\) there is a unique \(\beta\left(a\right)>0\) at which
\(\lam\left(A_a,\beta\left(a\right)\right)=\lam\left(D,\beta\left(a\right)\right)\). The annulus lies strictly
below the disk at smaller positive Robin parameters and strictly above it
at larger ones. The minimum
\[
 \beta_c=\min_{a>0}\beta\left(a\right)
\]
is attained and satisfies \(\beta_c>\beta_{\mathrm{dist}}\).
Every annulus lies strictly below the disk for
\(0<\beta<\beta_c\). At \(\beta_c\), the radii attaining the minimum
are precisely the annular equality cases. Each such annulus
has a strictly larger first eigenvalue than the disk for every \(\beta>\beta_c\).
\end{theorem}

For \(a,k>0\), define the annular parameter \(\beta_a(k)\) by
\begin{equation}\label{eq:annulus-inverse-parameter}
 \beta_a(k)=
 \min_{\substack{v\in H^1(A_a)\\
                  \int_{\partial A_a}v^2\dd s=1}}
       \int_{A_a}\left(|\nabla v|^2+k^2v^2\right)\dd x .
\end{equation}
Equivalently, this is the minimum of the energy divided by the
squared boundary trace over all \(H^1\left(A_a\right)\) functions
with nonzero boundary trace. The numerator controls the squared
\(H^1(A_a)\) norm since \(k>0\). A bounded minimizing sequence has a
weakly convergent subsequence in \(H^1(A_a)\) whose traces converge
strongly in \(L^2(\partial A_a)\) by compactness of the trace.
The normalization passes to the limit and lower semicontinuity gives
a minimizer \(v=v_{a,k}\). Replacing \(v\) by \(|v|\) preserves both
integrals, so we choose \(v\ge0\).
Its Euler--Lagrange equation and the minimizing inequality are,
for every \(\psi\in H^1\left(A_a\right)\),
\[
 \int_{A_a}\left(\nabla v\cdot\nabla\psi+k^2v\psi\right)\dd x
   =\beta_a(k)\int_{\partial A_a}v\psi\dd s,
\]
\[
 \int_{A_a}\left(|\nabla\psi|^2+k^2\psi^2\right)\dd x
   \ge \beta_a(k)\int_{\partial A_a}\psi^2\dd s.
\]
The second inequality also holds when the boundary trace of
\(\psi\) vanishes, since in this case the boundary term is zero and the bulk energy is nonnegative.
Consequently \(v\) is a ground state at eigenvalue \(-k^2\) and is
positive in the annulus.

For every rotation \(Q\), \(v\circ Q\) is a positive normalized
ground state for the same problem, so simplicity gives
\(v\circ Q=v\). Hence \(v\) is radial. The simple first eigenvalue and the associated ground state depend differentiably on \(\beta\) by perturbation
of the Robin form \cite[Corollary~7.2]{Daners2013}. Differentiation
in \(\beta\) gives
\[
 \partial_\beta\lam(A_a,\beta)
 =-\frac{\int_{\partial A_a}v^2\dd s}{\int_{A_a}v^2\dd x}<0.
\]
The boundary integral is positive for the normalized minimizer.
The inverse function theorem therefore gives differentiability of
\(\beta_a(k)\) and of the positive boundary-normalized eigenfunction
\(v_{a,k}\) in \(k\), since \(\lam(A_a,\beta_a(k))=-k^2\).
Writing \(\dot v=\partial_kv\), differentiation of the normalization
gives \(\int_{\partial A_a}v\dot v\dd s=0\). Testing the displayed
Euler--Lagrange equation with \(\dot v\) consequently gives
\[
 \int_{A_a}\left(\nabla v\cdot\nabla\dot v+k^2v\dot v\right)\dd x=0.
\]
Differentiating the normalized energy and using the preceding
identity gives
\[
 \beta_a'(k)=2k\int_{A_a}v^2\dd x
  +2\int_{A_a}(\nabla v\cdot\nabla\dot v+k^2v\dot v)\dd x
  =2k\int_{A_a}v^2\dd x .
\]
For an arbitrary normalization of \(v\), this is
\begin{equation}\label{eq:derivative-annulus}
 \beta_a'(k)=2k\frac{\int_{A_a}v^2\dd x}{\int_{\partial A_a}v^2\dd s}.
\end{equation}

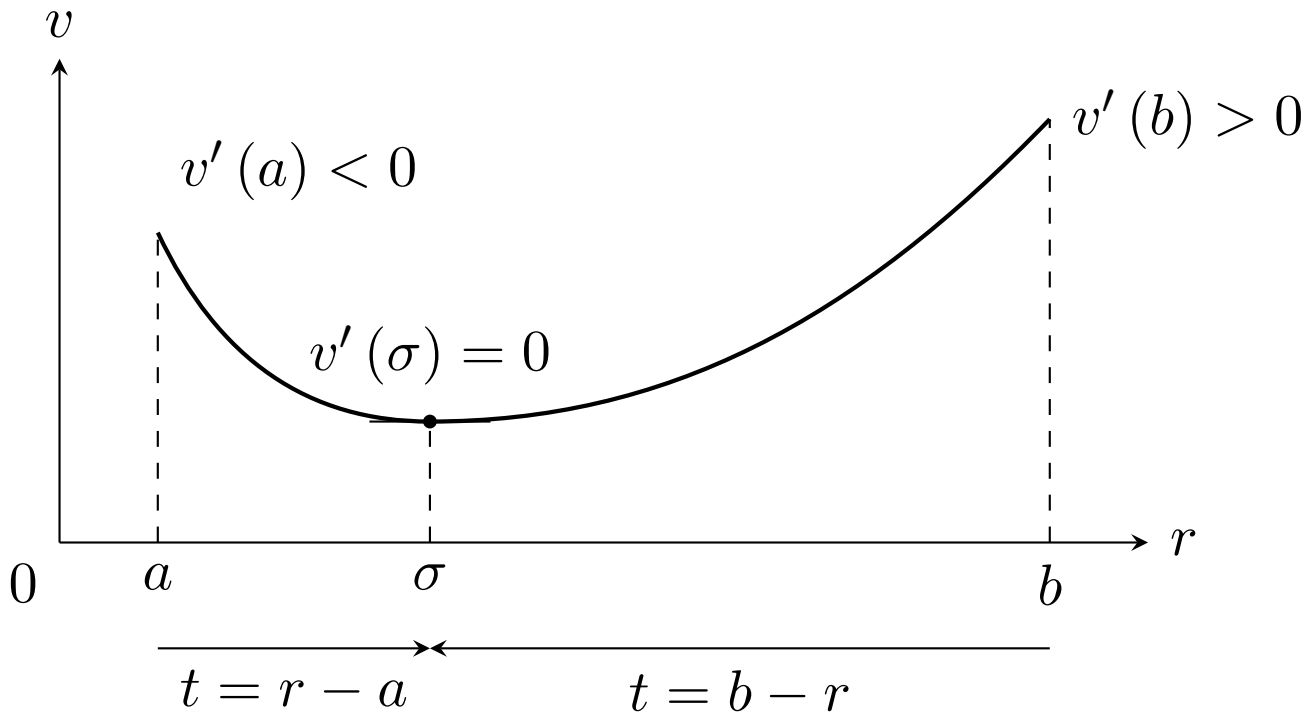
\begin{figure}[tb]
\centering
\begin{tikzpicture}[>=stealth,font=\small]
\draw[->] (0,0)--(7.2,0) node[right] {$r$};
\draw[->] (0,0)--(0,3.2) node[above] {$v$};
\node[below left] at (0,0) {$0$};
\draw[thick] (0.65,2.05) .. controls (1.05,1.2) and (1.65,0.8) .. (2.45,0.8)
 .. controls (4,0.8) and (5.25,1.45) .. (6.55,2.8);
\draw[dashed] (0.65,0)--(0.65,2.05);
\draw[dashed] (2.45,0)--(2.45,0.8);
\draw[dashed] (6.55,0)--(6.55,2.8);
\draw[thin] (2.05,0.8)--(2.85,0.8);
\fill (2.45,0.8) circle (1.3pt);
\node[above] at (2.45,0.9) {$v'\left(\sigma\right)=0$};
\node[above right] at (0.65,2.12) {$v'\left(a\right)<0$};
\node[right] at (6.55,2.8) {$v'\left(b\right)>0$};
\node[below] at (0.65,0) {$a$};
\node[below] at (2.45,0) {$\sigma$};
\node[below] at (6.55,0) {$b$};
\draw[->] (0.65,-0.7)--(2.45,-0.7) node[midway,below] {$t=r-a$};
\draw[->] (6.55,-0.7)--(2.45,-0.7) node[midway,below] {$t=b-r$};
\end{tikzpicture}
\caption{A schematic positive radial ground state \(v\) on the
annulus. Its unique minimum splits the profile into two layers, each
with a Robin boundary and a Neumann endpoint. The arrows give the
depth variables measured from the corresponding Robin circle.}
\label{fig:radial-minimum}
\end{figure}

Uniqueness follows from the sign of the derivative at each crossing. The next
lemma proves that every possible contact is transverse and has the
same orientation in the inverse spectral parameter.

\begin{lemma}\label{lem:crossing}
At every positive zero \(k\) of \(\beta_a-\beta_D\),
\(\beta_a'(k)-\beta_D'(k)>0\).
\end{lemma}
\begin{proof}
The positive radial solution \(v\) has a unique critical point
\(r=\sigma\in\left(a,b\right)\), a minimum. In fact
\(\left(r v'\right)'=k^2rv>0\) and \(v'\left(a\right)=-\beta_a(k)v\left(a\right)\),
\(v'\left(b\right)=\beta_a(k)v\left(b\right)\). Split at this point and use depth \(t\)
measured from the corresponding Robin circle towards \(\sigma\).
Figure~\ref{fig:radial-minimum} illustrates the two depth variables.
Each layer has length \(0<w<b-a=(a+b)^{-1}<1\). Dividing the
radial weight by the radius of the Robin circle gives
\(A\left(t\right)=1-t/b\) on the outer layer and \(A\left(t\right)=1+t/a\)
on the inner one. The corresponding quantities for the unit disk
are \(A_D\left(t\right)=1-t\), \(0\le t\le1\).

For a fixed layer let \(u\left(0\right)=1,\ u'\left(w\right)=0\) and
\(\left(Au'\right)'=k^2 A u\). The disk problem at the origin is taken
with the regular radial solution. Write \(\beta_{\mathrm{lay}}(k)=-u'\left(0\right)\).
Integrating \(\left(Au'\right)'=k^2Au\) from \(0\) to \(w\),
using \(A\left(0\right)=u\left(0\right)=1\) and
\(u'\left(w\right)=0\), yields the first identity below:
\begin{equation}\label{eq:layer-dtn}
 \beta_{\mathrm{lay}}(k)=k^2\int_0^w Au\dd t,\qquad
 \beta_{\mathrm{lay}}'(k)=2k\int_0^w Au^2\dd t .
\end{equation}
For the second identity, integration by parts first gives
\[
 \beta_{\mathrm{lay}}(k)=\int_0^w A\left(u'^2+k^2u^2\right)\dd t.
\]
Keep the layer length \(w\) fixed, and put \(\dot u=\partial_ku\).
Then \(\dot u\left(0\right)=0\), and differentiation gives
\[
 \begin{aligned}
 \beta_{\mathrm{lay}}'(k)
 &=2k\int_0^w Au^2\dd t
   +2\int_0^w\left(Au'\dot u'+k^2Au\dot u\right)\dd t\\
 &=2k\int_0^w Au^2\dd t+2\left[Au'\dot u\right]_0^w=2k\int_0^w Au^2\dd t.
 \end{aligned}
\]
For the disk, the endpoint contribution at the centre vanishes
because the disk weight is zero at the origin and the radial solution
is regular.

For either annular layer, write \(\kappa=-A'/A\), and let
\(\kappa_D=-A_D'/A_D\). The weights above give explicitly
\[
 \kappa_D(t)=\frac1{1-t},\qquad
 \kappa(t)=
 \begin{cases}
  \displaystyle\frac1{b-t},&\text{on the outer layer},\\[4pt]
  \displaystyle-\frac1{a+t},&\text{on the inner layer}.
 \end{cases}
\]
Since \(b>1\) and \(w<1\), these formulas imply
\(\kappa_D(t)>\kappa(t)\) for every \(0\le t\le w\).
The same weights also give \(A(t)>A_D(t)\) for \(0<t\le w\).

At a crossing, each annular layer and the disk have the same value
of \(\beta_{\mathrm{lay}}\). Set \(z=-u'/u\) and
\(z_D=-u_D'/u_D\).
The layer equation gives \(u''=k^2u+\kappa u'\). Hence
\[
 z'=-\frac{u''}{u}+\left(\frac{u'}{u}\right)^2
    =z^2+\kappa z-k^2.
\]
Thus \(z_D(0)=z(0)\). Put \(d=z_D-z\). Subtraction of the two
Riccati equations gives
\[
 d'=\left(z_D+z+\kappa_D\right)d
          +\left(\kappa_D-\kappa\right)z,\qquad d(0)=0.
\]
Moreover, integration from \(t\) to the Neumann endpoint gives
\[
 A(t)u'(t)=-k^2\int_t^w A(\xi)u(\xi)\dd\xi<0
 \qquad(0\le t<w),
\]
so \(z>0\) there. Variation of constants, using the strict
inequality \(\kappa_D>\kappa\) established above, now yields
\[
 d\left(t\right)=\int_0^t
 \exp\!\left(\int_\xi^t\left(z_D+z+\kappa_D\right)\dd\rho\right)
 \left(\kappa_D\left(\xi\right)-\kappa\left(\xi\right)\right)
 z\left(\xi\right)\dd\xi>0,\qquad 0<t\le w.
\]
The common normalization at \(t=0\) gives
\[
 \frac{u\left(t\right)}{u_D\left(t\right)}
   =\exp\!\left(\int_0^t d\left(\xi\right)\dd\xi\right)>1.
\]
At a crossing the first
identity in \eqref{eq:layer-dtn} reads
\(\int_0^w Au\dd t=\int_0^1 A_Du_D\dd t\).
Set \(c=u_D\left(w\right)>0\) and \(f\left(s\right)=s\left(s-c\right)\).
For \(0\le t\le w\), both \(u\left(t\right)\) and
\(u_D\left(t\right)\) are at least \(c\), and
\(f'\left(s\right)=2s-c>0\) for \(s\ge c\).
For \(w<t<1\), one has \(0<u_D\left(t\right)<c\), so
\(f\left(u_D\left(t\right)\right)<0\). Subtracting \(c\) times
the equality of the first moments therefore gives
\[
 \begin{aligned}
 \frac{\beta_{\mathrm{lay}}'(k)-\beta_D'(k)}{2k}
 &=\int_0^w Au^2\dd t-\int_0^1 A_Du_D^2\dd t\\
 &=\int_0^w\left(Af\left(u\right)-A_Df\left(u_D\right)\right)\dd t
   -\int_w^1 A_Df\left(u_D\right)\dd t>0.
 \end{aligned}
\]
Denote the derivatives for the inner and outer layers, with their
lengths fixed at the crossing, by \(\beta_{\mathrm{in}}'\) and \(\beta_{\mathrm{out}}'\).
Splitting the radial mass integral in
\eqref{eq:derivative-annulus} at \(\sigma\) gives
\[
 \beta_a'(k)
 =\frac{a v^2\left(a\right)\beta_{\mathrm{in}}'(k)
       +b v^2\left(b\right)\beta_{\mathrm{out}}'(k)}
       {a v^2\left(a\right)+b v^2\left(b\right)}
 >\beta_D'(k).
\]
No derivative of the splitting point is needed in this identity.
In particular, at every \(k_0>0\) satisfying
\(\beta_a\left(k_0\right)=\beta_D\left(k_0\right)\), it gives
\[
 \left(\beta_a-\beta_D\right)'\left(k_0\right)
 =\beta_a'\left(k_0\right)-\beta_D'\left(k_0\right)>0,
\]
which is the assertion of the lemma.

\end{proof}

\begin{proof}[Proof of Theorem~\ref{thm:annulus}]
We first determine the crossing for a fixed \(a>0\), then show
that a sequence of radii minimizing \(\beta(a)\) has a positive
finite limit.

\paragraph{Step 1. Signs at the small and large endpoints.}
At zero Robin parameter the normalized ground state of a
domain is the constant \(|\Omega|^{-1/2}\). Differentiating the
Rayleigh form with respect to the Robin parameter at this state yields
\[
 \left.\partial_\beta\lam\left(\Omega,\beta\right)\right|_{\beta=0}
 =-\frac{\Per\left(\Omega\right)}{|\Omega|}.
\]
For the annulus, \(|A_a|=\pi\) and
\(\Per\left(A_a\right)=2\pi\left(a+b\right)\), so
\[
 \lam\left(A_a,\beta\right)
   =-2\left(a+b\right)\beta+o\left(\beta\right)
 \quad\hbox{as }\beta\downarrow0.
\]
The constant trial in \eqref{eq:annulus-inverse-parameter} gives
\[
 0<\beta_a(k)\le\frac{k^2|A_a|}{\Per(A_a)}
                =\frac{k^2}{2(a+b)}.
\]
Thus \(\beta_a(k)\to0\), and substitution of
\(\beta=\beta_a(k)\) into the expansion, using
\(\lam\left(A_a,\beta_a(k)\right)=-k^2\), gives
\[
 \frac{k^2}{\beta_a(k)}=2\left(a+b\right)+o\left(1\right),
 \qquad
 \frac{\beta_a(k)}{k^2}\longrightarrow
       \frac{1}{2\left(a+b\right)}.
\]
The same calculation for the unit disk gives
\(\beta_D(k)/k^2\to1/2\), also evident from the series for \(I_0,I_1\).
Since \(a+b>1\),
\[
 \beta_a(k)-\beta_D(k)
 =\left(\frac{1}{2\left(a+b\right)}-\frac12\right)k^2+o(k^2)<0
\]
for all sufficiently small \(k>0\).

For large Robin parameters, the first two terms on a smooth planar domain
are \(-\beta^2-\beta\kappa_{\max}\), where \(\kappa_{\max}\) is
the largest signed boundary curvature, taken positive on the outer
circle \cite{Pankrashkin2013,PankrashkinPopoff2015}. The unit disk has
curvature \(1\), and the annulus has curvatures \(1/b\) and \(-1/a\).
Consequently the disk and annulus asymptotics
\cite[Theorem~3]{FreitasKrejcirik2015} are
\[
 \lam\left(D,\beta\right)=-\beta^2-\beta+o\left(\beta\right),\qquad
 \lam\left(A_a,\beta\right)=-\beta^2-\beta/b+o\left(\beta\right).
\]
Because \(b>1\), the fixed annulus eventually has a larger first
eigenvalue than the disk.

\paragraph{Step 2. A unique transverse crossing.}
For \(f(k)=\beta_a(k)-\beta_D(k)\),
strict decrease of \(\lambda_1(A_a,\beta)\) in \(\beta\) gives
\[
 \operatorname{sgn}\!\left(\lam\left(A_a,\beta_D(k)\right)+k^2\right)
   =\operatorname{sgn}f(k),
 \qquad \lam\left(A_a,\beta_a(k)\right)=-k^2.
\]
The endpoint signs from Step~$1$, together with
\(\beta_D(k)\to+\infty\) as \(k\to+\infty\), therefore imply that
\(f\) has a positive zero. Lemma~\ref{lem:crossing} gives
\(f'(k)>0\) at every such zero.
To prove uniqueness, suppose that \(k_1<k_2\) were two zeros.
Their positive derivatives give \(k_1<k_L<k_R<k_2\) with
\(f(k_L)>0>f(k_R)\). Define
\[
 k_0=\inf\{\kappa\in[k_L,k_R]:f(\kappa)\le0\}.
\]
By continuity \(k_L<k_0<k_R\), \(f(k_0)=0\), and \(f(k_0-h)>0\)
for sufficiently small \(h>0\). Consequently
\[
 f'(k_0)=\lim_{h\downarrow0}\frac{f(k_0)-f(k_0-h)}{h}\le0,
\]
contrary to Lemma~\ref{lem:crossing}. This proves the unique
crossing and the change of sign for fixed \(a\).

\paragraph{Step 3. Continuity of the crossing parameter.}
On a compact interval of positive \(a\), the substitution
\(r=a+\left(\sqrt{1+a^2}-a\right)t\), \(0<t<1\),
pulls the radial Robin form back to a fixed interval with smooth,
uniformly positive bulk weights. Its simple first eigenvalue
is therefore continuously differentiable in \(a\) and \(\beta\).
The derivative in \(\beta\) was shown to be strictly negative at
each crossing. The inverse function theorem makes \(\beta_a(k)\)
continuously differentiable jointly in \(\left(a,k\right)\).
Set \(G\left(a,k\right)=\beta_a(k)-\beta_D(k)\).
At the unique positive zero of \(G(a,\cdot)\), Lemma~\ref{lem:crossing} gives
\(G_k>0\). The implicit function theorem consequently provides
a continuously differentiable crossing parameter \(k=k\left(a\right)\),
and hence \(\beta\left(a\right)=\beta_D(k(a))\).
The local functions agree on overlaps because the positive crossing
is unique for each \(a\). In particular, \(\beta\left(a\right)\)
is continuous on \(\left(0,+\infty\right)\).

\paragraph{Step 4. Compactness of the crossing radii.}
Choose one radius \(a_0>0\) and a finite number \(B>\beta(a_0)\).
A minimizing sequence \(\beta_j=\beta(a_j)\) can be chosen with
\(\beta_j\le B\). Theorem~\ref{thm:distance} places every first
crossing strictly above \(\beta_{\mathrm{dist}}\), since an annulus
is a non-disk domain. Thus
\(\beta_j\in[\beta_{\mathrm{dist}},B]\). Since \(\beta_D\) is
strictly increasing from \(0\) to \(+\infty\), the spectral
parameters defined by \(\beta_D(k_j)=\beta_j\) lie in a compact
interval \(K\subset(0,+\infty)\). We show that the corresponding
radii remain in a compact subset of \((0,+\infty)\).

The constant trial function gives
\begin{equation}\label{eq:large-radius}
 \lam\left(A_a,\beta\right)\le -2\beta\left(a+b\right).
\end{equation}
At a crossing, \(\lam(A_{a_j},\beta_j)=-k_j^2\), so
\eqref{eq:large-radius} yields
\[
 a_j+\sqrt{1+a_j^2}\le\frac{k_j^2}{2\beta_j}
   \le\max_{k\in K}\frac{k^2}{2\beta_D(k)}.
\]
The right-hand side is finite. Since
\(a_j+\sqrt{1+a_j^2}>2a_j\), the radii are bounded above.

To bound the radii away from zero, take \(\beta=\beta_D(k)\) and use
the disk profile from \eqref{eq:disk-robin-parameter} as the
trial \(v(r)=\phi_k(r/b)\) for \(a<r<b\). The substitution
\(t=r/b\) changes the bulk interval to \([a/b,1]\). Extending it
to \([0,1]\) increases the nonnegative bulk integral. In the shifted
form \eqref{eq:distance-shift}, use also \(\phi_k(1)=1\) and
\(\phi_k(a/b)\ge\phi_k(0)\) to obtain
\[
 \begin{aligned}
 \frac{\mathcal Q_{A_a,\beta,k}\left(v\right)}{2\pi}
 &=\int_a^b r\left(b^{-2}\phi_k'^2\left(r/b\right)
                   +k^2\phi_k\left(r/b\right)^2\right)\dd r
    -\beta b-\beta a\phi_k\left(a/b\right)^2\\
 &\le\int_0^1 t\left(\phi_k'^2\left(t\right)
                     +k^2b^2\phi_k^2\left(t\right)\right)\dd t
       -\beta b-\beta a\phi_k\left(0\right)^2\\
 &=\beta\left(1-b\right)
     +k^2a^2\int_0^1 t\phi_k\left(t\right)^2\dd t
     -\beta a\phi_k\left(0\right)^2.
 \end{aligned}
\]
In the last line we used \(b^2=1+a^2\) and the disk energy identity
\[
 \int_0^1t(\phi_k'^2+k^2\phi_k^2)\dd t
 =[t\phi_k\phi_k']_0^1=\phi_k'(1)=\beta .
\]
For the compact spectral interval \(K\) fixed above, let
\[
 C_K=\max_{k\in K}k^2\int_0^1t\phi_k\left(t\right)^2\dd t,
 \qquad c_K=\min_{k\in K}\beta_D(k)\phi_k^2\left(0\right)>0.
\]
The displayed upper bound is at most \(C_Ka^2-c_Ka<0\)
when \(0<a<c_K/C_K\), uniformly for \(k\in K\).

At a crossing, \(\lam(A_a,\beta_D(k))+k^2=0\), so the shifted
form is nonnegative on \(H^1(A_a)\). The strictly negative trial
value above therefore excludes
\(0<a_j<c_K/C_K\).

\paragraph{Step 5. Attainment and the strict threshold gap.}
The two radius bounds allow a subsequence such that
\(a_j\to a_*\in\left(0,+\infty\right)\) and
\(\beta_j\to\beta_*\ge\beta_{\mathrm{dist}}\).
We verify the eigenvalue continuity needed to pass to the limit
directly from the radial variational problem. Put
\(b=\sqrt{1+a^2}\), \(\ell=b-a\), and
\(r=a+\ell t\). The radial Robin quotient becomes
\[
 \frac{\displaystyle\int_0^1\frac{a+\ell t}{\ell}|\psi'|^2\dd t
             -\beta\left(a\psi\left(0\right)^2+b\psi\left(1\right)^2\right)}
      {\displaystyle\int_0^1\ell\left(a+\ell t\right)|\psi|^2\dd t}.
\]
On the compact set of admissible radii, the radial bulk weights
are uniformly positive and continuous in \(a\). For a convergent sequence of parameters in this compact set, a fixed
minimizer at the limit bounds the \(\limsup\) of the infima.
For the \(\liminf\), normalize the minimizing functions by the
denominator. The trace estimate
\[
 |\psi(0)|^2+|\psi(1)|^2
 \le\epsilon\|\psi'\|_2^2+C_\epsilon\|\psi\|_2^2
\]
allows \(\epsilon\) to be chosen uniformly so that the negative
boundary contribution absorbs at most half of the positive Dirichlet
term. Mass normalization bounds \(\|\psi\|_2\), while a fixed trial
function bounds the minimizing energies above. The minimizing functions
are therefore bounded in \(H^1(0,1)\).
Weak \(H^1\) and strong \(C[0,1]\) subsequential convergence preserve
the mass and boundary terms. Lower semicontinuity bounds the limiting
Dirichlet term, so the first eigenvalue is continuous in \((a,\beta)\).
Passing to the limit in
\(\lam\left(A_{a_j},\beta_j\right)=\lam\left(D,\beta_j\right)\)
therefore gives
\(\lam\left(A_{a_*},\beta_*\right)=\lam\left(D,\beta_*\right)\).
The unique crossing for \(a_*\) is consequently \(\beta_*\), so
the infimum is attained. If \(\beta_*=\beta_{\mathrm{dist}}\),
Theorem~\ref{thm:distance} would make the annulus a disk, a contradiction.
Hence the attained minimum is strictly larger than
\(\beta_{\mathrm{dist}}\).

The remaining assertions follow from the signs at the
unique crossing of each fixed annulus.
\end{proof}

\begin{proposition}\label{prop:critical-annulus}
Among the area-\(\pi\) annuli \(A_a\), the minimum crossing parameter
\(\beta_c=\min_{a>0}\beta(a)\) is attained at exactly one radius
\(a_c\). With \(k_c=\beta_D^{-1}(\beta_c)\), the triple
\((a_c,k_c,\beta_c)\) satisfies the certified enclosures
\eqref{eq:annulus-certified-contact}. At \(\beta=\beta_c\), equality
with the disk occurs only for \(A_{a_c}\). This fixed annulus has a
strictly larger first eigenvalue than the disk for every
\(\beta>\beta_c\).
\end{proposition}

\begin{proof}
Theorem~\ref{thm:annulus} gives existence of a minimizing radius.
We first derive the equations for a minimizing contact and bound the range of the two parameters. The interval calculation then isolates a unique zero in the resulting rectangle.

\paragraph{Step 1. Contact equations and stationarity.}

At fixed \(k\), write \(\beta_D\) for the value \(\beta_D(k)\) in
\eqref{eq:disk-robin-parameter}.
Put \(x_D=k^2-\beta_D^2\) and \(b=\sqrt{1+a^2}\).
On \(a<r<b\), solve \(u''+u'/r=k^2u\) with \(u\left(a\right)=1\) and \(u'\left(a\right)=-\beta_D\).
To verify positivity, put \(v_D=\beta_D/k=I_1(k)/I_0(k)\) and
\[
 c_I=K_1(ka)-v_DK_0(ka),\qquad
 c_K=I_1(ka)+v_DI_0(ka).
\]
The integral representations give \(0<v_D<1\) and
\(K_1(z)>K_0(z)>0\) for \(z>0\), so \(c_I,c_K>0\).
The Wronskian identity and the derivative formulas are
\[
 I_0(z)K_1(z)+I_1(z)K_0(z)=\frac1z,\qquad
 I_0'=I_1,\quad K_0'=-K_1
\]
\cite[Eqs.~(10.28.2) and~(10.29.3)]{DLMF}. Consequently
\begin{equation}\label{eq:annulus-positive-solution}
 u(r)=ka\bigl[c_II_0(kr)+c_KK_0(kr)\bigr]>0.
\end{equation}
Indeed, substitution at \(a\) gives \(u(a)=1\) and
\[
 u'(a)=k^2a\bigl[c_II_1(ka)-c_KK_1(ka)\bigr]
       =-k^2av_D\bigl[I_0(ka)K_1(ka)+I_1(ka)K_0(ka)\bigr]
       =-\beta_D.
\]
Thus \eqref{eq:annulus-positive-solution} is the prescribed initial-value solution.

Write \(U=u\left(b\right)\), \(F=u'\left(b\right)/U-\beta_D\) and
\[
 D_i=x_D+\beta_D/a,\qquad D_o=x_D-\beta_D/b,\qquad H=D_oU^2-D_i.
\]
The residual \(F\) measures the failure of the outer Robin
condition, while \(H\) detects stationarity with respect to the hole
radius at a crossing.

For a smooth real-valued trial \(v\), the product rule gives
\[
 |\nabla v|^2=u^2|\nabla(v/u)|^2+\nabla u\cdot\nabla(v^2/u).
\]
Integrating the last term by parts with \(\Delta u=k^2u\) cancels
the bulk term \(k^2v^2\). The remaining boundary density is
\((\partial_\nu u/u-\beta_D)v^2\), which vanishes on the inner
circle and is \(Fv^2\) on the outer circle. Thus, by density in
\(H^1(A_a)\),
\[
\begin{aligned}
 &\int_{A_a}\left(|\nabla v|^2+k^2v^2\right)\dd x
       -\beta_D\int_{\partial A_a}v^2\dd s\\
 &\qquad=\int_{A_a}u^2\left|\nabla\left(v/u\right)\right|^2\dd x
       +F\int_{|x|=b}v^2\dd s .
\end{aligned}
\]
Thus \(F\) and \(\lambda_1\left(A_a,\beta_D\right)+k^2\) have the same sign,
including zero. For \(F\le0\), the trial \(v=u\) makes the gradient term vanish
and gives a shifted energy of sign \(F\). If \(F=0\), the right side
is nonnegative for every trial. If \(F>0\) and the minimum shifted
Rayleigh quotient were zero, a corresponding minimizer \(v\not\equiv0\) would satisfy
\[
 \nabla(v/u)=0,\qquad \int_{|x|=b}v^2\dd s=0.
\]
The first condition gives \(v=c u\) for a constant \(c\), and the
second then gives \(c=0\) since \(u(b)>0\). This contradiction
gives strict positivity.

We next relate stationarity of the crossing parameter to the
residuals \(F,H\). Throughout the next calculation \(k\) is fixed
when differentiating in \(a\). Put \(w=\partial_a u\), where the
derivative is taken at a fixed radial coordinate. Differentiating
the initial conditions at the moving endpoint gives
\(w(a)+u'(a)=0\) and \(w'(a)+u''(a)=0\), hence
\[
 w\left(a\right)=\beta_D,\qquad
 w'\left(a\right)=-\left(k^2+\beta_D/a\right).
\]
Since \((ru')'=k^2ru\) and \((rw')'=k^2rw\), the derivative of
the weighted Wronskian is
\[
 \left[r(uw'-u'w)\right]'=u(rw')'-w(ru')'=0 .
\]
At \(r=a\) the constant is
\(a(-k^2-\beta_D/a+\beta_D^2)=-aD_i\), so
\(uw'-u'w=-aD_i/r\).

The derivatives of \(u(b)\) and \(u'(b)\) along the moving endpoint
are \(w(b)+b_a u'(b)\) and \(w'(b)+b_a u''(b)\), with \(b_a=a/b\).
Since \(\beta_D\) is fixed when \(a\) varies, the quotient rule gives
\[
 F_a=\frac{(uw'-u'w)(b)}{U^2}
     +b_a\left[\frac{u''(b)}{U}-\left(\frac{u'(b)}{U}\right)^2\right].
\]
Now \(u'(b)/U=\beta_D+F\) and the radial equation gives
\(u''(b)/U=k^2-(\beta_D+F)/b\). Substitution and the definitions
of \(D_o,H\) yield
\begin{equation}\label{eq:annulus-contact-a-derivative}
 \begin{aligned}
 F_a
 &=-\frac{aD_i}{bU^2}
   +\frac ab\left[k^2-\frac{\beta_D+F}{b}-\left(\beta_D+F\right)^2\right]\\
 &=\frac ab\left[\frac{H}{U^2}-\left(2\beta_D+b^{-1}\right)F-F^2\right].
 \end{aligned}
\end{equation}
To differentiate the equation \(F=0\) defining a crossing, we also
need the derivative \(F_k\). Let \(\zeta=\partial_k u\), keeping
\(a\) and the radial coordinate fixed. Then
\[
 \zeta\left(a\right)=0,\quad \zeta'\left(a\right)=-\beta_D'\left(k\right),
 \qquad
 \left[r\left(u\zeta'-u'\zeta\right)\right]'=2kru^2.
\]
At the lower endpoint,
\(a(u\zeta'-u'\zeta)(a)=-a\beta_D'(k)\).
At the upper endpoint, \(b\) is fixed when \(k\) varies, so
\[
 (u\zeta'-u'\zeta)(b)
 =U^2\partial_k\bigl(u'(b)/U\bigr)
 =U^2\bigl(F_k+\beta_D'(k)\bigr).
\]
Integrating the Wronskian derivative and subtracting these endpoint
values therefore gives
\[
 bU^2\left(F_k+\beta_D'\left(k\right)\right)+a\beta_D'\left(k\right)
   =2k\int_a^b ru^2\dd r.
\]
At a crossing, \(u\) is the annular ground state with boundary
values \(1,U\). By \eqref{eq:derivative-annulus},
\(\beta_a'(k)=2k\int_a^b ru^2\dd r/(a+bU^2)\). Therefore
\[
 \begin{aligned}
 bU^2 F_k
 &=2k\int_a^b ru^2\dd r-\beta_D'\left(k\right)\left(a+bU^2\right)\\
 &=\left(a+bU^2\right)
       \left(\beta_a'(k)-\beta_D'(k)\right)>0.
 \end{aligned}
\]
The last sign is precisely Lemma~\ref{lem:crossing}.
Write \(k(a)\) for the spectral parameter along the crossing curve. The implicit equation \(F\left(a,k\left(a\right)\right)=0\)
and the preceding strict sign imply
\[
 k'\left(a\right)=-\frac{F_a}{F_k},\qquad
 \beta'\left(a\right)=\beta_D'\left(k\left(a\right)\right)k'\left(a\right)
   =-\beta_D'\left(k\left(a\right)\right)\frac{F_a}{F_k}.
\]
The attained global minimum is at a positive, finite radius. Thus
\(\beta'\left(a\right)=0\) there. Since \(\beta_D'>0\) and \(F_k>0\),
we obtain \(F_a=0\), and at \(F=0\) the formula for \(F_a\) gives
\[
 0=F_a=\frac{aH}{bU^2},\qquad\hbox{hence }F=H=0.
\]
This proves the stationarity assertion used in the contact calculation.

\paragraph{Step 2. A compact search rectangle.}
We first confine every minimizing contact to a compact rectangle.
To bound \(k_c\) from above, we test the competitor \(A_{1/8}\). The positive Bessel series with outward rational rounding,
as implemented in \texttt{verify\_upper\_face.cjs}, give
\[
 9.62372654324\times10^{-6}
 <F\left(\frac18,4.65\right)
 <9.62372654326\times10^{-6}.
\]
By the ground-state transformation above,
\(\lam\left(A_{1/8},\beta_D\left(4.65\right)\right)>
\lam\left(D,\beta_D\left(4.65\right)\right)\).
Theorem~\ref{thm:annulus} therefore places the unique crossing
for this radius below \(\beta_D\left(4.65\right)\):
\[
 \beta_c\le\beta\left(\frac18\right)<\beta_D\left(4.65\right).
\]
As \(\beta_D\) is strictly increasing, every minimizing contact has
\(k_c=\beta_D^{-1}\left(\beta_c\right)<4.65\).

For a fixed \(0<k\le4.65\), use the disk profile
\(\phi(r)=I_0(kr)/I_0(k)\) as the annular trial \(v(r)=\phi(r/b)\).
The change \(t=r/b\), positivity of the omitted integral on
\([0,a/b]\), and \(\phi(a/b)\ge\phi(0)=I_0(k)^{-1}\) give
\[
\begin{aligned}
 \frac{\mathcal Q_{A_a,\beta_D,k}(v)}{2\pi}
 &\le\int_0^1t\bigl(\phi'(t)^2+k^2b^2\phi(t)^2\bigr)\dd t
       -\beta_Db-\frac{\beta_Da}{I_0(k)^2}\\
 &=\beta_D(1-b)+k^2a^2\int_0^1t\phi(t)^2\dd t
       -\frac{\beta_Da}{I_0(k)^2}\\
 &=\beta_D(1-b)+\frac{a^2x_D}{2}
       -\frac{\beta_Da}{I_0(k)^2}.
\end{aligned}
\]
Here the disk energy is \(\beta_D\), as shown above. For the mass
identity in the last line, the Bessel derivative formulas give
\[
 \frac{\dd}{\dd r}\left\{\frac{r^2}{2}
       \bigl[I_0(kr)^2-I_1(kr)^2\bigr]\right\}=rI_0(kr)^2.
\]
Its lower endpoint is zero. Integrating and dividing by \(I_0(k)^2\)
therefore yields
\[
 k^2\int_0^1r\phi(r)^2\dd r
 =\frac{k^2}{2}\left(1-\frac{I_1(k)^2}{I_0(k)^2}\right)
 =\frac{k^2-\beta_D^2}{2}=\frac{x_D}{2}.
\]
To justify the bounds used here, write
\(h\left(k\right)=\sqrt{1+k^2}-1\). The expansions
\[
 \beta_D\left(k\right)=\frac{k^2}{2}-\frac{k^4}{16}+O\left(k^6\right),
 \qquad h\left(k\right)=\frac{k^2}{2}-\frac{k^4}{8}+O\left(k^6\right)
\]
give \(\beta_D>h\) for small \(k>0\). At any positive contact
\(\beta_D=h\), the Riccati equation \(\beta_D'=k-\beta_D^2/k\) would give
\[
 \left(\beta_D-h\right)'=\frac{2h}{k}-\frac{k}{h+1}
   =\frac{h^2}{k\left(h+1\right)}>0.
\]
A first contact from above is therefore impossible, proving
\(\beta_D>h\) for all \(k>0\). It follows that
\(x_D=k^2-\beta_D^2<k^2-h^2=2h<2\beta_D\).
Since \(I_0\left(4.65\right)<20\), for \(0<a\le1/400\) the
trial bound is strictly smaller than
\[
 \beta_D\left(1-b\right)+\beta_D a^2-\frac{\beta_D a}{400}<0.
\]
We also claim that every \(a\ge1.13\) is excluded by the constant
trial. The endpoint bounds in Table~\ref{tab:annulus-face-bounds},
proved below, give
\[
 a+b\ge1.13+\sqrt{2.2769}>2.63,
 \qquad
 \frac{k^2}{2\beta_D(k)}
 \le\frac{4.65^2}{2\beta_D(4.65)}<2.63.
\]
Indeed, \(2.2769>1.5^2\), and these inequalities make
\(-2\beta_D(a+b)<-k^2\) in the constant-trial bound
\eqref{eq:large-radius}. The required monotonicity of
\(k^2/(2\beta_D(k))\) follows directly from the positive Bessel series. With \(X=k^2/4\), set
\[
 P\left(X\right)=\sum_{n=0}^{+\infty}\frac{X^n}{\left(n!\right)^2},
 \qquad Q\left(X\right)=\sum_{n=0}^{+\infty}\frac{X^n}{n!\left(n+1\right)!}.
\]
Then \(k^2/\left(2\beta_D\right)=P/Q\). If \(A_n=1/\left(n!\right)^2\)
and \(B_n=1/\left(n!\left(n+1\right)!\right)\), then
\(A_n/B_n=n+1\), so
\[
 P'Q-PQ'=\sum_{m>n\ge0}\left(m-n\right)
            \left(A_mB_n-A_nB_m\right)X^{m+n-1}>0,
 \qquad X>0.
\]
All series converge absolutely, which justifies their multiplication
and differentiation.

At the lower face, Table~\ref{tab:annulus-face-bounds} gives
\(\beta_D(2.25)<1.66<\beta_{\mathrm{dist}}\), where the second
inequality follows from \eqref{eq:distance-endpoint-enclosures}.
Since \(\beta_D\) is increasing, Theorem~\ref{thm:distance}
therefore gives strict comparison at that face and below it.
Together with the strict upper spectral bound and the two radius
exclusions just proved, this places every minimizing contact in
the interior of the compact rectangle
\begin{equation}\label{eq:annulus-contact-search-region}
 \left[0.0025,1.13\right]\times\left[2.25,4.65\right].
\end{equation}

We now give the series and remainder bounds used to verify the
endpoint exclusions and enclose the contact equations on
\eqref{eq:annulus-contact-search-region}.

Use outward interval arithmetic at scale \(10^{30}\). Each operation
rounds the two interval endpoints outwards by integer floor and ceiling.
For \(z>0\), set \(X=z^2/4\), let \(t_0=1\),
\(t_n=t_{n-1}X/n^2\), and set \(s_0=0,\ s_n=s_{n-1}+1/n\).
Consider the four absolutely convergent series
\[
 S_0=\sum_{n=0}^{+\infty}t_n,\quad
 S_1=\sum_{n=0}^{+\infty}2nt_n,\quad
 S_2=\sum_{n=0}^{+\infty}s_nt_n,\quad
 S_3=\sum_{n=0}^{+\infty}2ns_nt_n.
\]
For each series we sum through \(n=30\) and bound the positive tail.
All Bessel arguments on the rectangle satisfy
\(0<z\le4.65\sqrt{1+1.13^2}<8\), so \(X<16\) and
\(32X/31^3<512/31^3<1\). For \(0\le j\le3\), \(n\ge31\),
\[
 \frac{(n+1)^jt_{n+1}}{n^jt_n}
 =\frac{X(n+1)^{j-2}}{n^j}
 \le\frac{X(n+1)}{n^3}\le\frac{32X}{31^3}.
\]
Thus \(T_j=31^jt_{31}/(1-32X/31^3)\) bounds the tail of
\(\sum n^jt_n\). Since \(s_n\le n\), the four omitted sums are
bounded by \(T_0,2T_1,T_1,2T_2\), respectively.

Put \(L(z)=\log(z/2)+\gamma\). The Bessel series
\cite[Eqs.~(10.25.2) and~(10.31.2)]{DLMF} give
\[
 I_0(z)=S_0,\qquad I_1(z)=S_1/z,\qquad K_0(z)=S_2-L(z)S_0.
\]
Termwise differentiation gives \(zS_0'=S_1\),
\(zS_2'=S_3\), and \(L'(z)=1/z\). Hence
\[
 K_1(z)=-K_0'(z)=\frac{S_0-S_3+L(z)S_1}{z}.
\]
In these formulas we substitute the finite sums with their tail
intervals and the outward enclosure of \(L(z)\).

For \(I_\nu\), \(\nu=0,1\), on a positive interval, use the
increasing endpoint evaluations of the positive series for \(I_\nu\).
For \(K_\nu\), evaluate at the interval endpoints using
monotone decrease. For \(\beta_D\left(k\right)\) and \(\beta_D\left(k\right)/k\) use the increasing
endpoint evaluations. The latter is the derivative of the strictly
convex function \(\log I_0\left(k\right)\).

To evaluate \(\log z\), take \(z=2^m v\), \(1\le v<2\), and
\(\theta=\left(v-1\right)/\left(v+1\right)\). The $45$ terms
\(2\sum_{j=0}^{44}\theta^{2j+1}/\left(2j+1\right)\) give \(\log v\) with
nonnegative remainder at most \(2\theta^{91}/\left(91\left(1-\theta^2\right)\right)\).
Use \(\theta=1/3\) for \(\log 2\).

Euler's constant and the Bernoulli numbers are defined by
\[
 \gamma=\lim_{N\to+\infty}\left(\sum_{n=1}^N\frac1n-\log N\right),
 \qquad
 \frac{t}{e^t-1}=\sum_{n=0}^{+\infty}B_n\frac{t^n}{n!}
 \quad(|t|<2\pi)
\]
\cite[Eqs.~(5.2.3) and~(24.2.1)]{DLMF}.
To enclose \(\gamma\) rationally, recall that the
digamma function is \(\psi(z)=\Gamma'(z)/\Gamma(z)\). The identities
\(\psi(1)=-\gamma\) and \(\psi(z+1)=\psi(z)+1/z\) imply
\[
 \psi(100)=s_{100}-\frac1{100}-\gamma.
\]
For positive \(z\), the $7$-term Bernoulli expansion with remainder is
\[
 \psi(z)=\log z-\frac1{2z}
       -\sum_{m=1}^7\frac{B_{2m}}{2m z^{2m}}+R_7(z),
 \qquad
 |R_7(z)|\le\frac{|B_{16}|}{16z^{16}}.
\]
The digamma expansion and the first-omitted-term bound on the positive real
axis are given in \cite[Eq.~(5.11.2) and Section~5.11(ii)]{DLMF}.
Substituting \(z=100\) and the preceding recurrence gives
\[
 \gamma=s_{100}-\log100-\frac1{200}
       +\sum_{m=1}^7\frac{B_{2m}}{2m100^{2m}}-R_7(100).
\]
Evaluate the finite terms and bound the omitted term \(R_7(100)\) in absolute value by
\(3617/(510\cdot16\cdot100^{16})\), since \(B_{16}=-3617/510\).
The Bernoulli inputs used in that finite expression are
\[
 (B_2,B_4,\ldots,B_{14})
  =(1/6,-1/30,1/42,-1/30,5/66,-691/2730,7/6).
\]
Together with the positive-series tails already specified, this
gives an entirely rational enclosure of the constants entering
the Bessel series \cite[Sections~10.25 and~10.31]{DLMF}.

Table~\ref{tab:annulus-face-bounds} records the endpoint estimates
used to restrict the annular contact calculation to the stated
rectangle. To obtain each row, enclose \(I_0(k)\) and
\(G(k)=kI_1(k)\) by the positive sums and tails above, then use
\[
 \underline\beta_D=\frac{\underline G}{\overline I_0}
 \le\beta_D(k)\le
 \frac{\overline G}{\underline I_0}=\overline\beta_D,\qquad
 \frac{k^2}{2\overline\beta_D}
 \le\frac{k^2}{2\beta_D(k)}
 \le\frac{k^2}{2\underline\beta_D}.
\]
The accompanying \texttt{verify\_endpoint\_tables.py} independently
checks all four rows by exact \texttt{Fraction} arithmetic, using
positive-series sums through \(n=30\) and rational geometric tail bounds.
\begin{table}[tb]
\centering
\caption{Rational enclosures at the spectral endpoints of the
annular contact rectangle.}
\label{tab:annulus-face-bounds}
\small
\setlength{\tabcolsep}{4pt}
\begin{tabular}{c|c}
\hline
Quantity & Enclosure\\\hline
\(\beta_D\left(2.25\right)\) & \(\left[1.65339101785320,1.65339101785321\right]\)\\
\(I_0\left(4.65\right)\) & \(\left[19.95533,19.95534\right]\)\\
\(\left(4.65\right)^2/\left(2\beta_D\left(4.65\right)\right)\) & \(\left[2.62836,2.62838\right]\)\\
\(\beta_D\left(4.65\right)\) & \(\left[4.11329,4.11330\right]\)\\
\hline
\end{tabular}
\end{table}
In particular, they give \(\beta_D\left(2.25\right)<1.66\),
\(I_0\left(4.65\right)<20\), and
\(4.65^2/\left(2\beta_D\left(4.65\right)\right)<2.63\), as required
in the preceding exclusions.

\paragraph{Step 3. Global interval exclusion.}
Every minimizing contact lies in \eqref{eq:annulus-contact-search-region}
and satisfies \(F=H=0\). The global interval check confines all
possible zeros to a smaller rectangle by enclosing \(H\) and a
rescaled version of \(F\).

Differentiate the positive solution \eqref{eq:annulus-positive-solution}
at \(r=b\), using \(I_0'=I_1\) and \(K_0'=-K_1\):
\[
 u'(b)=k^2a[c_I I_1(kb)-c_KK_1(kb)].
\]
Subtract \(\beta_DU\), with \(U=u(b)\) from
\eqref{eq:annulus-positive-solution}. Since
\(u'(b)-\beta_DU=UF\) and \(\beta_D/k=v_D\), the residual
\(\mathcal R=UF/\left(k^2a\right)\) is
\[
 \mathcal R=c_I\left(I_1\left(kb\right)-v_D I_0\left(kb\right)\right)
       -c_K\left(K_1\left(kb\right)+v_D K_0\left(kb\right)\right).
\]
The factor \(U/(k^2a)\) is positive, so \(\mathcal R=0\)
is equivalent to \(F=0\). An enclosing interval missing zero
therefore excludes every point of a box from the contact equations.
a retained box is only a possible location, not an asserted root.
We evaluate the \(I_1-v_DI_0\) difference by factoring \(b-1\) before
interval substitution. Put
\[
 t_n(k)=\frac{(k^2/4)^n}{(n!)^2},\qquad
 V_j=\sum_{i=0}^j b^i,
 \quad V_0=1,\quad V_j=1+bV_{j-1}.
\]
The disk relation \(\beta_D I_0(k)=kI_1(k)\) is exactly
\(\sum_{n\ge0}(2n-\beta_D)t_n(k)=0\). On the other hand,
\[
 kb\bigl(I_1(kb)-v_D I_0(kb)\bigr)
   =\sum_{n\ge0}t_n(k)\bigl(2n b^{2n}-\beta_D b^{2n+1}\bigr).
\]
Subtract the exact zero
\(\sum_{n\ge0}(2n-\beta_D)t_n(k)\) from this series.
Absolute convergence permits the subtraction term by term, and
\(b^j-1=(b-1)V_{j-1}\) for \(j\ge1\) then yields
\[
\begin{aligned}
 kb\bigl(I_1(kb)-v_D I_0(kb)\bigr)
 &=\sum_{n\ge0}t_n(k)
       \bigl(2n(b^{2n}-1)-\beta_D(b^{2n+1}-1)\bigr)\\
 &=(b-1)\left[-\beta_D+\sum_{n\ge1}t_n(k)
                 \bigl(2nV_{2n-1}-\beta_D V_{2n}\bigr)\right].
\end{aligned}
\]
Since \(b-1=a^2/(b+1)\), this proves
\[
 I_1(kb)-v_D I_0(kb)=\frac{a^2}{(b+1)kb}
 \left[-\beta_D+\sum_{n\ge1}t_n(k)
                    \bigl(2nV_{2n-1}-\beta_D V_{2n}\bigr)\right].
\]
To bound the bracket tail after \(n=30\), observe that \(b\ge1\)
and hence \(0<V_j\le(j+1)b^j\). On the search rectangle,
\(0<\beta_D(k)<k\le4.65<5\), since \(I_1(k)<I_0(k)\).
Thus \(0<\beta_D<5\), and for \(n\ge31\),
\[
\begin{aligned}
 \left|2nV_{2n-1}-\beta_D V_{2n}\right|
 &\le4n^2b^{2n-1}+5(2n+1)b^{2n}\\
 &\le\bigl(4n^2+5(2n+1)\bigr)b^{2n}
   <5n^2b^{2n}.
\end{aligned}
\]
Here the last inequality follows from
\(n^2-10n-5>0\) for \(n\ge31\). Since
\(t_n(k)b^{2n}=t_n(kb)\), the absolute value of the omitted sum is
bounded by \(5\sum_{n\ge31}n^2t_n(kb)\le5T_2(kb)\).
The bracket tail is therefore enclosed in
\([-5T_2(kb),5T_2(kb)]\).

The series bounds now provide enclosures on every closed box.
On the integer mesh \(10^{-8}\), start with the full rectangle
\eqref{eq:annulus-contact-search-region}.
Retain rectangles already contained in
\(X_0=\left[0.12,0.13\right]\times\left[4.63,4.65\right]\).
Otherwise discard if \(\mathcal R\) does not contain zero, or if \(H\) does not contain zero.
Otherwise split \(a\) if \(4\Delta a>\Delta k\), and split \(k\)
otherwise, at the integer midpoint rounded down.
The program \texttt{verify\_global\_exclusion.cjs} produces a finite
cover with $23905$ visited rectangles. It excludes
$7552$ final cells by \(\mathcal R\) and $4331$ by \(H\), and retains $70$
in \(X_0\). The initial rectangle has depth $0$ and each bisection
increases the depth by $1$, up to a maximum of $27$.
The total number of final cells is
\[
 7552+4331+70=11953=\frac{23905+1}{2},
\]
as required for a binary subdivision tree in which each internal
node has exactly two children. This identity checks the cell counts.
the interval tests and coverage record justify the exclusions.

A standalone program in \texttt{numeric\_materials},
\texttt{verify\_global\_exclusion.cjs}, generates the cover.
The file \texttt{global\_exclusion\_certificate.json} records the result.
For each final cell, the output gives the $4$ integer-coordinate
endpoints, depth, and either an exclusion test with the enclosing
interval or containment in \(X_0\). The coordinate denominator
is \(10^8\) and the interval-endpoint denominator is \(10^{30}\).
The separate program \texttt{verify\_cover\_record.cjs} checks that
these final cells cover the initial rectangle and that each recorded
exclusion interval has the required sign. Thus every stationary
contact still possible after this cover lies in \(X_0\).

\paragraph{Step 4. Local certification.}
We prove that \(X_0\) contains exactly one zero of \((F,H)\).
Uniform Jacobian bounds will give uniqueness, and a small invariant
ball will give existence. We first derive the formulas used to enclose the derivatives.
Recall that $b=\sqrt{1+a^2}$, $u(a)=1$,
$U=u(b)$, $u'(a)=-\beta_D$, and $u'(b)=(\beta_D+F)U$.
At fixed $a$, let $\zeta=\partial_k u$. The weighted Wronskian
calculation in the proof of stationarity gives
\[
 bU^2(F_k+\beta_D')+a\beta_D'=2k\int_a^b r u^2\dd r.
\]
To evaluate the integral, differentiate the expression
$r^2(u^2-u'^2/k^2)/2$. The equation
$u''=k^2u-u'/r$ gives
\[
\begin{aligned}
 \frac{\mathrm d}{\mathrm d r}
 \left[\frac{r^2}{2}\left(u^2-u'^2/k^2\right)\right]
 &=r\left(u^2-u'^2/k^2\right)
   +r^2\left(uu'-u'u''/k^2\right)\\
 &=r\left(u^2-u'^2/k^2\right)+ru'^2/k^2=ru^2 .
\end{aligned}
\]
Integrating from $a$ to $b$ gives
\begin{equation}\label{eq:annulus-mass-primitive}
 \int_a^b ru^2\dd r
 =\left[\frac{r^2}{2}\left(u^2-u'^2/k^2\right)\right]_a^b,
 \qquad u'(a)=-\beta_D,\quad u'(b)=(\beta_D+F)U .
\end{equation}
With $x_D=k^2-\beta_D^2$, the right-hand side of the
Wronskian equation is
\[
 2k\int_a^b r u^2\dd r=
 \frac{b^2U^2(x_D-2\beta_DF-F^2)-a^2x_D}{k}.
\]
Divide by $bU^2$ and subtract
$\beta_D'(1+a/(bU^2))$. Since $\beta_D'=x_D/k$ and
$b-1=a^2/(b+1)$, this gives
\[
 F_k=\frac{x_D}{k}\left[\frac{a^2}{b+1}
                     -\frac{a(a+1)}{bU^2}\right]
                     -\frac b k(2\beta_DF+F^2).
\]

Next, define
\[
 v(r)=K_0(ka)I_0(kr)-I_0(ka)K_0(kr).
\]
This combination of radial solutions satisfies $v(a)=0$.
The Bessel Wronskian gives $v'(a)=1/a$. Since
$(ru')'=k^2ru$ and $(rv')'=k^2rv$,
\[
 [r(uv'-u'v)]'=u(rv')'-v(ru')'=0,\qquad
 r(uv'-u'v)=1 .
\]
Consequently $(v/u)'=1/(ru^2)$. Integrating and using
$v(a)=0$ gives the formula evaluated by the interval program:
\[
 J_{\mathrm W}:=\int_a^b\frac{\dd r}{ru^2}
   =\frac{K_0(ka)I_0(kb)-I_0(ka)K_0(kb)}{U}.
\]
For the derivative in $a$, let $w=\partial_a u$ at fixed $r,k$.
The earlier Wronskian equation is
$r(uw'-u'w)=-aD_i$. Hence
\[
 \frac{w(b)}{U}
 =\frac{w(a)}{u(a)}+\int_a^b(w/u)'\dd r
 =\beta_D-aD_iJ_{\mathrm W}.
\]
The outer radius also varies, so $U_a=w(b)+(a/b)u'(b)$.
Substitution gives
\begin{equation}\label{eq:annulus-endpoint-a-derivative}
 \frac{U_a}{U}=\beta_D-aD_iJ_{\mathrm W}+(\beta_D+F)a/b .
\end{equation}

The derivatives of $H=D_oU^2-D_i$ now use the product rule.
For fixed $k$, $(D_o)_a=\beta_D a/b^3$ and
$(D_i)_a=-\beta_D/a^2$. For fixed $a$,
$(D_o)_k=x_D'-\beta_D'/b$ and $(D_i)_k=x_D'+\beta_D'/a$.
Thus
\[
\begin{aligned}
 H_a&=\frac{\beta_D aU^2}{b^3}+\frac{\beta_D}{a^2}
        +2D_oU^2\bigl[\beta_D-aD_iJ_{\mathrm W}
                                  +(\beta_D+F)a/b\bigr],\\
 H_k&=(x_D'-\beta_D'/b)U^2+2D_oUU_k-x_D'-\beta_D'/a .
\end{aligned}
\]
Here $v_D=\beta_D/k$ and primes on $\beta_D,x_D,v_D$ denote
$k$ derivatives. In differentiating $\beta_D=k I_1(k)/I_0(k)$,
use $I_0'=I_1$ and $I_1'=I_0-I_1/k$. Thus
\[
 \beta_D'=v_D+k(1-v_D/k-v_D^2)
           =k(1-v_D^2)=x_D/k .
\]
The other two derivatives are
\[
 x_D'=2k-2\beta_D\beta_D',\qquad
 v_D'=\frac{x_D}{k^2}-\frac{\beta_D}{k^2}
     =1-v_D^2-v_D/k .
\]
To compute $U_k$, start with
$U=ka[c_I I_0(kb)+c_K K_0(kb)]$. At fixed $a$ and $b$,
\[
\begin{aligned}
 (c_I)_k
 &=-aK_0(ka)-K_1(ka)/k-v_D'K_0(ka)+v_DaK_1(ka),\\
 (c_K)_k
 &=aI_0(ka)-I_1(ka)/k+v_D'I_0(ka)+v_DaI_1(ka),\\
 U_k
 &=\frac Uk+ka\bigl[(c_I)_kI_0(kb)+c_I bI_1(kb)
                     +(c_K)_kK_0(kb)-c_K bK_1(kb)\bigr].
\end{aligned}
\]
In the first line, differentiating $K_1(ka)$ gives
$-aK_0(ka)-K_1(ka)/k$, and differentiating
$-v_DK_0(ka)$ gives the last two terms. The second line
comes from $I_1(ka)+v_DI_0(ka)$ by the same product rule.
The third line differentiates both the prefactor $ka$
and the expression in brackets.

We next apply the interval rules to these derivative identities.
On \(X_0\), accept a box only if the interval enclosures give
\begin{equation}\label{eq:annulus-jacobian-bounds}
 -0.004<F_a<0.003,\quad 0.004<F_k<0.007,\quad
 -125<H_a<-85,\quad 30<H_k<55.
\end{equation}
Each full derivative enclosure must lie in the corresponding range in
\eqref{eq:annulus-jacobian-bounds}. In particular, the permitted interval for \(F_a\) straddles
zero: a stationary contact requires \(F_a=0\), whereas these tests
are used to control the Jacobian throughout \(X_0\).
Use the same integer mesh, splitting \(a\) if
\(2\Delta a>\Delta k\) and \(k\) otherwise. This gives $4633$
visited boxes and $2317$ accepted final cells, maximum depth $12$.
The preconditioner
\(C=\left(\begin{smallmatrix}74&-0.01\\187&-0.001\end{smallmatrix}\right)\)
is invertible. Use the weighted norm
\[
 \|\xi\|_*=\max\{ |\xi_1|/20,\ |\xi_2|/27\}.
\]
For a matrix \(M=(M_{ij})\), bound the operator norm by
\[
 \|M\|_*\le\max\left\{
 |M_{11}|+\frac{27}{20}|M_{12}|,
 \frac{20}{27}|M_{21}|+|M_{22}|\right\}.
\]
Indeed, with \(S=\operatorname{diag}(20,27)\),
\(\|\xi\|_*=\|S^{-1}\xi\|_\infty\) and
\(\|M\|_*=\|S^{-1}MS\|_\infty\). The two displayed sums are
the absolute row sums of the displayed matrix. Since \(C\) is invertible, zeros of \((F,H)\) are
exactly fixed points of \(\Phi(z)=z-C(F,H)(z)\).
For example, the first diagonal entry of
$M=I-C\mathrm D(F,H)$ is $1-74F_a+0.01H_a$. Its lower
bound is $1-74(0.003)+0.01(-125)=-0.472$. Its upper
bound is $1-74(-0.004)+0.01(-85)=0.446$. Applied to
each entry, the intervals in \eqref{eq:annulus-jacobian-bounds} give
\[
\begin{array}{c|cc}
 &\text{first column}&\text{second column}\\ \hline
 \text{first row}&[-0.472,0.446]&[-0.218,0.254]\\
 \text{second row}&[-0.686,0.663]&[-0.279,0.307].
\end{array}
\]
Indeed the other entries are
$-74F_k+0.01H_k$, $-187F_a+0.001H_a$, and
$1-187F_k+0.001H_k$, respectively. The diagonal scaling
multiplies entry $(i,j)$ by $S_{jj}/S_{ii}$. The weighted
row sums are bounded by
\[
 0.472+\frac{27}{20}(0.254)=0.8149,\qquad
 \frac{20}{27}(0.686)+0.307<0.815149 .
\]
Both are below $q_{\mathrm{ctr}}=0.82$.
Thus, for \(\Phi(z)=z-C(F,H)(z)\) and \(z,w\in X_0\),
\[
\begin{aligned}
 \Phi(z)-\Phi(w)
 &=\int_0^1\bigl[I-C\mathrm D(F,H)(w+t(z-w))\bigr](z-w)\dd t,\\
 \|\Phi(z)-\Phi(w)\|_*
 &\le q_{\mathrm{ctr}}\|z-w\|_* .
\end{aligned}
\]
This proves contraction on every line segment in \(X_0\).
In particular, two zeros in \(X_0\) would be two fixed points of
\(\Phi\), and the displayed inequality would force them to coincide.

At the rational center
\(z_0=(0.12538906221062042066,4.64825786250323330597)\),
the components of \(C(F,H)(z_0)\) lie in
\([-2.582,-2.580]10^{-21}\) and
\([-1.552,-1.548]10^{-21}\), respectively.
Here a half-width means the distance from the center to either
endpoint of the corresponding coordinate interval. Choose
\[
 r_a=10^{-19},\qquad r_k=\frac{27}{20}10^{-19},\qquad
 B=[a_0-r_a,a_0+r_a]\times[k_0-r_k,k_0+r_k].
\]
The ratio \(r_k/r_a=27/20\) agrees with the norm weights, so
\(B\) is the closed \(\|\cdot\|_*\)-ball of radius
\(\rho=r_a/20=r_k/27=5\cdot10^{-21}\) about \(z_0\).
The center residual bounds give
\[
 |(C(F,H)(z_0))_1|<0.18r_a,\qquad
 |(C(F,H)(z_0))_2|<0.18r_k,
\]
or equivalently
\(\|\Phi(z_0)-z_0\|_*<(1-q_{\mathrm{ctr}})\rho\).
For every \(z\in B\), the contraction estimate now gives
\[
 \|\Phi(z)-z_0\|_*
 \le q_{\mathrm{ctr}}\|z-z_0\|_*+\|\Phi(z_0)-z_0\|_*
 <q_{\mathrm{ctr}}\rho+(1-q_{\mathrm{ctr}})\rho=\rho.
\]
Thus \(\Phi(B)\subset B\), and Banach's fixed-point theorem gives
a zero in \(B\). The contraction inequality on \(X_0\) proves
that it is the only zero in \(X_0\).
The local Jacobian cover and these residual bounds are reproduced by
\texttt{verify\_local\_contraction.cjs}. Their exact output is
\texttt{local\_contraction\_certificate.json}, in the same
accompanying directory. The resulting enclosures are

\begin{equation}\label{eq:annulus-certified-contact}
\begin{aligned}
 0.12538906221062042056 &\le a_c\le 0.12538906221062042076 ,\\
 4.648257862503233305835 &\le k_c\le 4.648257862503233306105 ,\\
 4.111530371727139344211385671521
 &\le \beta_D(k_c),\\
 \beta_D(k_c)
 &\le 4.111530371727139344484485230809 .
\end{aligned}
\end{equation}

Every interval test above applies to a whole closed box. The
global cover restricts all minimizing contacts to \(X_0\), while
the invariant ball proves existence of an actual zero. Evaluating
the increasing function \(\beta_D\) on the certified interval for \(k_c\)
gives the last enclosure in \eqref{eq:annulus-certified-contact}.

The attained minimum must be an interior stationary contact by the
strict face comparisons. The global cover places it in \(X_0\),
where uniqueness identifies it with \(\left(a_c,k_c\right)\).
At \(k_c\), every annular equality radius also attains that minimum,
so it too is an interior stationary point and must equal \(a_c\).
Lemma~\ref{lem:crossing} gives the strict counterexample on this
fixed annulus for every \(\beta>\beta_D\left(k_c\right)\).
\end{proof}

\section{Gradient-level estimates}
\label{sec:gradient-core}

We derive a rejection criterion for domains whose first Robin
eigenvalue is at least that of the disk. The obstacle problem below
produces the contact-area lower bound \eqref{eq:obstacle-contact}.
Section~\ref{sec:gradient-level-geometry} relates the geometry of the
logarithmic-gradient sublevels to the deficit $J=\pi w^2-A$.
Section~\ref{sec:gradient-reference} rescales the level variable and
compares the flux radius with a reference radius. The terminal area
bound \eqref{eq:kernel-terminal-area} depends on the growth of the
normalized deficit $j$. Section~\ref{sec:gradient-phase} uses the phase
of the gradient to strengthen that growth estimate. Finally,
Section~\ref{sec:kernel-cert} gives cellwise bounds for the reference
solution and the deficit and turns them into the rejection tests in
Proposition~\ref{prop:gradient-box-rejection}.

Assume $\partial\Omega$ is $C^2$ and $|\Omega|=\pi$.
The passage to Lipschitz domains is given in
Section~\ref{app:lipschitz-upper}. Fix $k>0$ by
$\beta=\beta_D(k)$ in \eqref{eq:disk-robin-parameter}, so
$\lam(D,\beta)=-k^2$. We call $\Omega$ a candidate if
$\lam(\Omega,\beta)\ge-k^2$.

\paragraph{Geometry of the filled domain.}

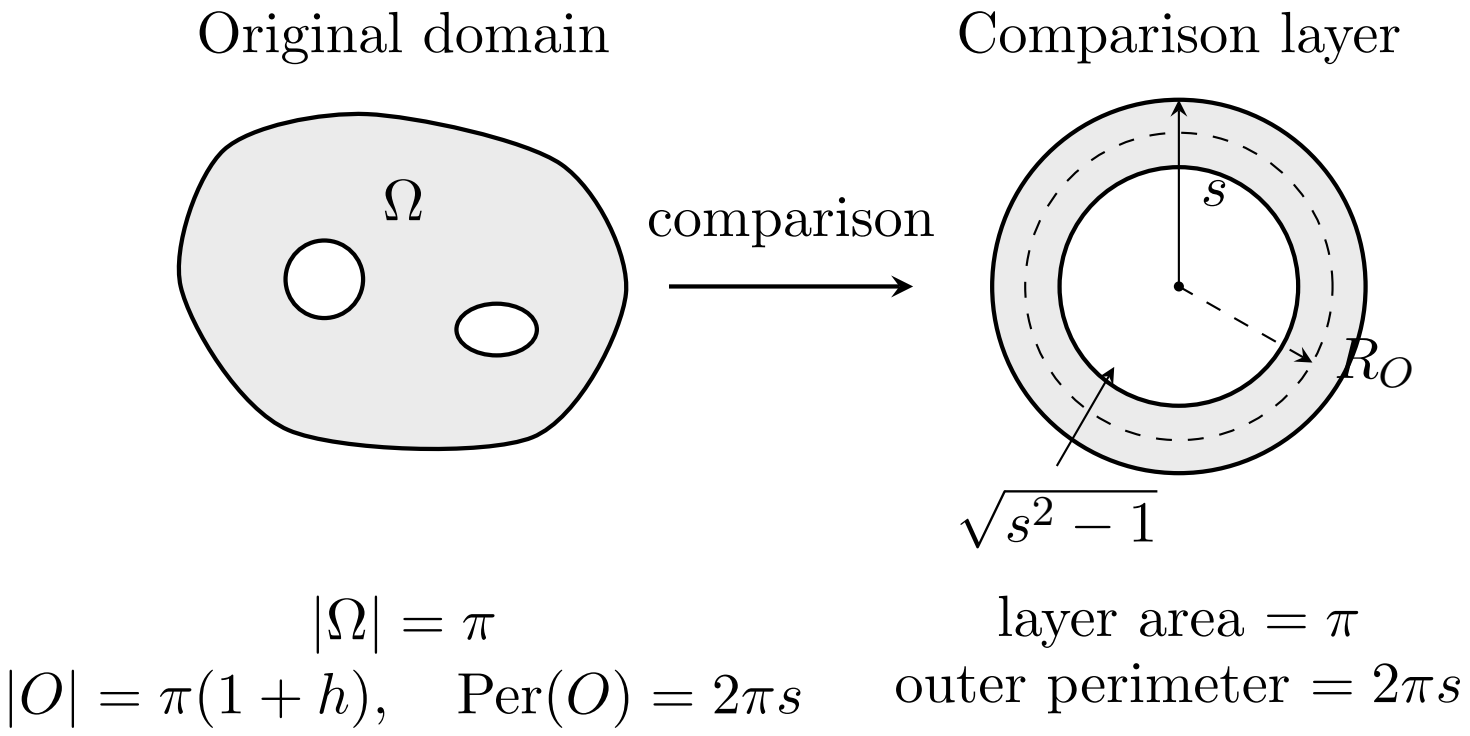
\begin{figure}[tb]
\centering
\begin{tikzpicture}[>=stealth,font=\small,scale=0.95]
\begin{scope}[xshift=-2.7cm]
\filldraw[fill=black!8,thick] plot[smooth cycle] coordinates
{(-1.55,0) (-1.25,0.95) (-0.25,1.2) (1.1,0.85)
 (1.55,-0.05) (0.9,-1.05) (-0.8,-1.0)};
\filldraw[fill=white,thick] (-0.55,0.05) circle (0.27);
\filldraw[fill=white,thick] (0.65,-0.3) ellipse (0.28 and 0.18);
\node at (0,0.6) {$\Omega$};
\node[above] at (0,1.4) {Original domain};
\node[below] at (0,-2.0)
 {\shortstack{$|\Omega|=\pi$\\$|O|=\pi(1+h),\quad \Per(O)=2\pi s$}};
\end{scope}
\draw[->,thick] (-0.85,0)--(0.85,0);
\node[above] at (0,0.12) {comparison};
\begin{scope}[xshift=2.7cm]
\fill[black!8,even odd rule] (0,0) circle (1.3) (0,0) circle (0.83066);
\draw[thick] (0,0) circle (1.3);
\draw[thick] (0,0) circle (0.83066);
\draw[dashed] (0,0) circle (1.07);
\draw[->] (0,0)--(0,1.3) node[midway,right] {$s$};
\fill (0,0) circle (1pt);
\draw[->] (-0.85,-1.25)--(-0.45,-0.56);
\node[below] at (-0.85,-1.25) {$\sqrt{s^2-1}$};
\draw[->,dashed] (0,0)--(0.93,-0.53);
\node[right] at (0.93,-0.53) {${R_O}$};
\node[above] at (0,1.4) {Comparison layer};
\node[below] at (0,-2.0)
 {\shortstack{layer area $=\pi$\\outer perimeter $=2\pi s$}};
\end{scope}
\end{tikzpicture}
\caption{Comparison layer with material area \(\pi\) and outer
perimeter \(2\pi s\). The dashed circle bounds a disk of area \(|O|\).
The inner and outer solid circles carry the Neumann and Robin
conditions, respectively.}
\label{fig:equivalent-layer}
\end{figure}

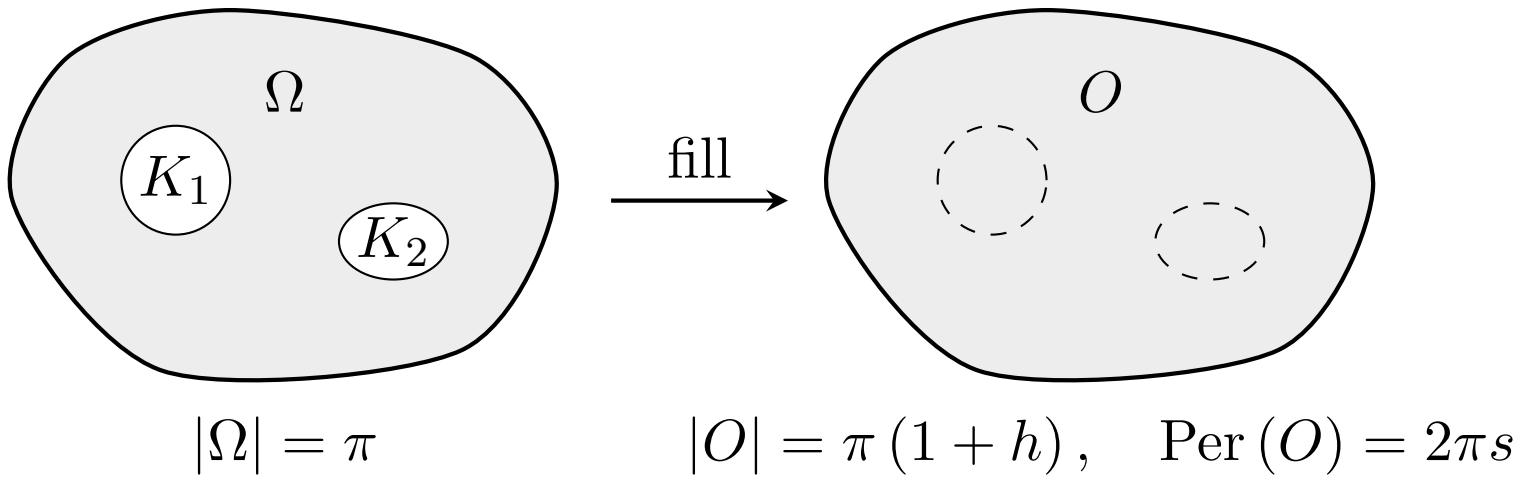
\begin{figure}[tb]
\centering
\begin{tikzpicture}[>=stealth,font=\small,scale=0.9]
\filldraw[fill=black!7,thick] plot[smooth cycle] coordinates
{(-2,0) (-1.6,1.05) (-0.4,1.4) (1.4,1.05) (2,0.1) (1.3,-1.1) (-0.9,-1.25)};
\filldraw[fill=white] (-0.8,0.15) circle (0.4);
\filldraw[fill=white] (0.8,-0.3) ellipse (0.4 and 0.28);
\node at (0,0.8) {$\Omega$}; \node at (-0.8,0.15) {$K_1$}; \node at (0.8,-0.3) {$K_2$};
\draw[->,thick] (2.4,0)--(3.7,0) node[midway,above] {fill};
\begin{scope}[xshift=6cm]
\filldraw[fill=black!7,thick] plot[smooth cycle] coordinates
{(-2,0) (-1.6,1.05) (-0.4,1.4) (1.4,1.05) (2,0.1) (1.3,-1.1) (-0.9,-1.25)};
\draw[dashed] (-0.8,0.15) circle (0.4); \draw[dashed] (0.8,-0.3) ellipse (0.4 and 0.28);
\node at (0,0.8) {$O$};
\end{scope}
\node at (0,-1.8) {$|\Omega|=\pi$};
\node at (6,-1.8) {$|O|=\pi\left(1+h\right),\quad \Per\left(O\right)=2\pi s$};
\end{tikzpicture}
\caption{Filling the holes adds area \(\pi h\) and preserves the
outer boundary.}
\label{fig:filled}
\end{figure}

Write $O$ for the simply connected domain obtained by filling
the holes of $\Omega$. Let $K_1,\ldots,K_n$ be the closed filled
holes, so $\Omega=O\setminus\bigcup_{i=1}^{n}K_i$. Set
\begin{equation}\label{eq:geometry-deficit}
\begin{aligned}
 h&=|O|/\pi-1,\qquad R_O=\sqrt{1+h},\\
 s&=\Per\left(O\right)/\left(2\pi\right),\qquad d=s^2/R_O^2-1.
\end{aligned}
\end{equation}
The total hole area is $\pi h$. The disk of area $|O|$ has
radius $R_O$, and the circle of length $\Per(O)$ has radius $s$.
The isoperimetric inequality gives the dimensionless deficit
$d\ge0$, and the radii satisfy
\[
 s^2=R_O^2(1+d),\qquad s\ge R_O.
\]
The parallel-coordinate layer from Section~\ref{sec:distance} has
outer radius \(s\), inner radius \(\sqrt{s^2-1}\), and area \(\pi\).
The comparison layer matches the material area and outer
perimeter. The central disk has area
\[
 \pi(s^2-1)=\pi(h+d+hd),
\]
which depends on the hole area and the perimeter deficit.
Figures~\ref{fig:equivalent-layer} and~\ref{fig:filled} show
the comparison layer and the filled domain.

\paragraph{Two positive functions on $O$.}
Let $u_O$ be the positive ground state on $O$ at the parameter
$\beta$. For a candidate, the shifted form is nonnegative on
$\Omega$. Restricting $u_O$ to $\Omega$ gives
\[
\begin{aligned}
 0&\le\mathcal Q_{\Omega,\beta,k}(u_O|_\Omega)\\
 &=\bigl(\lam(O,\beta)+k^2\bigr)\|u_O\|_{L^2(O)}^2
   -\sum_{i=1}^{n}\int_{K_i}\bigl(|\nabla u_O|^2+k^2u_O^2\bigr)\dd x\\
 &\quad
   -\beta\sum_{i=1}^{n}\int_{\partial K_i}u_O^2\dd s .
\end{aligned}
\]
Thus $\lam(O,\beta)\ge-k^2$. If $h>0$, the sum of the
deleted bulk terms is positive, so $\lam(O,\beta)>-k^2$.
We use one of the following two positive functions $u$ on $O$.

The first is the ground state at the unique parameter \(\beta_*\ge \beta\)
for which \(\lam\left(O,\beta_*\right)=-{k^2}\). Indeed,
\(\lam(O,0)=0\). The constant trial gives
\[
 \lam(O,\widehat\beta)
 \le-\widehat\beta\,\Per(O)/|O|\longrightarrow-\infty
 \qquad(\widehat\beta\to+\infty).
\]
Continuity and strict decrease in \(\widehat\beta\), together
with \(\lam\left(O,\beta\right)\ge-{k^2}\), give existence, uniqueness,
and $\beta_*\ge\beta$. For the ground-state choice, set
$C=\varnothing$.

\paragraph{The obstacle minimizer.}
If $\lam(O,\beta)>-k^2$, the second choice minimizes the shifted
energy $E$ over the feasible set
\[
 \mathcal K=\{v\in H^1(O):v\ge1\ \hbox{almost everywhere in }O\}.
\]
The shifted energy and the associated bilinear form are
\[
 E\left(v\right)=\int_O\left(|\nabla v|^2+{k^2}v^2\right)\dd x
       -\beta\int_{\partial O}v^2\dd s ,
\]
and
\[
 \mathcal B\left(v,w\right)=
 \int_O\left(\nabla v\cdot\nabla w+{k^2}vw\right)\dd x
       -\beta\int_{\partial O}vw\dd s .
\]
We give the coercivity and obstacle equation explicitly. Put
\(\gamma=\lam\left(O,\beta\right)+{k^2}>0\). The Rayleigh principle implies
\(\mathcal B\left(v,v\right)\ge\gamma\|v\|_{L^2(O)}^2\).
For every \(\delta>0\), the trace inequality has the form
\[
 \|v\|_{L^2(\partial O)}^2
 \le\delta\|\nabla v\|_{L^2(O)}^2+C_\delta\|v\|_{L^2(O)}^2.
\]
Choose \(\delta\) with \(\beta\delta\le1/2\) and put
\(C_0=\max\{\beta C_\delta-{k^2},0\}\). Then
\[
 \mathcal B\left(v,v\right)
 \ge\tfrac12\|\nabla v\|_{L^2(O)}^2-C_0\|v\|_{L^2(O)}^2.
\]
Multiply this bound by
\(\theta=\gamma/[2(\gamma+C_0)]\), and the spectral-gap bound by
\(1-\theta\), and add. This gives
\[
 \mathcal B\left(v,v\right)
 \ge\frac{\theta}{2}\|\nabla v\|_{L^2(O)}^2
       +\frac{\gamma}{2}\|v\|_{L^2(O)}^2
 \ge\min\{\theta/2,\gamma/2\}\|v\|_{H^1(O)}^2.
\]
The constant function $1$ belongs to $\mathcal K$. Convexity
means that $\theta v+(1-\theta)w\in\mathcal K$ for
$v,w\in\mathcal K$ and $0\le\theta\le1$. Indeed, outside the union
of the null sets where the two constraints may fail,
\[
 \theta v+(1-\theta)w\ge\theta+(1-\theta)=1 .
\]
For weak closure, suppose $v_j\rightharpoonup v$ in $H^1(O)$ with
$v_j\in\mathcal K$. For every $\eta\in L^2(O)$ with $\eta\ge0$,
\[
 \int_O(v-1)\eta\dd x
 =\lim_{j\to+\infty}\int_O(v_j-1)\eta\dd x\ge0 .
\]
Choosing $\eta=(1-v)_+$ gives $-\|(1-v)_+\|_{L^2(O)}^2\ge0$, so
$v\in\mathcal K$. In particular $\mathcal K$ is also closed in
the strong topology of $H^1(O)$.

Coercivity bounds any minimizing sequence for $E$ on $\mathcal K$
in $H^1(O)$. The positive form $\mathcal B$ defines an equivalent
Hilbert norm, so $E(v)=\mathcal B(v,v)$ is weakly lower
semicontinuous. Weak closure yields a minimizer. For $0<\theta<1$
and distinct $v,w$, the identity
\[
 \theta E(v)+(1-\theta)E(w)-E\bigl(\theta v+(1-\theta)w\bigr)
   =\theta(1-\theta)\mathcal B(v-w,v-w)>0
\]
gives uniqueness of the obstacle minimizer $u$.

To derive the equation satisfied by $u$, take $0<\epsilon<1$ and
let $u_\epsilon$ minimize over $H^1(O)$ the penalized energy
\[
 E_\epsilon(v)=E(v)+2k^2\int_O J_\epsilon(1-v)\dd x,\qquad
 J_\epsilon(t)=
 \begin{cases}
  0,&t\le0,\\
  t^2/(2\epsilon),&0<t<\epsilon,\\
  t-\epsilon/2,&t\ge\epsilon .
 \end{cases}
\]
The three branches come from integrating
$J_\epsilon'(t)=\min\{1,\max\{0,t/\epsilon\}\}$ with
$J_\epsilon(0)=0$. At $t=\epsilon$ the quadratic branch has value
$\epsilon/2$, which fixes the constant in the linear branch.
The penalty is convex and nonnegative, so $E_\epsilon$ is strictly
convex and coercive. Along a minimizing sequence, compactness in
$L^2(O)$ and the $1$-Lipschitz bound for $J_\epsilon$ give convergence
of the penalty integrals. Weak lower semicontinuity of $E$ then
gives the unique minimizer $u_\epsilon$. For every $\zeta\in H^1(O)$,
the Euler--Lagrange equation for $u_\epsilon$ is
\[
 \mathcal B\left(u_\epsilon,\zeta\right)
 =\int_O f_\epsilon\zeta\dd x,\qquad
 f_\epsilon={k^2}\min\{1,\max\{0,(1-u_\epsilon)/\epsilon\}\},
 \qquad 0\le f_\epsilon\le {k^2} .
\]
Put \(w_\epsilon=(1-\epsilon-u_\epsilon)_+\).
On \(\{w_\epsilon>0\}\), one has \(f_\epsilon={k^2}\) and
\(u_\epsilon-(1-\epsilon)=-w_\epsilon\).
Test the penalized equation with $w_\epsilon$. The trace of
$w_\epsilon$ is the positive part of $1-\epsilon$ minus the trace
of $u_\epsilon$, so the truncation identity also applies to the
boundary term. We obtain
\[
 \begin{aligned}
 -\mathcal B\left(w_\epsilon,w_\epsilon\right)
 &=\mathcal B\left(u_\epsilon-(1-\epsilon),w_\epsilon\right)\\
 &={k^2}\epsilon\int_Ow_\epsilon\dd x
       +\beta(1-\epsilon)\int_{\partial O}w_\epsilon\dd s\ge0.
 \end{aligned}
\]
Coercivity forces \(w_\epsilon=0\), hence \(u_\epsilon\ge1-\epsilon\).
Every feasible \(v\ge1\) has zero penalty, so
\[
 E\left(u_\epsilon\right)
 \le E\left(u_\epsilon\right)+2{k^2}\int_OJ_\epsilon(1-u_\epsilon)\dd x
 \le E\left(v\right).
\]
Consequently \((u_\epsilon)\) is bounded in \(H^1(O)\).

After passage to a subsequence,
\[
 u_\epsilon\rightharpoonup u \ \hbox{in }H^1(O),\qquad
 u_\epsilon\to u \ \hbox{in }L^2(O)\hbox{ and almost everywhere},\qquad
 f_\epsilon\overset{*}{\rightharpoonup} f \ \hbox{in }L^\infty(O),
\]
The bound $u_\epsilon\ge1-\epsilon$ yields $u\ge1$, and the
weak-star limit satisfies $0\le f\le k^2$. Since
$E(u_\epsilon)\le E(v)$ for every $v\in\mathcal K$, weak lower
semicontinuity shows that the limit $u$ is the unique obstacle
minimizer. Passing to the limit in the equation for $u_\epsilon$
gives
\[
 \mathcal B(u,\zeta)=\int_Of\zeta\dd x.
\]
On the active set \(\{u>1\}\), almost-everywhere convergence implies
\(u_\epsilon>1\) eventually at almost every point, so
\(f_\epsilon\to0\) there. For every $\zeta\in L^1(O)$ vanishing outside $\{u>1\}$,
dominated convergence and the weak-star limit give
\[
 \int_O f\zeta\dd x=\lim_{\epsilon\downarrow0}
                \int_O f_\epsilon\zeta\dd x=0 .
\]
Thus $f=0$ almost everywhere on $\{u>1\}$.

The interior equation \(-\Delta u+{k^2}u=f\) and \(0\le f\le {k^2}\)
give \(u\in W^{2,q}_{\mathrm{loc}}(O)\) for every finite \(q\).
The Sobolev constant-level-set property implies
\(\nabla u=0\) almost everywhere on \(C=\{u=1\}\).
Applying the same property to each first derivative gives
\(D^2u=0\), and hence \(\Delta u=0\), almost everywhere on \(C\).
The equation then yields \(f={k^2}\) almost everywhere on \(C\).
We have proved
\[
 \mathcal B(u,\zeta)={k^2}\int_C\zeta\dd x,\qquad
 E(u)=\mathcal B(u,u)={k^2}\int_Cu\dd x={k^2}|C|.
\]
The standard Robin regularity estimates on the \(C^2\) domain give
\(u\in C^1(\overline O)\) and \(\partial_\nu u=\beta u\).
If \(x_0\in\partial O\) satisfied \(u(x_0)=1\), then for all
sufficiently small \(t>0\), \(x_0-t\nu(x_0)\in O\), and
\[
 u\left(x_0-t\nu(x_0)\right)
 =u(x_0)-t\,\partial_\nu u(x_0)+o(t)
 =1-t\beta+o(t)<1.
\]
This contradicts \(u\ge1\). Thus the closed contact set is disjoint
from the compact outer boundary, so \(C\Subset O\).

\paragraph{Inner-layer trials and the contact-area bound.}
For the obstacle solution $u$, we construct a trial profile from
each hole boundary. The disk relation \eqref{eq:disk-robin-parameter}
and $0<I_1(k)<I_0(k)$ give $0<\beta<k$. For an inner radius $a>0$,
let $q_a$ solve the initial-value problem
\[
 q_a'(t)=q_a^2(t)-k^2-\frac{q_a(t)}{a+t},\qquad q_a(0)=\beta.
\]
At $t=0$, $q_a'(0)=\beta^2-k^2-\beta/a<0$. If $q_a$ first
returned to $\beta$ from below at $t_*>0$ before reaching zero,
then $q_a'(t_*)\ge0$. The differential equation instead gives
$q_a'(t_*)=\beta^2-k^2-\beta/(a+t_*)<0$. Thus $0\le q_a\le\beta$
up to the first zero. While $q_a$ is in this range, the equation
gives $q_a'\le-(k^2-\beta^2)$, so
\[
 q_a(t)\le\beta-(k^2-\beta^2)t.
\]
The bounded solution continues as long as $0\le q_a\le\beta$.
Consequently the first zero $\tau_a$ satisfies
$0<\tau_a\le\beta/(k^2-\beta^2)$.
Put \(b_a=a+\tau_a\) and define the positive radial profile
\[
 \psi_a(a+t)=\exp\left(\int_t^{\tau_a}q_a(s)\dd s\right),
 \qquad 0\le t\le\tau_a.
\]
Then \(\psi_a\ge1\),
\(\psi_a(b_a)=1\), \(\psi_a'(b_a)=0\), and
\(\psi_a'(a)=-\beta\psi_a(a)\).
Indeed, \(\psi_a'/\psi_a=-q_a\) and
\[
 \frac{\psi_a''}{\psi_a}
 =-q_a'+q_a^2
 ={k^2}+\frac{q_a}{a+t},
 \qquad
 \psi_a''+\frac{\psi_a'}{r}={k^2}\psi_a,\qquad r=a+t.
\]
This derives the slope equation as well as the circular-layer
equation \((r\psi_a')'={k^2}r\psi_a\).
Write
\[
 T_{\mathrm{in}}(a)=\pi(b_a^2-a^2)
\]
for the layer area, and extend \(\psi_a\) by \(1\) for \(r\ge b_a\).
The excess energy density
$e(\psi_a)=|\psi_a'|^2+k^2(\psi_a^2-1)$ of the extended profile
is nonnegative.
Integration by parts gives the exact model balance
\[
 \begin{aligned}
 2\pi\int_a^{b_a}r\left(\psi_a'^2+{k^2}\psi_a^2\right)\dd r
 &=2\pi\left[r\psi_a\psi_a'\right]_a^{b_a}
 =2\pi a\beta\,\psi_a^2(a),\\
 2\pi\int_a^{b_a}r\,e(\psi_a)\dd r
       -2\pi a\beta\,\psi_a^2(a)&=-{k^2}T_{\mathrm{in}}(a).
 \end{aligned}
\]

For each filled hole $K_i$, put $a_i=\Per(K_i)/(2\pi)$ and
define the distance and trial function on the whole plane by
\[
 \delta_i(X)=\operatorname{dist}(X,K_i),\qquad
 v_i(X)=\psi_{a_i}\bigl(a_i+\delta_i(X)\bigr),
 \qquad X\in\mathbb R^2.
\]
In the definition of $v_i$, use the extension of $\psi_{a_i}$
by $1$ for radial arguments at least $b_{a_i}$. The estimates
use $v_i$ on $\mathbb R^2\setminus K_i$ and its trace on
$\partial K_i$. Since $|\nabla\delta_i|=1$ almost everywhere
in $\mathbb R^2\setminus K_i$, the chain rule and coarea formula
convert the bulk integral into an integral over distance levels.
The outer parallel-set inequality \cite{Nagy1959} gives, for
almost every $t>0$,
\[
 L_i(t):=\mathcal H^1(\{\delta_i=t\})
 \le \Per(K_i)+2\pi t=2\pi(a_i+t).
\]
Since the density is nonnegative and vanishes for \(t\ge\tau_{a_i}\),
\[
 \begin{aligned}
 \int_\Omega e(v_i)\dd x
 &\le\int_{\mathbb R^2\setminus K_i}e(v_i)\dd x\\
 &=\int_0^{\tau_{a_i}}L_i(t)
       \left(\psi_{a_i}'{}^2(a_i+t)
                 +{k^2}(\psi_{a_i}^2(a_i+t)-1)\right)\dd t\\
 &\le2\pi\int_{a_i}^{b_{a_i}}r\,e(\psi_{a_i})\dd r .
 \end{aligned}
\]
On $\partial K_i$, $\delta_i=0$ and hence
$v_i=\psi_{a_i}(a_i)$. The circular-layer balance gives
\[
 \beta\int_{\partial K_i}v_i^2\dd s
 =2\pi a_i\beta\,\psi_{a_i}^2(a_i),\qquad
 \int_\Omega e(v_i)\dd x-\beta\int_{\partial K_i}v_i^2\dd s
 \le-{k^2}T_{\mathrm{in}}(a_i).
\]

Write $E_\Omega$ for the shifted form on $\Omega$, and define
\[
 v_{\max}(X)=\max\{u(X),v_1(X),\ldots,v_n(X)\},\qquad X\in\Omega.
\]
All functions in this maximum are at least \(1\).
The weak gradient of a finite maximum agrees almost everywhere
with a gradient of a maximizing function. Also
\(v_{\max}^2-1\le(u^2-1)+\sum_i(v_i^2-1)\). Consequently
\[
 e(v_{\max})\le e(u)+\sum_i e(v_i)
 \quad\hbox{almost everywhere},\qquad
 v_{\max}|_{\partial O}\ge u|_{\partial O},\quad
 v_{\max}|_{\partial K_i}\ge v_i|_{\partial K_i}.
\]
Using these inequalities and \(|O|-\pi=\pi h\), we obtain
\[
 \begin{aligned}
 E_\Omega(v_{\max})
 &\le {k^2}\pi+\int_\Omega e(u)\dd x-\beta\int_{\partial O}u^2\dd s\\
 &\quad+\sum_i\left(\int_\Omega e(v_i)\dd x
                         -\beta\int_{\partial K_i}v_i^2\dd s\right)\\
 &\le E(u)-{k^2}\pi h-\int_{\bigcup_iK_i}e(u)\dd x
                         -{k^2}\sum_iT_{\mathrm{in}}(a_i)\\
 &={k^2}\left(|C|-\pi h-\sum_iT_{\mathrm{in}}(a_i)\right)
                         -\int_{\bigcup_iK_i}e(u)\dd x .
 \end{aligned}
\]
Here the second line uses
\[
 {k^2}\pi+\int_\Omega e(u)\dd x-\beta\int_{\partial O}u^2\dd s
 =E(u)-{k^2}\pi h-\int_{\bigcup_iK_i}e(u)\dd x.
\]
For a candidate, every shifted trial energy is nonnegative.
in particular \(E_\Omega(v_{\max})\ge0\). Dropping the nonnegative
deleted-hole integral therefore gives
\[
 |C|\ge\pi h+\sum_iT_{\mathrm{in}}(a_i).
\]

To bound \(\sum_i T_{\mathrm{in}}(a_i)\) in terms of the total hole
area \(\pi h\), we compare the slopes \(q_a\) for different radii.
For $a_2>a_1>0$, put $D=q_{a_2}-q_{a_1}$. On the common
positive interval of $q_{a_1}$ and $q_{a_2}$,
\[
 D'=\left(q_{a_2}+q_{a_1}-\frac1{a_2+t}\right)D
       +q_{a_1}\left(\frac1{a_1+t}-\frac1{a_2+t}\right),\qquad D(0)=0.
\]
The source term
$q_{a_1}((a_1+t)^{-1}-(a_2+t)^{-1})$ is positive before
either slope reaches zero. The integrating-factor formula gives
$D(t)>0$ for $0<t\le\min(\tau_{a_1},\tau_{a_2})$, including the
endpoint by integration of the positive source on the preceding
interval. If $\tau_{a_2}\le\tau_{a_1}$, then
$D(\tau_{a_2})=-q_{a_1}(\tau_{a_2})\le0$, a contradiction.
Therefore $\tau_{a_2}>\tau_{a_1}$.

Thus \(T_{\mathrm{in}}(a)=\pi(2a\tau_a+\tau_a^2)\) strictly
increases with \(a\).

In relative radius \(\rho=1+t/a\), put
\(Q_a(\rho)=q_a(a(\rho-1))\). Its equation is
\[
 Q_a'=a(Q_a^2-{k^2})-Q_a/\rho,\qquad Q_a(1)=\beta.
\]
For \(a_2>a_1\), the difference \(D=Q_{a_2}-Q_{a_1}\) satisfies
\[
 D'=\left(a_2(Q_{a_2}+Q_{a_1})-\frac1\rho\right)D
       +(a_2-a_1)(Q_{a_1}^2-{k^2}).
\]
Here $D(1)=0$. The source $(a_2-a_1)(Q_{a_1}^2-k^2)$ is
negative while both slopes are nonnegative, since
$Q_{a_1}\le\beta<k$. The integrating-factor formula gives
$D<0$ on the common positive interval and at its right endpoint.
If $\rho_{a_1}\le\rho_{a_2}$, then at the first zero of $Q_{a_1}$
we would have $D(\rho_{a_1})=Q_{a_2}(\rho_{a_1})\ge0$. Thus
the first zero $\rho_a=b_a/a$ strictly decreases with $a$.
Therefore \(T_{\mathrm{in}}(a)/a^2=\pi(\rho_a^2-1)\) strictly decreases.

If there are holes, set \(a_\Sigma=(\sum_i a_i^2)^{1/2}\). The ratio
inequality just proved yields, for each \(i\),
\[
 T_{\mathrm{in}}(a_i)\ge\frac{a_i^2}{a_\Sigma^2}T_{\mathrm{in}}(a_\Sigma),
 \qquad \sum_iT_{\mathrm{in}}(a_i)\ge T_{\mathrm{in}}(a_\Sigma).
\]
Isoperimetry gives \(|K_i|\le\pi a_i^2\), and thus
\(a_\Sigma^2\ge\sum_i|K_i|/\pi=h\). The increasing property then gives
\begin{equation}\label{eq:contact-inner-superadd}
 \sum_iT_{\mathrm{in}}(a_i)\ge T_{\mathrm{in}}(a_\Sigma)
                         \ge T_{\mathrm{in}}(\sqrt h).
\end{equation}
Finally, integrating
\[
 \left(\frac{r\psi_a'}{\psi_a}\right)'
 =r\left({k^2}-\left(\frac{\psi_a'}{\psi_a}\right)^2\right)
\]
between \(a\) and \(b_a\) gives
\[
 a\beta=\int_a^{b_a}r({k^2}-q_a^2(r-a))\dd r,\qquad
 \frac{2\pi a\beta}{{k^2}}\le T_{\mathrm{in}}(a)
 \le\frac{2\pi a\beta}{{k^2}-\beta^2}.
\]
Extend \(T_{\mathrm{in}}\) continuously by \(T_{\mathrm{in}}(0)=0\)
to include domains without holes.
For a candidate using the obstacle solution, we have proved
\begin{equation}
 c:=|C|/\pi\ \ge\ h+T_{\mathrm{in}}(\sqrt h)/\pi
       \ \ge\ h+2\beta\sqrt h/{k^2} .
\label{eq:obstacle-contact}
\end{equation}

For the ground state at $\beta_*$, the convention
$C=\varnothing$ gives $c=0$. The obstacle contact set $C=\{u=1\}$
is a subset of the filled domain $O$, and \eqref{eq:obstacle-contact}
relates $|C|$ to the total hole area $\pi h$.

For the two choices of $u$ above, the logarithmic gradient
$F=\nabla\log u$ satisfies
\[
 \operatorname{div}F=k^2-|F|^2\quad\hbox{in }O\setminus C,
 \qquad F\cdot\nu\ge\beta\quad\hbox{on }\partial O .
\]
In the obstacle case, $F=0$ on $C$: every point of the interior
contact set is a minimum of the $C^1$ function $u$. Thus each
sublevel $\{X\in O:|F(X)|<\varrho\}$ with $\varrho>0$ contains
$C$. We next use the area
lower bound \eqref{eq:obstacle-contact} together with the flux
of $F$ to compare those sublevels with the circular reference
layer.

\subsection{Geometry of gradient levels}
\label{sec:gradient-level-geometry}

We compare the area and flux of the gradient sublevels
$U_\varrho=\{z\in O:|F(z)|<\varrho\}$, where $F=\nabla\log u$ and
$0<\varrho<\beta$. Each positive sublevel contains the contact set $C$.
The displaced level curves yield a differential inequality for the
deficit in Lemma~\ref{lem:gradient-area}.
Set $T(\varrho)=k^2-\varrho^2$ and
write
\[
 A\left(\varrho\right)=|U_\varrho|,\qquad
 w\left(\varrho\right)=\frac{1}{2\pi \varrho}\int_{U_\varrho\setminus C}\left({k^2}-|F|^2\right)\dd x,
 \qquad J\left(\varrho\right)=\pi w^2\left(\varrho\right)-A\left(\varrho\right).
\]
Since $0<\varrho<\beta<k$, the factor $T(\varrho)$ is positive.
Define $Q_{\mathrm{lev}}(\varrho)=T(\varrho)w(\varrho)-\varrho$.
\begin{lemma}\label{lem:gradient-area}
For the sublevels $U_\varrho$ we have $J\ge0$ and $w^2(0+)\ge c$.
For almost every $\varrho\in(0,\beta)$,
\[
 Q_{\mathrm{lev}}(\varrho)>0,\qquad
 \frac{\mathrm dw}{\mathrm d\varrho}>0,\qquad
 \frac{\mathrm dJ}{\mathrm d\varrho}
 \ge\frac{2\varrho J}{\max\{\varrho^2,Q_{\mathrm{lev}}^2\}}.
\]
Throughout the proof, primes on $A,w,J$ denote derivatives with respect
to the level $\varrho$.
\end{lemma}

\begin{proof}
For every $\xi\in B_\beta$, the boundary vector $F-\xi$
has positive outward component:
\[
 (F-\xi)\cdot\nu\ge \beta-|\xi|>0\quad\hbox{on }\partial O.
\]
Here $\deg(F,O,\xi)$ denotes the Brouwer degree. In the plane it
equals the winding number of the boundary map $F-\xi$ about the
origin, with the orientation induced by $O$. At a regular target it
also equals the sum of $\operatorname{sgn}\det DF(z)$ over the
preimages $z$ in $O$. See \cite[Sections~5--6]{Milnor1997} for the
degree and its boundary interpretation.

The boundary homotopy $(1-t)(F-\xi)+t\nu$ has positive outward
component for $0\le t\le1$. The unit tangent of the positively
oriented Jordan boundary of $O$ has rotation index $1$ by the
turning-tangent theorem \cite[Section~5--7, p.~396]{doCarmo1976}.
The outward unit normal has the same index because it differs from
the tangent by a fixed rotation. Thus
\begin{equation}\label{eq:gradient-degree}
 \deg(F,O,\xi)=\operatorname{wind}(F-\xi;\partial O)
  =\operatorname{wind}(\nu;\partial O)=1,\qquad |\xi|<\beta .
\end{equation}

Nonzero gradient levels lie in $O\setminus C$, which we call
the active region. There the equation $\Delta u={k^2}u$ and interior regularity make
$u$, and hence $F$, analytic. We first check that $|F|^2$
is nonconstant on each connected component of this region.
Put $\phi=\log u$, so that
\[
 F=\nabla\phi,\qquad \Delta\phi={k^2}-|\nabla\phi|^2.
\]
The Euclidean Bochner identity, in the convention for $\Delta$
used here, is
\[
 \frac12\Delta|\nabla\phi|^2
 =|D^2\phi|^2+\nabla\phi\cdot\nabla\Delta\phi.
\]
See \cite{Bochner1946} for the classical formula and
\cite[Proposition~1.1]{Colding2005} for the Euclidean form. In the present smooth setting
the calculation is
\[
 \begin{aligned}
 \frac12\sum_{j=1}^2\partial_{jj}
       \sum_{i=1}^2(\partial_i\phi)^2
 &=\sum_{i,j=1}^2(\partial_{ij}\phi)^2
       +\sum_{i,j=1}^2\partial_i\phi\,\partial_{ijj}\phi\\
 &=|D^2\phi|^2+\sum_{i=1}^2\partial_i\phi\,
                                      \partial_i\Delta\phi.
 \end{aligned}
\]
Suppose $|\nabla\phi|^2$ were constant on an active component.
The equation for $\phi$ would make $\Delta\phi$ constant there,
and the identity would imply
\[
 0=\frac12\Delta|\nabla\phi|^2
   =|D^2\phi|^2,\qquad D^2\phi=0.
\]
Thus $\nabla\phi=F$ would be a constant vector on that component.
If the component meets $C$ along its boundary in $O$, continuity
and $\nabla u=0$ on $C$ give $F=0$ throughout the component. The equation
$\operatorname{div}F=k^2-|F|^2=k^2>0$ rules out the zero field.
If the component has no boundary in $O$, connectedness makes the
component equal to $O$. A constant field on $O$ would give
\[
 0=\int_O\operatorname{div}F\dd x
   =\int_{\partial O}F\cdot\nu\dd s
   \ge \beta \Per(O)>0,
\]
again a contradiction. These alternatives exclude a constant
gradient length on every active component.

On each active component $|F|^2$ is analytic and nonconstant,
so its critical set has measure zero. Coarea gives local absolute
continuity in the positive level variable.
The contact set $C$, which may have positive area, is kept
separate. All these coarea differentiations concern positive levels.

Fix a regular level, that is, a value $\varrho$ for which
$\nabla|F|\ne0$ on $\partial U_\varrho$. Let $\nu$ point out of
$U_\varrho$, and orient each boundary component with $U_\varrho$ to its
left. Write $v^\perp=(-v_2,v_1)$ for counterclockwise rotation
through $\pi/2$. The oriented unit tangent is $\tau=\nu^\perp$.

Write $\partial_\tau$ for differentiation along the unit tangent.

On this level put $e=F/\varrho$, $g=|\nabla|F||>0$, and
$a_\nu=e\cdot\nu$. Choose a local continuous argument $\theta$
of the unit vector $e$. Although the argument can increase by a
multiple of $2\pi$ around a component, its tangential derivative
is unambiguous. Since $DF=D^2\phi$ is symmetric,
\[
 \nabla|F|=(DF)^{\mathsf T}\frac F{|F|}=DF\,e=g\nu,
 \qquad \operatorname{tr}DF=\Delta\phi=T(\varrho)={k^2}-\varrho^2.
\]

Differentiate $F=\varrho e$ along the fixed level. The scalar $\varrho$
is constant along it. The chain rule gives
\[
 DF\,\tau=\partial_\tau F
       =\varrho\,\partial_\tau e
       =\varrho(\partial_\tau\theta)e^\perp.
\]

To compute $e^\perp\cdot DF\,\tau$, use
$e=a_\nu\nu+(e\cdot\tau)\tau$, whence
$e^\perp=a_\nu\tau-(e\cdot\tau)\nu$. Symmetry gives
\[
 g=\nu\cdot DF\,e
   =a_\nu\,\nu\cdot DF\,\nu
       +(e\cdot\tau)\nu\cdot DF\,\tau.
\]
Combining the tangent and normal components yields
\[
 \begin{aligned}
 \varrho\,\partial_\tau\theta
 &=e^\perp\cdot DF\,\tau\\
 &=a_\nu\,\tau\cdot DF\,\tau
       -(e\cdot\tau)\nu\cdot DF\,\tau\\
 &=a_\nu\bigl(\tau\cdot DF\,\tau+\nu\cdot DF\,\nu\bigr)-g
 =T a_\nu-g.
 \end{aligned}
\]
Thus $\partial_\tau\theta=(T a_\nu-g)/\varrho$.
We now compute the flux and the integral of $g$ at a regular level. The field
$F$ vanishes on $C$, and its distributional divergence is
$({k^2}-|F|^2){\mathbf1}_{O\setminus C}$. The divergence theorem and
the definition of $w$ therefore give
\[
 \varrho\int_{\partial U_\varrho}a_\nu\dd s
 =\int_{\partial U_\varrho}F\cdot\nu\dd s
 =\int_{U_\varrho\setminus C}({k^2}-|F|^2)\dd x=2\pi \varrho w.
\]
In particular, $\int_{\partial U_\varrho}a_\nu\dd s=2\pi w$.
All zeros of $F$ lie in $U_\varrho$. Excision and
\eqref{eq:gradient-degree} give
\[
 \operatorname{wind}(F;\partial U_\varrho)
 =\deg(F,U_\varrho,0)=\deg(F,O,0)=1 .
\]
With the chosen orientations, the winding of $F$ along
$\partial U_\varrho$ is the total change in the argument of $e=F/\varrho$
divided by $2\pi$. Therefore
\begin{equation}\label{eq:gradient-level-turn}
 \int_{\partial U_\varrho}\partial_\tau\theta\dd s
 =2\pi\operatorname{wind}(F;\partial U_\varrho)=2\pi.
\end{equation}

The nonzero degree in \eqref{eq:gradient-degree} implies
\[
 \deg(F,O,0)=1
 \ \Longrightarrow\ \exists z_0\in O:\ F(z_0)=0
 \ \Longrightarrow\ z_0\in U_\varrho .
\]
On $\partial O$, $|F|\ge F\cdot\nu\ge\beta>\varrho$. Continuity
on $\overline O$ yields $\overline{U_\varrho}\subset O$, hence
$\partial U_\varrho\ne\varnothing$. At a regular level the implicit
function theorem gives a smooth arc $I\subset\partial U_\varrho$
with $\mathcal H^1(I)>0$ and $g>0$ on $I$. Integrating
$\varrho\partial_\tau\theta=T a_\nu-g$ and using
$\int_{\partial U_\varrho}a_\nu\dd s=2\pi w$ now gives
\begin{equation}\label{eq:gradient-level-g}
 \begin{aligned}
 0<G:=\int_{\partial U_\varrho}g\dd s
 &=T\int_{\partial U_\varrho}a_\nu\dd s
   -\varrho\int_{\partial U_\varrho}\partial_\tau\theta\dd s\\
 &=2\pi Q_{\mathrm{lev}} .
 \end{aligned}
\end{equation}

The coarea formula, first on a compact interval of positive
regular values and then by local absolute continuity, gives
\[
 A'(\varrho)=\int_{\partial U_\varrho}\frac1g\dd s,
\]
and differentiation of the flux integral gives
\begin{equation}\label{eq:gradient-physical-flux}
 2\pi\frac{\mathrm d}{\mathrm d\varrho}\bigl(\varrho w(\varrho)\bigr)
 =\int_{\partial U_\varrho}\frac{k^2-|F|^2}{g}\dd s
 =T(\varrho)A'(\varrho).
\end{equation}
The coarea identities hold at almost every positive level. For
any target $0<|\xi|<\varrho$, the nonzero degree
\eqref{eq:gradient-degree} gives a point $z$ with $F(z)=\xi$.
In a neighborhood of $z$ we have $0<|F|<\varrho$ and
$k^2-|F|^2>0$. Consequently the flux integral defining
$w(\varrho)$ is positive.

We next differentiate $J=\pi w^2-A$. Since
$TA'=2\pi(w+\varrho w')$, direct substitution gives
\[
\begin{aligned}
 2\pi \varrho J'
 &=2\pi \varrho(2\pi ww'-A')\\
 &=2\pi(Tw-\varrho)A'-(2\pi w)^2
 =A'G-(2\pi w)^2.
\end{aligned}
\]
Cauchy--Schwarz on the level and $|a_\nu|\le1$ give, in order,
\[
 A'G=\left(\int_{\partial U_\varrho}g^{-1}\dd s\right)
       \left(\int_{\partial U_\varrho}g\dd s\right)
 \ge\mathcal H^1(\partial U_\varrho)^2
 \ge\left(\int_{\partial U_\varrho}a_\nu\dd s\right)^2=(2\pi w)^2.
\]
Thus $J'\ge0$. The same substitution without multiplying by
$\varrho$ gives
\[
 T J'=2\pi\bigl((Tw-\varrho)w'-w\bigr)
       =2\pi(Q_{\mathrm{lev}}w'-w).
\]
Since $T>0$, $Q_{\mathrm{lev}}>0$, and $w>0$, it follows that
\[
 w'\ge\frac{w}{Q_{\mathrm{lev}}}>0.
\]
For any fixed $\varrho_1\in(0,\beta)$, one consequently has
$0<w(\varrho)\le w(\varrho_1)<+\infty$ for $0<\varrho<\varrho_1$.
The increasing function $w$ therefore has a finite limit
$w_0=w(0+)\ge0$.

To relate $w_0$ to the contact area, first note that
$\bigcap_{\varrho>0}U_\varrho=\{F=0\}$. The zero set of the nonconstant
analytic field in the active region has area zero, whereas
$F=0$ on $C$. Continuity of area for decreasing sets gives
\[
 A(0+)=|\{F=0\}|=|C|.
\]
The isoperimetric inequality, combined with the first
Cauchy--Schwarz bound above, gives
\[
 A'G\ge\mathcal H^1(\partial U_\varrho)^2\ge4\pi A(\varrho)\ge4\pi|C|.
\]
Fix $0<\epsilon<\beta$. For $0<\varrho<\epsilon$, monotonicity of
$w$ gives
\[
 0<G=2\pi\bigl(({k^2}-\varrho^2)w(\varrho)-\varrho\bigr)
 \le2\pi {k^2} w(\epsilon).
\]
It follows that $A'(\varrho)\ge2|C|/({k^2} w(\epsilon))$ at almost
every such $\varrho$. Integrating from $\delta$ to $\epsilon$
and letting $\delta\downarrow0$, we obtain
\[
 A(\epsilon)-|C|
 \ge\frac{2|C|\epsilon}{{k^2} w(\epsilon)}.
\]

For the upper bound, $|F|<\epsilon$ on
$U_\epsilon\setminus C$ implies
\[
 ({k^2}-\epsilon^2)(A(\epsilon)-|C|)
 \le\int_{U_\epsilon\setminus C}({k^2}-|F|^2)\dd x
 =2\pi\epsilon w(\epsilon).
\]

Since $k^2-\epsilon^2>0$, the lower and upper area bounds give
\[
 \frac{2|C|\epsilon}{{k^2} w(\epsilon)}
 \le A(\epsilon)-|C|
 \le\frac{2\pi\epsilon w(\epsilon)}{{k^2}-\epsilon^2}.
\]
Multiplying by ${k^2} w(\epsilon)({k^2}-\epsilon^2)/(2\pi\epsilon)$
and rearranging yields
\[
 w^2(\epsilon)\ge\frac{|C|}{\pi}
       \left(1-\frac{\epsilon^2}{{k^2}}\right).
\]
Letting $\epsilon\downarrow0$ gives $w_0^2\ge c$.
Therefore $J(0+)=\pi w_0^2-|C|\ge0$, and the already
proved inequality $J'\ge0$ gives $J(\varrho)\ge0$.

Let $X_{\mathrm{pos}}$ be the position vector along a regular level.
Figure~\ref{fig:gradient-displacement} shows the pointwise geometry
of the displacement used below.

\begin{figure}[tb]
\centering
\begin{tikzpicture}[>=stealth,font=\small]
\filldraw[fill=black!6,thick] (0,0) ellipse (2 and 1.7);
\node at (-0.9,0.25) {$U_\varrho$};
\node at (-0.65,2.02) {$\left|F\right|=\varrho$};
\fill (2,0) circle (1.4pt);
\node[above left] at (2,0) {$X_{\mathrm{pos}}$};
\draw[->,thick] (2,0)--(3.8,0) node[right] {$\nu$};
\draw[->,thick] (2,0)--(3.56,0.9) node[above right] {$e=F/\varrho$};
\draw (2.55,0) arc (0:30:0.55);
\draw[->,dashed,thick] (2,0)--(0.79,-0.7) node[midway,above left] {$-we$};
\fill (0.79,-0.7) circle (1.4pt);
\node[below left] at (0.79,-0.8) {$X_{\mathrm{pos}}-we$};
\end{tikzpicture}
\caption{At a regular point of a logarithmic-gradient level,
$e$ is the gradient direction and $\nu$ the outward normal.
The displacement from $X_{\mathrm{pos}}$ to $X_{\mathrm{pos}}-we$
has direction $-e$ and length $w$.}
\label{fig:gradient-displacement}
\end{figure}
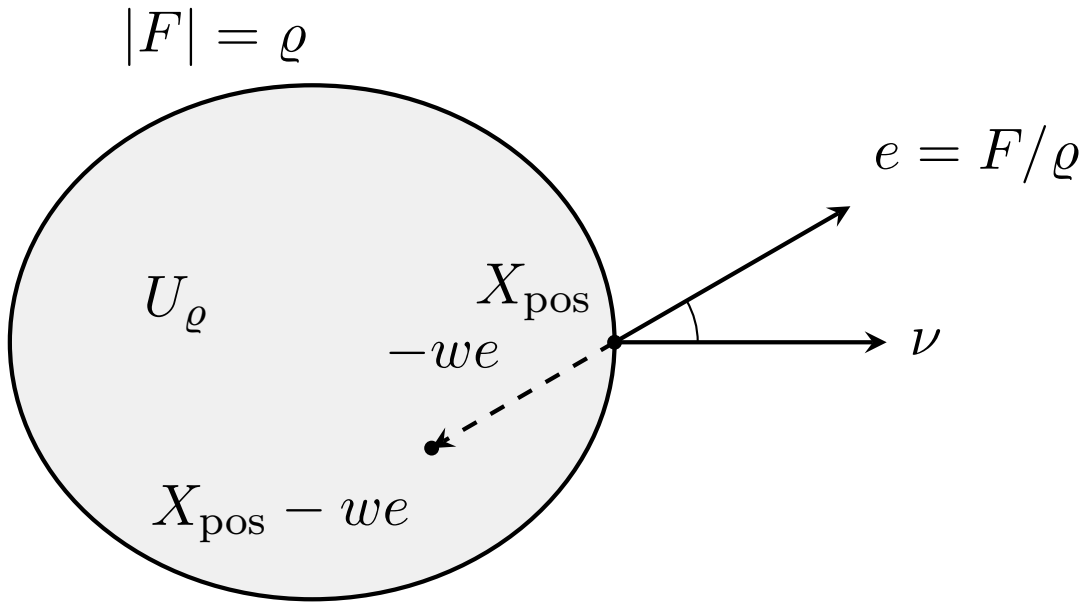

The displacement is taken at a fixed level $\varrho$, so $w=w(\varrho)$
is constant along every component of $\partial U_\varrho$. For vectors in
the plane, $v\times z=v_1z_2-v_2z_1$ denotes the signed scalar
cross product. Green's formula gives the total signed area enclosed
by $X_{\mathrm{pos}}$ as $A$, with the inner components carrying
their induced negative orientation. Expanding the signed-area
integral of the displaced curves gives
\[
\begin{aligned}
 &\frac12\int_{\partial U_\varrho}
 (X_{\mathrm{pos}}-we)\times(\tau-w\partial_\tau e)\dd s\\
 &\quad=A-\frac w2\int_{\partial U_\varrho}
       \bigl(X_{\mathrm{pos}}\times\partial_\tau e+e\times\tau\bigr)\dd s
       +\frac{w^2}{2}\int_{\partial U_\varrho}e\times\partial_\tau e\dd s.
\end{aligned}
\]
Each component is closed. Integration by parts and the identity
$\tau=\nu^\perp$ therefore give
\[
 \int_{\partial U_\varrho}X_{\mathrm{pos}}\times\partial_\tau e\dd s
 =-\int_{\partial U_\varrho}\tau\times e\dd s
 =\int_{\partial U_\varrho}e\times\tau\dd s
 =\int_{\partial U_\varrho}a_\nu\dd s.
\]
Also $e\times\partial_\tau e=\partial_\tau\theta$, whose
integral is $2\pi$ by \eqref{eq:gradient-level-turn}. Using the flux
identity $\int_{\partial U_\varrho}a_\nu\dd s=2\pi w$, the signed
area is
\begin{equation}\label{eq:gradient-displaced-area}
 \begin{aligned}
 \frac12\int_{\partial U_\varrho}
     (X_{\mathrm{pos}}-we)\times(\tau-w\partial_\tau e)\dd s
 &=A-w\int_{\partial U_\varrho}a_\nu\dd s+\pi w^2\\
 &=A-\pi w^2=-J .
 \end{aligned}
\end{equation}
The formula uses signed area, including when displaced curves
have self-intersections.

Let $\gamma:[0,L]\to\mathbb R^2$ be the arclength parametrization of a
closed rectifiable curve of length $L>0$. Set
\[
 \bar\gamma=\frac1L\int_0^L\gamma(s)\dd s,\qquad
 \gamma_0=\gamma-\bar\gamma,\qquad\int_0^L\gamma_0(s)\dd s=0.
\]
Signed area is unchanged by this translation, since
\[
 \frac12\int_0^L(\gamma_0\times\gamma_0'-\gamma\times\gamma')\dd s
 =-\frac12\bar\gamma\times\bigl(\gamma(L)-\gamma(0)\bigr)=0.
\]
For periodic functions of mean zero the Wirtinger inequality
\cite[Section~7.7, Theorem~258]{HardyLittlewoodPolya1952} gives
\[
 \int_0^L|\gamma_0|^2\dd s
 \le\frac{L^2}{4\pi^2}\int_0^L|\gamma_0'|^2\dd s.
\]
Indeed the Fourier mode $n=0$ is absent, and the derivative on
each remaining mode has squared multiplier
$(2\pi n/L)^2\ge(2\pi/L)^2$. By Cauchy--Schwarz and
$|\gamma_0'|=|\gamma'|=1$ almost everywhere,
\[
 \left|\frac12\int_0^L\gamma\times\gamma'\dd s\right|
 =\left|\frac12\int_0^L\gamma_0\times\gamma_0'\dd s\right|
 \le\frac12\|\gamma_0\|_{L^2}\|\gamma_0'\|_{L^2}
 \le\frac{L}{4\pi}\int_0^L|\gamma_0'|^2\dd s
 =\frac{L^2}{4\pi}.
\]
A component of length zero has zero signed area. For the displaced
components of lengths $L_i$, the triangle inequality and
\eqref{eq:gradient-displaced-area} give
\[
 4\pi J\le\sum_i L_i^2\le\left(\sum_iL_i\right)^2
 =\ell_{\mathrm{disp}}^2,\qquad \ell_{\mathrm{disp}}=\sum_iL_i .
\]
We now bound the displaced length $\ell_{\mathrm{disp}}$.
In the orthonormal frame $(e,e^\perp)$,
\[
 \tau=-(\nu\cdot e^\perp)e+a_\nu e^\perp,
 \qquad
 \partial_\tau(X_{\mathrm{pos}}-we)
 =-(\nu\cdot e^\perp)e+\frac{wg-Q_{\mathrm{lev}} a_\nu}{\varrho}e^\perp.
\]
The second formula uses $\varrho\partial_\tau\theta=T a_\nu-g$ and
$Q_{\mathrm{lev}}=Tw-\varrho$. Since $(\nu\cdot e^\perp)^2=1-a_\nu^2$,
\[
 \left|\partial_\tau(X_{\mathrm{pos}}-we)\right|^2
 =1-a_\nu^2+\frac{(wg-Q_{\mathrm{lev}} a_\nu)^2}{\varrho^2}.
\]
Apply Cauchy--Schwarz with the positive weight $g$:
\[
 \ell_{\mathrm{disp}}^2
 \le\left(\int_{\partial U_\varrho}g\dd s\right)
       \left(\int_{\partial U_\varrho}
       \frac{|\partial_\tau(X_{\mathrm{pos}}-we)|^2}{g}\dd s\right).
\]
Expanding the square before using $G=2\pi Q_{\mathrm{lev}}$,
$\int a_\nu\dd s=2\pi w$, and $\int g^{-1}\dd s=A'$, gives
\[
\begin{aligned}
 \ell_{\mathrm{disp}}^2
 &\le A'G-G\int_{\partial U_\varrho}\frac{a_\nu^2}{g}\dd s
       +\frac{w^2G^2}{\varrho^2}\\
 &\quad-\frac{2wQ_{\mathrm{lev}}G}{\varrho^2}\int_{\partial U_\varrho}a_\nu\dd s
       +\frac{Q_{\mathrm{lev}}^2G}{\varrho^2}\int_{\partial U_\varrho}\frac{a_\nu^2}{g}\dd s\\
 &=A'G-\frac{Q_{\mathrm{lev}}^2}{\varrho^2}(2\pi w)^2
       +\left(\frac{Q_{\mathrm{lev}}^2}{\varrho^2}-1\right)
                G\int_{\partial U_\varrho}\frac{a_\nu^2}{g}\dd s\\
 &=A'G-(2\pi w)^2
       +\left(\frac{Q_{\mathrm{lev}}^2}{\varrho^2}-1\right)
          \left(G\int_{\partial U_\varrho}\frac{a_\nu^2}{g}\dd s-(2\pi w)^2\right).
\end{aligned}
\]
To control the correction term in the upper bound for
$\ell_{\mathrm{disp}}^2$, weighted Cauchy--Schwarz and
$|a_\nu|\le1$ give
\[
 0\le G\int_{\partial U_\varrho}\frac{a_\nu^2}{g}\dd s-(2\pi w)^2
 \le A'G-(2\pi w)^2=2\pi \varrho J'.
\]
If $Q_{\mathrm{lev}}^2\ge \varrho^2$, insert the upper bound for the bracket.
if $Q_{\mathrm{lev}}^2<\varrho^2$, insert its lower bound because the coefficient
is then negative. The result in both cases is
\[
 \ell_{\mathrm{disp}}^2
 \le\max\left\{1,\frac{Q_{\mathrm{lev}}^2}{\varrho^2}\right\}\,2\pi \varrho J'.
\]
Combine the upper bound for $\ell_{\mathrm{disp}}^2$ with
the lower bound $4\pi J$ from \eqref{eq:gradient-displaced-area}
and divide by the positive coefficient of $J'$ to obtain
\[
 J'\ge\frac{2\varrho J}{\max\{\varrho^2,Q_{\mathrm{lev}}^2\}},
\]
as required.

\end{proof}

The inequality in Lemma~\ref{lem:gradient-area} controls how the
deficit grows between positive gradient levels in the domain.
We next convert the flux and deficit into a system on $0<x<1$
and compare that system with a radial solution.

\subsection{Reference radius and terminal area}
\label{sec:gradient-reference}

We first put the estimates of Section~\ref{sec:gradient-level-geometry}
in normalized form. The resulting equations allow a comparison at
fixed terminal flux radius $W$. The main consequence for $W>1$ is the
lower bound \eqref{eq:kernel-terminal-area} for $a(1)$, with a
coefficient determined by the growth of $j$.

\paragraph{Normalized level equations.}
Put $x=\varrho/\beta$, so that $0<x<1$, and write
\[
 a(x)=\frac{A(\beta x)}{\pi},\qquad j(x)=\frac{J(\beta x)}{\pi}.
\]
We continue to write $w(x)$ for $w(\beta x)$. From this point a
prime denotes differentiation in $x$. Set
\[
 W=w(1),\qquad
 \eta=\frac{{k^2}-\beta^2-\beta}{\beta},\qquad
 B(x)=1+\eta+\beta(1-x^2),\qquad Q_w=Bw-x.
\]
Values at $x=1$ mean limits from below. In particular
$T(\beta x)=\beta B(x)$, $Q_{\mathrm{lev}}(\beta x)=\beta Q_w(x)$, and
$j=w^2-a$. In particular, $B(x)=(k^2-\beta^2x^2)/\beta>0$.
The scaled profile uses the same flux-radius value as the physical
profile at level $\beta x$.

To rescale the flux identity \eqref{eq:gradient-physical-flux},
differentiate $A(\beta x)=\pi a(x)$ and
$(\beta x)w(\beta x)=\beta xw(x)$ with respect to $x$. Here the
$w(\beta x)$ on the left is the physical profile and the $w(x)$
on the right is the reparametrized profile. The chain rule gives
\[
 \left.\frac{\mathrm dA}{\mathrm d\varrho}\right|_{\varrho=\beta x}
 =\frac{\pi}{\beta}a'(x),\qquad
 \left.\frac{\mathrm d}{\mathrm d\varrho}(\varrho w(\varrho))
 \right|_{\varrho=\beta x}=(xw(x))'.
\]
Because $T(\beta x)=\beta B(x)$, the physical flux identity becomes
\begin{equation}\label{eq:gradient-normalized-flux}
 2\pi(xw)'=(\beta B)\frac{\pi}{\beta}a'=\pi Ba',
 \qquad (xw)'=\frac12 Ba'.
\end{equation}
Substitution in $j'=2ww'-a'$ gives
\[
 B j'=2Bww'-2(w+xw')=2(Q_ww'-w).
\]
Finally, rescale the differential inequality in
Lemma~\ref{lem:gradient-area}, using
$\frac{\mathrm d J}{\mathrm d\varrho}=(\pi/\beta)j'$, $\varrho=\beta x$, and $Q_{\mathrm{lev}}=\beta Q_w$. The results are
\[ j'\ge\frac{2xj}{\max\{x^2,Q_w^2\}}.
\]
\begin{equation}\label{eq:gradient-base-flow}
 w'=\frac{w+(B/2)j'}{Q_w}.
\end{equation}

\paragraph{Area and perimeter constraints.}
We first bound the area of each sublevel from below. For each nonzero regular
target point $\xi$ with $|\xi|<\beta x$, every preimage lies in
$U_{\beta x}\setminus C$, and \eqref{eq:gradient-degree} gives
\[
 \sum_{z\in F^{-1}(\xi)}\operatorname{sgn}\det DF(z)=1.
\]
At least one inverse image therefore has positive determinant.
At each such image the symmetric matrix $DF=D^2\log u$ has
trace $k^2-|\xi|^2$. Write $\lambda_1,\lambda_2$ for the eigenvalues
of $DF$ at that point. Then
\[
 0<\det DF=\lambda_1\lambda_2
 \le\frac{(\lambda_1+\lambda_2)^2}{4}
 =\frac{({k^2}-|\xi|^2)^2}{4}.
\]
The positive preimage may depend on $\xi$. No common inverse branch
is needed. For $0<\epsilon<\beta x$, put
$D_{\epsilon,x}=\{\xi:\epsilon<|\xi|<\beta x\}$ and
$E_{\epsilon,x}=\{z\in O:F(z)\in D_{\epsilon,x},\ \det DF(z)\ne0\}$.
Then $E_{\epsilon,x}\subset U_{\beta x}\setminus C$. On this set
$F$ is locally Lipschitz. Apply the area formula
\cite[Theorem~3.9]{EvansGariepy2015} with weight $|\det DF|^{-1}$
on $E_{\epsilon,x}$ and weight zero elsewhere, using truncation
of the weight and a compact exhaustion of the active region.
The Jacobian cancels the weight on the source side, giving
\[
 A(\beta x)-|C|\ge |E_{\epsilon,x}|
 =\int_{D_{\epsilon,x}}
       \sum_{\substack{z\in F^{-1}(\xi)\\\det DF(z)\ne0}}
       \frac1{|\det DF(z)|}\dd\xi.
\]
Sard's theorem in the active region gives measure zero for the
nonzero critical targets. At almost every $\xi$ in $D_{\epsilon,x}$,
the positive-determinant preimage found above contributes a term
at least $4/(k^2-|\xi|^2)^2$. All other terms are nonnegative.
Thus integration of this pointwise lower bound followed by
$\epsilon\downarrow0$ gives
\[
\begin{aligned}
 A(\beta x)-|C|
 &\ge\int_{B_{\beta x}}
       \sum_{\substack{z\in F^{-1}(\xi)\\\det DF(z)\ne0}}
       \frac1{|\det DF(z)|}\dd\xi\\
 &\ge\int_{B_{\beta x}}\frac4{(k^2-|\xi|^2)^2}\dd\xi .
\end{aligned}
\]
The limiting integrals use monotone convergence. Adding the singleton
$\{0\}$ does not affect either integral. The contact area is
subtracted on the source side because $F=0$ throughout $C$. The radial integral is
\[
\begin{aligned}
 \int_{B_{\beta x}}\frac4{({k^2}-|\xi|^2)^2}\dd\xi
 &=8\pi\int_0^{\beta x}\frac{\rho}{({k^2}-\rho^2)^2}\dd\rho\\
 &=4\pi\left(\frac1{{k^2}-\beta^2x^2}-\frac1{k^2}\right)
 =\frac{4\pi \beta^2x^2}{{k^2}({k^2}-\beta^2x^2)}.
\end{aligned}
\]
Using ${k^2}=\beta(\beta+1+\eta)$, ${k^2}-\beta^2x^2=\beta B(x)$, and
$c=|C|/\pi$, we obtain
\begin{equation}\label{eq:gradient-level-area-lower}
 a(x)\ge c+\frac{4x^2}{(\beta+1+\eta)B(x)}.
\end{equation}

Next we retain the outer perimeter in the same system. Since
$U_\beta\subset O$,
\[ a(1)\le1+h.
\]
On $\partial O$, $F\cdot\nu=\beta$ for the obstacle solution
and $F\cdot\nu=\beta_*\ge \beta$ for the ground-state choice. Since $C\subset U_\beta$, the active region splits into
$U_\beta\setminus C$ and $O\setminus U_\beta$. On the latter,
$|F|\ge \beta$, so ${k^2}-|F|^2\le {k^2}-\beta^2$, regardless of its sign.
Splitting the total divergence integral therefore gives
\[
\begin{aligned}
 2\pi \beta s
 &\le\int_{\partial O}F\cdot\nu\dd s
 =\int_{O\setminus C}({k^2}-|F|^2)\dd x\\
 &=2\pi \beta W+\int_{O\setminus U_\beta}({k^2}-|F|^2)\dd x\\
 &\le2\pi \beta W+({k^2}-\beta^2)\bigl(|O|-A(\beta)\bigr).
\end{aligned}
\]
Divide by $2\pi \beta$, use $|O|=\pi(1+h)$ and
$({k^2}-\beta^2)/\beta=1+\eta$, and obtain
\begin{equation}\label{eq:gradient-base-perimeter}
 s\le W+\frac{1+\eta}{2}\bigl(1+h-a(1)\bigr).
\end{equation}
\begin{proposition*}[Reference comparison]
If $W\le1$, then $w\le\rho_D$ for the disk reference radius $\rho_D$,
$c=0$, and $s\le 1+(1+\eta)h/2$. If $W>1$, let $b$ be the
inner radius of the reference annulus with outer radius $W$ and let
$u_R(x)$ be its radius at normalized level $x$. Given a measurable
$v$ with $0\le v\le B(u_R-w)/(Bu_R-x)$, let $\ell$ be the coefficient in
\eqref{eq:kernel-coefficient-integral}. If
$\int_0^1\ell j'/(1-v)\dd x\ge L j(1)$ for some $L\ge0$, then
\[
 j(1)\le\frac{b^2-c}{1+L},\qquad
 a(1)\ge W^2-\frac{b^2-c}{1+L}.
\]
The initial-value equation \eqref{eq:kernel-coefficient-flow}
computes $\ell$.
\end{proposition*}

\paragraph{Positivity and terminal flux.}
The comparison equations require a positive denominator $Q_w$.
Lemma~\ref{lem:gradient-area} gives $Q_w>0$ almost everywhere, so
continuity gives $Q_w\ge0$ on $(0,1]$, using the left limit at $1$.
Since $j'\ge0$, equation~\eqref{eq:gradient-base-flow} implies
\[
 Q_w'=B'w+Bw'-1
 \ge B'w+\frac{Bw}{Q_w}-1=B'w+\frac{x}{Q_w}
 \qquad \text{almost everywhere on }(0,1).
\]
If $Q_w(x_0)=0$ for $0<x_0\le1$, then $B'w$ is bounded and $x$
is bounded away from zero just to the left of $x_0$. On a short
left neighborhood of $x_0$, the differential inequality gives
$Q_w'>0$ almost everywhere. Local absolute continuity and the
left limit at $x_0$ then force $Q_w(x_0)>0$, a contradiction.
Thus $Q_w>0$ throughout $(0,1]$.

Integration by parts in the normalized flux
identity \eqref{eq:gradient-normalized-flux} uses the limits
$a(0+)=c$ and $xw(x)\to0$ as $x\downarrow0$:
\[
 \int_0^1\frac{2(xw)'}{B}\dd x
 =\left[\frac{2xw}{B}\right]_0^1
   +2\int_0^1\frac{xw B'}{B^2}\dd x.
\]
With $B(1)=1+\eta$ and $B'=-2\beta x$, this gives
\begin{equation}\label{eq:gradient-terminal-flux}
 a(1)-c=\frac{2W}{1+\eta}
       -4\beta\int_0^1\frac{x^2w(x)}{B^2(x)}\dd x.
\end{equation}

\paragraph{Comparison with the disk when $W\le1$.}
Compare with the disk radius
\(\rho_D(x)\), defined by
\[
 \frac{kI_1(k\rho_D(x))}{I_0(k\rho_D(x))}=\beta x,
 \qquad \rho_D(0)=0,\quad \rho_D(1)=1.
\]
The disk logarithmic slope has positive derivative by the strict
convexity of $\log I_0$. Consequently the disk radius satisfies
$\rho_D'=\rho_D/(B\rho_D-x)$ with $B\rho_D-x>0$ for $x>0$.
The gap equation for $\rho_D-w$ has the nonnegative terminal
difference $1-W$. Variation of constants again yields
\begin{equation}\label{eq:gradient-disk-comparison}
 0\le w(x)\le\rho_D(x),\qquad w_0=0.
\end{equation}
The equality $w_0=0$ contradicts the bound $w_0^2\ge c$ when $c>0$.
For $c=0$, use \eqref{eq:gradient-terminal-flux} for the domain.
For the disk use the same identity with $w=\rho_D$, $W=1$, $a(1)=1$,
and $c=0$, which gives
\(1=2/(1+\eta)-4\beta\int_0^1 x^2\rho_D/B^2\dd x\).
Substitution in \eqref{eq:gradient-base-perimeter} consequently gives
\[
\begin{aligned}
 s&\le\frac{1+\eta}{2}(1+h)
       +2\beta(1+\eta)\int_0^1\frac{x^2w}{B^2}\dd x\\
  &\le\frac{1+\eta}{2}(1+h)+1-\frac{1+\eta}{2}
   =1+\frac{1+\eta}{2}h.
\end{aligned}
\]

\begin{figure}[htbp]
\centering
\begin{tikzpicture}[>=stealth,scale=0.9,font=\small]
 \fill[black!12] (1.4,1.5) circle (1.15);
 \fill[white] (1.4,1.5) circle (0.56);
 \draw (1.4,1.5) circle (1.15);
 \draw (1.4,1.5) circle (0.56);
 \fill (1.4,1.5) circle (0.025);
 \draw[->] (1.4,1.5)--(1.96,1.5) node[midway,above] {$b$};
 \draw[->] (1.4,1.5)--(0.58,0.69) node[midway,below left] {$W$};
 \node[below] at (1.4,0.25) {Reference annulus};
 \draw[->] (4.3,0.5)--(10.55,0.5) node[right] {$r$};
 \draw[->] (4.3,0.5)--(4.3,2.9) node[above] {$q(r)$};
 \draw[dashed] (4.3,2.45) node[left] {$\beta$}--(9.8,2.45)--(9.8,0.5);
 \draw[dashed] (4.3,1.47) node[left] {$\beta x$}--(7.75,1.47)--(7.75,0.5);
 \draw[thick] (5.05,0.5) .. controls (6.05,0.81) and (6.9,1.13) .. (7.75,1.47)
                       .. controls (8.6,1.81) and (9.3,2.17) .. (9.8,2.45);
 \fill (5.05,0.5) circle (0.038);
 \fill (7.75,1.47) circle (0.038);
 \fill (9.8,2.45) circle (0.038);
 \node[below] at (5.05,0.5) {\shortstack{$b$\\$x=0$\\Neumann}};
 \node[below] at (7.75,0.5) {\shortstack{$u_R(x)$\\$x=q(r)/\beta$}};
 \node[below] at (9.8,0.5) {\shortstack{$W$\\$x=1$\\Robin}};
\end{tikzpicture}
\caption{Reference annulus and schematic slope for $W>1$. The logarithmic slope
$q=U'/U$ increases from $q(b)=0$ to $q(W)=\beta$.
The inverse relation $q(u_R(x))=\beta x$ assigns a reference radius
to each normalized gradient level.}
\label{fig:reference-layer}
\end{figure}
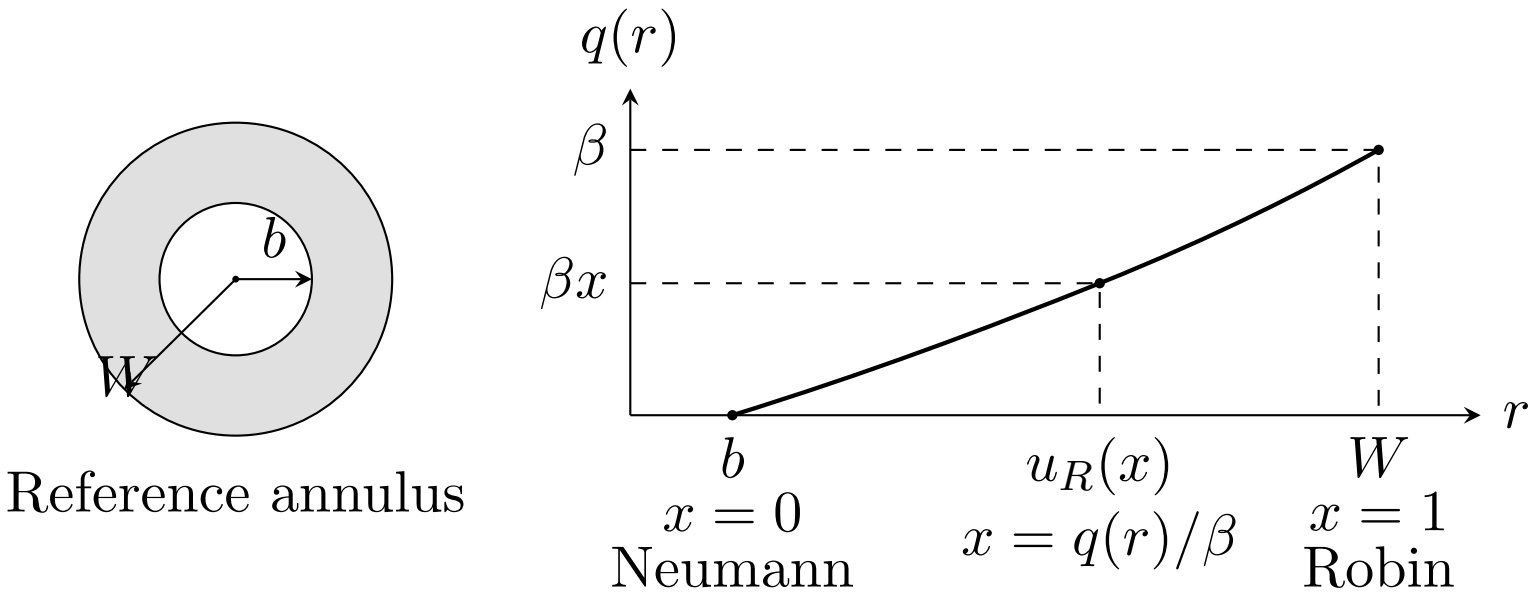

\paragraph{The reference annulus when $W>1$.}
For a fixed terminal flux radius $W>1$, construct a reference annulus
with outer radius $W$. The inner circle has zero normal derivative,
and the outer circle carries Robin parameter $\beta$. At normalized
level $x$, compare $w(x)$ with the radial position $u_R(x)$ where the
logarithmic gradient of the reference solution has length $\beta x$.
Figure~\ref{fig:reference-layer} shows the
change from radial position $r$ to normalized level $x$. The
difference between the two radius functions converts growth of the
deficit $j$ into the terminal area bound \eqref{eq:kernel-terminal-area}.

To construct the annulus, take the radial solution
$U(r)=I_0(kr)+c_KK_0(kr)$ with $U'(W)=\beta U(W)$, where
\[
 c_K=\frac{kI_1(kW)-\beta I_0(kW)}{kK_1(kW)+\beta K_0(kW)}.
\]
The modified Bessel functions $K_0,K_1$ are positive on
$(0,+\infty)$ by the integral representation in
\cite[Eq.~(10.32.9)]{DLMF}, so the denominator is positive.
For the numerator, use
\[
 I_0(z)=\frac1\pi\int_0^\pi e^{z\cos\theta}\dd\theta,\qquad
 (\log I_0)'(z)=\frac{I_1(z)}{I_0(z)}.
\]
Let $\dd\mu_z=e^{z\cos\theta}\dd\theta/(\pi I_0(z))$ on $[0,\pi]$.
Differentiation under the integral gives
\[
 (\log I_0)''(z)=\int_0^\pi\cos^2\theta\dd\mu_z
   -\left(\int_0^\pi\cos\theta\dd\mu_z\right)^2>0 .
\]
The strict inequality holds because $\cos\theta$ is nonconstant
on the support of $\mu_z$.
Since $\beta=kI_1(k)/I_0(k)$ and $W>1$,
\[
 kI_1(kW)-\beta I_0(kW)
 =kI_0(kW)\left(\frac{I_1(kW)}{I_0(kW)}
                    -\frac{I_1(k)}{I_0(k)}\right)>0.
\]
Thus $c_K>0$ and $U(r)>0$ for $0<r\le W$. Also $U'(W)=\beta U(W)>0$,
whereas $U'(r)<0$ near $r=0$ because
$I_1(z)=O(z)$ and $K_1(z)\sim z^{-1}$ as $z\downarrow0$
\cite[Eqs.~(10.30.1)--(10.30.2)]{DLMF}. Since
$(rU')'=k^2rU>0$, the radial derivative vanishes at exactly
one radius $b\in(0,W)$ and is positive on $(b,W]$.

Define $q=U'/U$ on $[b,W]$. The Riccati equation is
$q'=k^2-q^2-q/r$, where the prime denotes a radial derivative.
In particular $q'(b)=k^2>0$. Differentiating once more gives
\[
 q''+(2q+1/r)q'=q/r^2\ge0\qquad (b\le r\le W).
\]
Multiplication by the positive integrating factor shows that the
product of the factor with $q'$ is nondecreasing, and that product
is strictly positive at $b$. Thus $q'>0$ on $[b,W]$. The inverse
$u_R$ of $q/\beta$ exists on $[0,1]$ and satisfies $u_R(0)=b$.
Set $Q(x)=B(x)u_R(x)-x$. At $r=u_R(x)$ the Riccati equation gives
\[
 q'(u_R(x))=\beta B(x)-\frac{\beta x}{u_R(x)}
           =\frac{\beta Q(x)}{u_R(x)}.
\]
In particular $Q(x)>0$ on $[0,1]$, including $Q(0)=B(0)b$.
Differentiating $q(u_R(x))=\beta x$ gives the reference flow
\begin{equation}\label{eq:reference-radius-flow}
 u_R'=\frac{u_R}{Q},\qquad Q=Bu_R-x>0,\qquad u_R(1)=W.
\end{equation}

\paragraph{The radius gap and its contribution to terminal area.}
Put \(\delta=u_R-w\). The identity
\(wQ-u_RQ_w=x\delta\) shows that subtracting
\eqref{eq:gradient-base-flow} from the reference equation gives
\begin{equation}\label{eq:reference-gap-flow}
\begin{aligned}
 -\delta'
 &=\frac{w}{Q_w}-\frac{u_R}{Q}+\frac{B}{2Q_w}j'\\
 &=\frac{x\delta}{QQ_w}+\frac{B}{2Q_w}j',
 \qquad \delta(1)=0.
\end{aligned}
\end{equation}
On each interval $[x,1]$ with $x>0$, the factors $Q$ and $Q_w$
are continuous and strictly positive. Apply variation of constants
to \eqref{eq:reference-gap-flow} on $[x,y]$ and let $y\uparrow1$.
The homogeneous term tends to zero by $\delta(1)=0$. The integral
term converges by monotone convergence because $j'\ge0$.
For $0<x<1$, the resulting formula is
\begin{equation}\label{eq:reference-gap-integral}
 \delta(x)=\int_x^1\frac{B(t)j'(t)}{2Q_w(t)}
       \exp\left(\int_x^t\frac{\xi}{Q(\xi)Q_w(\xi)}\dd\xi\right)\dd t
 \ge0.
\end{equation}
The nonnegative integral proves the backward comparison $w\le u_R$.

The reference equation implies \((xu_R)'=(B/2)(u_R^2)'\).
Integrate \((u_R^2)'=2(xu_R)'/B\) from \(0\) to \(1\).
The boundary term is \(2W/B(1)\), and the integral term uses
\(B'=-2\beta x\). Thus
\[
 W^2-b^2=\frac{2W}{1+\eta}
       -4\beta\int_0^1\frac{x^2u_R(x)}{B^2(x)}\dd x.
\]

Subtract the identity for \(W^2-b^2\) from the identity for
\(a(1)-c\). With \(\delta=u_R-w\), the resulting excess area is
\[
 D:=a(1)-c-(W^2-b^2)
   =4\beta\int_0^1\frac{x^2\delta(x)}{B^2(x)}\dd x\ge0.
\]
In particular \(a(1)-c\ge W^2-b^2\).

For $0<x\le1$, the backward comparison gives $\delta\ge0$.
The identity $Q_w=Q-B\delta$ and positivity of both denominators give
\[
 0\le \frac{B\delta}{Q}=1-\frac{Q_w}{Q}<1 .
\]
Choose any measurable $v$ with $0\le v\le B\delta/Q$ on $(0,1]$.
Then $0<Q_w\le Q(1-v)$. Taking reciprocals in the nonnegative
terms of \eqref{eq:reference-gap-flow} gives
\[
 -\delta'\ge\frac{x}{Q^2(1-v)}\delta
                +\frac{B}{2Q(1-v)}j'.
\]
Integrating the differential inequality backwards from
$\delta(1)=0$ gives
\[
 \delta(x)\ge\int_x^1\frac{B(t)j'(t)}{2Q(t)(1-v(t))}
       \exp\left(\int_x^t\frac{\xi}{Q^2(\xi)(1-v(\xi))}\dd\xi\right)\dd t.
\]

Multiply by \(4\beta x^2/B^2(x)\), integrate in \(x\), and use
Tonelli's theorem for the nonnegative integrand. The result is
\[
 D\ge\int_0^1\frac{\ell(t)j'(t)}{1-v(t)}\dd t,
\]
where the coefficient is
\begin{equation}\label{eq:kernel-coefficient-integral}
 \ell(t)=\frac{B(t)}{2Q(t)}\int_0^t\frac{4\beta x^2}{B^2(x)}
       \exp\left(\int_x^t\frac{\xi}{Q^2(\xi)(1-v(\xi))}\dd\xi\right)\dd x.
\end{equation}
The integral bound for $D$ extends down to $x=0$ by monotone
convergence of the nonnegative integrands.
To compute $\ell$, set $m=2\beta x^2/(BQ)$ and $a_0=x/Q^2$.
Since $B(0)=\beta+1+\eta$, the area bound
\eqref{eq:gradient-level-area-lower} and $w^2\ge a$ give
\[
 Q_w=Bw-x\ge 2x\sqrt{\frac{B(x)}{B(0)}}-x\ge \frac{x}{2}
 \qquad \text{for small }x>0.
\]
Using $Q(0)=B(0)b>0$ and $Q(1-v)\ge Q_w$, we get
\[
 0\le \frac{a_0(x)}{1-v(x)}
 \le \frac{x}{Q(x)Q_w(x)}
 \le \frac{2}{Q(x)} .
\]
Thus the coefficient in the exponential is bounded near $0$, and
$B(0),Q(0)>0$ keep both $B(t)/(2Q(t))$ and $1/B(x)^2$ bounded.
For some constants $C,M>0$ and all sufficiently small $t>0$,
\[
 0\le\ell(t)\le C e^{Mt}\int_0^t x^2\dd x
                  =\frac{C e^{Mt}t^3}{3}.
\]
In particular $\ell(t)=O(t^3)$, so the integral in
\eqref{eq:kernel-coefficient-integral} extends continuously by
$\ell(0)=0$.
The reference equation gives
\[
 Q'=-2\beta xu_R+\frac{x}{Q},\qquad
 \left(\log\frac BQ\right)'
 =-\frac{2\beta x}{B}+\frac{2\beta xu_R}{Q}-\frac{x}{Q^2}
 =m-a_0.
\]
Leibniz' rule applied to \eqref{eq:kernel-coefficient-integral}
gives the endpoint term $m$ and the coefficient $a_0/(1-v)$ from
the exponential. Combined with the prefactor derivative
$(\log(B/Q))'=m-a_0$, this yields, almost everywhere,
\begin{equation}\label{eq:kernel-coefficient-flow}
 \ell'=m+\left(m+\frac{a_0v}{1-v}\right)\ell,
 \qquad \ell(0)=0.
\end{equation}
The coefficient $m+a_0v/(1-v)$ is locally bounded near $0$ by
$m+a_0/(1-v)$ and is integrable on $[0,1]$.
The initial value $\ell(0)=0$ therefore fixes the unique absolutely
continuous solution of \eqref{eq:kernel-coefficient-flow}.

Suppose \(L\ge0\) is such that the integral lower bound for \(D\)
obtained from \eqref{eq:kernel-coefficient-integral} is at least
\(L j(1)\). Since \(j(1)=W^2-a(1)\), the definition of \(D\)
gives \(D=b^2-c-j(1)\). Therefore
\((1+L)j(1)\le b^2-c\), or
\begin{equation}\label{eq:kernel-terminal}
 j(1)\le\frac{b^2-c}{1+L}.
\end{equation}
Substituting this bound into \(a(1)=W^2-j(1)\) gives
\begin{equation}\label{eq:kernel-terminal-area}
 a(1)\ge W^2-\frac{b^2-c}{1+L}.
\end{equation}

The bound \eqref{eq:kernel-terminal-area} improves as $L$ increases.
To bound $L$ from below, we need quantitative control of $j(1)-j(x)$
along the level interval. The next subsection strengthens the
differential bound on $j$ using the phase of $F$.

\subsection{Phase and displacement estimates}\label{sec:gradient-phase}

This subsection bounds the deficit $j$ by a multiple of the
local energy $E=xj'/2$. A bound $j\le\alpha E$ with $\alpha>0$
gives $j'\ge 2j/(\alpha x)$. The interval verification uses this
inequality to control how much of the deficit can accumulate by an
intermediate level. We derive two phase tests,
\eqref{eq:phase-basic} and \eqref{eq:phase-opt}, from the signed
area and the change of direction of the logarithmic gradient.

\begin{figure}[tb]
\centering
\begin{tikzpicture}[>=stealth,font=\small,scale=0.95]
\def\firstphasecurve{(0,0) .. controls (-0.26,0.68) and (-1.43,1.04) ..
  (-1.67,0.32) .. controls (-1.99,-0.51) and (-0.25,-0.68) .. (0,0)}
\def\secondphasecurve{(0,0) .. controls (-0.57,-0.28) and (-0.57,-1.32) ..
  (-0.05,-1.54) .. controls (0.58,-1.58) and (0.53,-0.52) .. (0,0)}
\begin{scope}[shift={(-2.55,0)}]
\draw[thick] \firstphasecurve;
\fill (0,0) circle (1.5pt);
\draw[->,thick] (0,0)--(0,0.68) node[above] {$e_1$};
\node at (-0.86,0.16) {$P_1$};
\end{scope}
\begin{scope}[shift={(-1.12,0.43)}]
\draw[thick,blue!65!black] \secondphasecurve;
\fill (0,0) circle (1.5pt);
\draw[->,thick,blue!65!black] (0,0)--(0.68,0) node[above] {$e_2$};
\node at (0,-0.92) {$P_2$};
\end{scope}
\node at (-2.65,-1.42) {displaced components};
\draw[->] (0.14,0.12)--(1.10,0.12);
\begin{scope}[shift={(3.18,0)}]
\draw[thick] \firstphasecurve;
\begin{scope}[rotate=90]
\draw[thick,blue!65!black] \secondphasecurve;
\end{scope}
\fill (0,0) circle (1.5pt);
\draw[->,thick] (0,0)--(0,0.68) node[above] {$e_1=e_2$};
\node at (-0.86,0.16) {$P_1$};
\node at (0.92,0) {$P_2$};
\end{scope}
\node at (3.18,-1.42) {closed path with a common join};
\end{tikzpicture}
\caption{Two displaced level components before and after
translation and rotation. The arrows show the gradient directions
carried with the marked points. The closed path traverses $P_1$
and then $P_2$.}
\label{fig:phase-concatenation}
\end{figure}
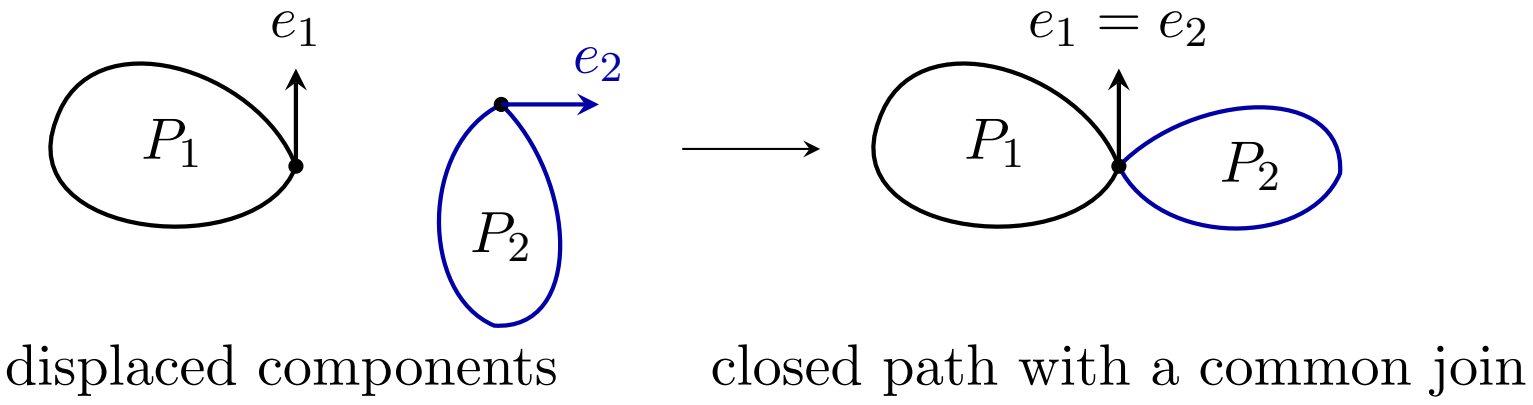

Fix a regular positive level $\varrho=\beta x$ and use the
physical notation $e=F/\varrho$, $g=|\nabla|F||$ and
$Q_{\mathrm{lev}}=\beta Q_w$. Parametrize each level component by
$\dd t=g\dd s/Q_{\mathrm{lev}}$. Displace the position
$X_{\mathrm{pos}}$ to $X_{\mathrm{pos}}-we$ as in
Figure~\ref{fig:gradient-displacement}. Each displaced component
is a closed curve, with a marked initial point and gradient
direction. Translate the next component to the preceding endpoint
and rotate it about the join until the two marked directions agree.
Figure~\ref{fig:phase-concatenation} illustrates this construction.
The signed area is additive under concatenation and each rotation
and translation preserves the component's signed area.

By \eqref{eq:gradient-level-g}, the joined path has period
$\int_{\partial U_\varrho}g\dd s/Q_{\mathrm{lev}}=2\pi$.
Choose a continuous argument $\theta$ of the rotated gradient field
along the path. By \eqref{eq:gradient-level-turn},
$\theta(2\pi)-\theta(0)=2\pi$. Thus $\theta(t)-t$ is periodic and we
can write
\[
 \theta_0=\frac{1}{2\pi}\int_0^{2\pi}(\theta(t)-t)\dd t,\qquad
 \gamma(t)=\theta(t)-t-\theta_0,\qquad
 e=e^{i(t+\theta_0+\gamma(t))}.
\]
The phase $\gamma$ is real and has mean zero.

Identify the plane with $\mathbb C$. On each translated and rotated
component, the velocity of the displaced path is
\[
 X=\frac{\mathrm d}{\mathrm dt}(X_{\mathrm{pos}}-we)
   =e(u_0+iv_0),
\]
where $u_0,v_0$ are real components along $e$ and $ie$, respectively.
The velocity has one-sided limits at the joins and is used almost
everywhere. For $2\pi$-periodic functions use
\[
\begin{gathered}
 \langle f\rangle=\frac{1}{2\pi}\int_0^{2\pi}f(t)\dd t,\qquad
 \|f\|_2^2=\langle|f|^2\rangle,\\
 \widehat f_n=\langle f e^{-int}\rangle,\qquad
 \langle f,g\rangle=\langle f\overline g\rangle.
\end{gathered}
\]
The Fourier multiplier of $K$ is $-1/n$ for $n\ne0$ and $0$ at $n=0$.

\begin{lemma}\label{lem:phase-identities}
At each regular positive gradient level,
\[
 \langle X\rangle=0,\qquad
 \langle u_0\rangle=\langle v_0\rangle=0.
\]
With $z=Q_w/x$,
\begin{equation}\label{eq:phase-level-identities}
 \gamma'=-\left(B/Q_w\right)v_0,\qquad
 E:=\|u_0\|_2^2+z^{-2}\|v_0\|_2^2=\frac{xj'}2,\qquad
 j=\langle X,KX\rangle .
\end{equation}
The prime on $\gamma$ denotes differentiation in $t$, and that
on $j$ denotes differentiation in $x$.
\end{lemma}

\begin{proof}
Write $T=k^2-\varrho^2$ and $L=Q_{\mathrm{lev}}/g$, so
$\dd s=L\dd t$. Resolve the outward unit normal as
$\nu=a_\nu e+b_0ie$, where $a_\nu^2+b_0^2=1$.
The unit tangent is $i\nu=e(-b_0+ia_\nu)$.
Since $w$ is constant along the fixed level and
$\partial_\tau\theta=(Ta_\nu-g)/\varrho$, the velocity and
the argument derivative satisfy
\[
 \begin{aligned}
  \frac{\mathrm d\theta}{\mathrm dt}
  &=L\partial_\tau\theta
    =\frac{TLa_\nu-Q_{\mathrm{lev}}}{\varrho},\\
  X&=Li\nu-wie\frac{\mathrm d\theta}{\mathrm dt}\\
   &=e\left[-Lb_0+i\left(
        La_\nu-\frac{wTLa_\nu}{\varrho}
          +\frac{wQ_{\mathrm{lev}}}{\varrho}\right)\right]\\
   &=e\left[-Lb_0+i\frac{Q_{\mathrm{lev}}}{\varrho}
                    (w-La_\nu)\right].
 \end{aligned}
\]
The last equality uses $Q_{\mathrm{lev}}=Tw-\varrho$.
Here $Q_{\mathrm{lev}}/\varrho=Q_w/x=z$, so
$u_0=-Lb_0$ and $v_0=z(w-La_\nu)$.

The flux identity on the physical level gives
$\int_{\partial U_\varrho}F\cdot\nu\dd s=2\pi\varrho w$.
Since $F\cdot\nu=\varrho a_\nu$ and $\dd t=\dd s/L$,
\[
 \langle La_\nu\rangle
 =\frac{1}{2\pi}\int_{\partial U_\varrho}La_\nu\,\frac{\dd s}{L}
 =\frac{1}{2\pi\varrho}\int_{\partial U_\varrho}F\cdot\nu\dd s=w.
\]
The same change of variables, $b_0=-e\cdot i\nu$, and
$F=\nabla\log u$ give
\[
 \langle Lb_0\rangle
 =-\frac{1}{2\pi\varrho}\int_{\partial U_\varrho}F\cdot i\nu\dd s=0 .
\]
The last integral is the sum of the changes of the
single-valued function $\log u$ around the closed components.
These averages yield $\langle u_0\rangle=\langle v_0\rangle=0$.
The integral of $X$ over a full period is the difference of the
end and start positions of the closed displaced path, so
$\langle X\rangle=0$.

For the energy, expand the squares and use $a_\nu^2+b_0^2=1$:
\[
 \begin{aligned}
 E&=\langle (Lb_0)^2+(w-La_\nu)^2\rangle
   =\langle L^2-2wLa_\nu+w^2\rangle
   =\langle L^2\rangle-w^2,\\
 \langle L^2\rangle
   &=\frac{Q_{\mathrm{lev}}}{2\pi}
           \int_{\partial U_\varrho}g^{-1}\dd s
     =\frac{Q_{\mathrm{lev}}}{2\pi}\frac{\mathrm d A}{\mathrm d\varrho}.
 \end{aligned}
\]
By \eqref{eq:gradient-physical-flux},
$T\,\mathrm dA/\mathrm d\varrho=2\pi(w+\varrho\,\mathrm dw/\mathrm d\varrho)$.
Consequently
\[
 Q_{\mathrm{lev}}\frac{\mathrm dA}{\mathrm d\varrho}-2\pi w^2
 =2\pi\varrho w\frac{\mathrm dw}{\mathrm d\varrho}
    -\varrho\frac{\mathrm dA}{\mathrm d\varrho}
 =\varrho\frac{\mathrm dJ}{\mathrm d\varrho}.
\]
Together with $J(\beta x)=\pi j(x)$, this gives
$E=\varrho(\mathrm dJ/\mathrm d\varrho)/(2\pi)=xj'/2$.
For the phase derivative, use
$\varrho+Q_{\mathrm{lev}}=Tw$, $v_0=(Q_{\mathrm{lev}}/\varrho)(w-La_\nu)$,
and $T/\beta=B$:
\[
 \gamma'=\frac{\mathrm d\theta}{\mathrm dt}-1
  =\frac{TLa_\nu-Q_{\mathrm{lev}}-\varrho}{\varrho}
  =-\frac{T}{\varrho}(w-La_\nu)
  =-\frac{T}{Q_{\mathrm{lev}}}v_0
  =-\frac{B}{Q_w}v_0.
\]

Let $\mathcal P$ be the displaced position with its mean subtracted.
Then $\mathcal P'=X$. Periodic integration by parts gives
$\widehat X_n=in\widehat{\mathcal P}_n$ for every integer $n$, and
$\widehat X_0=0$. For planar vectors $p,x$ represented as complex
numbers, $p\times x=\operatorname{Im}(\overline p x)$. Translation by
the mean preserves signed area by periodicity. Green's area formula
and Parseval therefore yield
\[
 \begin{aligned}
 \frac{\operatorname{Area}_{\mathrm{signed}}(\mathcal P)}{\pi}
 &=\frac{1}{2\pi}\int_0^{2\pi}
             \operatorname{Im}(\overline{\mathcal P(t)}X(t))\dd t\\
 &=\operatorname{Im}\sum_{n\ne0}
             \overline{\frac{\widehat X_n}{in}}\,\widehat X_n
  =\operatorname{Im}\sum_{n\ne0}\frac{i|\widehat X_n|^2}{n}
  =\sum_{n\ne0}\frac{|\widehat X_n|^2}{n}.
 \end{aligned}
\]
The series converges absolutely since $\sum_n|\widehat X_n|^2=\|X\|_2^2$.
The signed area in \eqref{eq:gradient-displaced-area} is
$-J=-\pi j$. Thus $j=\sum_{n\ne0}(-1/n)|\widehat X_n|^2
=\langle X,KX\rangle$.
\end{proof}

Multiply $X$ by $e^{-i\gamma}$ and put
\[
 X_{\mathrm{ph}}=e^{-i\gamma}X=e^{i(t+\theta_0)}(u_0+iv_0).
\]
By Lemma~\ref{lem:phase-identities}, $\widehat u_{0,0}=\widehat v_{0,0}=0$.
Multiplication by $e^{i(t+\theta_0)}$ shifts frequency $n$ to $1+n$
and multiplies the coefficient by $e^{i\theta_0}$. Since $u_0,v_0$
are real, their coefficients at $-n$ are the conjugates of those at
$n$. Hence, for $n\ge2$, the contribution of the frequencies
$1+n,1-n$ to $\langle X_{\mathrm{ph}},KX_{\mathrm{ph}}\rangle$ is
\[
\begin{aligned}
 -\frac{|a+ib|^2}{n+1}+\frac{|a-ib|^2}{n-1}
 &=\frac{2(|a|^2+|b|^2)}{n^2-1}
      -\frac{4n\,\operatorname{Im}(a\overline b)}{n^2-1}\\
 &\le\frac23(|a|^2+|b|^2)+\frac83|a||b|,
 \qquad a=\widehat u_{0,n},\quad b=\widehat v_{0,n}.
\end{aligned}
\]
The equality uses $|a\pm ib|^2=|a|^2+|b|^2\pm2\operatorname{Im}(a\overline b)$.
The bounds are $2/(n^2-1)\le2/3$,
$4n/(n^2-1)=2/(n-1)+2/(n+1)\le8/3$, and
$|\operatorname{Im}(a\overline b)|\le|a||b|$.
The pair $n=1$ contributes
$-|\widehat u_{0,1}+i\widehat v_{0,1}|^2/2\le0$, since the multiplier at
frequency $0$ vanishes. Parseval for a real mean-zero function $f$
gives $\|f\|_2^2=2\sum_{n\ge1}|\widehat f_n|^2$. Thus
\[
 \sum_{n\ge2}|\widehat u_{0,n}|\,|\widehat v_{0,n}|
 \le\left(\sum_{n\ge1}|\widehat u_{0,n}|^2\right)^{1/2}
     \left(\sum_{n\ge1}|\widehat v_{0,n}|^2\right)^{1/2}
 =\tfrac12\|u_0\|_2\|v_0\|_2,
\]
and summing the frequency pairs yields
\[
 \langle X_{\mathrm{ph}},KX_{\mathrm{ph}}\rangle
 \le\frac13(\|u_0\|_2^2+\|v_0\|_2^2)
      +\frac43\|u_0\|_2\|v_0\|_2.
\]

\paragraph{The change under multiplication by the phase.}
The estimate in this paragraph uses only that $X$ is square
integrable and mean zero and that $\gamma$ is real, periodic,
and mean zero with $\gamma'\in L^2$. Put
$\epsilon=\|\gamma'\|_2$. If $\epsilon=0$, then $\gamma=0$ and
$X_{\mathrm{ph}}=X$. Suppose $\epsilon>0$. For $0\le\sigma\le1$ put
$X_\sigma=e^{-i\sigma\gamma}X$ and $Z_\sigma=X_\sigma-\langle X_\sigma\rangle$.
Since $\langle Z_\sigma\rangle=0$, the integral
$\int_0^t Z_\sigma(s)\dd s$ is periodic. Subtract its mean to
obtain the periodic primitive $\mathcal P_\sigma$, which satisfies
$\mathcal P_\sigma'=Z_\sigma$. For each $n\ne0$,
\[
 \widehat{(-i\mathcal P_\sigma)}_n
 =\frac{-i}{in}\widehat Z_{\sigma,n}
 =-\frac1n\widehat X_{\sigma,n}
 =\widehat{(KX_\sigma)}_n.
\]
Both zeroth coefficients are zero, so $KX_\sigma=-i\mathcal P_\sigma$.

Since $\gamma$ is bounded and $\partial_\sigma X_\sigma=-i\gamma X_\sigma$
in $L^2$, the product rule and self-adjointness of the real multiplier
$K$ give
\[
\begin{aligned}
 \frac{\dd}{\dd\sigma}\langle X_\sigma,KX_\sigma\rangle
 &=2\operatorname{Re}\langle-i\gamma X_\sigma,-i\mathcal P_\sigma\rangle\\
 &=2\operatorname{Re}\langle\gamma\mathcal P_\sigma'
                     \overline{\mathcal P_\sigma}\rangle
   +2\operatorname{Re}\!\left(
       \langle X_\sigma\rangle\langle\gamma\overline{\mathcal P_\sigma}\rangle
                         \right).
\end{aligned}
\]
The first term equals
$\langle\gamma(|\mathcal P_\sigma|^2)'\rangle
 =-\langle\gamma'|\mathcal P_\sigma|^2\rangle$.
The boundary term of integration by parts is zero because
$\gamma$ and $\mathcal P_\sigma$ are periodic. In particular,
\[
 \left|\frac{\dd}{\dd\sigma}\langle X_\sigma,KX_\sigma\rangle\right|\le
 |\langle\gamma'|\mathcal P_\sigma|^2\rangle|
 +2|\langle X_\sigma\rangle|\,
       |\langle\gamma\overline{\mathcal P_\sigma}\rangle|.
\]

To bound the second term, use
$|e^{-is}-1|=2|\sin(s/2)|\le|s|$ for real $s$.
Since $\langle X\rangle=0$, Cauchy--Schwarz gives
\[
 |\langle X_\sigma\rangle|
 =|\langle(e^{-i\sigma\gamma}-1)X\rangle|
 \le\sigma\langle|\gamma||X|\rangle
 \le\sigma\|\gamma\|_2\|X\|_2.
\]
Let $\mathcal P_\gamma$ be the periodic mean-zero primitive of $\gamma$, obtained
by subtracting the mean from $\int_0^t\gamma(s)\dd s$. Then
\[
 |\langle\gamma\overline{\mathcal P_\sigma}\rangle|
 =|\langle\mathcal P_\gamma\overline{Z_\sigma}\rangle|
 \le\|\mathcal P_\gamma\|_2\|Z_\sigma\|_2\le\|\mathcal P_\gamma\|_2\|X\|_2.
\]
Here the equality follows from periodic integration by parts after taking
the absolute value. The last bound follows from
$\|Z_\sigma\|_2^2=\|X_\sigma\|_2^2-|\langle X_\sigma\rangle|^2$ and
$|X_\sigma|=|X|$. For $n\ge1$ set
$\alpha_n=2|\widehat{\gamma'}_n|^2/\epsilon^2$.
The reality and zero mean of $\gamma'$ give $\sum_{n\ge1}\alpha_n=1$.
Using $\widehat{\gamma'}_n=in\widehat\gamma_n$
and $\widehat\gamma_n=in\widehat{\mathcal P_\gamma}_n$, Parseval gives
\[
 \|\gamma\|_2^2=\epsilon^2\sum_{n\ge1}\frac{\alpha_n}{n^2},
 \qquad
 \|\mathcal P_\gamma\|_2^2=\epsilon^2\sum_{n\ge1}\frac{\alpha_n}{n^4}.
\]
Consequently the integrated contribution is
\[
\begin{aligned}
 &\int_0^1 2|\langle X_\sigma\rangle|\,
               |\langle\gamma\overline{\mathcal P_\sigma}\rangle|\dd\sigma\\
 &\qquad\le\|X\|_2^2\|\gamma\|_2\|\mathcal P_\gamma\|_2
 \le\frac{\epsilon^2\|X\|_2^2}{2}
       \sum_{n\ge1}\alpha_n(n^{-2}+n^{-4}).
\end{aligned}
\]
The first inequality integrates $2\sigma$ over $[0,1]$. The second
uses $2\|\gamma\|_2\|\mathcal P_\gamma\|_2\le\|\gamma\|_2^2+\|\mathcal P_\gamma\|_2^2$.

To bound the term involving $\gamma'$, fix $\sigma$.
If $\|Z_\sigma\|_2=0$, then $\mathcal P_\sigma=0$ and this term is zero.
Otherwise put
\[
 a_{\mathrm{F},j}=\frac{|\widehat Z_{\sigma,j}|^2}{\|Z_\sigma\|_2^2},
 \qquad t_n=2\sum_{j\in\mathbb Z}a_{\mathrm{F},j}a_{\mathrm{F},j-n}.
\]
Parseval gives $a_{\mathrm{F},0}=0$ and $\sum_j a_{\mathrm{F},j}=1$.
In the product $\mathcal P_\sigma\overline{\mathcal P_\sigma}$,
coefficients at $j$ and $l$ produce the frequency $j-l$.
At frequency $n$ one must therefore take $l=j-n$. For $n\ge1$,
\[
 \widehat{|\mathcal P_\sigma|^2}_n
 =\sum_{j\ne0,n}
    \frac{\widehat Z_{\sigma,j}\overline{\widehat Z_{\sigma,j-n}}}{j(j-n)}.
\]
The product expansion converges because
$\sum_{j\ne0}|\widehat{\mathcal P_\sigma}_j|
 \le\|Z_\sigma\|_2(\sum_{j\ne0}j^{-2})^{1/2}$.
Cauchy--Schwarz gives
\[
 \left|\widehat{|\mathcal P_\sigma|^2}_n\right|
 \le \|Z_\sigma\|_2^2\sqrt{\frac{t_n}{2}}\,
               \left(\sum_{j\ne0,n}\frac1{j^2(j-n)^2}\right)^{1/2}.
\]
Both $\gamma'$ and $|\mathcal P_\sigma|^2$ are real, and
$\widehat{\gamma'}_0=0$. The contributions of frequencies $n,-n$
to $\langle\gamma'|\mathcal P_\sigma|^2\rangle$ are conjugates, whence
\[
\begin{aligned}
 |\langle\gamma'|\mathcal P_\sigma|^2\rangle|
 &\le 2\sum_{n\ge1}|\widehat{\gamma'}_n|\,
                            \left|\widehat{|\mathcal P_\sigma|^2}_n\right|\\
 &\le\epsilon\|Z_\sigma\|_2^2
    \sum_{n\ge1}\left(\alpha_n t_n
                     \sum_{j\ne0,n}\frac1{j^2(j-n)^2}\right)^{1/2}.
\end{aligned}
\]
In the second line, $2|\widehat{\gamma'}_n|\sqrt{t_n/2}
=\epsilon\sqrt{\alpha_nt_n}$.

For $j\ne0,n$ the partial fraction identity is
\[
 \frac1{j^2(j-n)^2}
 =\frac1{n^2}\left(\frac1{j^2}+\frac1{(j-n)^2}\right)
  +\frac2{n^3}\left(\frac1j-\frac1{j-n}\right).
\]
Each squared-reciprocal sum is
$2\sum_{j\ge1}j^{-2}-n^{-2}=\pi^2/3-n^{-2}$.
For the two simple reciprocals, take the same symmetric truncation
$-M\le j\le M$, with $M>2n$. Then
\[
\begin{aligned}
 \sum_{\substack{-M\le j\le M\\j\ne0,n}}\frac1j
 &=-\frac1n,\\
 \sum_{\substack{-M\le j\le M\\j\ne0,n}}\frac1{j-n}
 &=\frac1n-\sum_{l=M-n+1}^{M+n}\frac1l
 \longrightarrow\frac1n.
\end{aligned}
\]
In the first sum the opposite indices cancel before removing $j=n$.
In the second sum the index $l=j-n$ ranges from $-M-n$ to $M-n$,
with $l=0,-n$ omitted. Pairing positive and negative indices leaves
the left tail and the correction $1/n$ for the omitted index $-n$.
The tail has at most $2n/(M-n+1)$ in absolute value.
Thus the squared-reciprocal terms contribute
$2\pi^2/(3n^2)-2/n^4$, and the simple-reciprocal difference contributes
$-4/n^4$. This proves
\begin{equation}\label{eq:phase-fourier-error}
 |\langle\gamma'|\mathcal P_\sigma|^2\rangle|
 \le\epsilon\|Z_\sigma\|_2^2
        \sum_{n\ge1}\sqrt{\alpha_nt_n\left(\frac{2\pi^2}{3n^2}-\frac6{n^4}\right)}.
\end{equation}

Let \(D\) be a set of positive integers. On the vertex set \(\mathbb Z\), draw an
edge between distinct integers \(j,l\) when \(|j-l|\in D\). A clique is a
set of vertices with an edge between every pair. The largest clique size
\(m(D)\) counts the vertices in a largest such set. By the definition of
the convolution mass,
\[
 \sum_{n\in D}t_n
 =2\sum_{\substack{\{j,l\}\ \text{an edge}\\ |j-l|\in D}}
       a_{\mathrm{F},j}a_{\mathrm{F},l}.
\]
Each unordered edge of length \(n>0\) appears once in the sum for
\(t_n\), with \(j\) the larger endpoint. The Motzkin--Straus theorem
\cite{MotzkinStraus1965} gives
\[
 \sum_{n\in D}t_n\le 1-\frac1{m(D)}.
\]
Indeed, apply the finite theorem on \(\{-M,\ldots,M\}\) with the weights
divided by \(s_M=\sum_{|j|\le M}a_{\mathrm{F},j}>0\). The induced graph
has clique size at most \(m(D)\). Multiplying back by \(s_M^2\) and
letting \(M\to+\infty\) proves the inequality by monotone convergence.

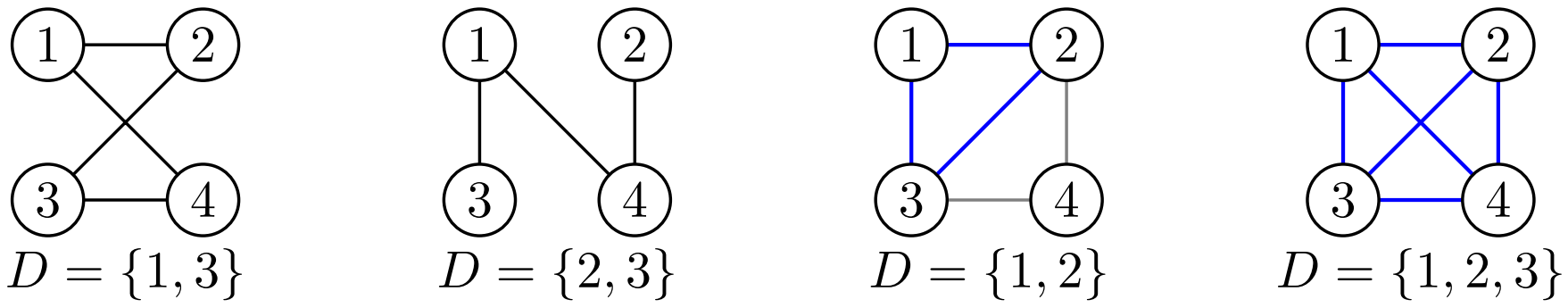
\begin{figure}[htbp]
\centering
\begin{tikzpicture}[font=\small,line width=0.65pt,
  vertex/.style={circle,draw,fill=white,inner sep=0pt,minimum size=5.3mm}]
\begin{scope}[xshift=0cm]
  \coordinate (a) at (0,1.15);
  \coordinate (b) at (1.15,1.15);
  \coordinate (c) at (0,0);
  \coordinate (d) at (1.15,0);
  \draw (a)--(b)--(c)--(d)--(a);
  \node[vertex] at (a) {$1$};
  \node[vertex] at (b) {$2$};
  \node[vertex] at (c) {$3$};
  \node[vertex] at (d) {$4$};
  \node at (0.575,-0.55) {$D=\{1,3\}$};
\end{scope}
\begin{scope}[xshift=3.2cm]
  \coordinate (a) at (0,1.15);
  \coordinate (b) at (1.15,1.15);
  \coordinate (c) at (0,0);
  \coordinate (d) at (1.15,0);
  \draw (c)--(a)--(d)--(b);
  \node[vertex] at (a) {$1$};
  \node[vertex] at (b) {$2$};
  \node[vertex] at (c) {$3$};
  \node[vertex] at (d) {$4$};
  \node at (0.575,-0.55) {$D=\{2,3\}$};
\end{scope}
\begin{scope}[xshift=6.4cm]
  \coordinate (a) at (0,1.15);
  \coordinate (b) at (1.15,1.15);
  \coordinate (c) at (0,0);
  \coordinate (d) at (1.15,0);
  \draw[gray] (c)--(d)--(b);
  \draw[blue,thick] (a)--(b)--(c)--cycle;
  \node[vertex] at (a) {$1$};
  \node[vertex] at (b) {$2$};
  \node[vertex] at (c) {$3$};
  \node[vertex] at (d) {$4$};
  \node at (0.575,-0.55) {$D=\{1,2\}$};
\end{scope}
\begin{scope}[xshift=9.6cm]
  \coordinate (a) at (0,1.15);
  \coordinate (b) at (1.15,1.15);
  \coordinate (c) at (0,0);
  \coordinate (d) at (1.15,0);
  \draw[blue,thick] (a)--(b)--(d)--(c)--cycle (a)--(d) (b)--(c);
  \node[vertex] at (a) {$1$};
  \node[vertex] at (b) {$2$};
  \node[vertex] at (c) {$3$};
  \node[vertex] at (d) {$4$};
  \node at (0.575,-0.55) {$D=\{1,2,3\}$};
\end{scope}
\end{tikzpicture}
\caption{The four difference graphs on the vertices \(\{1,2,3,4\}\),
marked by numbered circles. The blue edges identify a clique of size \(3\)
for \(D=\{1,2\}\) and a clique of size \(4\) for \(D=\{1,2,3\}\).}
\label{fig:phase-cliques}
\end{figure}

For a single difference \(D=\{n\}\), an edge exists, and three
ordered vertices with successive differences \(n,n\) would have
endpoints at distance \(2n\). Thus \(m(\{n\})=2\). For \(D=\{1,3\}\)
every edge joins opposite parities, so a triangle is impossible.
For \(D=\{2,3\}\) the endpoints of any three ordered vertices with
successive differences in \(D\) are at distance at least \(4\).
Hence these two sets also have \(m(D)=2\). For \(D=\{1,2\}\) a clique
has span at most \(2\), and \(\{1,2,3\}\) attains the resulting size
\(3\). For \(D=\{1,2,3\}\) the span is at most \(3\), and
\(\{1,2,3,4\}\) attains size \(4\). Figure~\ref{fig:phase-cliques}
shows the edges in each case. Applying the theorem to these sets
gives the feasible weight constraints
\[
 \begin{gathered}
 0\le t_i\le1/2\quad(i=1,2,3),\qquad
 t_1+t_3,\ t_2+t_3\le1/2,\\
 t_1+t_2\le2/3,\qquad
 t_1+t_2+t_3\le3/4.
 \end{gathered}
\]

The total convolution mass is
\[
 \sum_{n\ge1}t_n
   =2\sum_{j>l}a_{\mathrm{F},j}a_{\mathrm{F},l}
   =\left(\sum_j a_{\mathrm{F},j}\right)^2
       -\sum_j a_{\mathrm{F},j}^2\le1.
\]
Group the tail \(n\ge4\) by setting \(t_* =1-t_1-t_2-t_3\) and
\(\alpha_*=\sum_{n\ge4}\alpha_n\). The bound on the total mass gives
\(\sum_{n\ge4}t_n\le t_*\). The frequency-dependent coefficients
in \eqref{eq:phase-fourier-error} and in the integrated mean term are
\[
 S(n)=\frac{2\pi^2}{3n^2}-\frac6{n^4},
 \qquad q(n)=\frac{n^{-2}+n^{-4}}2.
\]
Use the following upper bounds \(S_i\) for \(S(n)\) and \(q_i\)
for \(q(n)\), with \(i=*\) denoting the grouped tail:
\[
 \begin{array}{c|c|c|c}
 i & n & S_i & q_i\\\hline
 1 & 1        & 0.58  & 1\\
 2 & 2        & 1.27  & (1/4+1/16)/2=5/32\\
 3 & 3        & 0.658 & (1/9+1/81)/2=5/81\\
 * & n\ge4    & 0.388 & (1/16+1/256)/2=17/512
 \end{array}
\]
For \(S(n)\), substituting the upper bound \(3.1416\) for \(\pi\) at
\(n=1,2,3,4\) gives respectively
\(0.57976704,\ 1.26994176,\ 0.65701115\ldots,\ 0.38779794\).
Each is below the stated \(S_i\). The \(n=4\) bounds cover the
tail because for a real \(s\ge4\),
\[
 \frac{\mathrm d}{\mathrm ds}S(s)
   =\frac{24-4\pi^2s^2/3}{s^5}<0,\qquad
 \frac{\mathrm d}{\mathrm ds}q(s)=-s^{-3}-2s^{-5}<0.
\]
Cauchy--Schwarz then yields
\[
 \sum_{n\ge4}\sqrt{\alpha_n t_n S(n)}
 \le\sqrt{S_*}
       \left(\sum_{n\ge4}\alpha_n\right)^{1/2}
       \left(\sum_{n\ge4}t_n\right)^{1/2}
 \le\sqrt{S_*\alpha_*t_*}.
\]

Write \(I=\{1,2,3,*\}\). The table uses a scalar \(v\) for
Young's inequality. This choice is independent of the gap control
in Section~\ref{sec:gradient-reference}. Choose \(v>\epsilon\).
Every \(q_i\) satisfies
\(0<q_i\le1\), so \(d_i=v-\epsilon q_i\ge v-\epsilon>0\). For each
\(i\in I\),
\[
 0\le\left(\sqrt{d_i\alpha_i}
             -\frac{\sqrt{S_i t_i}}{2\sqrt{d_i}}\right)^2
   =d_i\alpha_i-\sqrt{S_i\alpha_i t_i}
             +\frac{S_i t_i}{4d_i}.
\]
Adding \(\epsilon q_i\alpha_i\) to the resulting bound on
\(\sqrt{S_i\alpha_i t_i}\), then summing and using
\(\sum_{i\in I}\alpha_i=1\), gives
\[
 \sum_{i\in I}\sqrt{S_i\alpha_i t_i}+
        \epsilon\sum_{i\in I}q_i\alpha_i
 \le
 H_{\epsilon,v}(t_1,t_2,t_3)
 := v+\frac14\sum_{i\in I}\frac{S_i t_i}{v-\epsilon q_i}.
\]

Let \(M(\epsilon)\) be the supremum of the left side over
\(\alpha_i\ge0\) with sum \(1\) and the preceding feasible weights.
For \(\epsilon>0\), integrate the differentiated phase pairing from
\(\sigma=0\) to \(\sigma=1\). The convolution estimate at
\(\sigma\) is bounded by
\(\epsilon\|X\|_2^2\sum_{i\in I}\sqrt{S_i\alpha_i t_i(\sigma)}\),
since \(\|Z_\sigma\|_2\le\|X\|_2\). When \(Z_\sigma=0\) the convolution
term vanishes, and the same bound holds with \(t_1=t_2=t_3=0\).
The integrated mean term is bounded by
\(\epsilon^2\|X\|_2^2\sum_{i\in I}q_i\alpha_i\).
This last sum is independent of \(\sigma\), so it can be included
inside the integral over an interval of length \(1\). Consequently,
\[
\begin{aligned}
 &\bigl|\langle X,KX\rangle
             -\langle X_{\mathrm{ph}},KX_{\mathrm{ph}}\rangle\bigr|\\
 &\qquad\le \epsilon\|X\|_2^2\int_0^1
       \left(\sum_{i\in I}\sqrt{S_i\alpha_i t_i(\sigma)}
                    +\epsilon\sum_{i\in I}q_i\alpha_i\right)\dd\sigma\\
 &\qquad\le \epsilon M(\epsilon)\|X\|_2^2 .
\end{aligned}
\]

Define \(\Gamma\) using Table~\ref{tab:phase-gamma}. For consecutive
nodes \((\epsilon_a,\Gamma_a)\) and \((\epsilon_b,\Gamma_b)\), set
\[
 \Gamma(\epsilon)=
 \frac{\epsilon_b-\epsilon}{\epsilon_b-\epsilon_a}\Gamma_a
 +\frac{\epsilon-\epsilon_a}{\epsilon_b-\epsilon_a}\Gamma_b,
       \qquad \epsilon_a\le\epsilon\le\epsilon_b .
\]
For fixed \(\alpha_i,t_i\), the expression defining \(M\) is affine in
\(\epsilon\). Its supremum \(M\) is therefore convex and bounded by
this interpolation wherever \(M(\epsilon_a)\le\Gamma_a\) and
\(M(\epsilon_b)\le\Gamma_b\). For \(\epsilon>1\) set
\(\Gamma(\epsilon)=1.612\epsilon\). Indeed,
\(M(\epsilon)/\epsilon\) is the supremum of the functions
\[
 \frac{\sum_{i\in I}\sqrt{S_i\alpha_i t_i}}{\epsilon}
    +\sum_{i\in I}q_i\alpha_i,
\]
each nonincreasing in \(\epsilon>0\). Thus
\(M(\epsilon)/\epsilon\le M(1)\le1.612\) on this range. In particular,
the phase error satisfies
\[
 \bigl|\langle X,KX\rangle-\langle X_{\mathrm{ph}},
             KX_{\mathrm{ph}}\rangle\bigr|
 \le \epsilon\Gamma(\epsilon)\|X\|_2^2,
\]
also for \(\epsilon=0\), when \(X_{\mathrm{ph}}=X\).

\begin{table}[htbp]
\centering
\small
\setlength{\tabcolsep}{4pt}
\caption{Young parameters $v$ and certified upper bounds $\Gamma$
for the phase error at each interpolation node $\epsilon$.}
\label{tab:phase-gamma}
\begin{tabular}{r|r|r}
\hline
\(\epsilon\) & \(v\) & \(\Gamma\)\\\hline
\(0\) & \(0.464\) & \(0.928\)\\
\(0.05\) & \(0.476\) & \(0.940\)\\
\(0.10\) & \(0.490\) & \(0.9531\)\\
\(0.15\) & \(0.506\) & \(0.9674\)\\
\(0.20\) & \(0.525\) & \(0.9833\)\\
\(0.25\) & \(0.547\) & \(1.001\)\\
\(0.30\) & \(0.589\) & \(1.0244\)\\
\(0.35\) & \(0.623\) & \(1.0511\)\\
\(0.40\) & \(0.683\) & \(1.0815\)\\
\(0.45\) & \(0.735\) & \(1.1195\)\\
\(0.50\) & \(0.780\) & \(1.159\)\\
\(0.60\) & \(0.888\) & \(1.2437\)\\
\(0.70\) & \(0.984\) & \(1.3335\)\\
\(0.80\) & \(1.082\) & \(1.4251\)\\
\(1\) & \(1.278\) & \(1.612\)\\
\hline
\end{tabular}
\end{table}

For the node verification, \(t_*=1-t_1-t_2-t_3\) makes
\(H_{\epsilon,v}\) affine in \((t_1,t_2,t_3)\). It attains a maximum
at a vertex of the bounded feasible polytope. At a vertex, select
three linearly independent active constraints and write them as
\(At=b\), where \(t=(t_1,t_2,t_3)^{\mathsf T}\). Each row of \(A\)
is a signed coordinate vector or one of
\[
 (1,0,1),\qquad(0,1,1),\qquad(1,1,0),\qquad(1,1,1).
\]
If a signed coordinate row occurs, expansion along that row leaves
a \(2\times2\) determinant of absolute value at most \(1\).
Among the four triples of the displayed rows, the first three rows
give determinant of absolute value \(2\), and each triple containing the last row
gives determinant of absolute value \(1\).
The entries of \(12b\) are integers since the possible right-hand
sides are \(0,1/2,2/3,3/4\). Cramer's rule, with \(A_i\) denoting
\(A\) with column \(i\) replaced by \(b\), gives
\[
 t_i=\frac{12\det A_i}{12\det A}
       \in\frac1{24}\mathbb Z .
\]
Together with \(0\le t_i\le1/2\), this places every vertex among the
feasible points \((j_1,j_2,j_3)/24\), \(0\le j_i\le12\).

The verification file
\texttt{numeric\_materials/verify\_gradient\_tables.py}
reads the \(15\) node rows directly from the manuscript.
It certifies \(\pi<3.1416\) using Machin's formula and alternating
series bounds, checks \(v>\epsilon\), enumerates the \(9\) vertices and
\(742\) feasible grid points, and evaluates \(H_{\epsilon,v}\)
on the grid using exact rational arithmetic. For example, at
\(\epsilon=0.15,\ v=0.506\), a maximizing triple on the grid is
\((1/6,1/2,0)\), with \(t_*=1/3\). The node margin is
\[
 \begin{aligned}
 H_{0.15,0.506}(1/6,1/2,0)
  &=0.506+\frac{0.58/6}{4(0.506-0.15)}
           +\frac{1.27/2}{4(0.506-0.15\cdot5/32)}\\
  &\qquad+\frac{0.388/3}{4(0.506-0.15\cdot17/512)},\\
 0.9674-H_{0.15,0.506}(1/6,1/2,0)
  &=\frac{9104064}{1124196213125}>0.00000809 .
 \end{aligned}
\]
The program checks that all node margins exceed \(0.00000809\)
and records the exact values in its JSON output. With directed
decimal arithmetic at precision \(10^{-16}\), the same upper
bounds can be checked by rounding each positive denominator
\(4(v-\epsilon q_i)\) down, each quotient up, and their sum with
\(v\) up. Each numerator \(S_i t_i\) is nonnegative, so decreasing
a denominator or rounding a quotient up preserves an upper bound.

\paragraph*{The basic phase test.}
The energy $E$ in Lemma~\ref{lem:phase-identities} is a sum of
nonnegative squared norms. If $E=0$, then $u_0=v_0=0$ almost
everywhere, so $X=0$ and $j=\langle X,KX\rangle=0$.
For the estimates that divide by $E$, suppose $E>0$ and set
\[
 q_0=\frac{\|v_0\|_2}{z\sqrt E},\qquad
 Z=1-(1-z^2)q_0^2,\qquad t_0=\frac{B}{x}\sqrt E .
\]
Here $0\le q_0\le1$. The component norms and phase size are
\[
 \begin{gathered}
 \|u_0\|_2=\sqrt E\sqrt{1-q_0^2},\qquad
 \|v_0\|_2=z\sqrt E\,q_0,\qquad
 \|X\|_2^2=EZ,\\
 \epsilon=\|\gamma'\|_2=\frac{B}{Q_w}\|v_0\|_2
           =\frac{B}{x}\sqrt E\,q_0=t_0q_0 .
 \end{gathered}
\]
Since the multiplier of $K$ is at most $1$ at every frequency,
$j=\langle X,KX\rangle\le\|X\|_2^2$. The Fourier estimate for
$\langle X_{\mathrm{ph}},KX_{\mathrm{ph}}\rangle$ and the phase
error bound give the second entry below after division by $E$:
\begin{equation}\label{eq:phase-basic}
 j/E\le\min\left\{Z,\,
       Z/3+4zq_0\sqrt{1-q_0^2}/3+Z\epsilon\Gamma(\epsilon)\right\}.
\end{equation}

\paragraph*{Optimizing the displacement radius.}
At the same level, replace $w$ in the displacement by $w-\xi$ and write
$X_\xi$ for the new velocity. The new position is the old
displaced position plus $\xi e$. Both terms agree at the joins
and at the ends of the period, so the new path is closed and
$\langle X_\xi\rangle=0$. The signed-area calculation in
\eqref{eq:gradient-displaced-area} gives
\[
 \operatorname{Area}_{\mathrm{signed}}
 =A-2\pi w(w-\xi)+\pi(w-\xi)^2
 =-\pi(j-\xi^2).
\]
The change of velocity is $\xi\,ie\,(\mathrm d\theta/\mathrm dt)$.
Because $\mathrm d\theta/\mathrm dt=1+\gamma'=1-(B/Q_w)v_0$,
\[
 X_\xi=e\bigl[u_0+i(\xi+c_\xi v_0)\bigr],\qquad
 c_\xi=1-\frac{B\xi}{Q_w}.
\]
The area identity for the Fourier multiplier now reads
$j-\xi^2=\langle X_\xi,KX_\xi\rangle$.
Multiply $X_\xi$ by $e^{-i\gamma}$ to obtain
\[
 e^{-i\gamma}X_\xi=e^{i(t+\theta_0)}(u_0+ic_\xi v_0)
                      +i\xi e^{i(t+\theta_0)} .
\]
The first term has zero Fourier coefficient at frequency $1$
because $\langle u_0\rangle=\langle v_0\rangle=0$. The
second term is supported at frequency $1$ and its contribution
to the $K$ quadratic form is $-\xi^2$. The mean of $v_0$
also removes the cross term from the squared velocity norm:
\[
 \|X_\xi\|_2^2=\|u_0\|_2^2+c_\xi^2\|v_0\|_2^2+\xi^2 .
\]

For $0\le\xi\le Q_w/B$, we have $c_\xi\ge0$. The Fourier estimate
for the two mean-zero components and the phase correction for
$X_\xi$ therefore give, with $\mathcal D=\epsilon\Gamma(\epsilon)$,
\[
 \begin{aligned}
 j-\xi^2
 &\le-\xi^2+\tfrac13(\|u_0\|_2^2+c_\xi^2\|v_0\|_2^2)
      +\tfrac43 c_\xi\|u_0\|_2\|v_0\|_2\\
 &\quad+\mathcal D(\|u_0\|_2^2+c_\xi^2\|v_0\|_2^2+\xi^2).
 \end{aligned}
\]
The phase correction uses the same $\epsilon$ because the
displacement changes the velocity while the gradient direction $e$
and its argument remain fixed. For $E>0$, rewrite the squared norms as
\[
 \frac{\|u_0\|_2^2}{E}=1-q_0^2,\qquad
 \frac{\|v_0\|_2^2}{E}=z^2q_0^2,\qquad
 \frac{\|u_0\|_2\|v_0\|_2}{E}=zq_0\sqrt{1-q_0^2}.
\]
Put $Y=zc_\xi=z-B\xi/x$. This affine map sends
$\xi=0$ to $Y=z$ and $\xi=Q_w/B$ to $Y=0$, with inverse
$\xi=(x/B)(z-Y)$. Thus
\[
 \frac{c_\xi^2\|v_0\|_2^2}{E}=q_0^2Y^2,\qquad
 \frac{c_\xi\|u_0\|_2\|v_0\|_2}{E}=Yq_0\sqrt{1-q_0^2},\qquad
 \frac{\xi^2}{E}=\frac{(z-Y)^2}{t_0^2}.
\]
Add $\xi^2$ to both sides of the velocity estimate to cancel
the frequency-$1$ term and divide by $E$. The squared component
norms have total coefficient $1/3+\mathcal D$. The mixed term has
coefficient $4/3$, and the remaining $\xi^2$ in the phase correction
has coefficient $\mathcal D$. Each $Y\in[0,z]$ yields an upper
bound. The objective is continuous on this interval, so its
minimum gives
\begin{equation}\label{eq:phase-opt}
 j/E\le
 \min_{0\le Y\le z}
 \left\{(1/3+\mathcal D)(1-q_0^2+q_0^2Y^2)
       +\tfrac43q_0Y\sqrt{1-q_0^2}
       +\frac{\mathcal D}{t_0^2}(z-Y)^2\right\}.
\end{equation}

For the verification we need the minimum in \eqref{eq:phase-opt}
to be nondecreasing in $z$ and $t_0$, with $q_0$ fixed.
If $z_1\le z_2$ and $Y_2$ is a minimizer at $z_2$, test
$Y_1=\min(Y_2,z_1)$ at $z_1$. Since
$Y_1\le Y_2$ and $0\le z_1-Y_1\le z_2-Y_2$, every
$Y$-dependent term at $(z_1,Y_1)$ is at most its counterpart at
$(z_2,Y_2)$. This proves the monotonicity in $z$.

If $q_0=0$, then $\epsilon=\mathcal D=0$ and the minimum is
$1/3$. Otherwise $t_0>0$ and $q_0>0$, so $\epsilon=t_0q_0>0$.
Put $C_Y=\mathcal D/t_0^2>0$. The $Y$-dependent terms in the
objective are
\[
 (1/3+\mathcal D)q_0^2Y^2+\tfrac43q_0\sqrt{1-q_0^2}\,Y
       +C_Y(z-Y)^2.
\]
The objective is strictly convex. Its unconstrained minimizer is
\[
 \frac{C_Yz-\tfrac23q_0\sqrt{1-q_0^2}}{(1/3+\mathcal D)q_0^2+C_Y}.
\]
The constrained minimizer $Y_*$ is this value clipped to $[0,z]$.
In particular, $Y_*=0$ when
$C_Yz\le\tfrac23q_0\sqrt{1-q_0^2}$.
An interior minimizer satisfies
\[
 C_Y(z-Y_*)=(1/3+\mathcal D)q_0^2Y_*
                   +\tfrac23q_0\sqrt{1-q_0^2}.
\]
At the left endpoint $Y_*=0$ the right derivative of the objective is
nonnegative, so the left-hand side is at most the right-hand side.
At $Y_*=z$ the left-hand side vanishes. Using
$C_Y=q_0\Gamma(\epsilon)/t_0$ gives in all cases
\[
 \frac{z-Y_*}{t_0}\le
 \frac{(1/3+\mathcal D)q_0Y_*+\tfrac23\sqrt{1-q_0^2}}{\Gamma(\epsilon)} .
\]

At differentiable points of $\Gamma$, differentiation in $t_0$
gives $\partial_{t_0}\mathcal D=q_0(\Gamma+\epsilon\Gamma')$ and
$\partial_{t_0}C_Y=-q_0(\Gamma-\epsilon\Gamma')/t_0^2$, with
$\Gamma'$ denoting differentiation in $\epsilon$. The derivative
of the minimum is the partial derivative at $Y_*$: the
$Y$ derivative vanishes on an interior branch, and $Y_*$ is fixed
on each endpoint branch. Dividing by $q_0$ gives
\[
 (\Gamma+\epsilon\Gamma')(1-q_0^2+q_0^2Y_*^2)
 -(\Gamma-\epsilon\Gamma')\left((z-Y_*)/t_0\right)^2 .
\]
On the interpolation intervals $\Gamma+\epsilon\Gamma'>0$.
If $\Gamma-\epsilon\Gamma'\le0$, the derivative is
nonnegative. Otherwise Cauchy--Schwarz gives
\[
 \left((1/3+\mathcal D)q_0Y_*+\tfrac23\sqrt{1-q_0^2}\right)^2
 \le\bigl((1/3+\mathcal D)^2+4/9\bigr)(q_0^2Y_*^2+1-q_0^2).
\]
The derivative is thus nonnegative whenever
\[
 \Gamma^2\ge
 \bigl((1/3+\mathcal D)^2+4/9\bigr)
 \max\left\{0,\frac{\Gamma-\epsilon\Gamma'}{\Gamma+\epsilon\Gamma'}\right\}.
\]
On an interpolation interval, write $\Gamma=a_\Gamma+b_\Gamma\epsilon$.
The table gives $a_\Gamma>0$ and $b_\Gamma\ge0$, so the quotient
is $a_\Gamma/(a_\Gamma+2b_\Gamma\epsilon)$ and is nonincreasing.
Use the left endpoint for a lower bound on $\Gamma$ and an upper
bound on the quotient. Use the right endpoint for an upper bound
on $\mathcal D$. The verification program for
Table~\ref{tab:phase-gamma} evaluates these bounds on all $14$
intervals and gives rational margins exceeding $0.27$.
The quotient vanishes on the linear
extension $\Gamma=1.612\epsilon$. Continuity across the
interpolation nodes and the minimizer transitions proves the
claimed monotonicity in $t_0$.

\paragraph*{Displacement estimates without a phase correction.}
The multiplier bound gives
$j-\xi^2=\langle X_\xi,KX_\xi\rangle\le\|X_\xi\|_2^2$.
Hence
\[
 j\le 2\xi^2+\|u_0\|_2^2+\left(1-\frac{B\xi}{Q_w}\right)^2\|v_0\|_2^2
 \le 2\xi^2+\max\left\{1,\left(\frac{Q_w-B\xi}{x}\right)^2\right\}E.
\]
For $\xi=\max\{0,w-2x/B\}$, the identity $Q_w=Bw-x$
gives $Q_w-B\xi=\min\{Q_w,x\}\in(0,x]$. With $E=xj'/2$ this yields
\[
 j'\ge\frac{2}{x}\left(j-2\max\{0,w-2x/B\}^2\right).
\]
This choice is useful at low levels when integrating the differential
inequality for $j/x^2$.

\begin{figure}[tb]
\centering
\begin{tikzpicture}[>=stealth,font=\small]
\begin{scope}[x=1.9cm,y=2.15cm]
\draw[->] (0,0)--(1.16,0) node[right] {$b_{\mathrm{frac}}$};
\draw[->] (0,0)--(0,1.02) node[above] {$f/E$};
\draw[thick,domain=0:1,samples=32,variable=\b] plot
  ({\b},{1-\b+2*\b*0.9*0.9/(2+0.7*\b)-0.5});
\fill (0,0.5) circle (1.5pt);
\node[below] at (0,0) {$0$};
\node[below] at (1,0) {$1$};
\node at (0.52,-0.31) {maximum at $0$};
\end{scope}
\begin{scope}[xshift=3.65cm,x=1.9cm,y=2.15cm]
\draw[->] (0,0)--(1.16,0) node[right] {$b_{\mathrm{frac}}$};
\draw[->] (0,0)--(0,1.02) node[above] {$f/E$};
\draw[thick,domain=0:1,samples=32,variable=\b] plot
  ({\b},{1-\b+2*\b*1.35*1.35/(2+0.6*\b)-0.5});
\fill (1,0.901923) circle (1.5pt);
\draw[dashed] (1,0.901923)--(1,0);
\node[below] at (0,0) {$0$};
\node[below] at (1,0) {$1$};
\node at (0.52,-0.31) {maximum at $1$};
\end{scope}
\begin{scope}[xshift=7.30cm,x=1.9cm,y=2.15cm]
\draw[->] (0,0)--(1.16,0) node[right] {$b_{\mathrm{frac}}$};
\draw[->] (0,0)--(0,1.02) node[above] {$f/E$};
\draw[thick,domain=0:1,samples=32,variable=\b] plot
  ({\b},{1-\b+2*\b*1.4*1.4/(2+1.6*\b)-0.5});
\fill (0.5,0.7) circle (1.5pt);
\draw[dashed] (0.5,0.7)--(0.5,0);
\node[below] at (0,0) {$0$};
\node[below] at (1,0) {$1$};
\node at (0.52,-0.31) {interior maximum};
\end{scope}
\end{tikzpicture}
\caption{Graphs of the normalized upper bound $f/E$, for
$(z_{\mathrm{up}},K_{\mathrm{low}}E)=(0.9,0.7)$,
$(1.35,0.6)$, and $(1.4,1.6)$, respectively. The horizontal
axes are drawn at height $f/E=1/2$. The marked points maximize
the bound over $0\le b_{\mathrm{frac}}\le1$.}
\label{fig:phase-absolute-energy}
\end{figure}
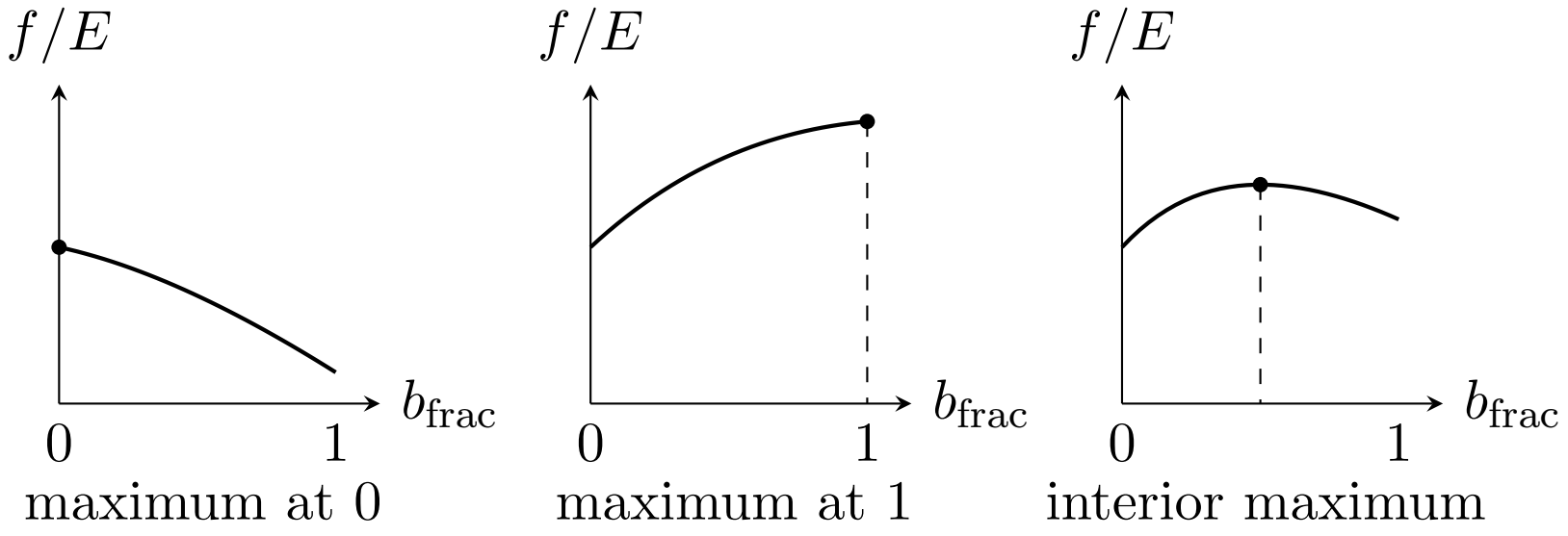

For a bound on the absolute size of $E$, again treat $E=0$ by
$j=0$. If $E>0$, write
$b_{\mathrm{frac}}=\|v_0\|_2^2/(z^2E)\in[0,1]$, so
$\|u_0\|_2^2=(1-b_{\mathrm{frac}})E$.
Minimize the sum of squared component speeds directly:
\[
 j\le (1-b_{\mathrm{frac}})E
             +2\xi^2+b_{\mathrm{frac}}E\left(z-\frac{B}{x}\xi\right)^2 .
\]
The last two terms form a quadratic with positive coefficient
$2+b_{\mathrm{frac}}E(B/x)^2$ of $\xi^2$. Its minimizer is
\[
 \xi_*=\frac{b_{\mathrm{frac}}E(B/x)z}{2+b_{\mathrm{frac}}E(B/x)^2},
 \qquad 0\le \xi_*\le \frac{Q_w}{B}.
\]
Indeed, $z/(B/x)=Q_w/B$ and
$b_{\mathrm{frac}}E(B/x)^2/(2+b_{\mathrm{frac}}E(B/x)^2)\le1$.
The constant term of the quadratic is $b_{\mathrm{frac}}Ez^2$.
At $\xi_*$, subtract
$(b_{\mathrm{frac}}E(B/x)z)^2/(2+b_{\mathrm{frac}}E(B/x)^2)$
from this constant. Factoring $b_{\mathrm{frac}}Ez^2$ in the
difference leaves $2/(2+b_{\mathrm{frac}}E(B/x)^2)$, giving
\[
 j\le E\left(1-b_{\mathrm{frac}}
          +\frac{2b_{\mathrm{frac}}z^2}{2+b_{\mathrm{frac}}(B/x)^2E}\right).
\]
For enclosures $z\le z_{\mathrm{up}}$ and $(B/x)^2\ge K_{\mathrm{low}}>0$,
the right-hand side is at most
\[
 f(b_{\mathrm{frac}})=E\left(1-b_{\mathrm{frac}}
          +\frac{2b_{\mathrm{frac}}z_{\mathrm{up}}^2}
                 {2+b_{\mathrm{frac}}K_{\mathrm{low}}E}\right).
\]
The derivative and its monotonicity determine the three possible
locations of the maximum on $[0,1]$:
\[
 f'(b_{\mathrm{frac}})
   =E\left(-1+\frac{4z_{\mathrm{up}}^2}{(2+b_{\mathrm{frac}}K_{\mathrm{low}}E)^2}\right),
 \qquad
 f''(b_{\mathrm{frac}})
   =-\frac{8z_{\mathrm{up}}^2 K_{\mathrm{low}}E^2}
           {(2+b_{\mathrm{frac}}K_{\mathrm{low}}E)^3}<0 .
\]
Here $z_{\mathrm{up}}\ge z>0$. If $z_{\mathrm{up}}\le1$, then
$f'(0)\le0$ and the maximum is $f(0)=E$. If $z_{\mathrm{up}}>1$
and $K_{\mathrm{low}}E\le2(z_{\mathrm{up}}-1)$, then $f'(1)\ge0$
and the maximum is $f(1)=2z_{\mathrm{up}}^2E/(2+K_{\mathrm{low}}E)$.
If $z_{\mathrm{up}}>1$ and $K_{\mathrm{low}}E>2(z_{\mathrm{up}}-1)$,
then $f'(0)>0>f'(1)$. The unique maximizer is
$b_{\mathrm{frac}}=2(z_{\mathrm{up}}-1)/(K_{\mathrm{low}}E)$,
where the denominator in $f$ equals $2z_{\mathrm{up}}$. Substitution
gives the maximum $E+2(z_{\mathrm{up}}-1)^2/K_{\mathrm{low}}$.
Figure~\ref{fig:phase-absolute-energy} illustrates the three cases.

These maxima turn a lower bound $j_0$ for $j$ into a lower bound
for $E$. In all three cases,
\[
 E\ge j_0-\frac{2(z_{\mathrm{up}}-1)^2}{K_{\mathrm{low}}}.
\]
For $z_{\mathrm{up}}\le1$ this follows from $j\le E$.
For $z_{\mathrm{up}}>1$, the stationary point on the larger
interval $b_{\mathrm{frac}}\ge0$ gives
$f\le E+2(z_{\mathrm{up}}-1)^2/K_{\mathrm{low}}$.
We also use a sharper lower bound when
$z_{\mathrm{up}}\ge1$ and
$0\le j_0\le2z_{\mathrm{up}}(z_{\mathrm{up}}-1)/K_{\mathrm{low}}$:
\[
 E\ge\frac{2j_0}{2z_{\mathrm{up}}^2-K_{\mathrm{low}}j_0}.
\]
The denominator is at least $2z_{\mathrm{up}}>0$. In the branch
maximized at $1$, multiply
$j_0\le 2z_{\mathrm{up}}^2E/(2+K_{\mathrm{low}}E)$ by the
positive denominator and rearrange. In the interior branch
$E>2(z_{\mathrm{up}}-1)/K_{\mathrm{low}}$, while the claimed
lower bound is at most this threshold since its numerator is
at most $4z_{\mathrm{up}}(z_{\mathrm{up}}-1)/K_{\mathrm{low}}$.
The case $z_{\mathrm{up}}=1$ has $j_0=0$ in the stated range.

The next subsection uses the phase tests to control relative
deficit growth and the displacement estimates to control
absolute energy on individual parameter boxes.

\subsection{Interval bounds and rejection tests}
\label{sec:kernel-cert}

\begin{figure}[!htbp]
\centering
\begin{tikzpicture}[>=stealth,font=\small,
  flowbox/.style={draw=black!60,fill=black!5,rounded corners=2pt,
    minimum width=3.75cm,minimum height=0.98cm}]
 \node[flowbox] (rad) at (0,1.62) {\shortstack{Enclose the reference\\radius $u_R(x)$}};
 \node[flowbox] (start) at (4.43,1.62) {\shortstack{Bound the terminal\\deficit $j(1)$ below}};
 \node[flowbox] (tail) at (8.86,1.62) {\shortstack{Run backwards\\to bound $j(1)-j(x)$}};
 \node[flowbox] (update) at (8.86,0) {\shortstack{Improve the cell bounds\\using the radius gap $\delta$}};
 \node[flowbox] (area) at (4.43,0) {\shortstack{Integrate the gap\\to bound $a(1)$ below}};
 \node[flowbox] (check) at (0,0) {\shortstack{Test the area and\\perimeter constraints}};
 \draw[->] (rad.east)--(start.west);
 \draw[->] (start.east)--(tail.west);
 \draw[->] ([xshift=-0.18cm]tail.south)--([xshift=-0.18cm]update.north);
 \draw[->] ([xshift=0.18cm]update.north)--([xshift=0.18cm]tail.south);
 \draw[->] (update.west)--(area.east);
 \draw[->] (area.west)--(check.east);
\end{tikzpicture}
\caption{Order of the estimates on one parameter box in
Section~\ref{sec:kernel-cert}. The backward sweep and the cell
updates can be repeated. Each update must certify a stronger
bound before that bound is used to test the box.}
\label{fig:kernel-workflow}
\end{figure}
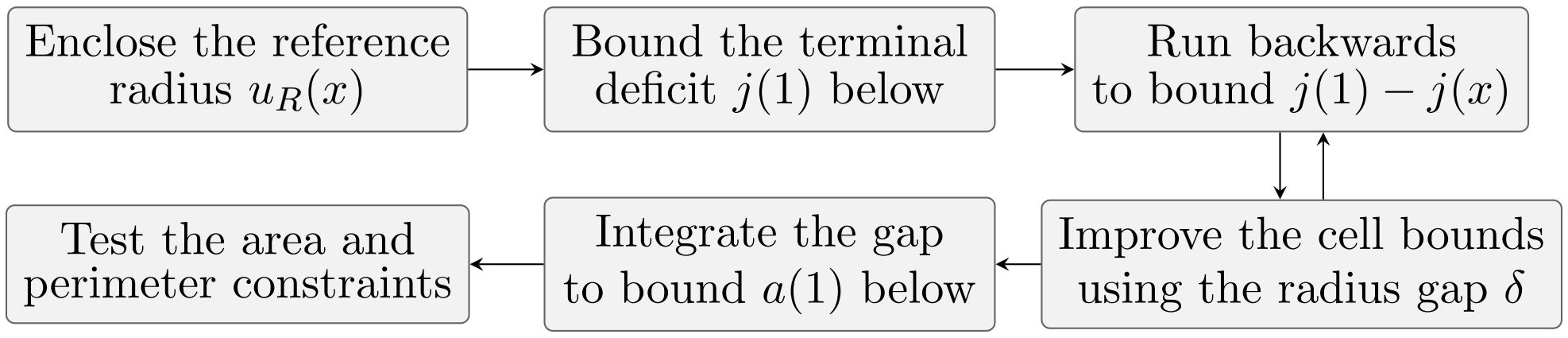

The terminal comparison requires a lower bound for the surplus integral
in Section~\ref{sec:gradient-reference}. On each parameter box we
enclose the reference trajectory, bound the deficit at the terminal
level, and work backwards to bound the tail $j(1)-j(x)$.
The phase estimates of Section~\ref{sec:gradient-phase} improve the
tail bound on cells where the test certifies $j\le\alpha E$.
Figure~\ref{fig:kernel-workflow} shows how the bounds enter the
following rejection criterion.

\begin{proposition}[Rejection of a parameter box]
\label{prop:gradient-box-rejection}
Let $W\le W_+$, $d\ge d_0$, and $h\in[h_-,h_+]$ on a box
with $W>1$. Suppose $A_-(h)\le a(1)$ and
$c_R^+\ge (1+\eta)/2$. If either of the following two margins
is strictly positive throughout the hole interval, the box
contains no candidate:
\begin{equation}\label{eq:kernel-rejection-margins}
\begin{aligned}
 A_-(h)-(1+h),\\
 \sqrt{(1+d_0)(1+h)}-W_+
                +c_R^+\bigl(A_-(h)-(1+h)\bigr).
\end{aligned}
\end{equation}
For concave $A_-$ it suffices to check that the same margin
is positive at both endpoints.
\end{proposition}

The paragraphs below construct $A_-$ and prove the criterion
under \emph{Terminal rejection}. The box subdivisions and the
recorded results of applying the tests are given in
Section~\ref{sec:contact-comparisons}.

\paragraph{Rounding and radial inputs.}
For interval computations we use outward rounding at scale
$D=10^{16}$ unless another scale is specified \cite{Rump2010}.
For a real number $v$ put
\[
 [v]_+=\frac{\lceil Dv\rceil}{D},\qquad
 [v]_-=\frac{\lfloor Dv\rfloor}{D}.
\]
For $v\ge0$, a lower and an upper bound on $\sqrt v$ can be
checked by squaring the two nonnegative endpoints. We round each
operation in the direction of the bound being computed. In particular,
to bound $p/q$ for $p\ge0$ and $q>0$ from below, use the lower
endpoint for $p$ and the upper endpoint for $q$. In a lower bound
for $p-q$, use the upper endpoint for $q$.

Fix the spectral parameter $k$ and an annulus $a<r<S$, where $r$
is the radial variable and $0<a<S$. To solve
$U''+U'/r=k^2U$, set
\[
 \begin{gathered}
 t_0=1,\qquad t_n=\frac{k^2r^2}{4n^2}\,t_{n-1}\quad(n\ge1),
 \qquad H_0=0,\quad H_n=\sum_{j=1}^n\frac1j,\\
 F_B(r)=\sum_{n\ge0}t_n=I_0(kr),\qquad
 G(r)=\sum_{n\ge0}H_nt_n,\qquad
 R(r)=rF_B'(r),\qquad V(r)=rG'(r).
 \end{gathered}
\]
The primes here denote radial derivatives. In particular $R,V$
are obtained by multiplying the summands of $F_B,G$ by $2n$.
Define $\mathcal L_r v=v''+v'/r-k^2v$. For $n\ge1$,
$t_n''+t_n'/r=4n^2t_n/r^2=k^2t_{n-1}$. Applying this
identity term by term gives $\mathcal L_r F_B=0$ and
\[
 \mathcal L_r G
 =k^2\sum_{n\ge0}(H_{n+1}-H_n)t_n
 =k^2\sum_{n\ge0}\frac{t_n}{n+1}
 =\frac{2F_B'(r)}r.
\]
The product rule also gives
$\mathcal L_r(F_B\log(r/S))=2F_B'(r)/r$. Thus
$\Psi(r)=G(r)-F_B(r)\log(r/S)$ satisfies $\mathcal L_r\Psi=0$,
and
\[
 r\Psi'(r)=V(r)-F_B(r)-R(r)\log(r/S).
\]
The radial equation makes $r(F_B'\Psi-F_B\Psi')$ constant.
The expansions $F_B(r)=1+O(r^2)$, $F_B'(r)=O(r)$ and
$\Psi'(r)=-1/r+O(r(1+|\log r|))$ as $r\downarrow0$ give the
constant $1$.

For an annulus of area $\pi m$ with a Neumann inner edge, set
$a=\sqrt{S^2-m}$ and $L_0=\log(S/a)$. The solution with
$U(a)=1$ and $U'(a)=0$ is
\[
 U=C_0F_B+R(a)\Psi,\qquad C_0=-a\Psi'(a)=F_B(a)-V(a)-R(a)L_0.
\]
Indeed $aU'(a)=C_0R(a)+R(a)a\Psi'(a)=0$, and
$U(a)=a(F_B'(a)\Psi(a)-F_B(a)\Psi'(a))=1$.
The identity $(rU')'=k^2rU$ implies $U\ge1$ on $[a,S]$:
on any interval to the right of $a$ where $U>0$, it gives $U'\ge0$.
At $S$ the logarithm vanishes, so $\Psi(S)=G(S)$ and
$S\Psi'(S)=V(S)-F_B(S)$. Substituting these values into
$U'(S)/U(S)$ gives
\begin{equation}\label{eq:kernel-radial-slope}
 \frac{C_0R(S)+R(a)\bigl(V(S)-F_B(S)\bigr)}
      {S\bigl(C_0F_B(S)+R(a)G(S)\bigr)}.
\end{equation}

At an inner Robin edge the outward normal points toward decreasing
$r$, so the radial boundary equation is $U'(a)=-\beta U(a)$.
In $U=C_0F_B+B_0\Psi$, take
\[
 \begin{aligned}
 B_0&=a\bigl(F_B'(a)+\beta F_B(a)\bigr)=R(a)+\beta aF_B(a),\\
 C_0&=-a\bigl(\Psi'(a)+\beta\Psi(a)\bigr)
     =F_B(a)-V(a)-\beta aG(a)-B_0L_0.
 \end{aligned}
\]
The two coefficients give $a(U'(a)+\beta U(a))=0$ and cancel the
terms proportional to $\beta$ in $U(a)$, leaving the same Wronskian
value $U(a)=1$. The sign of the derivative at the trial outer edge
$S$ is the sign of
\[
 S U'(S)=C_0R(S)+B_0\bigl(V(S)-F_B(S)\bigr).
\]

Write $X=k^2r^2/4$ in the series truncation. For $X\le12$ the
remainder of any of the four series after $n=30$ is nonnegative
and bounded by $\sum_{n\ge31}2n^2t_n$. For $n\ge31$,
\[
 \frac{2(n+1)^2t_{n+1}}{2n^2t_n}
 =\frac X{n^2}\le\frac{12}{31^2},
 \qquad
 \sum_{n\ge31}2n^2t_n
 \le\frac{2\cdot31^2t_{31}}{1-12/31^2}<2000t_{31}.
\]
This condition on $X$ holds for $k\le4.65$ and $r\le1.44$.
For the logarithm, put $v=(S^2-a^2)/(S^2+a^2)\in(0,1)$.
Then $S^2/a^2=(1+v)/(1-v)$. The series for
$\tfrac12\log((1+v)/(1-v))$ gives, after $N$ terms,
\[
 L_0=\sum_{j=0}^{N-1}\frac{v^{2j+1}}{2j+1}+\mathcal R,
 \qquad
 0\le\mathcal R\le\frac{v^{2N+1}}{(2N+1)(1-v^2)}.
\]
The bound replaces each denominator in the remaining sum by
$2N+1$ and sums the resulting geometric series.

At $r=1$ the disk slope is $\beta_D(k)=R(1)/F_B(1)$ and is
strictly increasing in $k$. If $\beta_D(k_-)<\beta<\beta_D(k_+)$,
then $k_-<k(\beta)<k_+$. The input columns headed $10^8 k_-$
and $10^7\eta^+$ in the Robin-parameter tables of
Sections~\ref{sec:middle-uniform-contact} and~\ref{sec:band-38-parameters}
give the brackets used below. In both tables $k_+=k_-+10^{-8}$.

The verification file
\texttt{numeric\_materials/}\allowbreak\texttt{verify\_endpoint\_tables.py}
checks these disk brackets by bounding the $F_B$ and $R$ tails
separately with ratios $X/32^2$ and $X/(31\cdot32)$ after $n=30$.
The four-series bound above is used when enclosing the annular
quantities.

\begin{figure}[htbp]
\centering
\begin{tikzpicture}[>=stealth,font=\small]
\draw[->] (0,0)--(4.7,0) node[right] {$\beta$};
\draw[->] (0,0)--(0,2.3) node[above] {$g$};
\draw[thick] (0.35,0.95) .. controls (1.05,1.35) and (1.54,1.72) ..
 (2.18,1.72) .. controls (2.83,1.72) and (3.52,1.35) .. (4.37,0.59);
\draw[dashed] (2.18,0)--(2.18,1.72);
\fill (2.18,1.72) circle (1.4pt);
\node[above] at (2.18,1.72) {$g'=0$};
\node[below] at (0.35,0) {$1.66$};
\node[below] at (4.37,0) {$2.26$};
\begin{scope}[xshift=6.4cm]
 \draw[->] (0,0)--(4.55,0) node[right] {$\beta$};
 \draw[->] (0,0)--(0,2.3) node[above] {$\eta$};
 \draw[thick] (0.35,1.99) .. controls (1.17,0.91) and (2.63,0.55) ..
   (4.2,0.45);
 \node[above] at (2.75,1.18) {$\eta'<0,\quad \eta''>0$};
 \node[below] at (0.35,0) {$1.66$};
 \node[below] at (4.2,0) {$\beta_c$};
\end{scope}
\end{tikzpicture}
\caption{Schematic profiles of $g=k^2-\beta^2-\beta$ on the lower
band and $\eta=g/\beta$ on the full band. The stationary point of
$g$ is a strict maximum. The derivative of $\eta$ is negative
and increases with $\beta$.}
\label{fig:kernel-parameter-shapes}
\end{figure}
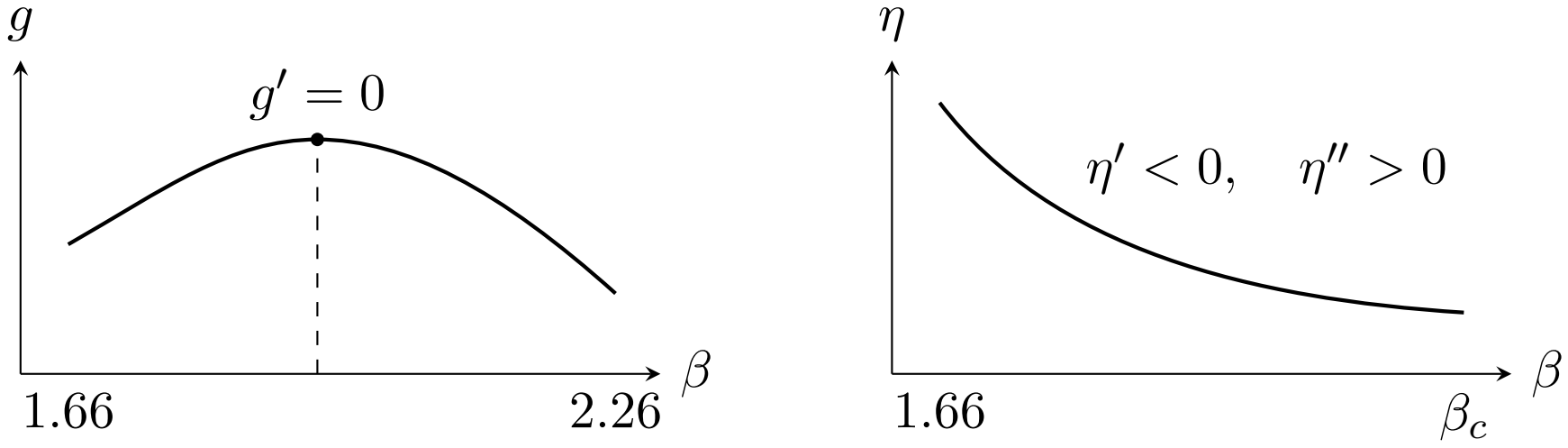

\paragraph{Parameter monotonicity.}
Let $g=k^2-\beta^2-\beta$ and $\eta=g/\beta$, with
$k=k(\beta)$. In this paragraph primes denote differentiation
in $\beta$ except on $\beta_D'(k)$.
The identity $\beta_D'(k)=(k^2-\beta^2)/k=(\beta+g)/k$ gives
\[
 \frac{\mathrm dk}{\mathrm d\beta}=\frac{k}{\beta+g},
 \qquad k^2=\beta^2+\beta+g.
\]
Differentiating $g$ and then $\eta$ gives
\begin{equation}\label{eq:kernel-parameter-derivatives}
 \begin{aligned}
 g'&=\frac{2(\beta^2+\beta+g)}{\beta+g}-2\beta-1
     =\frac{\beta+(1-2\beta)g}{\beta+g},\\
 \eta'&=\frac{\beta g'-g}{\beta^2}
       =-\frac{2g-1+\eta^2}{\beta+g}.
 \end{aligned}
\end{equation}
On $[1.66,2.26]$, the two endpoint brackets in
Section~\ref{sec:middle-uniform-contact} give
\[
 0.67567<g(1.66)<0.67568,\qquad
 0.67229<g(2.26)<0.67231.
\]
To locate possible extrema, write $G_*(\beta)=\beta/(2\beta-1)$.
Equation~\eqref{eq:kernel-parameter-derivatives} can be written
as $g'=-(2\beta-1)(g-G_*)/(\beta+g)$.
At a zero of $g-G_*$ we have $g'=0$ and
\[
 (g-G_*)'=-G_*'=\frac1{(2\beta-1)^2}>0.
\]
Differentiating $g'$ at that point gives
$g''=-1/((\beta+g)(2\beta-1))<0$. Thus each zero
of $g-G_*$ crosses from negative to positive, and $g'$
crosses from positive to negative. Every interior stationary
point is a strict local maximum. The minimum on the
closed interval is at an endpoint. The endpoint values also
satisfy $g(1.66)<G_*(1.66)$ and $g(2.26)>G_*(2.26)$, so the
left panel of Figure~\ref{fig:kernel-parameter-shapes} shows
one interior maximum.

At $g=0.73$ the numerator of $g'$ is $0.73-0.46\beta<0$
on this interval. Starting with $g(1.66)<0.73$, an upward first
crossing of $0.73$ is impossible. Thus $0.67<g<0.73$.
Since $0<\eta=g/\beta<0.73/1.66<1/2$,
\[
 0<2\cdot0.67-1<2g-1+\eta^2
    <2\cdot0.73-1+1/4=0.71<\beta+g.
\]
Inserting these inequalities into \eqref{eq:kernel-parameter-derivatives}
gives $-1<\eta'<0$. An equivalent formula and its derivative are
\[
 -\eta'=\frac{2\eta}{1+\eta}-\frac{1-\eta}{\beta},
 \qquad
 \eta''=\left(\frac{2}{(1+\eta)^2}+\frac1\beta\right)(-\eta')
          -\frac{1-\eta}{\beta^2}.
\]
For each of the $13$ cells $[\beta_-,\beta_+]$ up to $2.26$
in Section~\ref{sec:middle-uniform-contact}, let
$l=\eta^+(\beta_+)-2\cdot10^{-7}$ and $u=\eta^+(\beta_-)$.
The endpoint brackets, together with $\eta'<0$, give
$l\le\eta\le u$. In the first formula, $2\eta/(1+\eta)$
increases with $\eta$ and $(1-\eta)/\beta$ is at most
$(1-l)/\beta_-$. Thus the two successive lower bounds are
\[
 D_*=\frac{2l}{1+l}-\frac{1-l}{\beta_-}\le-\eta',
 \qquad
 \left(\frac2{(1+u)^2}+\frac1{\beta_+}\right)D_*
              -\frac{1-l}{\beta_-^2}\le\eta''.
\]
For the second inequality the endpoint values give
$D_*>0.14165>0$. Substitution of the same endpoints in the
second lower bound gives a value greater than $0.08407$ on
each cell. Thus $\eta''>0$ up to $2.26$.

For $\beta\ge2.26$ in the range considered here, the positive
value of $g-G_*$ at $2.26$ and the same crossing argument give
$g>G_*>1/2$ and $g'<0$. Hence $g<0.73$ still. Both
$2g-1+\eta^2>0$ and $\eta'<0$ hold by
\eqref{eq:kernel-parameter-derivatives}. The positive numerator
$2g-1+\eta^2$ is strictly decreasing, while
\[
 (\beta+g)'=\frac{2[\beta(1-g)+g]}{\beta+g}>0.
\]
Therefore $\eta'$ is strictly increasing and $\eta''>0$.
Since $\eta'(2.26)>-1$, we retain $-1<\eta'<0$ on the whole
range. This decreasing, convex profile is shown in the right
panel of Figure~\ref{fig:kernel-parameter-shapes}.

At fixed $x$, $B=1+\eta+\beta(1-x^2)$ therefore satisfies
\begin{equation}\label{eq:reference-parameter-convexity}
 B_{\beta\beta}=\eta''>0,\qquad
 \partial_\beta(\beta/B)=\frac{1+\eta-\beta\eta'}{B^2}>0.
\end{equation}
At fixed $\beta$, $B_x=-2\beta x\le0$. On a cell
$[x_i,x_{i+1}]$ and a parameter interval $[\beta_-,\beta_+]$
take $B_i^+$ to be the larger of the upper bounds at
$(\beta_-,x_i)$ and $(\beta_+,x_i)$. For a lower bound on
$\beta/B$ throughout the cell use $\beta_-/B_i^L$, where
$B_i^L$ is the upper bound at $(\beta_-,x_i)$.

\paragraph{Dependence on the reference data.}
For fixed $\beta$, write the reference equation
\eqref{eq:reference-radius-flow} as
\[
 u_R'=f(x,u_R),\qquad f(x,u)=\frac{u}{B(x)u-x},\qquad
 Q=B(x)u_R-x,\qquad u_R(1)=W.
\]
Here and below a prime on a profile denotes an $x$ derivative.
The derivative $\partial_u f=-x/(Bu-x)^2$ at fixed $x$ gives
$(\partial_Wu_R)'=-(x/Q^2)\partial_Wu_R$ and
$\partial_Wu_R(1)=1$. Solving the linear equation gives
$\partial_Wu_R(x)=\exp(\int_x^1 t/Q^2(t)\dd t)>0$.
As $u_R(0)=b$, we obtain
\begin{equation}\label{eq:kernel-reference-sensitivity}
 \frac{\mathrm d(b^2)}{\mathrm dW}
 =2b\,\partial_Wu_R(0)
 =2b\exp\left(\int_0^1\frac{x}{Q^2(x)}\dd x\right).
\end{equation}

Next fix the initial radius $b$. Write $u_b=u_{R,\beta,b}$,
$Q_b=Bu_b-x$, and $\sigma_\beta(x)=\partial_\beta B
=\eta'(\beta)+1-x^2$. Here $u_0$ denotes the disk reference
radius $\rho_D$ of Section~\ref{sec:gradient-reference}.
At fixed $x,u$, the parameter derivative of $f$ is
$\partial_\beta f=-u^2\sigma_\beta/(Bu-x)^2$. Therefore
$Y_b=\partial_\beta u_b$ satisfies
\[
 Y_b'+\frac{x}{Q_b^2}Y_b=-\frac{u_b^2}{Q_b^2}\sigma_\beta,\qquad
 Y_b(0)=0.
\]
The initial derivative vanishes because $u_b(0)=b$ is fixed.
For $b>0$ the integrating factor normalized to be $1$ at $x=1$ is
$\mathcal I_b(x)=\exp(-\int_x^1 t/Q_b^2(t)\dd t)$. Indeed
$\mathcal I_b'=(x/Q_b^2)\mathcal I_b$, so
$(\mathcal I_bY_b)'=-\mathcal I_bu_b^2\sigma_\beta/Q_b^2$.
Integration from $0$ to $1$ gives
\[
 \partial_\beta u_b(1)=-\int_0^1K_b(x)\sigma_\beta(x)\dd x,
 \qquad
 K_b(x)=\frac{u_b^2(x)}{Q_b^2(x)}
         \exp\left(-\int_x^1\frac{t}{Q_b^2(t)}\dd t\right).
\]

To obtain the disk comparison, expand the disk logarithmic slope
at $r=0$. From $I_0(s)=1+s^2/4+O(s^4)$ and
$I_1(s)=s/2+s^3/16+O(s^5)$,
\[
 \frac{kI_1(kr)}{I_0(kr)}
 =\frac{k^2r}{2}-\frac{k^4r^3}{16}+O(r^5).
\]
The inverse relation at slope $\beta x$ gives
$u_0=2\beta x/k^2+\beta^3 x^3/k^4+O(x^5)$ by matching the
coefficients of $x$ and $x^3$. As $B=(k^2-\beta^2x^2)/\beta$,
we have
\[
 Q_0=x-\frac{\beta^2}{k^2}x^3+O(x^5),\qquad
 z:=Q_0/x=1-\frac{\beta^2}{k^2}x^2+O(x^4).
\]
The inverse relation is smooth in $\beta$ near $x=0$,
so $Y_0=\partial_\beta u_0=O(x)$. Since $0<\mathcal I_0(x)\le1$
for the integrating factor at $b=0$, its boundary product
with $Y_0$ tends to zero. Also $u_0/Q_0=O(1)$, so the integrand
$K_0\sigma_\beta$ is integrable at zero. We may integrate
from $\varepsilon>0$ and pass to the limit as $\varepsilon\downarrow0$.
Because $u_0(1)=1$, the resulting identity is
$\int_0^1K_0\sigma_\beta\dd x=0$.

For $x>0$, differentiating $Q_0=Bu_0-x$ with $u_0'=u_0/Q_0$
gives $Q_0'=-2\beta xu_0+x/Q_0$. With $u_0=x(1+z)/B$,
this is
\[
 xz'=(1+z)\left(\frac{1-z}{z}-\frac{2\beta x^2}{B}\right).
\]
Set $z_{\mathrm{cmp}}=(1+2\beta x^2/B)^{-1}$. Its Taylor
expansion is $1-2\beta^2x^2/k^2+O(x^4)$, so $z>z_{\mathrm{cmp}}$
for small $x>0$. Also
\[
 \left(\frac{x^2}{B}\right)'=\frac{2xB-x^2B_x}{B^2}>0
 \quad(x>0),
\]
so $z_{\mathrm{cmp}}'<0$. At equality the displayed equation
for $z$ gives $z'=0$. Thus $(z-z_{\mathrm{cmp}})'>0$ at a
contact, which rules out a first zero reached from above.
We obtain $z\ge z_{\mathrm{cmp}}$ on $(0,1]$.

For $b>0$ we have $u_b>u_0$ near $x=0$ since $u_b(0)=b$
and $u_0(0)=0$. At any first meeting with $x>0$, both solutions
would have the positive denominator $Q_0(x)$. Uniqueness for
$u'=f(x,u)$ on that region precludes a first meeting.
Consequently $Q_b-Q_0=B(u_b-u_0)>0$ on $(0,1]$.
To compare the two kernels, use $u_b'=u_b/Q_b$,
$Q_b'=-2\beta xu_b+x/Q_b$, and $Bu_b=Q_b+x$. They give
\[
 (\log K_b)'=\frac{2}{Q_b}-\frac{2Q_b'}{Q_b}+\frac{x}{Q_b^2}
   =\frac{4\beta x}{B}+\frac{2+4\beta x^2/B}{Q_b}-\frac{x}{Q_b^2}.
\]
Subtracting the formula at $b=0$ yields
\[
 \left(\log\frac{K_b}{K_0}\right)'
 =(Q_b^{-1}-Q_0^{-1})
  \left(2+\frac{4\beta x^2}{B}-x(Q_b^{-1}+Q_0^{-1})\right)\le0.
\]
The first factor is negative. For the second, the bound on $z$
gives $x(Q_b^{-1}+Q_0^{-1})\le2x/Q_0=2/z\le2+4\beta x^2/B$.

The function $\sigma_\beta$ changes sign at
$x_*=\sqrt{1+\eta'(\beta)}\in(0,1)$. Since $K_b/K_0$
is nonincreasing, the difference
$K_b(x)/K_0(x)-K_b(x_*)/K_0(x_*)$ has the same sign as
$\sigma_\beta(x)$. Using $\int_0^1K_0\sigma_\beta\dd x=0$ gives
\[
 \int_0^1 K_b\sigma_\beta\dd x
 =\int_0^1 K_0(x)\sigma_\beta(x)
   \left(\frac{K_b(x)}{K_0(x)}-\frac{K_b(x_*)}{K_0(x_*)}\right)\dd x
 \ge0.
\]
Thus $\partial_\beta u_b(1)\le0$. At fixed $\beta$, the terminal
radius increases strictly with $b$, since differentiation at
the initial endpoint gives
$\partial_b u_b(1)=\exp(-\int_0^1 x/Q_b^2\dd x)>0$.
It follows by implicit differentiation of $u_b(1)=W$ that the
initial radius $b$ is nondecreasing in $\beta$ at fixed $W>1$.

\paragraph{Backward bounds for the reference flow.}
Let the grid have $N$ cells with $x_i=i/N$ and $\Delta=1/N$.
On a box $W\in[W_-,W_+]$, start with $U_N=W_+$ and construct
$U_i\ge u_R(x_i)$ by backward induction. On cell $i$ let
$U=U_{i+1}$. Since $u_R'=u_R/Q>0$, we have
$u_R(x)\le U$ throughout the cell. Define the upper bounds
$Q_i,R_i$ and the lower bounds $\lambda_i,X_i,Y_i$ by
\[
 \begin{gathered}
 Q_i=[B_i^+ U-x_i]_+,\qquad R_i=[Q_i/B_i^+]_+,\qquad
 \lambda_i=[U/Q_i]_-,\\
 X_i=[U(1+2\beta_-x_iU)/Q_i^2]_-,\qquad
 Y_i=[x_i/Q_i^2]_-.
 \end{gathered}
\]
Thus $Q\le Q_i$ and
$Q/B=u_R-x/B\le U-x_i/B_i^+\le R_i$.

For the two partial derivatives of $f$, the quotient rule gives
\[
 \begin{aligned}
 f_x(x,u)&=\frac{-u(B_xu-1)}{(Bu-x)^2}
         =\frac{u(1+2\beta xu)}{(Bu-x)^2}
         &&\text{at fixed }u,\\
 f_u(x,u)&=\frac{Bu-x-uB}{(Bu-x)^2}
         =-\frac{x}{(Bu-x)^2}
         &&\text{at fixed }x.
 \end{aligned}
\]
In particular $f_x>0$, and $f_u<0$ whenever $x>0$.
On the part of the cell where $u_R(x)\le u\le U$, the denominator
$Bu-x$ is positive. We have $f(x,u)\ge f(x_i,U)\ge\lambda_i$
by $f_x>0$, $f_u\le0$ and $f(x_i,U)=U/(B(x_i)U-x_i)\ge U/Q_i$.
For $f_x$, divide the numerator and denominator by $u^2$ to see
\[
 f_x(x,u)=\frac{1/u+2\beta x}{(B-x/u)^2}
 \ge\frac{1/U+2\beta_-x_i}{(B_i^+-x_i/U)^2}\ge X_i.
\]
Similarly $-f_u(x,u)\ge x_i/Q_i^2\ge Y_i$.
By integrating $u_R'\ge\lambda_i$ from $x$ to $x_{i+1}$,
\[
 u_R(x)=u_R(x_{i+1})-\int_x^{x_{i+1}}f(t,u_R(t))\dd t
       \le U-\lambda_i(x_{i+1}-x).
\]
The two partial derivative bounds now give
\[
 \begin{aligned}
 f(x,u_R(x))
 &= f(x_i,U)+\int_{x_i}^x f_x(t,U)\dd t
                   +\int_{u_R(x)}^U[-f_u(x,s)]\dd s\\
 &\ge \lambda_i+X_i(x-x_i)+Y_i\lambda_i(x_{i+1}-x).
 \end{aligned}
\]
Integrating the lower bound on the cell gives
$\int_{x_i}^{x_{i+1}} f(x,u_R(x))\dd x
 \ge M_i$, where
$M_i=\Delta\lambda_i+\tfrac12\Delta^2(X_i+\lambda_iY_i)$.
Since
\[
 u_R(x_i)\le U-M_i\le U-[M_i]_-,
\]
we set
\begin{equation}\label{eq:kernel-upper-step}
 U_i=U-\left[\Delta\lambda_i+
             \tfrac12\Delta^2(X_i+\lambda_iY_i)\right]_-.
\end{equation}
In a recorded Euler row the lower integral bound is
$M_i=\Delta\lambda_i$, obtained directly from $f\ge\lambda_i$.

All cell arrays $(U_i,Q_i,R_i,\lambda_i,X_i,Y_i)$ in the
integral estimates are enclosures over the full parameter box.
In particular $b^2\le[U_0^2]_+$. For a row specifying a
corner evaluation, apply \eqref{eq:kernel-upper-step} separately
at $(\beta_+,W_+)$ and call the resulting initial upper radius
$U^{\mathrm{corner}}_0$. Then the verified monotonicities give
\[
 b^2(\beta,W)
 \le b^2(\beta_+,W_+)
 \le \bigl[(U^{\mathrm{corner}}_0)^2\bigr]_+.
\]
The bound $b_+^2$ used at the terminal test is this corner
bound on such rows and $[U_0^2]_+$ on full-box rows.
The arrays used in the integral bounds always come from the
full-box recursion.

For the terminal correction in \eqref{eq:kernel-terminal-area-lower},
define $C_b$ to be a nonnegative lower bound for the derivative
\eqref{eq:kernel-reference-sensitivity} throughout the box.
Construct a lower radius bound by starting with $l=W_-$.
When $l\le u_R(x_{i+1})$, put $\tilde l=l-8\Delta$ and let
$B_i^-$ be a lower bound on $B$ on the full cell. For instance,
monotonicity of $\eta$ gives
$1+\eta^-(\beta_+)+\beta_-(1-x_{i+1}^2)\le B$,
where $\eta^-(\beta_+)$ is the endpoint lower bound.
Check that $B_i^-\tilde l-x_{i+1}>0$ and that
\[
 s_i^+=\left[\frac{\tilde l}{B_i^-\tilde l-x_{i+1}}\right]_+\le8.
\]
For $u\ge\tilde l$, monotonicity in $u$ and the enclosure
of $B,x$ imply $f(x,u)\le s_i^+$. The line
$l-s_i^+(x_{i+1}-x)$ stays above $\tilde l$ and has $x$
derivative $s_i^+\ge f$ along the line. Backward comparison from
$x_{i+1}$ therefore places the line below $u_R$. The updated lower
endpoint is $l-[\Delta s_i^+]_+$.

Set $P_n(t)=\sum_{q=0}^n t^q/q!$ and put
\[
 m_i=\left[\frac{2\Delta \beta_-x_i^2}{B_i^L Q_i}\right]_-,
 \quad a_i=\left[\frac{\Delta x_i}{Q_i^2}\right]_-,
 \quad H_i^{(0)}=\left[\frac{2\Delta x_i}
             {\max\{x_{i+1}^2,Q_i^2\}}\right]_-.
\]
The cell integrals of $2\beta x^2/(BQ)$ and $x/Q^2$
are bounded below by $m_i$ and $a_i$, respectively.
Since $Q_w\le Q\le Q_i$, the cell integral of
$2x/\max\{x^2,Q_w^2\}$ is bounded below by $H_i^{(0)}$.
After completing the lower recursion, $l\le b$ and
$\sum_i a_i\le\int_0^1 x/Q^2(x)\dd x$.
Hence \eqref{eq:kernel-reference-sensitivity} gives the bound
$C_b=[2lP_{12}(\sum_i a_i)]_-$. If a guard check fails,
use the bound $C_b=0$ from nonnegativity of the derivative.
To evaluate $P_n(t)$ from below at $t\ge0$, start with $p_0=1$,
iterate $p_q=[p_{q-1}t/q]_-$ and sum the $p_q$.
Terms with an extra denominator $q+1$ are rounded down again.

\paragraph*{Terminal deficit and backward tails.}
Let $h\in[h_-,h_+]$, $d\ge d_0$, and $W\in[W_-,W_+]$ on the
parameter box. Write $t=1+h$ and $M=1+h_+$. The upper
endpoint $\eta^+(\beta_-)$ bounds $\eta$ on the parameter interval
because $\eta$ is decreasing in $\beta$. Set
\[
 c_R^+=\left[\frac{1+\eta^+(\beta_-)}{2}\right]_+,
 \qquad s_-\le\sqrt{(1+d_0)M},
\]
where $s_-$ is a rounded lower bound for this square root.
From $0\le t-a(1)$, $s=\sqrt{(1+d)t}$, and
\eqref{eq:gradient-base-perimeter}, we obtain
\[
 \sqrt{(1+d_0)t}\le W+c_R^+\bigl(t-a(1)\bigr),
 \qquad
 a(1)\le\min\left\{t,\ t-\frac{\sqrt{(1+d_0)t}-W}{c_R^+}\right\}.
\]
When $c_R^+\ge\sqrt{1+d_0}/2$, the second expression in the minimum
has derivative $1-\sqrt{1+d_0}/(2c_R^+\sqrt t)\ge0$ for $t\ge1$.
Both entries are then nondecreasing in $t$. Evaluating at $M$,
bounding the square root below by $s_-$, and using $W\le W_+$
give
\[
 a(1)\le M-\frac{\max\{0,s_--W_+\}}{c_R^+}.
\]
Since $W\ge W_-\ge1$ and $j(1)=W^2-a(1)\ge0$, a lower bound for
$j(1)$ is
\begin{equation}\label{eq:kernel-deficit-lower}
 J_*=\left[\max\left\{0,\ W_-^2-M+
          \frac{\max\{0,s_--W_+\}}{c_R^+}\right\}\right]_-.
\end{equation}
Some boxes in Section~\ref{sec:contact-comparisons} retain the same
$W$ in both terms. The function
$W^2+\max\{0,s_--W\}/c_R^+$ increases on $[1,+\infty)$ since its
derivatives, where defined, are $2W$ and $2W-1/c_R^+\ge0$.
In those boxes evaluate both terms at $W_-$.

On cell $[x_i,x_{i+1}]$, the number $e_i$ bounds $\delta$ from
below, and $v_i$ bounds $B\delta/Q$ from below. By
\eqref{eq:reference-gap-integral} and $B>0$, both quantities are nonnegative.
Initialize $e_i=v_i=0$. Write $j_i=j(x_i)$ and define
\[
 p_{\mathrm{lev}}(x)=\frac{2x}{\max\{x^2,Q_w^2(x)\}}
 \quad (x>0).
\]
The normalized level inequality from Lemma~\ref{lem:gradient-area}
gives $j'\ge p_{\mathrm{lev}}j$.
Here $0<Q_w=Q-B\delta\le Q\le Q_i$, so on cell $i$ we have
\[
 p_{\mathrm{lev}}(x)\ge\frac{2x_i}{\max\{x_{i+1}^2,Q_i^2\}}.
\]
Multiplication by $\Delta$ and downward rounding give the initial
$H_i=H_i^{(0)}$. For $x_i>0$, the product rule gives
\[
 \frac{\mathrm d}{\mathrm d x}
 \left[j(x)e^{-\int_{x_i}^x p_{\mathrm{lev}}(s)\dd s}\right]
 =e^{-\int_{x_i}^x p_{\mathrm{lev}}(s)\dd s}
        \bigl(j'(x)-p_{\mathrm{lev}}(x)j(x)\bigr)\ge0
\]
almost everywhere. Therefore
\[
 j_i\le j_{i+1}e^{-\int_{x_i}^{x_{i+1}}p_{\mathrm{lev}}(s)\dd s}
       \le e^{-H_i}j_{i+1}.
\]
On the first cell the initial exponent is $H_0^{(0)}=0$, and
$j_0\le j_1$ follows by letting the positive left endpoint tend to $0$.
Each update below replaces $H_i$ by the maximum of exponents for
which $j_i\le e^{-H_i}j_{i+1}$ holds. These comparisons do not require
division by $j$.

The backward sweep constructs $Z_i$ with $j_i\le Z_i j_N$.
Set $Z_N=1$. If $j_{i+1}\le Z_{i+1}j_N$, then
\[
 j_i\le e^{-H_i}Z_{i+1}j_N
     \le \frac{Z_{i+1}}{P_{12}(H_i)}j_N,\qquad
 P_{12}(H_i)\le e^{H_i}.
\]
The last comparison uses $H_i\ge0$ and the positive terms in the
exponential series. Thus
$\left[Z_{i+1}/P_{12}(H_i)\right]_+$ is an upper choice for $Z_i$,
including the case $j_N=0$.

A second bound retains the finite displacement at low levels.
For $x\in[x_i,x_{i+1}]$, the reference radius is increasing and
$w=u_R-\delta$. Thus
\[
 w(x)\le U_{i+1}-e_i,\qquad
 \frac{2x}{B(x)}\ge\frac{2x_i}{B_i^+}.
\]
The cell displacement is therefore bounded by
\[
 \max\{0,w(x)-2x/B(x)\}\le
     M_i:=\max\left\{0,U_{i+1}-e_i-\frac{2x_i}{B_i^+}\right\}.
\]
The displacement estimate in Section~\ref{sec:gradient-phase} gives
$j'\ge 2(j-2M_i^2)/x$. Hence
\[
 \left(\frac{j}{x^2}\right)'
   =\frac{j'}{x^2}-\frac{2j}{x^3}\ge-\frac{4M_i^2}{x^3}.
\]
For $x_i>0$, integration and multiplication by $x_i^2$ yield
\[
 \frac{j_{i+1}}{x_{i+1}^2}-\frac{j_i}{x_i^2}
 \ge 2M_i^2\left(\frac1{x_{i+1}^2}-\frac1{x_i^2}\right)
 \quad\Longrightarrow\quad
 j_i\le r_i j_{i+1}+(1-r_i)\,2M_i^2,\qquad
 r_i=\left(\frac{x_i}{x_{i+1}}\right)^2 .
\]
Integrating from $x>0$ in the first cell and letting $x\downarrow0$
gives $j_0\le2M_0^2$, which is the same inequality with $r_0=0$.
When $J_*>0$, we have $j_N\ge J_*>0$. Dividing by $j_N$ gives
the further upper bound
\[
 \frac{j_i}{j_N}\le r_i Z_{i+1}+(1-r_i)\frac{2M_i^2}{J_*}.
\]
For outward rounding use an upper value of $r_i$ in the first term and
a lower value in the second. Take the minimum of the certified
bounds for $Z_i$. The exponential and displacement bounds can be
stronger on different cells. Put $T_i=1-Z_i$ so that
$j_N-j_i\ge T_i j_N$. The exponential bound and $Z_N=1$ ensure
$0\le Z_i\le1$ and $T_i\ge0$.

\paragraph*{Nonlinear and area updates.}
For the nonlinear update, use a suffix lower bound for the kernel
prefactor and a cellwise lower bound for its exponential growth:
\[
 \mu_i=\min_{m\ge i}\left[\frac{1}{2R_m\left(1-v_m\right)}\right]_-,
 \qquad
 G_i=P_{12}\left(\left[\frac{a_i}{1-v_i}\right]_-\right).
\]
Compute
\begin{equation}\label{eq:kernel-nonlinear-update}
 D_{N-1}=0,\qquad
 D_i=\left[\left(\mu_{i+1}G_i-\mu_i\right)T_{i+1}+G_iD_{i+1}\right]_- .
\end{equation}

The suffix minimum makes \(\mu_i\) nondecreasing. Since \(G_i\ge1\),
the difference \(\mu_{i+1}G_i-\mu_i\) is nonnegative.
Here \(D_i\) records
weighted kernel jumps in \eqref{eq:kernel-nonlinear-update},
rather than the excess area \(D\).
Replace \(e_i\)
by the larger of its old value and
\[
 \left[J_*\left(\mu_{i+1}T_{i+1}+D_{i+1}\right)\right]_-
 ,\qquad i<N-1.
\]

In the integral from \(x_{i+1}\) in \eqref{eq:reference-gap-integral},
the kernel on cell \(m\) is at least \(c_m=\mu_m\prod_{i<l<m}G_l\).
These weights are nondecreasing since \(\mu_m\) is nondecreasing and
\(G_l\ge1\). Writing \(j_m=j(x_m)\), summation by parts gives
\[
 \sum_{m=i+1}^{N-1} c_m(j_{m+1}-j_m)
 =c_{i+1}(j_N-j_{i+1})
   +\sum_{m=i+2}^{N-1}(c_m-c_{m-1})(j_N-j_m).
\]
Substituting \(j_N-j_m\ge J_*T_m\) gives the lower bound in the
update for \(e_i\), with the weighted jumps accumulated by
\eqref{eq:kernel-nonlinear-update}. Every term on the right of \eqref{eq:reference-gap-flow} is
nonnegative, so $-\delta'\ge0$. Hence the lower bound at
$x_{i+1}$ also holds throughout cell $i$.
Update \(v_i\) by the larger of its old value and
\(\left[e_i/R_i\right]_-\), since \(R_i\) bounds \(Q/B\) from above.
Values \(v_i\ge1\) contradict \(Q_w>0\).
The improved bound $v_i\le B\delta/Q$ gives
\[
 0<Q_w=Q(1-B\delta/Q)\le Q_i(1-v_i)
                     \le [Q_i(1-v_i)]_+.
\]
Use this upper value for $Q_w$ in the denominator of
$p_{\mathrm{lev}}$. Integrating the resulting lower bound and
using the same product rule gives the update
\[
 H_i\gets\max\left\{H_i,\
  \left[\frac{2\Delta x_i}
   {\max\{x_{i+1}^2,[Q_i(1-v_i)]_+^2\}}\right]_-\right\}.
\]
Recompute $Z_i,T_i$ with these exponents.

For the area enclosure, discretize \eqref{eq:kernel-coefficient-flow}.
Put
\(f_i=\left[1/\left(1-v_i\right)\right]_-\) and \(A_i=m_i+\left[a_i\left(f_i-1\right)\right]_-\).
With \(\ell_0=0\), write \(\theta=(x-x_i)/\Delta\) on a
cell. The numbers \(m_i\) and \(A_i\) give uniform coefficient
bounds \(m_i/\Delta\) and \(A_i/\Delta\). After rescaling the cell
to $0\le\theta\le1$, the scalar comparison uses
the comparison equation
\[
 \frac{\mathrm d\ell}{\mathrm d\theta}=m_i+A_i\ell,
 \qquad
 \ell(1)=e^{A_i}\ell(0)+m_i\frac{e^{A_i}-1}{A_i}.
\]

At $A_i=0$, the quotient has value $1$. The positive series
\(e^{A_i}=\sum_{n\ge0}A_i^n/n!\) and
\((e^{A_i}-1)/A_i=\sum_{n\ge0}A_i^n/(n+1)!\), truncated below,
therefore give
\begin{equation}\label{eq:kernel-area-update}
 \ell_{i+1}=\left[P_8\left(A_i\right)\ell_i\right]_-
 +\left[m_i\sum_{n=0}^8 A_i^n/\left(n+1\right)!\right]_- .
\end{equation}
Take \(\Lambda_i=\min_{m\ge i}\left[\ell_m f_m\right]_-\).
The values from \eqref{eq:kernel-area-update} give nondecreasing
lower bounds for \(\ell/\left(1-v\right)\)
on the cells. Since $\Lambda_0=0$, summation by parts gives
\[
 \begin{aligned}
 \int_0^1\frac{\ell}{1-v}j'\dd x
 &\ge\sum_{i=0}^{N-1}\Lambda_i(j_{i+1}-j_i)\\
 &=\sum_{i=1}^{N-1}(\Lambda_i-\Lambda_{i-1})(j_N-j_i)\\
 &\ge j_N\sum_{i=1}^{N-1}(\Lambda_i-\Lambda_{i-1})T_i .
 \end{aligned}
\]
With the jumps and products rounded down, the last sum defines
$L$. This yields \eqref{eq:kernel-terminal} and
\eqref{eq:kernel-terminal-area}.

\paragraph*{Phase updates.}
Here an accepted group coefficient means \(j\le\alpha E\)
throughout that group. The phase variable
$q_0=\|v_0\|_2/(z\sqrt E)$ ranges over $[0,1]$ when $E>0$.
Accept $\alpha$ only after every subinterval of $[0,1]$ passes.
A phase update starts at \(i=\left\lceil4N/5\right\rceil\), then takes
consecutive groups of the width specified for the band in
Section~\ref{sec:contact-comparisons}, truncating the last group.
Round the two group parameters upward to multiples of \(10^{-4}\)
unless the band specifies a different grid. For one group take
separate upper bounds
\[
\begin{gathered}
 z^+=\max_i\left[Q_i\left(1-v_i\right)/x_i\right]_+,\qquad
 B^+=\max_i\left[B_i^+/x_i\right]_+,\\
 j^+=\max_i\left[\left(b_+^2-c_-\right)Z_{i+1}/\left(1+L\right)\right]_+ .
\end{gathered}
\]
Round \(z^+\) and \(T^+=\left[B^+\sqrt{j^+}\right]_+\) upward to the phase
grid, with the square root rounded up. Here \(c_-\) is a known
lower bound on \(c\). The group quantity \(B^+\) bounds \(B/x\),
and the resulting \(T^+\) bounds \((B/x)\sqrt j\).
A negative \(b_+^2-c_-\) excludes the
whole box before phase updates. When \(\left[\left(z^+\right)^2\right]_+<1\), test
$\alpha=m_\alpha/1000$ by bisection of the integers $300$ to $1000$.
The bound $j\le E$ for $z\le1$ guarantees acceptance of
$m_\alpha=1000$. Retain the last certified coefficient if a test
for a smaller one fails.
Suppose $j>\alpha E$. Since $t_0=(B/x)\sqrt E$, we get
\[
 t_0=\frac{B}{x}\sqrt E<\frac{B}{x}\sqrt{j/\alpha}
     \le T^+\sqrt{1/\alpha}\le t^+,
 \qquad
 t^+=\left[T^+\sqrt{[1/\alpha]_+}\right]_+,
\]
with the square root rounded up. The cases $E=0$ and $j=0$ already
satisfy $j\le\alpha E$.
In a phase interval \(q_0\in\left[l,u\right]\), bound
\(Z\) by \(Z_+=1-\left[\left(1-\left[\left(z^+\right)^2\right]_+\right)\left[l^2\right]_-\right]_-\).
If \(Z_+\le\alpha\), accept the phase interval. Otherwise set
\(\epsilon^+=\left[t^+u\right]_+\), \(P=\left[\epsilon^+\Gamma\left(\epsilon^+\right)\right]_+\)
and \(D=\left[u\sqrt{1-\left[l^2\right]_-}\right]_+\), with the root rounded up.
Check the basic bound \(\left[Z_+/3\right]_++\left[\left[4z^+D\right]_+/3\right]_+
+\left[Z_+P\right]_+\le\alpha\). Otherwise try \eqref{eq:phase-opt}
with \(\epsilon^+>0\) and with the following upper coefficients:
\[
 A^+=\left[1/3\right]_++P,\quad B_1^+=\left[4D/3\right]_+,\quad
 C^+=\left[P/\left[\left(t^+\right)^2\right]_-\right]_+,\quad D_1^+=\left[A^+\left[u^2\right]_+\right]_+ .
\]
If the denominator for $C^+$ vanishes, omit the inverse-bound test using $C^+$.
Set
\[
 Y=\min\left\{z^+,\left[
 \frac{\max\left\{0,\left[2C^+z^+\right]_+-B_1^+\right\}}{2\left(C^++D_1^+\right)}
 \right]_-\right\}.
\]
The test is
\[
 \relax\left[A^+\left(1-\left[l^2\right]_-\right)\right]_+ + \left[D_1^+\left[Y^2\right]_+\right]_+
       + \left[B_1^+Y\right]_+ + \left[C^+\left[\left(z^+-Y\right)^2\right]_+\right]_+ \le \alpha .
\]
By the monotonicity proved for \eqref{eq:phase-opt}, the minimum
at the actual $(z,t_0)$ is at most the minimum at $(z^+,t^+)$.
At the latter parameters, $q_0\in[l,u]$ gives
$t^+q_0\le\epsilon^+$, $q_0^2\le u^2$, and
$q_0\sqrt{1-q_0^2}\le u\sqrt{1-l^2}$.
The interpolation and extension in Section~\ref{sec:gradient-phase}
make $\epsilon\Gamma(\epsilon)$ nondecreasing, so
$t^+q_0\Gamma(t^+q_0)\le P$.
The displayed coefficients
majorize the corresponding positive terms of the objective at
$(z^+,t^+)$. Evaluating at the displayed $Y\in[0,z^+]$ therefore
gives an upper bound for the minimum, sufficient to contradict
$j>\alpha E$ when the test passes. Use the interpolation from
Table~\ref{tab:phase-gamma} to evaluate $\Gamma$. Compute the
linear increment with exact rational node values and round the result
upward.
Unless a row says otherwise, start phase bisection at
\(\left[0,1\right]\), stopping without acceptance if neither
upper-bound test passes at width \(2^{-11}\).

For an accepted \(\alpha>0\), use \(E=xj'/2\) to write
$j'\ge 2j/(\alpha x)$ throughout the accepted cell.
The same product-rule argument, now with coefficient
$2/(\alpha x)$, gives
\[
 j_i\le j_{i+1}\exp\left(-\int_{x_i}^{x_{i+1}}
                           \frac{2}{\alpha x}\dd x\right),
 \qquad
 \int_{x_i}^{x_{i+1}}\frac{2}{\alpha x}\dd x
 \ge\frac{2\Delta}{\alpha x_{i+1}}.
\]
Consequently use
$H_i\gets\max\{H_i,[2\Delta/(\alpha x_{i+1})]_-\}$.
In each combined phase and nonlinear round, recompute \(Z,T\)
after the phase update, and again after the nonlinear update
before computing \(L\) and testing for contradiction.

\paragraph{Contact lower bound on a hole cell.}
On a cell $h\in[h_-,h_+]$ choose the function prescribed for that
band in Section~\ref{sec:contact-comparisons}. The expressions used
there are all of the form
\[
 c_0(h)=h+\kappa\sqrt h+\tau,\qquad \kappa,\tau\ge0 .
\]
For the basic bound, let $K_{\mathrm{cell}}^+$ be the upper bound
on $k^2$ in \eqref{eq:contact-y-upper}. Use
$\kappa=[2\beta_-/K_{\mathrm{cell}}^+]_-$ and $\tau=0$.
By \eqref{eq:obstacle-contact},
\[
 c\ge h+2\beta\sqrt h/k^2\ge h+\kappa\sqrt h.
\]
If the band uses a positive left endpoint $h_-$ and
$T_-\le T_{\mathrm{in}}(\sqrt{h_-})/\pi$, the monotone ratio of
inward layer area to initial hole radius from
Section~\ref{sec:band-38-medium} gives
\[
 \frac{T_{\mathrm{in}}(\sqrt h)}{\pi}
 \ge \frac{T_{\mathrm{in}}(\sqrt{h_-})}{\pi}\sqrt{\frac{h}{h_-}}
 \ge T_-\sqrt{\frac{h}{h_-}}.
\]
The corresponding coefficients are $\kappa=T_-/\sqrt{h_-}$ and
$\tau=0$. Where a row uses the constant inward layer bound $T_-$,
monotonicity of $T_{\mathrm{in}}$ gives
$T_{\mathrm{in}}(\sqrt h)/\pi\ge T_-$, so that $\kappa=0$ and
$\tau=T_-$. In all three cases $0\le c_0(h)\le c$. When $h=0$ and the
ground state construction has $c=0$, the basic bound gives $c_0(0)=0$.
On $h>0$, the second derivative
$c_0''(h)=-\kappa/(4h^{3/2})\le0$ proves concavity, which extends
to $h=0$ by continuity.

\paragraph{Terminal area and rejection.}
Hold the bounds $L,C_b,b_+^2$ fixed over the terminal box.
For fixed $\beta$, write
\[
 \mathcal A_{\beta}(W)=W^2-\frac{b_\beta^2(W)}{1+L},
 \qquad
 g_+=\max\left\{0,\,2W_+-\frac{C_b}{1+L}\right\}.
\]
Here $b_\beta(W)$ is the inner radius of the reference annulus at
Robin parameter $\beta$ and outer radius $W$. The derivative bound
$C_b\le\mathrm d b_\beta^2/\mathrm d W$ gives
$\mathrm d\mathcal A_\beta/\mathrm d W\le g_+$ on the box.
Since $b_\beta^2(W_+)\le b_+^2$,
\[
 \begin{aligned}
 \mathcal A_\beta(W)
 &=\mathcal A_\beta(W_+)
     -\int_W^{W_+}\frac{\mathrm d\mathcal A_\beta}{\mathrm d S}(S)\dd S\\
 &\ge W_+^2-\frac{b_+^2}{1+L}-g_+(W_+-W_-).
 \end{aligned}
\]
We also have $\mathcal A_\beta(W)\ge W_-^2-b_+^2/(1+L)$ from
the interval endpoints. Add $c_0(h)/(1+L)$ to the larger lower
bound and apply \eqref{eq:kernel-terminal-area}:
\begin{equation}\label{eq:kernel-terminal-area-lower}
 \begin{aligned}
 a(1)\ge A_-(h)&=V_0-\frac{b_+^2-c_0(h)}{1+L},\\
 V_0&=\max\{W_-^2,\ W_+^2-g_+(W_+-W_-)\}.
 \end{aligned}
\end{equation}
The $h$-dependent term has the positive coefficient $1/(1+L)$,
so $A_-$ is concave on the hole cell.

\begin{proof}[Proof of Proposition~\ref{prop:gradient-box-rejection}]
Write $t=1+h$. The terminal constraints \eqref{eq:gradient-base-perimeter}
and $a(1)\le t$ give
\[
 A_-(h)\le a(1)\le t,\qquad
 \sqrt{(1+d_0)t}\le s
     \le W_++c_R^+(t-A_-(h)).
\]
The last step uses $0\le t-a(1)\le t-A_-(h)$
and $(1+\eta)/2\le c_R^+$. The two inequalities say
that both margins in \eqref{eq:kernel-rejection-margins} are
nonpositive for a candidate. Both margins are concave in $h$
when $A_-$ is concave. The chord between the two endpoint
values of a margin is a lower bound for that margin, so strict
positivity at both endpoints suffices.
\end{proof}

For cells using a constant area lower bound, take
$A_{\min}=\min\{A_-(h_-),A_-(h_+)\}$, which bounds $a(1)$ from
below by concavity. With $M,s_-$ and $c_R^+$ as in the derivation
of \eqref{eq:kernel-deficit-lower}, the common area upper bound is
\[
 a(1)\le M-\frac{\max\{0,s_--W_+\}}{c_R^+}.
\]
This single inequality excludes the box if $A_{\min}>M$ or if
$s_->W_++c_R^+(M-A_{\min})$.

For small outer perimeter deficit, the next section compares trial
energies directly. Section~\ref{sec:contact-comparisons} applies
Proposition~\ref{prop:gradient-box-rejection} and the uniform tests
on the remaining parameter bands.

\section{Trial functions near circular geometry}
\label{sec:critical-band}

For small outer perimeter deficit, radial layers give trial
functions at the disk spectral target
$-k^2=\lam(D,\beta)$ from \eqref{eq:disk-robin-parameter}.
With $R_O,s,d$ as in \eqref{eq:geometry-deficit}, the normalized
filled domain $O/R_O$ has area $\pi$ and perimeter
$2\pi\sqrt{1+d}$.

Section~\ref{sec:critical-near} constructs the inner and outer
trial profiles and reduces the small-deficit comparison to explicit
energy inequalities. Section~\ref{sec:near-checks} certifies the
Fourier bounds and the radial energy tests. Section~\ref{sec:terminal-screen}
bounds the admissible hole area and closes the comparison, including
its equality cases. The same layer bounds supply the data for the
contact estimates. Section~\ref{sec:micro-shell} extends the trial
method to very small holes at larger perimeter deficit.

\subsection{A uniform small-deficit comparison}
\label{sec:critical-near}

The circular layers separate the energy contribution of the outer
boundary from that of the holes. They give the following comparison
for small outer-boundary deficit. The finite estimates used in the
proof are established in Section~\ref{sec:near-checks}.
\begin{proposition}\label{prop:small-deficit}
Let \(\Omega\) be a bounded planar \(C^2\) domain of area
\(\pi\), with finitely many holes. If
\(1.66\le \beta\le\beta_c\) and \(0\le d\le0.025\), then
\[
 \lam\left(\Omega,\beta\right)\le\lam\left(D,\beta\right).
\]
Equality holds only for the disk, or for the critical concentric
annulus when \(\beta=\beta_c\), up to translation.
\end{proposition}

\begin{proof}[Energy reduction]
It suffices to consider candidates, for which \(\lam(\Omega,\beta)\ge-{k^2}\).
The Rayleigh formula \eqref{eq:rayleigh} then gives
\begin{equation}\label{eq:shifted-trial-form}
 Q_\Omega(V)=\int_\Omega (|\nabla V|^2+{k^2}V^2)\dd X
              -\beta\int_{\partial\Omega}V^2\dd s\ge0
 \quad\text{for every }V\in H^1(\Omega).
\end{equation}
We derive sufficient conditions for a negative shifted energy.
The verification and the equality argument are completed in
Sections~\ref{sec:near-checks} and \ref{sec:terminal-screen}.

\paragraph{Radial layers and their areas.}
A layer starts at one Robin circle and ends where the radial
derivative first vanishes. At that Neumann circle, the normalized
profile has value $1$. The layer may then be joined to the constant
$1$ with matching value and first derivative. That matching is
what allows the two profiles below to be combined on a domain
whose boundaries are not circles.

Fix $\beta$, and allow the spectral parameter $k$ to vary from
$\beta_D^{-1}(\beta)$ upward. Consider first the outer radius
$S\ge1$. A positive multiple of
\[
 I_0(kr)+\frac{kI_1(kS)-\beta I_0(kS)}{kK_1(kS)+\beta K_0(kS)}K_0(kr)
\]
has outer derivative $\beta$ times its value at $S$.
The coefficient of $K_0$ is nonnegative because
$I_1/I_0$ increases in its argument and
$kI_1(k)/I_0(k)=\beta_D(k)\ge\beta$.
If the coefficient is positive, the derivative is negative
near $0$ and positive at $S$. In fact $K_1(kr)\sim1/(kr)$
near $0$, and the derivative of $K_0(kr)$ is $-kK_1(kr)$.
Since $(ru')'=k^2ru>0$, there is a unique Neumann radius
$\sigma\in(0,S)$. If the coefficient is zero, the profile
is a multiple of $I_0(kr)$ and we take $\sigma=0$.
Write $u_{\mathrm{out}}$ for this profile on $[\sigma,S]$,
normalized by $u_{\mathrm{out}}(\sigma)=1$.

For the inner radius $a>0$, first solve
$(ru')'=k^2ru$ with $u(a)=1$ and $u'(a)=-\beta$.
While $u>0$, its logarithmic slope $p=u'/u$ satisfies
\[
 p'=k^2-p^2-p/r .
\]
On $-\beta\le p\le0$ the derivative is at least
$k^2-\beta^2>0$. Starting from $-\beta$, the slope
increases until it reaches $0$ at a radius $\rho>a$.
To see that the profile stays positive up to that point, integrate
$p\ge-\beta$ to obtain $u(r)\ge e^{-\beta(r-a)}$.
Also $p(r)\ge-\beta+(k^2-\beta^2)(r-a)$ until the first zero
of $p$, so $\rho-a\le\beta/(k^2-\beta^2)$.
Normalize this profile at $\rho$ and call it $u_{\mathrm{in}}$
on $[a,\rho]$. Both profiles are at least $1$ on their layers.
The layer areas are
\[
 T_{\mathrm{out}}(S)=\pi(S^2-\sigma^2),\qquad
 T_{\mathrm{in}}(a)=\pi(\rho^2-a^2),\qquad T_{\mathrm{in}}(0)=0.
\]
The areas and end radii also depend on $\beta$ and $k$.
The argument displayed in $T_{\mathrm{out}}$ or
$T_{\mathrm{in}}$ is the fixed Robin radius.

The two radial intervals are shown in Figure~\ref{fig:layers}.

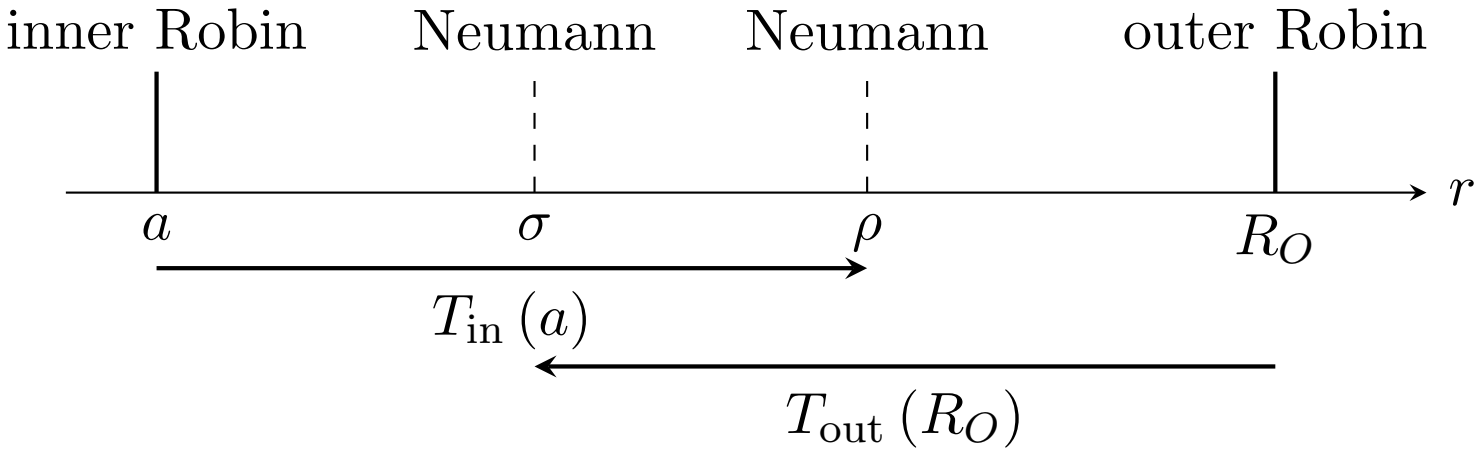
\begin{figure}[htbp]
\centering
\begin{tikzpicture}[>=stealth,font=\small]
\draw[->] (0,0)--(9,0) node[right] {$r$};
\draw[thick] (0.6,0)--(0.6,0.8) node[above] {inner Robin};
\draw[dashed] (3.1,0)--(3.1,0.8) node[above] {Neumann};
\draw[dashed] (5.3,0)--(5.3,0.8) node[above] {Neumann};
\draw[thick] (8,0)--(8,0.8) node[above] {outer Robin};
\draw[->,thick] (0.6,-0.5)--(5.3,-0.5) node[midway,below] {$T_{\mathrm{in}}\left(a\right)$};
\draw[->,thick] (8,-1.15)--(3.1,-1.15) node[midway,below] {$T_{\mathrm{out}}\left(R_O\right)$};
\node[below] at (0.6,0) {$a$}; \node[below] at (3.1,0) {$\sigma$};
\node[below] at (5.3,0) {$\rho$}; \node[below] at (8,0) {$R_O$};
\end{tikzpicture}
\caption{The two radial layer trials and their depth directions.
The inner layer occupies \(a<r<\rho\), with area
\(\pi(\rho^2-a^2)\). The outer layer occupies \(\sigma<r<R_O\),
with area \(\pi(R_O^2-\sigma^2)\). The comparison at the disk
spectral target requires \(\rho\ge\sigma\), so the layer intervals
cover the material annulus. For an annular eigenfunction,
\(\rho=\sigma\).}
\label{fig:layers}
\end{figure}

To vary $k$, keep $\beta$ and the Robin radius fixed.
At a positive Neumann radius $r_0$, the derivative of $u'$ with
respect to $r$ is $u''(r_0)=k^2u(r_0)>0$. Thus the
Neumann endpoint depends differentiably on $k$ by the
implicit function theorem, applied to the solution initially
normalized at the fixed Robin endpoint. Rescale by its value
at the moving Neumann endpoint so that $u(r_0)=1$ as above,
and write $\dot u=\partial_k u$ at fixed $r$.

For the next calculation, $u$ denotes $u_{\mathrm{out}}$ on
$[r_-,r_+]=[\sigma,S]$ or $u_{\mathrm{in}}$ on
$[r_-,r_+]=[a,\rho]$. Let $r_{\mathrm R}$ be the fixed Robin
radius $S$ or $a$, respectively. On expanding the derivative,
\[
 (ruu')'=r(u')^2+u(ru')'=r(u'^2+k^2u^2).
\]
At the Neumann endpoint $ruu'$ vanishes. At the Robin endpoint,
the value is $\beta S u(S)^2$ for the outer layer and
$-\beta a u(a)^2$ for the inner layer. The boundary value in
the inner case is subtracted because $a$ is the lower limit.
Thus either layer satisfies
\[
 2\pi\int_{r_-}^{r_+}r(u'^2+k^2u^2)\dd r
 =2\pi[ruu']_{r_-}^{r_+}=2\pi\beta r_{\mathrm R}u(r_{\mathrm R})^2.
\]
In the differentiated identity the profile variation is
\[
 \begin{aligned}
 4\pi\int_{r_-}^{r_+}r(u'\dot u'+k^2u\dot u)\dd r
 &=4\pi[ru'\dot u]_{r_-}^{r_+}\\
 &=4\pi\beta r_{\mathrm R}u(r_{\mathrm R})\dot u(r_{\mathrm R}).
 \end{aligned}
\]
The first equality integrates $ru'\dot u'$ by parts and uses
$(ru')'=k^2ru$. The second uses the signed Robin condition and
$u'=0$ at the Neumann endpoint. Hence this term cancels the
derivative of the right-hand side at fixed $\beta,r_{\mathrm R}$.
For clarity, differentiating the integral also gives the two
endpoint terms
\[
 2\pi\bigl[r(u'^2+k^2u^2)\bigr]_{r=r_+}\partial_k r_+
 -2\pi\bigl[r(u'^2+k^2u^2)\bigr]_{r=r_-}\partial_k r_-.
\]
Only the Neumann endpoint moves. There $u=1$ and $u'=0$.
For the outer layer the endpoint term is therefore
$-2\pi\sigma k^2\partial_k\sigma=k^2\partial_k T_{\mathrm{out}}(S)$.
For the inner layer it is
$2\pi\rho k^2\partial_k\rho=k^2\partial_k T_{\mathrm{in}}(a)$.
The remaining integral is the derivative of $k^2$ in
the bulk term, namely $4\pi k\int_{r_-}^{r_+}ru^2\dd r$.
After cancellation of the terms containing $\dot u$ the sum
of the endpoint term and this integral is zero. Divide by $k>0$
to obtain
\[
 \begin{aligned}
 k\,\partial_k T_{\mathrm{out}}(S)
   &=-4\pi\int_\sigma^S u_{\mathrm{out}}(r)^2r\dd r<0,\\
 k\,\partial_k T_{\mathrm{in}}(a)
   &=-4\pi\int_a^\rho u_{\mathrm{in}}(r)^2r\dd r<0,\qquad a>0 .
 \end{aligned}
\]
At the disk endpoint, the outer Neumann radius tends to $0$:
for every fixed $r>0$ the derivative of the outer Bessel profile
tends to the positive derivative of $I_0(kr)$ as the coefficient
of $K_0(kr)$ tends to zero. Thus the outer area approaches
$\pi S^2$ at that endpoint.

For \(h>0\), consider the concentric annulus with radii \(\sqrt h,R_O\), and write the annular first eigenvalue as \(-k_A^2\), with \(k_A>0\). At $k_A$, let $r_0$ be the radius where the annular ground
state has zero derivative. The positive radial ground state has
negative derivative at $\sqrt h$ and positive derivative at $R_O$.
The equation $(ru')'=k_A^2ru>0$ makes $r_0$ unique.
At this spectral value the two Neumann radii are both $r_0$,
so the areas add to
$\pi[(R_O^2-r_0^2)+(r_0^2-h)]=\pi$.
Now take $k=\beta_D^{-1}(\beta)$. The inequality
$\lambda_1(A_{\sqrt h},\beta)\le\lambda_1(D,\beta)$ in
Theorem~\ref{thm:annulus} says $-k_A^2\le-k^2$, hence $k_A\ge k$.
With the Robin parameter and boundary radii fixed, decreasing
the spectral value from $k_A$ to $k$ increases the layer areas.
The sum at $k$ is therefore at least $\pi$. If
\(h=0\), the model is the unit disk with \(\rho=\sigma=0\). Thus
\begin{equation}\label{eq:terminal-layer-area}
 T_{\mathrm{out}}\left(R_O\right)+T_{\mathrm{in}}\left(\sqrt h\right)
   =\pi\left(1+\rho^2-\sigma^2\right)\ge\pi .
\end{equation}
In this comparison the Robin radii are \(S=R_O\) and \(a=\sqrt h\).
An annulus gives equality in \eqref{eq:terminal-layer-area}
only at the critical parameter and critical radius.

For each hole set $a_i=\Per(K_i)/(2\pi)$ and, when there are
holes, put $a_\Sigma=(\sum_i a_i^2)^{1/2}$. The proof of
\eqref{eq:contact-inner-superadd} shows that
$T_{\mathrm{in}}(a)/a^2$ decreases strictly and $T_{\mathrm{in}}(a)$
increases strictly for $a>0$. Thus
\[
 T_{\mathrm{in}}(a_i)\ge
 \frac{a_i^2}{a_\Sigma^2}T_{\mathrm{in}}(a_\Sigma),\qquad
 a_\Sigma^2=\sum_i a_i^2\ge\sum_i |K_i|/\pi=h,
\]
where the last inequality is isoperimetry on each $K_i$.
Summing the first inequality and using the second gives
\begin{equation}\label{eq:terminal-inner-superadd}
 \sum_i T_{\mathrm{in}}(a_i)\ge T_{\mathrm{in}}(a_\Sigma)
                            \ge T_{\mathrm{in}}(\sqrt h).
\end{equation}
For at least two holes each $a_i<a_\Sigma$, so the first
comparison is strict. For one hole, equality in the second
comparison requires $a_i^2=|K_i|/\pi$, hence a circular hole.
When there are no holes, all layer terms in
\eqref{eq:terminal-inner-superadd} are zero.

\paragraph{Boundary radii from constant speed.}
Take the arclength centroid of $\partial O$ as origin and
parametrize $\partial(O/R_O)$ counterclockwise at constant
speed $\ell=\sqrt{1+d}$ on $[0,2\pi]$. For a periodic function $F$
write
\[
 \langle F\rangle=\frac{1}{2\pi}\int_0^{2\pi}F(t)\dd t,\qquad
 F_n=\langle Fe^{-int}\rangle.
\]
Let $\gamma(t)$ denote the position on this normalized boundary
and identify the plane with $\mathbb C$. The parameter $t$ is
arclength divided by $\ell$, so the length element is $\ell\dd t$.
With the arclength centroid at the origin one has
\[
 \frac{\int_{\partial(O/R_O)} Z\dd s}{\Per(O/R_O)}
 =\frac{1}{2\pi\ell}\int_0^{2\pi}\gamma(t)\ell\dd t
 =\langle\gamma\rangle=0 .
\]
Thus the zeroth Fourier coefficient of $\gamma$ vanishes.
Choose the phase so that $\gamma_1=R_\gamma\ge0$ and set
$w=\gamma-R_\gamma e^{it}$. For any integer $n$,
\[
 w_n=\gamma_n-R_\gamma\langle e^{i(1-n)t}\rangle
 =\begin{cases}
   0,& n=0,1,\\
   \gamma_n,& n\ne0,1.
  \end{cases}
\]
Parseval for $\gamma'$ and the signed-area formula give
\begin{equation}\label{eq:fourier-geometry}
 1+d=\sum_n n^2|\gamma_n|^2,\qquad
 1=\operatorname{Im}\langle\overline\gamma\gamma'\rangle
   =\sum_n n|\gamma_n|^2.
\end{equation}
The derivative has Fourier coefficient $in\gamma_n$, so
$\langle|\gamma'|^2\rangle=\sum_n n^2|\gamma_n|^2$ by Parseval.
It also equals $\ell^2=1+d$ by constant speed. To compute the
area, write $\gamma=\gamma_{\mathrm{re}}+i\gamma_{\mathrm{im}}$.
The signed area integral is
\[
 \begin{aligned}
 |O/R_O|
 &=\frac12\int_0^{2\pi}
     \bigl(\gamma_{\mathrm{re}}\gamma_{\mathrm{im}}'
           -\gamma_{\mathrm{im}}\gamma_{\mathrm{re}}'\bigr)\dd t\\
 &=\pi\,\operatorname{Im}\langle\overline\gamma\gamma'\rangle
  =\pi\sum_n n|\gamma_n|^2 .
 \end{aligned}
\]
The orientation is counterclockwise. Replacing the area by
$\pi$ gives the second equality in \eqref{eq:fourier-geometry}.

Subtract the area sum from the speed sum and put $x_n=n(n-1)$.
Then $d=\sum_{n\ne0,1}x_n|\gamma_n|^2$. If $d=0$, these
coefficients vanish since $x_n>0$ for $n\ne0,1$, and the
area identity gives $R_\gamma=1$. Suppose $d>0$ and set
$z_n=x_n|\gamma_n|^2/d$ for $n\ne0,1$. These numbers
are nonnegative and sum to $1$. The area identity gives
\[
 R_\gamma^2=1-\sum_{n\ne0,1}n|\gamma_n|^2
           =1-d\sum_{n\ne0,1}\frac{z_n}{n-1}.
\]
Since $|n-1|\ge1$, we have $|1-R_\gamma^2|\le d$ and
$R_\gamma\ge\sqrt{1-d}$.

Take $d_*=0.025$, $u=0.11$, and $L=d_* /(2u)$.
The weights $L_\pm(n)=L\pm d/(2(n-1))$ satisfy
$L_\pm(n)\ge L-d_*/2>0$. Applying Young's inequality to
$|\gamma_n|=\sqrt{z_n d/x_n}$ gives
\[
 |\gamma_n|\le L_\pm(n)z_n+\frac{d}{4L_\pm(n)x_n},
 \qquad
 \sum_{n\ne0,1} L_\pm(n)z_n=L\pm\frac{1-R_\gamma^2}{2}.
\]
With $e_\gamma=(1-R_\gamma)^2/2$, expansion of the square
gives $R_\gamma=1-(1-R_\gamma^2)/2-e_\gamma$. Also
\[
 0\le e_\gamma\le\frac{d_*^2}{2(1+\sqrt{1-d_*})^2}.
\]
Use the plus weights for $R_\gamma+\|w\|_\infty$ and the
minus weights for $R_\gamma-\|w\|_\infty$. In the first
case $\|w\|_\infty\le\sum_{n\ne0,1}|\gamma_n|$ adds
$L+(1-R_\gamma^2)/2$ to the estimate for $R_\gamma$.
In the second case it subtracts $L-(1-R_\gamma^2)/2$.
In detail, putting $\Delta_\gamma=1-R_\gamma^2$ and
$A_\pm=\sum_{n\ne0,1}d/(4L_\pm(n)x_n)$ gives
\[
\begin{aligned}
 R_\gamma+\|w\|_\infty
 &\le1-\Delta_\gamma/2-e_\gamma+L+\Delta_\gamma/2+A_+
       \le1+L+A_+,\\
 R_\gamma-\|w\|_\infty
 &\ge1-\Delta_\gamma/2-e_\gamma-L+\Delta_\gamma/2-A_-
       =1-L-e_\gamma-A_- .
\end{aligned}
\]
The two choices of weights cancel the first-mode correction in
both estimates. This improves the radius bounds compared with
estimating the first mode and the remaining modes separately.

The derivative of $d/L_\pm(n)$ with respect to $d$ is
$L/L_\pm(n)^2>0$, so its maximum on $[0,d_*]$ occurs
at $d_*$. There $d_*/(4L_\pm(n))=(u/2)/(1\pm u/(n-1))$.
Pair $n=j$ with $n=1-j$, for integers $j\ge2$. Both
have $x_n=j(j-1)$ and the two factors in the denominators
are $1\pm u/(j-1)$ and $1\mp u/j$. It follows that
\begin{equation}\label{eq:fourier-young-radius}
\begin{aligned}
 R_\gamma+\|w\|_\infty&\le1+L+(u/2)S_+(u),\\
 R_\gamma-\|w\|_\infty&\ge1-L-\frac{d_*^2}{2(1+\sqrt{1-d_*})^2}
                           -(u/2)S_-(u),\\
 S_\pm(u)&=\sum_{j=2}^{+\infty}
   \frac{(j-1)/(j-1\pm u)+j/(j\mp u)}{j(j-1)} .
\end{aligned}
\end{equation}

For $j\ge128$, one fraction in the numerator is at most $1$.
The other equals $1+u/(j-1-u)$ or $1+u/(j-u)$, so the
numerator is at most $2+u/(127-u)$. The tails after $127$ are
bounded by $(2+u/(127-u))/127$, since
\[
 \sum_{j=128}^{+\infty}\frac{1}{j(j-1)}
 =\lim_{M\to+\infty}\left(\frac{1}{127}-\frac{1}{M}\right)
 =\frac{1}{127}.
\]
The program \texttt{numeric\_materials/verify\_near\_radius.py}
evaluates the finite sums and the tail bound with exact rational
arithmetic, using $0.98742<\sqrt{1-d_*}$ in the lower bound.
It verifies
\[
 0.774<R_\gamma-\|w\|_\infty,\qquad
 R_\gamma+\|w\|_\infty<1.2224 .
\]
The homotopy $R_\gamma e^{it}+\theta w(t)$, $0\le\theta\le1$,
stays away from the origin by the lower bound. Its winding
number is $1$, so the origin lies in $O/R_O$. By the triangle
inequality all boundary radii belong to $[0.774,1.2224]$, and
the disk of radius $0.774$ lies in $O/R_O$.

\paragraph{The trial functions.}
Use $\widehat O=O/R_O$ for the normalized filled domain. Let
$f$ solve
\[
 f''+\frac1r f'=(kR_O)^2 f,\qquad
 f(1)=1,\qquad f'(1)=\beta_O,\qquad \beta_O=\beta R_O.
\]
Here $r=|Z|$ for $Z\in\widehat O$, while $|X|$ denotes the
physical radius. The solution $f$ is the outer-layer profile
rescaled to $\widehat O$. For instance, with $\kappa=kR_O$
the explicit profile is
\[
 f(r)=\bigl(\kappa K_1(\kappa)+\beta_O K_0(\kappa)\bigr)I_0(\kappa r)
      +\bigl(\kappa I_1(\kappa)-\beta_O I_0(\kappa)\bigr)K_0(\kappa r).
\]
In the value and derivative of this expression at $1$, use
the Bessel Wronskian
\[
 \kappa\bigl(I_0(\kappa)K_1(\kappa)+I_1(\kappa)K_0(\kappa)\bigr)=1 .
\]
The two evaluations give $1$ and $\beta_O$, respectively.
Put $m=f(\sigma/R_O)>0$. For the outer-boundary correction
we require the disk of radius $\sigma$ to lie inside $O$.
On the energy cells, Section~\ref{sec:near-checks} verifies
$\sigma/R_O<0.774$, so the Fourier radius estimate gives this
inclusion. Set
\[
 U_{\mathrm{out}}(X)=
 \begin{cases}
  1,& |X|\le\sigma,\\
  f(|X|/R_O)/m,& |X|>\sigma .
 \end{cases}
\]
For the $i$th hole use the inner radial profile defined
above with Robin radius $a_i=\Per(K_i)/(2\pi)$.
Write $\psi_i=u_{\mathrm{in}}$ for that profile on $[a_i,\rho_i]$.
Thus $(r\psi_i')'=k^2r\psi_i$, $\psi_i'(a_i)=-\beta\psi_i(a_i)$,
$\psi_i(\rho_i)=1$, and $\psi_i'(\rho_i)=0$.
For $X\in\overline\Omega$ let $d_i(X)=\operatorname{dist}(X,K_i)$.
Use the piecewise functions
\[
 U_i(X)=
 \begin{cases}
  \psi_i(a_i+d_i(X)),& 0\le d_i(X)<\rho_i-a_i,\\
  1,& d_i(X)\ge\rho_i-a_i,
 \end{cases}
 \qquad
 V=\max\{U_{\mathrm{out}},U_1,\ldots,U_n\}.
\]
Each profile is at least $1$ since it is normalized to $1$ at its
radial minimum. Matching the endpoint values makes each extended
profile locally Lipschitz. The distance functions are Lipschitz,
so the finite maximum belongs to $H^1(\Omega)$. With no holes the
maximum is just $U_{\mathrm{out}}$.

\paragraph{Shifted energy of the maximum.}
Write $e(U)=|\nabla U|^2+k^2(U^2-1)$. For the hole profile
let $L_i(t)=\mathcal H^1\{X\in\Omega:d_i(X)=t\}$.
The distance has gradient norm $1$ almost everywhere outside
$K_i$. Coarea and the outer parallel-length bound
$L_i(t)\le2\pi(a_i+t)$ \cite{Nagy1959} give
\[
\begin{aligned}
 \int_\Omega e(U_i)\dd X
 &=\int_0^{\rho_i-a_i}
    \bigl(\psi_i'(a_i+t)^2+k^2(\psi_i(a_i+t)^2-1)\bigr)L_i(t)\dd t\\
 &\le2\pi\int_{a_i}^{\rho_i}
            r\bigl(\psi_i'^2+k^2(\psi_i^2-1)\bigr)\dd r\\
 &=2\pi[r\psi_i\psi_i']_{a_i}^{\rho_i}
            -\pi k^2(\rho_i^2-a_i^2)\\
 &=\beta\int_{\partial K_i}U_i^2\dd s-k^2T_{\mathrm{in}}(a_i).
\end{aligned}
\]
The integrand used with the length bound is nonnegative.
In the last line $\psi_i'(\rho_i)=0$ and
$\psi_i'(a_i)=-\beta\psi_i(a_i)$, while $U_i=\psi_i(a_i)$
on the hole boundary and $\Per(K_i)=2\pi a_i$.

On $O\setminus B_\sigma$, where $B_\sigma$ is the open disk
centered at the arclength centroid, the outer trial satisfies
$\operatorname{div}(U_{\mathrm{out}}\nabla U_{\mathrm{out}})
=|\nabla U_{\mathrm{out}}|^2+k^2U_{\mathrm{out}}^2$.
The flux through $|X|=\sigma$ vanishes by the Neumann condition
(and by continuity when $\sigma=0$). As the excess is zero on
$B_\sigma$, we obtain
\[
 \int_O e(U_{\mathrm{out}})\dd X
  =\int_{\partial O}U_{\mathrm{out}}\partial_{\boldsymbol n}
                        U_{\mathrm{out}}\dd s
      -k^2\pi(R_O^2-\sigma^2).
\]
On $\partial\widehat O$ put $e_r=Z/|Z|$, the radial unit vector,
and $c_\nu=e_r\cdot\boldsymbol n$, where $\boldsymbol n$ is the
outward unit normal. Scaling by $R_O$ preserves this unit normal.
The physical normal derivative is $f'c_\nu/(R_Om)$ and the
physical arclength is $R_O$ times the normalized arclength.
Consequently
\[
 \int_\Omega e(U_{\mathrm{out}})\dd X
  -\beta\int_{\partial O}U_{\mathrm{out}}^2\dd s
 \le -k^2T_{\mathrm{out}}(R_O)+m^{-2}E_{\mathrm{out}},
 \qquad
 E_{\mathrm{out}}=\int_{\partial\widehat O}
             (ff'c_\nu-\beta_O f^2)\dd s.
\]
Here we used $\Omega\subset O$ and $e(U_{\mathrm{out}})\ge0$.

Almost everywhere $\nabla V$ is the gradient of a maximizing
profile at that point. Thus $e(V)\le e(U_{\mathrm{out}})+\sum_i e(U_i)$.
On each boundary component $V$ is at least the corresponding
profile, so its negative Robin contribution is at most the
contribution of that profile. Using $|\Omega|=\pi$ and then
\eqref{eq:terminal-inner-superadd} gives
\[
 \begin{aligned}
 Q_\Omega(V)
 &=k^2\pi+\int_\Omega e(V)\dd X-\beta\int_{\partial\Omega}V^2\dd s\\
 &\le k^2\bigl[\pi-T_{\mathrm{out}}(R_O)-\sum_i T_{\mathrm{in}}(a_i)\bigr]
       +m^{-2}E_{\mathrm{out}}\\
 &\le k^2\bigl[\pi-T_{\mathrm{out}}(R_O)-T_{\mathrm{in}}(\sqrt h)\bigr]
       +m^{-2}E_{\mathrm{out}}.
 \end{aligned}
\]
Since $R_O^2-h=1$, the bracket in the last line is
$\pi-\pi(R_O^2-\sigma^2)-\pi(\rho^2-h)
=-\pi(\rho^2-\sigma^2)$. Hence
\begin{equation}\label{eq:terminal-outer-energy}
 Q_\Omega(V)\le-\pi k^2(\rho^2-\sigma^2)
                   +f(\sigma/R_O)^{-2}E_{\mathrm{out}} .
\end{equation}

The layer-area comparison at the perimeter radius $s$ uses the same
inner profiles and the outer distance trial
\[
 V_{\mathrm{dist}}(X)=u\bigl(s-\min\{\operatorname{dist}(X,\partial O),
                                              s-\sigma_s\}\bigr),
\]
where $u$ is the outer radial profile on $[\sigma_s,s]$ with
$u(\sigma_s)=1$ and $u'(s)=\beta u(s)$. The inner parallel-length
bound from Section~\ref{sec:distance} gives length at most
$2\pi(s-t)$ at depth $t$. Coarea and
$(ruu')'=r(u'^2+k^2u^2)$ bound the outer shifted excess by
$-k^2T_{\mathrm{out}}(s)$. In this case the maximum of the outer
and inner profiles has shifted energy at most
$k^2[\pi-T_{\mathrm{out}}(s)-T_{\mathrm{in}}(\sqrt h)]$.
A strictly positive layer-area excess at $s$ therefore excludes a
candidate. We use this criterion for the hole-area screens and for
the distance cells recorded in Section~\ref{sec:near-checks}.

\paragraph{Bounding the outer-boundary correction.}
Set $\delta=r-1$, $Y=(kR_O)^2$, $g_O=Y-\beta_O^2-\beta_O$, and
\[
 N=\frac{2(ff'-\beta_Of^2-g_O\delta)}{\delta^2},\qquad
 g=A\delta+B\delta^2,\qquad C=3.897.
\]
Here $A>0,B$, $\omega\ge0$, and $\nu_{\mathrm{tr}}>0$ are the
coefficients chosen on the parameter cells in
Section~\ref{sec:near-checks}, and $g'$ is the derivative with
respect to $r$. The radial tests in that section establish
\begin{equation}\label{eq:terminal-outer-pointwise}
 ff'-\nu_{\mathrm{tr}}r-\omega(r-r^{-1})\ge(g')^2
\end{equation}
and
\begin{equation}\label{eq:terminal-outer-pointwise-second}
 N-(g_O-\nu_{\mathrm{tr}})+2\omega(1+r^{-1})\le C(A+B\delta)^2
\end{equation}
on the verified boundary radius interval.
Let $P(r)=f(r)f'(r)-\beta_O f(r)^2$. From $f(1)=1$,
$f'(1)=\beta_O$, and $f''(1)=Y-\beta_O$, one obtains
\[
 P(1)=0,\qquad
 P'(1)=f'(1)^2+f(1)f''(1)-2\beta_Of(1)f'(1)=g_O.
\]
Taylor's formula therefore gives
$N(r)=2[P(r)-P(1)-P'(1)(r-1)]/(r-1)^2\to P''(1)$.
For that limiting value, differentiate
$f''=Yf-f'/r$ to get $f'''(1)=Y\beta_O-Y+2\beta_O$.
The product rule gives
\[
\begin{aligned}
 N(1)&=3f'(1)f''(1)+f(1)f'''(1)
         -2\beta_O\bigl(f'(1)^2+f(1)f''(1)\bigr)\\
     &=2\beta_OY-Y+2\beta_O-\beta_O^2-2\beta_O^3 .
\end{aligned}
\]
Use $N(1)$ in the continuous expression at the center of
the radial interval.

Put $K(r)=\nu_{\mathrm{tr}}r+\omega(r-r^{-1})$. In normalized
coordinates $K e_r=(\nu_{\mathrm{tr}}+\omega)Z-\omega Z/r^2$.
The divergence of $Z/r^2$ vanishes for $r>0$, because
$\operatorname{div}(Z/r^2)=2/r^2-2|Z|^2/r^4=0$.
For a small $\varepsilon>0$ with $B_\varepsilon\subset\widehat O$,
the outward normal on the inner boundary of
$\widehat O\setminus B_\varepsilon$ is $-e_r$. The divergence theorem
therefore gives
\[
\begin{aligned}
 \int_{\partial\widehat O}Kc_\nu\dd s-2\pi\varepsilon K(\varepsilon)
  &=2(\nu_{\mathrm{tr}}+\omega)\pi(1-\varepsilon^2),\\
 2\pi\varepsilon K(\varepsilon)
  &=2\pi(\nu_{\mathrm{tr}}+\omega)\varepsilon^2-2\pi\omega,
\end{aligned}
\]
so the outer flux is $2\pi\nu_{\mathrm{tr}}$. Using
$ff'c_\nu=Kc_\nu+(ff'-K)-(ff'-K)(1-c_\nu)$ then gives
\[
 E_{\mathrm{out}}
 =2\pi\nu_{\mathrm{tr}}
  +\int_{\partial\widehat O}(ff'-K-\beta_Of^2)\dd s
  -\int_{\partial\widehat O}(ff'-K)(1-c_\nu)\dd s .
\]

On the normalized boundary, $\gamma'=\ell\tau$ with unit tangent
$\tau$, so $\dd s=\ell\dd t$ and
$r_t=\ell e_r\cdot\tau$. Since $(\tau,\boldsymbol n)$ is an
orthonormal basis and $-1\le c_\nu\le1$,
\[
 \frac{r_t^2}{\ell^2}=1-c_\nu^2=(1-c_\nu)(1+c_\nu)\le2(1-c_\nu).
\]
Figure~\ref{fig:outer-normal-defect} shows the projections
in the preceding identity.

\begin{figure}[!htbp]
\centering
\begin{tikzpicture}[>=stealth,font=\small,scale=0.91]
 \draw[thick] (0.5,-0.95) .. controls (1.45,-0.96) and (3.1,-0.09) ..
  (2.57,0.65) .. controls (2.16,1.22) and (1.22,1.4) .. (-0.29,1.29);
 \draw[thin,black!50] (0,0)--(2.57,0.65);
 \fill (0,0) circle (1.4pt) node[below] {$0$};
 \fill (2.57,0.65) circle (1.4pt) node[below right] {$\gamma(t)$};
 \draw[->,thick] (2.57,0.65)--(4.01,1.014) node[right] {$e_r$};
 \draw[->,thick] (2.57,0.65)--(3.55,1.35) node[above right] {$\boldsymbol n$};
 \draw[->,thick] (2.57,0.65)--(1.72,1.84) node[above] {$\tau$};
 \node at (0.43,0.82) {$\widehat O$};
\end{tikzpicture}
\caption{Radial, normal, and tangent directions at a point of the
normalized outer boundary. The radial speed is the projection
$\ell e_r\cdot\tau$. The squared tangential projection is
$1-(e_r\cdot\boldsymbol n)^2$, which explains why the
normal defect $1-c_\nu$ controls the change in boundary radius.}
\label{fig:outer-normal-defect}
\end{figure}
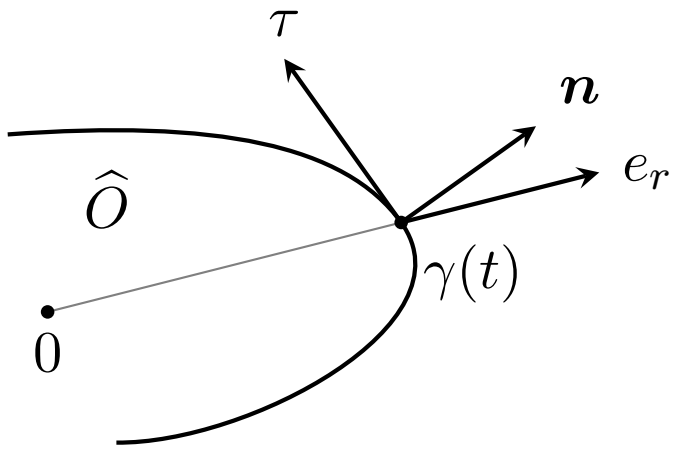

Now \eqref{eq:terminal-outer-pointwise} bounds $ff'-K$ from
below by $(g')^2$. Since the entire integral is subtracted,
and $g_t=g'r_t$, we obtain
\[
 -\int_{\partial\widehat O}(ff'-K)(1-c_\nu)\dd s
 \le-\frac{1}{2\ell}\int_0^{2\pi}g_t^2\dd t .
\]

For the other integral, write $q=g_O-\nu_{\mathrm{tr}}-2\omega$.
Since $r-r^{-1}=2\delta-\delta^2/r$ and
$\delta=(r^2-1-\delta^2)/2$, substitution gives
\[
\begin{aligned}
 ff'-K-\beta_O f^2
 &=g_O\delta+\tfrac12 N\delta^2-\nu_{\mathrm{tr}}(1+\delta)
                         -\omega(2\delta-\delta^2/r)\\
 &=-\nu_{\mathrm{tr}}+\tfrac q2(r^2-1)
    +\tfrac{\delta^2}{2}
       \bigl[N-(g_O-\nu_{\mathrm{tr}})+2\omega(1+r^{-1})\bigr] .
\end{aligned}
\]
By \eqref{eq:terminal-outer-pointwise-second} the last term is
at most $C\delta^2(A+B\delta)^2/2=Cg^2/2$.
The constant term integrates to $-2\pi\ell\nu_{\mathrm{tr}}$.
Using the normalized average defined above,
\[
 \frac q2\int_{\partial\widehat O}(r^2-1)\dd s
 =\frac{\ell q}{2}\int_0^{2\pi}(r^2-1)\dd t
 =\pi\ell q(\langle r^2\rangle-1).
\]
Adding the two estimates yields
\[
 E_{\mathrm{out}}
 \le-2\pi\nu_{\mathrm{tr}}(\ell-1)+\pi\ell q(\langle r^2\rangle-1)
     +\frac{1}{2\ell}\int_0^{2\pi}(C\ell^2g^2-g_t^2)\dd t .
\]

Put $\ell_*=\sqrt{1+d_*}$ and
$T=C\ell_*^2=3.897(1.025)=3.994425<4$. Parseval for the real
function $g$ gives
\[
 \frac1{2\ell}\int_0^{2\pi}(C\ell^2g^2-g_t^2)\dd t
 =\frac{\pi}{\ell}\sum_n(C\ell^2-n^2)|g_n|^2
 \le\frac{\pi}{\ell}\bigl[T|g_0|^2+2(T-1)|g_1|^2\bigr].
\]
In the inequality we discarded the nonpositive terms with
$|n|\ge2$, bounded $C\ell^2$ by $T$, and used
$|g_{-1}|=|g_1|$. For any real periodic function $H$, write
$\|H\|_*^2=T|H_0|^2+2(T-1)|H_1|^2$.
Section~\ref{sec:near-checks} proves the signed-moment bound
\eqref{eq:near-signed-moment} and the norm bound \eqref{eq:near-joint-norm}.
In the present range $d\le d_*$ they give
\[
 -d/2\le\langle r^2\rangle-1\le0.69d,\qquad
 \|g_*\|_*\le2.85d,\qquad g_*=1.831\delta+3.067\delta^2 .
\]
The norm bound also holds here with the smaller weight $T$,
since decreasing $T$ decreases both nonnegative coefficients.

The first coefficient of $w$ vanishes, so
$\langle e^{-it}w\rangle=0$. Hence
$\langle r\rangle=\langle|R_\gamma+e^{-it}w|\rangle\ge R_\gamma$,
and $\langle r^2\rangle=R_\gamma^2+\langle|w|^2\rangle$ by Parseval.
Combining the two relations and using $x_n\ge2$ for the
modes of $w$ gives
\[
 \begin{aligned}
 \langle\delta^2\rangle
 &=\langle r^2\rangle-2\langle r\rangle+1\\
 &\le(R_\gamma-1)^2+\langle|w|^2\rangle
 \le\frac{d^2}{(1+\sqrt{1-d})^2}+\frac d2
 \le0.525d.
 \end{aligned}
\]
For the last bound on $\langle\delta^2\rangle$, the denominator
$(1+\sqrt{1-d})^2$ is at least $1$, so the first term is at most
$d^2\le0.025d$. Also $(\delta^2)_0=\langle\delta^2\rangle$ and
$|(\delta^2)_1|\le\langle\delta^2\rangle$ by the integral
definition of the coefficient. Thus
\[
 \|\delta^2\|_*^2
 \le [T+2(T-1)]\langle\delta^2\rangle^2
 \le 10(0.525d)^2< 4d^2
 \qquad (d>0).
\]
The last numerical comparison is $10(0.525)^2=2.75625<4$.
The inequality $\|\delta^2\|_*\le 2d$ also holds for $d=0$,
when $r=1$.
Now write
\[
 g=\frac{A}{1.831}g_*+
           \left(B-\frac{3.067A}{1.831}\right)\delta^2,\qquad
 M=\frac{2.85A}{1.831}+2\left|B-\frac{3.067A}{1.831}\right|.
\]
The triangle inequality gives $\|g\|_*\le Md$.
For $d>0$ the identity $(\ell-1)/d=1/(1+\ell)$ and
$\nu_{\mathrm{tr}}>0$ give
$-2\nu_{\mathrm{tr}}(\ell-1)/d\le-2\nu_{\mathrm{tr}}/(1+\ell_*)$.
The signed moment contributes at most
$\ell_*\max\{0.69 q,-q/2,0\}$, by using its upper endpoint for
$q\ge0$ and lower endpoint for $q<0$.
Finally $\|g\|_*^2/(\ell d)\le M^2d\le M^2d_*$ because $\ell\ge1$.
Therefore
\[
 \frac{E_{\mathrm{out}}}{\pi d}\le
 -\frac{2\nu_{\mathrm{tr}}}{1+\ell_*}
  +\ell_*\max\{0.69q,-q/2,0\}+d_*M^2=:E_* .
\]

It suffices to have
\begin{equation}\label{eq:terminal-V}
 E_*<\frac{k^2}{d_*}f^2\left(\sigma/R_O\right)\left(\rho^2-\sigma^2\right).
\end{equation}
For \(0<\beta\le\beta_c\), \eqref{eq:terminal-layer-area} gives
\(\rho^2-\sigma^2\ge0\). Multiplying the strict inequality
\eqref{eq:terminal-V} by \(\pi d\), and using \(0<d/d_*\le1\),
gives \(E_{\mathrm{out}}<\pi {k^2} f(\sigma/R_O)^2(\rho^2-\sigma^2)\).
By \eqref{eq:terminal-outer-energy} this gives \(Q_\Omega(V)<0\).
In the interval test the known zero lower bound may replace a
negative computed lower bound for the area difference.
\end{proof}

\subsection{Small-deficit certification}\label{sec:near-checks}

Section~\ref{sec:critical-near} reduces the comparison to two
estimates for the boundary and two tests for the radial profiles.
We first bound the signed moment $\langle r^2\rangle-1$ and the
combined contribution of the mean and first Fourier mode of $g_*$.
The two boundary estimates control the terms in $E_*$. We then
verify the radial inequalities and compare $E_*$ with the layer
energy in \eqref{eq:terminal-V}.

\paragraph{The signed radial moment.}
Let $r=|\gamma|$, where $\gamma$ is the normalized
constant-speed parametrization in Section~\ref{sec:critical-near}.
For each mode $n\ne0,1$, put $x_n=n(n-1)$ and
$s_n^2=x_n|\gamma_n|^2$. From \eqref{eq:fourier-geometry},
$d=\sum_{n\ne0,1}s_n^2$. For $d>0$, let $z_n=s_n^2/d$.
Subtract the signed-area identity from Parseval for $\gamma$ to obtain
\[
 \frac{\langle r^2\rangle-1}{d}
 =\frac1d\sum_n(1-n)|\gamma_n|^2
 =-\sum_{n\ne0,1}\frac{z_n}{n}.
\]
The last equality uses $\gamma_0=0$ and
$1-n=-x_n/n$ for $n\ne0,1$. Since $\sum z_n=1$ and
$-1/n\ge-1/2$ on these modes, the normalized moment is at least $-1/2$.

To prove the upper bound on the range $d\le d^*:=0.038$,
take $m=0.690$ and suppose $(\langle r^2\rangle-1)/d>m$.
Then
\[
 \sum_{n\ne0,1}\left(m+\frac1n\right)s_n^2
   = md-(\langle r^2\rangle-1)<0.
\]
Only the coefficient at $n=-1$ is negative. Thus
$X:=s_{-1}=\sqrt2|\gamma_{-1}|>0$. Set
$Y_3=s_3=\sqrt6|\gamma_3|$ and $t=\sqrt3\,Y_3/X$.
Define the normalized masses
\[
 N_0=\frac{s_{-2}^2}{X^2}=\frac{6|\gamma_{-2}|^2}{X^2},\qquad
 N_1=\frac{1}{X^2}\sum_{n\le-3}s_n^2,\qquad
 P_*=\frac{1}{X^2}\sum_{\substack{n\ge2\\n\ne3}}
          \left(m+\frac1n\right)s_n^2.
\]
On expanding the negative sum above and dividing by $X^2$, we get
\[
 (m-1)+(m+1/3)\,\frac{t^2}{3}
 +(m-1/2)N_0
 +\frac{1}{X^2}\sum_{n\le-3}\left(m+\frac1n\right)s_n^2+P_*<0.
\]
For $n\le-3$ one has $1/n\ge-1/3$. Using the corresponding lower
bound on the tail in the strict inequality and moving the contributions
of the modes $-1$ and $3$ to the right gives
\begin{equation}\label{eq:near-moment-budget}
 (m-1/2)N_0+(m-1/3)N_1+P_*<
 D_m(t),\qquad D_m(t)=1-m-\frac{3m+1}{9}t^2.
\end{equation}
The left side is nonnegative because $m>1/2$.
Hence $D_m(t)>0$, and
$t^2<9(1-m)/(3m+1)<0.99^2$ at $m=0.690$.

\paragraph{What constant speed says about the modes.}
Write $\theta$ for the parameter of $\gamma$ during this calculation,
so that $t$ continues to denote $\sqrt{3}Y_3/X$. With
$w(\theta)=\sum_{n\ne0,1}\gamma_ne^{in\theta}$,
\[
 |\gamma'|^2=R_\gamma^2
   +R_\gamma\sum_{n\ne0,1}n\gamma_ne^{i(n-1)\theta}
   +R_\gamma\sum_{n\ne0,1}n\overline{\gamma_n}e^{i(1-n)\theta}
   +|w'|^2 .
\]
The coefficient at frequency $2$ is zero because the speed is
constant. The two sums contribute at $n=3$ and $n=-1$.
In the product $w'\overline{w'}$, frequencies $n,\ell$ produce
$n-\ell$. Consequently the same coefficient in that product is
the sum over $\ell=n-2$:
\[
 R_\gamma(3\gamma_3-\overline{\gamma_{-1}})=-(|w'|^2)_2,\qquad
 (|w'|^2)_2=\sum_{n,n-2\ne0,1}n(n-2)\gamma_n\overline{\gamma_{n-2}}.
\]
The product sum is absolutely convergent by Cauchy--Schwarz on the
Fourier coefficients of $w'\in L^2$.

\begin{figure}[htbp]
\centering
\begin{tikzpicture}[font=\small]
 \begin{scope}
  \draw (0,0) to[bend left=45] (1.7,0);
  \draw[blue,thick] (0.85,0) to[bend right=45] (2.55,0);
  \draw[blue,thick] (1.7,0) to[bend left=45] (3.4,0);
  \foreach \p/\n in {0/-5,0.85/-4,1.7/-3,2.55/-2,3.4/-1}
    \fill (\p,0) circle (1.25pt) node[below=10pt] {$\n$};
  \node at (1.7,-1.20) {Negative modes};
 \end{scope}
 \begin{scope}[xshift=5.15cm]
  \draw (0,0) to[bend left=45] (1.7,0);
  \draw[blue,thick] (0.85,0) to[bend right=45] (2.55,0);
  \draw (1.7,0) to[bend left=45] (3.4,0);
  \foreach \p/\n in {0/2,0.85/3,1.7/4,2.55/5,3.4/6}
    \fill (\p,0) circle (1.25pt) node[below=10pt] {$\n$};
  \node at (1.7,-1.20) {Positive modes};
 \end{scope}
\end{tikzpicture}
\caption{A product in $(|w'|^2)_2$ joins modes at distance $2$.
The modes $0,1$ are absent. The blue arcs single out
$(-1,-3)$, $(-2,-4)$ and $(5,3)$.}
\label{fig:near-moment-pairs}
\end{figure}
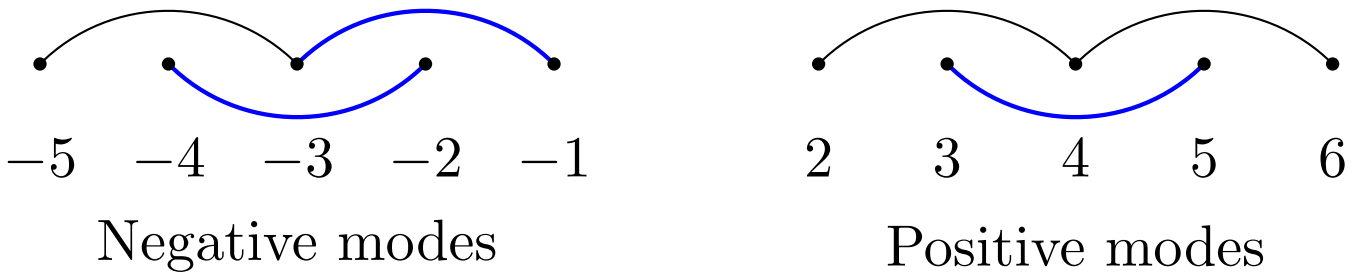

For two valid modes $n,\ell$, define the nonnegative coefficient
\[
 c_{n,\ell}
  =\frac{|n\ell|}{\sqrt{x_nx_\ell}}
  =\sqrt{\frac{|n|}{|n-1|}\frac{|\ell|}{|\ell-1|}}.
\]
By the triangle inequality,
\[
 |(|w'|^2)_2|\le\sum_{n,n-2\ne0,1}c_{n,n-2}s_ns_{n-2}.
\]
Three pairs involve a mode singled out in the masses. Their coefficients are
\[
 c_{-1,-3}=\frac3{\sqrt{2\cdot12}}=\sqrt{3/8},\qquad
 c_{5,3}=\frac{15}{\sqrt{20\cdot6}}=\sqrt{15/8},\qquad
 c_{-2,-4}=\frac8{\sqrt{6\cdot20}}=\sqrt{8/15}.
\]
Figure~\ref{fig:near-moment-pairs} shows the three exceptional
pairs among the first few indices on each side of zero.

The remaining negative pairs have $n\le-3$ and $n-2\le-5$.
For any negative $\ell$, $|\ell-1|=|\ell|+1$, so both factors
in $c_{n,n-2}^2$ are strictly below $1$. In particular
\[
 \sum_{n\le-3}c_{n,n-2}s_ns_{n-2}
 \le\Big(\sum_{n\le-3}s_n^2\Big)^{1/2}
      \Big(\sum_{n\le-5}s_n^2\Big)^{1/2}
 \le X^2N_1.
\]
For the positive pairs, $n\ge4$ and $n-2\ge2$. Hence
$n/(n-1)\le4/3$ and $(n-2)/(n-3)\le2$, which give
$c_{n,n-2}\le\sqrt{8/3}$. After removing $(5,3)$, both
indices lie in $J=\{n\ge2:n\ne3\}$. There are no pairs of opposite
sign because the indices $0,1$ are absent.
With $M_J=X^{-2}\sum_{n\in J}s_n^2$, the inequalities
$m\le m+1/n\le m+1/2$ for $n\in J$ imply
\[
 \frac{P_*}{m+1/2}\le M_J\le\frac{P_*}{m}.
\]
Both index sums in Cauchy--Schwarz for the remaining positive
pairs are at most $X^2M_J$. Thus the positive contribution
with $(5,3)$ omitted is at most $\sqrt{8/3}\,X^2P_*/m$.

For the three displayed pairs use
$s_{-1}=X$, $s_{-2}=X\sqrt{N_0}$, $s_{-3},s_{-4}\le X\sqrt{N_1}$,
$s_3=tX/\sqrt{3}$, and $s_5\le X\sqrt{P_* /(m+1/5)}$.
The bound on $s_5$ comes from its term alone in $P_*$.
The three contributions divided by $X^2$ are at most
\[
 \sqrt{3N_1/8},\qquad
 t\sqrt{\frac{5P_*}{8(m+1/5)}},\qquad
 \sqrt{8N_0N_1/15}.
\]
Finally, the definition of the deficit gives
\[
 d/X^2=1+t^2/3+N_0+N_1+M_J
 \ge 1+t^2/3+N_0+N_1+P_* /(m+1/2).
\]
Let $S$ denote the last expression. Since $t<1$ and
$3|\gamma_3|=tX/\sqrt2$, the modulus of the left side of the
constant-speed equation is at least $R_\gamma X(1-t)/\sqrt2$.
Also $1/X\ge\sqrt{S/d}$ and $R_\gamma\ge\sqrt{1-d}$.
Dividing the modulus inequality by $X^2$, and then using
$d\le d^*$, gives the necessary inequality
\begin{equation}\label{eq:near-moment-test}
\begin{aligned}
 &(1-t)\sqrt{1+t^2/3+N_0+N_1+P_* /(m+1/2)}\\
 &\quad\le \sqrt{\frac{2d^*}{1-d^*}}
 \left[
 \sqrt{3N_1/8}+t\sqrt{\frac{5P_*}{8(m+1/5)}}
 +\sqrt{8N_0N_1/15}+N_1+\sqrt{8/3}\frac{P_*}{m}
 \right].
\end{aligned}
\end{equation}

\paragraph{Reducing the moment test to a box.}
The zero triple $(N_0,N_1,P_*)=(0,0,0)$ is impossible in
\eqref{eq:near-moment-test}, because $t<0.99$ makes the left
side positive. For any other triple, divide
\eqref{eq:near-moment-test} by its square root on the left.
Replace $(N_0,N_1,P_*)$ by $s(N_0,N_1,P_*)$ with $s\ge1$.
The resulting right side is a nonnegative linear combination of
\[
 \sqrt{\frac{s}{H_0+sH_1}},\qquad
 \frac{s}{\sqrt{H_0+sH_1}},\qquad
 H_0=1+t^2/3,\quad H_1=N_0+N_1+P_* /(m+1/2).
\]
The first expression increases because the derivative of
$s/(H_0+sH_1)$ is $H_0/(H_0+sH_1)^2>0$. The second is the
product of the first with $\sqrt{s}$ and also increases.
Taking $s=D_m(t)/[(m-1/2)N_0+(m-1/3)N_1+P_*]$ therefore
preserves the necessary inequality and reaches equality in
the budget \eqref{eq:near-moment-budget}. This step allows us to
test only the boundary of the budget region.

Parameterize the entire equality constraint by fractions
\(u,(1-u)v,(1-u)(1-v)\) of \(D_m(t)\), setting
\[
 N_0=\frac{uD_m\left(t\right)}{m-1/2},\quad
 N_1=\frac{\left(1-u\right)vD_m\left(t\right)}{m-1/3},\quad
 P_*=\left(1-u\right)\left(1-v\right)D_m\left(t\right).
\]

The three fractions are nonnegative and sum to $1$.
Conversely, from any fractions $p_0,p_1,p_2$ with this property,
choose $u=p_0$ and, when $p_0<1$, $v=p_1/(1-p_0)$. If $p_0=1$,
use $u=1$ and $v=0$. This covers all triples on the budget boundary.

The code starts with $[0,0.99]\times[0,1]^2$ for $(t,u,v)$.
For each closed cell $[t_-,t_+]\times[u_-,u_+]\times[v_-,v_+]$,
$D_m(t_+)$ is a lower bound and $D_m(t_-)$ an upper bound
for $D_m$. Discard the cell if the upper bound is negative.
Otherwise intersect the interval for $D_m$ with $[0,+\infty)$.
For example, the fraction $(1-u)v$ is enclosed by
$[(1-u_+)v_-,(1-u_-)v_+]$. The fraction $(1-u)(1-v)$
is enclosed by $[(1-u_+)(1-v_+),(1-u_-)(1-v_-)]$.
Multiplying the nonnegative intervals by the bounds on $D_m$
and dividing by the positive denominators gives the intervals
for the masses.

In \eqref{eq:near-moment-test}, the lower bound on the left
uses $1-t_+$ in front and $t_-^2$, $N_{0,-}$, $N_{1,-}$,
$P_{*,-}$ inside the square root. The upper bound on the right
uses $t_+$, $N_{0,+}$, $N_{1,+}$, and $P_{*,+}$.
Here $-$ and $+$ are lower and upper endpoints, respectively.
The implementation rounds all bounds outward on the $10^{-30}$
grid. A cell is certified when the right upper bound is smaller
than the left lower bound. Otherwise the code bisects the
longest edge at the down-rounded midpoint, using the order
$t,u,v$ to break ties. Both children include the midpoint.

There are $21363$ visits, including
$9692$ strictly accepted final cells and $990$ discarded final cells.
The largest upper bound for the ratio of the two sides is
\[
 \frac{999994235209005026547781220877}{10^{30}}.
\]
The strict cell bounds contradict the necessary constant-speed
inequality. The program
\texttt{numeric\_materials/verify\_signed\_radial\_moment.py}
repeats the subdivision and saves the exact bounds for all final
cells. This proves
\begin{equation}\label{eq:near-signed-moment}
 -\frac d2\le\langle r^2\rangle-1\le0.69d
 \qquad (0\le d\le0.038),
\end{equation}
including $d=0$, when $\gamma(t)=e^{it}$ and $r=1$.

\paragraph{The mean and first mode of $g_*$.}
Recall that $g_*=A\delta+B\delta^2$, where $A=1.831$,
$B=3.067$, and $\delta=r-1$. We need a bound on the Euclidean
length of the vector
\[
 \big(\sqrt{T}\,|(g_*)_0|,\ \sqrt{2(T-1)}\,|(g_*)_1|\big),
 \qquad T=3.897(1+d^*),\quad d^*=0.026 .
\]
For a vector with nonnegative components, the largest scalar
product with a first-quadrant unit vector is its length.
Cauchy--Schwarz gives the upper bound, and the unit vector
in the vector's own direction attains it. For the zero vector
the identity is immediate. Hence it is enough to bound
$a|(g_*)_0|+u|(g_*)_1|$ for every direction, with
\[
 a=\sqrt{T}\frac{1-v^2}{1+v^2},\qquad
 u=\sqrt{2(T-1)}\frac{2v}{1+v^2},\qquad 0\le v\le1 .
\]
Here $v=\tan(\psi/2)$ gives the direction angle $\psi\in[0,\pi/2]$
by the half-angle formulas for $\cos\psi$ and $\sin\psi$.

The paired Young sums in \eqref{eq:fourier-young-radius}, with
Young parameter $0.112$ and deficit limit $d^*=0.026$, give
\[
 R_\gamma-\|w\|_\infty>0.7690=:r_-,\qquad
 R_\gamma+\|w\|_\infty<1.2270=:r_+.
\]
The second row of \texttt{numeric\_materials/verify\_near\_radius.py}
checks the bounds using $0.98691$ as a rational lower bound
for $\sqrt{1-d^*}$ and summing the tail from $j=128$.
For the angular calculation let $t$ again denote the
parameter of the curve, and write
\[
 \zeta=e^{-it}w=h_1+ij_1,\qquad s=R_\gamma+h_1,\qquad
 \sigma_0=R_\gamma-1,\qquad E=|w'|^2 .
\]
The functions $h_1,j_1$ are real. Both $r=|s+ij_1|$ and $s$
are between $R_\gamma-\|w\|_\infty$ and
$R_\gamma+\|w\|_\infty$. Put
\[
 w_0=1-\frac{2}{r+s},\qquad
 a_0=1-\frac1{r_+},\qquad a_1=1-\frac1{r_-}.
\]
The bounds $2r_-\le r+s\le 2r_+$ imply $a_1\le w_0\le a_0$.
Use $r^2=s^2+j_1^2$ to write $r-s=j_1^2/(r+s)$.
Expanding $(r-1)^2$ then gives
\[
 \delta^2=(s-1)^2+j_1^2-2(r-s)
         =(\sigma_0+h_1)^2+j_1^2w_0 .
\]
Also $r^2-1=2\delta+\delta^2$. Thus
with $C_0=B-A/2>0$,
$g_*=(A/2)(r^2-1)+C_0\delta^2$.
The mean of $h_1$ is zero because $\zeta$ has no constant mode.
Consequently
\[
 (g_*)_0
 =\frac{A}{2}\bigl(\langle r^2\rangle-1\bigr)
 +C_0\bigl(\sigma_0^2+\langle h_1^2+j_1^2w_0\rangle\bigr).
\]

To compute $(g_*)_1$, note that
$e^{-it}w'=h_1'-j_1+i(h_1+j_1')$. Expanding the square of
$\gamma'=iR_\gamma e^{it}+w'$ gives
$|\gamma'|^2=R_\gamma^2+2R_\gamma(h_1+j_1')+E$.
Since $\zeta_{-1}=0$ (the zero Fourier
coefficient of $w$), $(h_1)_{-1}+i(j_1)_{-1}=0$.
Conjugating gives $(h_1)_1=i(j_1)_1=(j_1')_1$.
The first Fourier coefficient of the constant speed squared
is zero, so $4R_\gamma(h_1)_1=-E_1$. The identity
$r^2=R_\gamma^2+2R_\gamma h_1+h_1^2+j_1^2$ and the formula for
$\delta^2$ now give
\begin{align*}
 (g_*)_1
 &= (AR_\gamma+2C_0\sigma_0)(h_1)_1
      +B(h_1^2)_1+\frac A2(j_1^2)_1+C_0(j_1^2w_0)_1\\
 &= -\frac A4 E_1-\frac{C_0\sigma_0}{2R_\gamma}E_1
      +B(h_1^2)_1+\frac A2(j_1^2)_1+C_0(j_1^2w_0)_1 .
\end{align*}
The coefficient of $(h_1^2)_1$ is $A/2+C_0=B$.

\paragraph{The two signs of the mean.}
Rotate the complex number $(g_*)_1$ so that its real part
equals its modulus. Since $g_*$ is real, the phase formula is
\[
 |(g_*)_1|=\max_\phi\langle g_* \chi\rangle,\qquad
 \chi(t)=\cos(\phi-t).
\]
If $(g_*)_0\ge0$, the directional expression at the
maximizing $\phi$ is $\langle g_*(a+u\chi)\rangle$. Pointwise,
put $b_\phi=a+u\chi$. When $b_\phi\ge0$, use
$w_0b_\phi\le a_0b_\phi$. When $b_\phi<0$, the excess over
$a_0b_\phi$ is at most $(a_0-a_1)(-b_\phi)$, and
$-b_\phi\le u-a$. Both cases give
\[
 w_0(a+u\chi)\le a_0(a+u\chi)+E_+,\qquad
 E_+=(a_0-a_1)\max\{0,u-a\}.
\]
Multiply by the nonnegative $C_0j_1^2$. In the mean this
replaces the contribution $aC_0\langle j_1^2w_0\rangle$
by at most $(aa_0+E_+)C_0\langle j_1^2\rangle$ when
combined with the first-mode contribution. In the first
coefficient the replacement uses $C_0a_0(j_1^2)_1$.

If $(g_*)_0<0$, the representation of $g_*$ and
\eqref{eq:near-signed-moment} give
$(g_*)_0\ge (A/2)(-d/2)=-Ad/4$. For the first mode use
\[
 u|(j_1^2w_0)_1|\le E_-\langle j_1^2\rangle,\qquad
 E_-=u\max\{-a_1,a_0\},
\]
by taking the absolute value under the integral defining the
coefficient. This bounds the contribution involving $w_0$
without a first-mode correction.

\paragraph{From the Fourier products to row bounds.}
With $\zeta=\sum_{n\ne0,1}\gamma_n e^{i(n-1)t}$, the identities
\[
 h_1^2=\tfrac12|\zeta|^2+\tfrac14(\zeta^2+\bar\zeta^2),\qquad
 j_1^2=\tfrac12|\zeta|^2-\tfrac14(\zeta^2+\bar\zeta^2)
\]
describe every product needed in the directional estimate.
For frequency $1$, the expression $|\zeta|^2$
pairs $n,\ell$ with $n-\ell=1$. The expressions $\zeta^2$
and $\bar\zeta^2$ pair $n+\ell=3$ and $n+\ell=1$,
respectively. For frequency $0$ the latter two expressions
both use $n+\ell=2$. The mean of $|\zeta|^2$ is
$\sum_{n\ne0,1}|\gamma_n|^2$.

Define $J_+=a(1-a_0)+E_+$ and $J_-=E_-$. In the case of a
nonnegative mean, the average terms involving $h_1^2,j_1^2$
have coefficients $aC_0$ and $(aa_0+E_+)C_0$.
Their combined coefficient on $\langle|\zeta|^2\rangle$
is $[a(1+a_0)+E_+]C_0/2$. The coefficient on the two
conjugate mean reflections has modulus bounded by
$J_+C_0/2$ after summing the two absolute values. For a
negative mean, the diagonal contribution from the mean
is at most $aAd/4$, and the additional mean term is
$E_-C_0\langle j_1^2\rangle$. The latter contributes
$E_-C_0/2$ to the coefficient on $\langle|\zeta|^2\rangle$
and at most $J_-C_0/2$ to the coefficient on the reflections.

For the first coefficient, the adjacent product at
$n-\ell=1$ in $E_1$ has coefficient $n\ell=x_{\max(n,\ell)}$.
Combining $-(A/4)E_1$ with the adjacent products from the squares
gives the coefficient
\[
 G_0+\frac{a_0 C_0}{2}-\frac A4 x_{\max(n,\ell)}
 \quad\text{or}\quad
 G_0-\frac A4 x_{\max(n,\ell)},\qquad
 G_0=\frac{B}{2}+\frac{A}{4}.
\]
The first expression is for the nonnegative mean, where the
replacement adds $C_0a_0(j_1^2)_1$. Combining before taking
absolute values retains the cancellation. The extra adjacent
term from $-(C_0\sigma_0/(2R_\gamma))E_1$ has coefficient at
most $2e_1 x_{\max(n,\ell)}$, where
\[
 R_0=\sqrt{1-d^*},\qquad
 e_1=\frac{C_0d^*}{4R_0(1+R_0)},\qquad
 m_0=\frac{C_0d^*}{(1+R_0)^2}.
\]
Indeed $R_\gamma\ge R_0$ and
$|\sigma_0|=|R_\gamma^2-1|/(1+R_\gamma)\le d^*/(1+R_0)$.
The reflections from the squares have coefficient
$(1-a_0)C_1$ or $C_1$, where $C_1=C_0/4$.
For example, in the nonnegative case their coefficient is
$[B-A/2-a_0C_0]/4=(1-a_0)C_1$.

Normalize by $d>0$ and put $z_n=x_n|\gamma_n|^2/d$ as in
the moment estimate. Then $|\gamma_n\gamma_\ell|/d
=\sqrt{z_nz_\ell}/\sqrt{x_nx_\ell}$.
Write the bound as
$\sum_n D_n^\pm z_n+\sum_{n,\ell}B_{n\ell}^\pm\sqrt{z_nz_\ell}$.
The indices in both sums are valid modes. In the symmetric sum,
each adjacent pair now appears in both orders, so its
coefficient is halved. Reflection sums already use both orders.
With $\mathbf1_{\mathcal C}$ equal to $1$ when the condition
$\mathcal C$ holds and $0$ otherwise, the entries are
\begin{align*}
 D_n^+&=a\left[\frac{m_0}{(n-1)^2}
       +\frac{C_0(1+a_0)}{2x_n}-\frac A{2n}\right]
       +\frac{E_+C_0}{2x_n},\\
 D_n^-&=aA/4+\frac{E_-C_0}{2x_n},\\
 B_{n\ell}^{\pm}&=\frac{uQ_{n\ell}^{\pm}
          +(J_\pm C_0/2)\mathbf1_{n+\ell=2}}{\sqrt{x_nx_\ell}},\\
 Q_{n\ell}^+
   &=\left[\frac{|G_0+a_0C_0/2-Ax_{\max(n,\ell)}/4|}{2}
               + e_1x_{\max(n,\ell)}\right]\mathbf1_{|n-\ell|=1}\\
   &\quad+(1-a_0) C_1\mathbf1_{n+\ell\in\{1,3\}},\\
 Q_{n\ell}^-
   &=\left[\frac{|G_0-Ax_{\max(n,\ell)}/4|}{2}
              + e_1x_{\max(n,\ell)}\right]\mathbf1_{|n-\ell|=1}
         +C_1\mathbf1_{n+\ell\in\{1,3\}} .
\end{align*}

The diagonal coefficient $-aA/(2n)$ in $D_n^+$ comes from
$(aA/2)(\langle r^2\rangle-1)/d=-(aA/2)\sum_n z_n/n$.
For the term in $\sigma_0^2$, use
$R_\gamma^2-1=-d\sum_n z_n/(n-1)$ and $\sum_n z_n=1$:
\[
 \frac{C_0\sigma_0^2}{d}
 =\frac{C_0d}{(1+R_\gamma)^2}
       \left(\sum_n\frac{z_n}{n-1}\right)^2
 \le m_0\sum_n\frac{z_n}{(n-1)^2}.
\]
The inequality is weighted Cauchy--Schwarz.

The moment estimate also gives
$\lambda\sum_n(0.69+1/n)z_n\ge0$ for every $\lambda\ge0$.
Adding this nonnegative quantity changes only the diagonal and
can improve the eventual maximum row bound. For each mode
$n$ choose an auxiliary positive row weight $w_n^{\mathrm{row}}$.
The square of
$\sqrt{z_n w_\ell^{\mathrm{row}}/w_n^{\mathrm{row}}}
-\sqrt{z_\ell w_n^{\mathrm{row}}/w_\ell^{\mathrm{row}}}$ gives
\[
 2\sqrt{z_nz_\ell}\le
 \frac{w_\ell^{\mathrm{row}}}{w_n^{\mathrm{row}}}z_n
 +\frac{w_n^{\mathrm{row}}}{w_\ell^{\mathrm{row}}}z_\ell .
\]
Each $B_{n\ell}^\pm$ is nonnegative and symmetric.
Summing this inequality with the coefficients
$B_{n\ell}^\pm/2$ makes the two terms identical after exchanging
$n$ and $\ell$. The normalized directional estimate is bounded by
\[
 \sum_n z_n\left[D_n^\pm+\lambda\left(0.69+\frac1n\right)
       +\sum_\ell B_{n\ell}^\pm\frac{w_\ell^{\mathrm{row}}}{w_n^{\mathrm{row}}}\right].
\]
Since the $z_n$ are nonnegative with sum $1$, this expression
is at most the supremum of the quantities in brackets.
There are at most five neighbors in each row. The interval
checks below handle $-30\le n\le30$, $n\ne0,1$ individually.

For $|n|>30$, any neighbor $\ell$ is among
$n\pm1,3-n,1-n,2-n$. Thus $|\ell|\ge28$,
$x_n,x_\ell\ge X_*:=28\cdot27$, and $w_n^{\mathrm{row}}=w_\ell^{\mathrm{row}}=1$
under the choice below. For adjacent indices,
\[
 \frac{x_{\max(n,\ell)}}{\sqrt{x_nx_\ell}}\le\frac{32}{28}.
\]
When both indices are negative the ratio is at most $1$.
When they are positive, let $j=\min(n,\ell)\ge30$.
The ratio is $\sqrt{(j+1)/(j-1)}\le\sqrt{31/29}<32/28$.
The constants $G_0$ and $G_0+a_0C_0/2$ are between $0$
and $A X_*/4$. Hence each absolute value in $Q^\pm$
is at most $A x_{\max(n,\ell)}/4$ on a tail row.
There are at most two adjacent terms and two reflections
from $Q^\pm$, and one from the mean. Adding their bounds gives
\[
 u\left[\frac{32}{28}\left(A/4+2e_1\right)+\frac{2C_1}{X_*}\right]
       +\frac{J_\pm C_0}{2X_*}.
\]
Here $0\le a_0<1$ ensures $(1-a_0)C_1\le C_1$.
The diagonal and added moment terms are bounded using
$|n-1|\ge27$ and $|n|\ge31$. Thus add
$\lambda(0.69+1/31)$ and
\[
 a\left[\frac{m_0}{27^2}+\frac{C_0(1+a_0)}{2X_*}
                           +\frac A{62}\right]+\frac{E_+C_0}{2X_*},
 \qquad\text{or}\qquad aA/4+\frac{E_-C_0}{2X_*},
\]
according to the sign of the mean. The resulting tail bound
reduces the infinite family of rows to finitely many interval tests.

For a direction interval \(\left[v_-,v_+\right]\), the coefficient
\(a\left(v\right)\) decreases and \(u\left(v\right)\) increases.
Enclose their ranges by evaluating \(a\) at \(v_+,v_-\), and \(u\)
at \(v_-,v_+\), respectively, with directed endpoint rounding.
Use outward arithmetic on the \(10^{-30}\) grid. Start with
the direction interval \(\left[0,1\right]\), and bisect on the grid of
denominator $1024$. For each direction interval try
\(\lambda=0,0.1,\ldots,24\) in order.

For each candidate let
\(D_i,B_{ij}\) denote the directed upper endpoints of the
diagonal (including the dual term) and off-diagonal intervals.
Discard a candidate if any \(D_i\ge2.85\) or if the tail
upper bound is \(\ge2.85\).

The weights can be generated
entirely by rational arithmetic. Start all weights at \(1\),
visit rows in increasing order, and if
\[
 \sum_j B_{ij}w_j>\left(1-10^{-7}\right)\left(2.85-D_i\right)w_i
\]
set \(w_i\) to the next multiple of \(10^{-9}\) at or above
\(\left(1+2\cdot10^{-4}\right)\sum_j B_{ij}w_j/\left(2.85-D_i\right)\).
Keep \(w_i=1\) for \(|i|\ge26\) and continue the row scan.

An iteration with no change is followed by the exact tests on every
row, including those whose weights remain fixed. Use at most $120$ iterations,
and reject a candidate when any weight exceeds \(10^5\).

The positive sign requires $15$ visits and gives eight accepted final
intervals. The negative sign is verified on the full direction interval
in one visit. Each accepted interval is checked using the rational
weights from the row iteration and the directed row bounds above.
The program \texttt{numeric\_materials/}\allowbreak\texttt{verify\_near\_direction.cjs} reproduces these
checks and writes the row bounds and weights to
\texttt{near\_direction\_}\allowbreak\texttt{certificate.json}.
For $d\le0.026$, the checked direction bounds give
\begin{equation}\label{eq:near-joint-norm}
 \bigl(T|(g_*)_0|^2+2(T-1)|(g_*)_1|^2\bigr)^{1/2}
 \le 2.85d,\qquad T=3.897(1+0.026).
\end{equation}
Both weights are increasing in $T$. The bound therefore also applies
to the norm used in \eqref{eq:terminal-V}, where $T=3.897(1+0.025)$.

\paragraph{Radial residuals and the energy test.}
The angular bound reduces the remaining verification to scalar and radial inequalities.
Take \(d_*=0.025\) and \(C=3.897\). The trial coefficients are
\[
 A=1.71+5.8(R_O-1),\quad B=3.024+8.2(R_O-1),\quad
 \omega=0.015+5(R_O-1),
\]
with the following choices for the first five rows of
Table~\ref{tab:terminal-near-cover}. With \(k_m\) the down-rounded
midpoint, the first row uses \(t=(k_m-2.256384990)/0.579086770\) and
\[
 A=1.03+0.23t,\qquad B=1.21+0.46t,\qquad \omega=0.
\]
In rows $2$--$5$ take \(t=\left(k_m-3.067921\right)/1.580339\) and use
\begin{align*}
 A&=1.29+0.43t+0.038t\left(2-t\right)-0.042t^4+4.42\left(R_O-1\right),\\
 B&=1.36+1.69t+0.09t\left(1-t\right)-0.01t^5+9.6\left(R_O-1\right),\\
 \omega&=0.11-0.097t-0.009t^5+1.09\left(R_O-1\right).
\end{align*}

Keep \(t\) constant within the cell. In the centered derivatives,
the coefficient derivatives in \(R_O\) are thus \(\left(0,0,0\right)\)
in row $1$ and \(\left(4.42,9.6,1.09\right)\) in rows $2$--$5$.
The coefficients in the remaining rows are as given above.
Use outward arithmetic on the grid \(10^{-30}\).

\paragraph{Computing the radial series.}
Recall that $Y=(kR_O)^2$, $\beta_O=\beta R_O$, and
$f''+r^{-1}f'=Y f$ with $f(1)=1$, $f'(1)=\beta_O$.
Put $\delta=r-1$ and write $f=\sum_{n\ge0}u_n\delta^n$.
Since $r=1+\delta$, the equation is
$(1+\delta)f''+f'=Y(1+\delta)f$. Equating coefficients
of $\delta^n$ gives
\[
 (n+1)(n+2)u_{n+2}+(n+1)^2u_{n+1}
       =Y(u_n+u_{n-1}),\qquad n\ge0,
\]
where $u_{-1}=0$, $u_0=1$, $u_1=\beta_O$.
The first $54$ coefficients are enclosed directly.
On each accepted parameter cell they lie in $(-20,20)$,
with $Y<26$ and $\beta_O<5$. For subsequent indices, the
sum of the absolute recurrence multipliers is
$[(n+1)^2+2Y]/[(n+1)(n+2)]\le1$ because $2Y\le n+1$.
Induction gives $|u_n|\le20$ for every $n$.

To compute $ff'$ and the divided Taylor residual, use
$F_2=f^2=\sum_{n\ge0}g_n\delta^n$. Its first derivatives satisfy
\[
 \begin{aligned}
 F_2'&=2ff',\\
 F_2''&=2(f')^2+2YF_2-r^{-1}F_2',\\
 F_2'''&=4f'f''+2YF_2'-r^{-1}F_2''+r^{-2}F_2'.
 \end{aligned}
\]
In the last line substitute
$4f'f''=2YF_2'-4r^{-1}(f')^2$ and eliminate $(f')^2$
using the second line. The resulting equation is
\[
 r^2F_2'''+3rF_2''+F_2'=4Y(r^2F_2'+rF_2).
\]
In the coefficient of $\delta^n$, the left side has terms
in $g_{n+3},g_{n+2},g_{n+1}$ with multipliers
$(n+1)(n+2)(n+3)$, $(n+1)(n+2)(2n+3)$ and $(n+1)^3$.
The right side has the multipliers
$4Y(n+1)$, $4Y(2n+1)$ and $4Yn$ on
$g_{n+1},g_n,g_{n-1}$. Hence
\[
\begin{aligned}
 g_{n+3}
 &=\frac{4Y[(n+1)g_{n+1}+(2n+1)g_n+ng_{n-1}]}
         {(n+1)(n+2)(n+3)}\\
 &\quad-\frac{(n+1)(n+2)(2n+3)g_{n+2}+(n+1)^3g_{n+1}}
               {(n+1)(n+2)(n+3)},\qquad n\ge0 .
\end{aligned}
\]
The starting coefficients are
$g_{-1}=0$, $g_0=1$, $g_1=2\beta_O$ and
$g_2=\beta_O^2+Y-\beta_O$. In the last identity
$2u_2=f''(1)=Y-\beta_O$.

The exact relation $2ff'=F_2'$ gives the polynomial $H_f$ below.
The series for $F_2'-2\beta_OF_2$ starts with $2g_O\delta$,
where $g_O=Y-\beta_O^2-\beta_O$.
Subtract $2g_O\delta$ and divide by $\delta^2$ to obtain the
residual $N$ in \eqref{eq:terminal-outer-pointwise-second},
including its continuous value at $\delta=0$. Keeping through
$g_{25}$ gives
\[
 H_f=\frac12\sum_{n=1}^{25}ng_n\delta^{n-1},\qquad
 N_f=\sum_{n=0}^{22}[(n+3)g_{n+3}-2\beta_Og_{n+2}]\delta^n .
\]
For the tails, $g_n=\sum_{i=0}^n u_i u_{n-i}$ implies
$|g_n|\le400(n+1)$. Write $b=0.226$ so $|\delta|\le b$.
For $n\ge26$, the contribution of $g_n$ to the $N$ tail is
bounded by $400n(n+1)b^{n-3}+4000(n+1)b^{n-2}$.
This bound and the corresponding $200n(n+1)b^{n-1}$
for $H_f$ are at most $1000(n+1)^2b^{n-3}$.
The ratio from $n$ to $n+1$ in the common majorant is
$b[(n+2)/(n+1)]^2<1/2$. The separate term omitted from $N_f$
has bound $4000\cdot26 b^{23}$. Twice the first majorant term
plus this separate bound is less than $15\cdot10^{-6}$.
For the radial derivatives, use
$1000(n+1)^2(n-2)b^{n-4}$ instead. Its ratios are again
less than $1/2$. Adding the derivative bound
$4000\cdot26\cdot23 b^{22}$ for the separate term gives
less than $0.003$. For $f$ truncated through $u_{53}$,
the geometric bound $20b^{54}/(1-b)$ fits the same value
tolerance. Differentiating the geometric sum gives a bound
$20b^{53}[54/(1-b)+b/(1-b)^2]<0.003$.

The pointwise tests \eqref{eq:terminal-outer-pointwise}
and \eqref{eq:terminal-outer-pointwise-second} are equivalent
to \(G\ge\nu_{\mathrm{tr}}\) and \(V\ge\nu_{\mathrm{tr}}\) after using the exact \(ff'\) and
\(N\) in the following expressions. For a closed \((k,R_O,r)\)
cell enclose their polynomial approximants
\[
 G=\frac{H_f-\omega\left(r-r^{-1}\right)-\left[A+2B\delta\right]^2}{r},\qquad
 V=C\left(A+B\delta\right)^2-N_f+g_O-2\omega\left(1+r^{-1}\right).
\]

For either polynomial residual, first evaluate the expression
on the full product of the parameter intervals and the radius
interval. Then compute a second enclosure centered at the
parameter midpoint $(k_m,R_m)$, keeping the same radius
interval. For example, at fixed $r$, let $S(k,R_O,r)$
stand for $G$ or $V$. The mean value formula on the
line segment from $(k_m,R_m)$ to $(k,R_O)$ gives
\[
 S(k,R_O,r)\in S(k_m,R_m,r)
 +(k-k_m)[\partial_k S]+(R_O-R_m)[\partial_{R_O} S].
\]
The brackets bound the derivatives on the whole cell.
Replace each point variable by its interval and intersect
the resulting enclosure with the first one.

Obtain the derivative coefficients by differentiating the
finite recurrences. For example, for $p=k$ or $R_O$,
\[
 \partial_p u_{n+2}=
 \frac{(\partial_pY)(u_n+u_{n-1})
       +Y(\partial_p u_n+\partial_p u_{n-1})
       -(n+1)^2\partial_p u_{n+1}}
      {(n+1)(n+2)} .
\]
The same product rule gives the differentiated recurrence for
$g_{n+3}$. The starting data use
$\beta_D'(k)=k-\beta^2/k$,
$Y_k=2kR_O^2$, $Y_{R_O}=2k^2R_O$,
$\partial_k\beta_O=R_O\beta_D'(k)$ and
$\partial_{R_O}\beta_O=\beta$.
Differentiating $g_O=Y-\beta_O^2-\beta_O$ gives
$\partial_p g_O=\partial_pY-(2\beta_O+1)\partial_p\beta_O$.
In particular $\partial_{R_O}g_O=2R_O(k^2-\beta^2)-\beta$.
The trial coefficients use the indicated $R_O$ derivatives
and no $k$ derivatives within a cell, since their $k_m$ is
held fixed. Enclose the finite polynomials first, then add
the series error once, dividing that error by $r$ in $G$.
The energy test uses the same centered enclosure for $g_O$.

For each \(\left(k,R_O\right)\) cell evaluate the finite expressions
at the parameter midpoint and the $73$ equally spaced radius points,
using interval arithmetic for the coefficients and values.
Take the least lower endpoint of \(G,V,10\), subtract \(0.005\),
and round down to \(10^{-6}\) to obtain the initial trial \(\nu_{\mathrm{tr}}\).
The radius samples propose the trial coefficient. The bounds on closed
radius intervals below certify it.

For a trial value of $\nu_{\mathrm{tr}}$, put
$K(r)=\nu_{\mathrm{tr}}r+\omega(r-r^{-1})$ as in the
outer-energy calculation. The first stage requires
$\nu_{\mathrm{tr}}>0$, $\omega\ge0$, $B>A/2$ and $K(0.774)>0$.
It also requires the upper bound for $E_*$ to be strictly
below the lower bound for the right side of \eqref{eq:terminal-V}.
If the computed upper bound for $E_*$ is already negative,
use the analytic lower bound zero on that side. Otherwise
compute the layer lower bound below.

The program next seeks more room in the pointwise tests by
reducing $\nu_{\mathrm{tr}}$. Bisect the interval between zero
and the proposed value eight times. A midpoint replaces
the upper endpoint only if both $K(0.774)>0$ and the strict
energy test still hold. Try the midpoint of the final upper
endpoint and the original proposal, adopting it only when
the strict energy test holds. The predicate on $K(0.774)$
continues to hold because $K(0.774)$ increases with
$\nu_{\mathrm{tr}}$. Check also that the lower enclosure
for $f(0.774)$ is positive.

For a closed radius interval, first apply the parameter-centered
enclosures for $G,V$ on that whole interval. Accept the radius
interval if both lower bounds are at least $\nu_{\mathrm{tr}}$.
On failure at depth $19$, reject the parameter cell. At smaller
depth, test the lower bounds at the radius midpoint $r_m$.
If either fails, reject the parameter cell. Otherwise use
the radius-centered bound
\[
 S(k,R_O,r)\in [S(k,R_O,r_m)]+(r-r_m)[\partial_r S],
 \qquad S=G,V,
\]
with the derivative error included. If both lower bounds
from this enclosure pass, accept the radius interval.
Otherwise bisect the radius at the down-rounded midpoint
and check both children. After all radius intervals pass,
\eqref{eq:terminal-outer-pointwise} and
\eqref{eq:terminal-outer-pointwise-second} hold throughout.
Also $K'(r)=\nu_{\mathrm{tr}}+\omega(1+r^{-2})>0$.
Together with $K(0.774)>0$ the first inequality gives
$ff'>0$ throughout the checked radius interval.
Since $f(0.774)>0$, continuity makes $f$ positive and $f'>0$
there. Thus the first inner Neumann radius of the outer
profile is strictly below $0.774R_O$.

\paragraph{Layer radii and the right side of the energy test.}
For the radial layer evaluations, at radius \(a\) set
\(U\left(a\right)=1,U'\left(a\right)=\xi\). Define
\[
\begin{gathered}
 \left(F_r,L_r,H_r,V_r\right)=\sum_{j\ge0} t_j\left(r\right)\left(1,2j,h_j,2jh_j\right),\\
 t_0=1,\qquad t_j\left(r\right)=\frac{k^2r^2}{4j^2}t_{j-1}\left(r\right),
 \qquad h_j=\sum_{i=1}^j\frac1i,\qquad h_0=0.
\end{gathered}
\]

Here $F(r)=F_r=I_0(kr)$ and $H(r)=H_r$, where $h_j$ is the $j$th harmonic sum. Termwise differentiation gives $rF'=L_r$
and $rH'=V_r$. The other radial solution is $H(r)-F(r)\log r$.
The Wronskian of these two solutions is $-1/r$:
its derivative is $-1/r$ times the Wronskian by the radial
equation, and its leading term at zero is $-1/r$ since
$F(r)=1+O(r^2)$ and $H(r)=O(r^2)$.
Changing the logarithm to $\log(r/a)$ adds a constant
multiple of $F$ and preserves the Wronskian.

Write $U=C_1F+C_2[H-F\log(r/a)]$.
At $r=a$ the value and derivative conditions give
\[
 \begin{pmatrix}F_a&H_a\\L_a&V_a-F_a\end{pmatrix}
  \begin{pmatrix}C_1\\C_2\end{pmatrix}
  =\begin{pmatrix}1\\a\xi\end{pmatrix}.
\]
The matrix determinant is $a$ times the Wronskian at $a$,
which is $-1$. Therefore
$C_1=F_a+a\xi H_a-V_a$ and $C_2=L_a-a\xi F_a$.
Differentiate the expression for $U$ using
$r\,\mathrm d\log(r/a)/\mathrm dr=1$ to get the second
of the two formulas
\begin{equation}\label{eq:terminal-inner-bessel}
 U(r)=(C_1-C_2\log(r/a))F_r+C_2H_r.
\end{equation}
\begin{equation}\label{eq:terminal-inner-bessel-derivative}
 rU'(r)=(C_1-C_2\log(r/a))L_r+C_2(V_r-F_r).
\end{equation}

For the small-deficit calculation retain \(j\le30\).
Writing \(z=k^2r^2/4\) and \(n=31\), use the four tail
bounds \(J,2nJ,nJ,2n^2J\), respectively, with
\[
 J=t_n\left(r\right)/\left(1-z\left(n+1\right)/n^3\right).
\]
Indeed, each weighted term is bounded by the corresponding
initial multiple of \(t_n\) times the corresponding linear or quadratic
weight ratio, whose successive ratios are at most
\(z\left(n+1\right)/n^3<1\).

For \(\log x\), reduce by powers of two to \(\left[1,2\right]\)
and put \(v=\left(x-1\right)/\left(x+1\right)\). Use the first $45$ terms
of \(2\sum_{i\ge0}v^{2i+1}/\left(2i+1\right)\), with positive tail at most
\(2v^{91}/\left[91\left(1-v^2\right)\right]\).
Apply the logarithm evaluation at interval endpoints.

At a fixed \(a,k\), the positive solution has increasing
\(rU'\left(r\right)\), so bisection with sign enclosures brackets a
Neumann point. Bisect at most $20$ times, stopping early
if the sign enclosure contains zero. Use the starting
brackets \(\left[0,R_O\right]\) for the outer root and \(\left[a,a+1\right]\)
for the inner root. The midpoint is strictly positive when
\(R_O>1\). Use an exact zero outer or inner root in the
unit disk case.

For the lower bound on the area difference, we evaluate at \(k=k_+\).
To justify evaluation at the upper wave-number endpoint, fix a Robin circle with \(R_O>1\) or \(a>0\),
and use the unit-trace energy \(\beta_{\mathrm{lay}}(k,w)\) from
\eqref{eq:layer-dtn}. Its radial density is \(A(t)=1-t/R_O\) for the
outer layer and \(A(t)=1+t/a\) for the inner layer.
For the unit-trace minimizer, differentiation gives
\(\partial_w\beta_{\mathrm{lay}}=k^2A(w)u(w)^2>0\) and
\(\partial_k\beta_{\mathrm{lay}}=2k\int_0^wA(t)u(t)^2\dd t\).
The Euler equation cancels the profile variation in both formulas.

At depth \(1\), the layer density satisfies \(A(t)>1-t\) for
\(0<t<1\). Thus the minimum energy for the layer density is strictly greater than the
energy of the same positive function for the disk density, which is
at least \(\beta_D(k)\). The matching depth \(w(k)\) is therefore
less than \(1\). At every match
\(\beta_{\mathrm{lay}}(k,w(k))=\beta_D(k)\), Lemma~\ref{lem:crossing}
gives \(\partial_k\beta_{\mathrm{lay}}>\beta_D'(k)\). Hence
\[
 \frac{\mathrm{d}w}{\mathrm{d}k}
 =\frac{\beta_D'(k)-\partial_k\beta_{\mathrm{lay}}(k,w(k))}
        {\partial_w\beta_{\mathrm{lay}}(k,w(k))}<0.
\]

Each layer area increases with the layer depth, so their sum in
\eqref{eq:terminal-layer-area} decreases as \(k\) increases. 
The first outer Neumann radius increases with $R_O$ at fixed
$k$. To see this, let $q=U'/U$ for the positive radial solution
starting at a Neumann circle. Then
\[
 q'=k^2-q^2-q/r,\qquad q''=-(2q+r^{-1})q'+q/r^2.
\]
After the Neumann point $q'>0$ initially. At a possible first
zero of $q'$ with $q>0$, the second identity gives $q''>0$.
A first zero reached from positive $q'$ would instead have
$q''\le0$. Thus $q$ increases on the outward layer. For
Neumann radii $\sigma_1<\sigma_2$, the solution for $\sigma_1$
has positive logarithmic slope at $\sigma_2$, where the
solution for $\sigma_2$ has zero slope. Uniqueness of
solutions of the first-order slope equation preserves
the strict inequality outward. Therefore a larger Robin
radius with the same slope $\beta$ requires a larger
Neumann radius. The point $\sigma=0$ uses the regular
radial solution and the same comparison for $r>0$.
The inner Neumann radius increases with the initial hole
radius by the earlier comparison in
\eqref{eq:terminal-inner-superadd}.

Use the outer root's upper endpoint at \(R_{O,+},k_+\) and the
inner root's lower endpoint at \(a=\sqrt{R_{O,-}^2-1},k_+\),
rounding the inner square root downwards. Within the admissible range
\(0<\beta_D(k)\le\beta_c\), replace a negative computed lower
bound of \(\rho^2-\sigma^2\) by zero, using the analytic nonnegativity
in \eqref{eq:terminal-layer-area}. The certified parameter rectangles cover
the parameter range. Each energy certificate checks the coefficient
and radial inequalities on the entire certified rectangle and uses this
nonnegativity bound where \(0<\beta_D(k)\le\beta_c\).

For a nonzero area difference use the lower root endpoint
\(\sigma_0\) at \(k_-,R_{O,-}\) and the lower bound
\(f\left(\sigma/R_O\right)\ge U_{\sigma_0\to R_{O,+}}\left(R_{O,+}\right)^{-1}\), where
the comparison solution \(U\) uses \(k_+\) and zero initial derivative.
If \(\sigma_0=0\) one may use zero. To justify the bound,
at \(X=\left(r^2-\sigma^2\right)/2\) the normalized positive solution
satisfies
\[
 U'\left(X\right)=\frac{k^2}{\sigma^2+2X}\int_0^X U\left(Z\right)\dd Z.
\]

In fact $\mathrm dX/\mathrm dr=r$, so
$(r^2 U_X)_X=k^2U$. Integrating once from $0$ uses $U_X(0)=0$.
After a second integration the solution satisfies
\[
 U(X)=1+\int_0^X\frac{k^2}{\sigma^2+2S}
                         \int_0^S U(Z)\,\mathrm dZ\,\mathrm dS .
\]
For positive $\sigma$, successive substitution starting with $1$
converges to the solution of this Volterra equation.
The integral operator is positive. Increasing $k$ or decreasing
$\sigma$ increases the integrand at every substitution.
The terminal argument $X=(R_O^2-\sigma^2)/2$ increases with
$R_O$ and decreases with $\sigma$. Since $U$ is increasing in
$X$, the comparison solution at the terminal argument supplies
the asserted upper bound. The case $\sigma_0=0$ uses the
nonnegative lower bound stated above. Multiply the layer and
profile lower bounds by $k_-^2/d_*$ in \eqref{eq:terminal-V}.

For example, the first certified subrectangle of row $1$ is
\[
 [2.256384990,2.26543322078125]\times[1,1.00265625]
 \qquad\text{in the variables }(k,R_O).
\]
On the full radius interval the saved bounds give
\(G>0.51032\), \(V>0.50566\), both above
\(\nu_{\mathrm{tr}}=0.4814908046875\). The energy bound is \(E_*<-0.16296\),
so the analytic lower bound zero for the right side of
\eqref{eq:terminal-V} suffices in this cell.

On a failed parameter cell, bisect \(k\) if the \(k\)-interval width is
at least four times the width in \(R_O\), and bisect \(R_O\)
otherwise. Use both subcells and the down-rounded grid
midpoint. Test a cell at depth $34$ before declaring failure. For row $6$ of Table~\ref{tab:terminal-near-cover}
also allow the direct distance-profile comparison if
\(\rho\left(k_+,\sqrt{R_{O,-}^2-1}\right)>\sigma\left(k_+,R_{O,+}\sqrt{1+d_*}\right)\)
with directed root endpoints. This yields strictness
because the required inner-plus-outer layer area is
then greater than \(\pi\), even at the physical perimeter radius
\(s\in\left[R_O,R_O\sqrt{1+d_*}\right]\). It uses the usual planar
inner-parallel bound \(\mathcal L_t\le2\pi\left(s-t\right)\) and the maximum
of the profiles as in \eqref{eq:terminal-outer-energy}.

\paragraph{Coverage and strict margins.}
Table~\ref{tab:terminal-near-cover} summarizes the resulting
small-deficit comparison on the indicated rectangles, restricted to
\(0<\beta_D(k)\le\beta_c\). The counts \(N_E\) and \(N_D\)
give the accepted subrectangles for the energy and direct distance
comparisons, respectively. In the energy column the margin is an upper
bound for the left side minus the right side of \eqref{eq:terminal-V}.
In the distance column it is an upper bound for \(\sigma-\rho\), with
the radii used in the direct comparison above. Every listed margin is
strictly negative. A dash means that the corresponding branch is unused.

\begin{center}
\begin{minipage}{\linewidth}
\centering
\setlength{\tabcolsep}{3pt}
\footnotesize
\captionsetup{hypcap=false}
\captionof{table}{Small-deficit comparison on the enclosing rectangles,
restricted to $0<\beta_D(k)\le\beta_c$.
The margins are strict upper bounds including rounding errors.
Evaluating $\beta_D(k)$ at the endpoints verifies the brackets
for $\beta=1.66,3.5,4,4.1$.}
\label{tab:terminal-near-cover}
\begin{tabular}{rrlrrrr}
\hline
\(k_-\)&\(k_+\)&\(R_O\) interval&\(N_E\)&\(N_D\)&Energy margin&Distance margin\\\hline
2.256384990&2.835471760&\(\left[1,1.021250\right]\)&852&0&\(-0.04866543174\)&\(\text{---}\)\\
2.835471750&3.067921000&\(\left[1,1.021250\right]\)&83&0&\(-0.00301992220\)&\(\text{---}\)\\
3.067921000&3.457174280&\(\left[1,1.021250\right]\)&237&0&\(-0.00460271355\)&\(\text{---}\)\\
3.457174270&3.652657924&\(\left[1,1.021250\right]\)&175&0&\(-0.04849785667\)&\(\text{---}\)\\
3.652657924&4.045139350&\(\left[1,1.021250\right]\)&505&0&\(-0.06127651177\)&\(\text{---}\)\\
4.045139349&4.538036420&\(\left[1,1.029077\right]\)&1769&13&\(-0.00049948545\)&\(-0.00028050222\)\\
4.538036419&4.636858805&\(\left[1,1.033350\right]\)&1834&0&\(-0.00000769024\)&\(\text{---}\)\\
4.636858804&4.648257863&\(\left[1,1.041160\right]\)&408&0&\(-0.00167706573\)&\(\text{---}\)\\
\hline
\end{tabular}
\end{minipage}
\end{center}

The program \texttt{numeric\_materials/verify\_near\_energy.cjs} reproduces all eight rows of
Table~\ref{tab:terminal-near-cover}. Its outputs give $5863$ energy cells
and $13$ distance cells for those rows. The independent program
\texttt{numeric\_materials/check\_near\_energy\_cover.py} checks their partitions and the
signs of the saved bounds. An energy certificate specifies \(\nu_{\mathrm{tr}}\),
lower bounds for \(G,V\) and the layer term, and an upper bound
for \(E_*\). A distance certificate bounds \(\sigma-\rho\) from
above. The endpoints recover the partition of each rectangle into
closed cells with disjoint interiors, and their areas sum to the
area of the rectangle.

\subsection{Layer bounds near the threshold}
\label{sec:terminal-screen}

Two geometric bounds will shorten the remaining comparisons.
First we give limits on the hole area $h=|O|/\pi-1$ for any candidate,
that is, any domain with $\lam(\Omega,\beta)\ge-k^2$ at the disk
value $\beta=kI_1(k)/I_0(k)$. We then bound the terminal flux radius
$W=w(1)$ in Section~\ref{sec:gradient-reference}.

\paragraph{The slope of a layer of fixed area.}
Fix $m>0$, so the layer area is $\pi m$, and fix $k>0$.
For every $S>\sqrt m$ set $a=\sqrt{S^2-m}$, and let $U$ solve
\[
 (rU')'=k^2rU,\qquad a<r<S,\qquad
 U'(a)=0,\qquad U(S)=1 .
\]
Define the outer logarithmic slope
$\tau(k,S,m)=U'(S)/U(S)$. To compare slopes at different $S$, set
$z=a^2$ and change variables from $r$ to $x=(r^2-z)/2$.
If $v(x)=U(\sqrt{z+2x})$, then
\[
 x\in[0,m/2],\qquad \dd x=r\dd r,\qquad U'(r)=r v'(x).
\]
Integration of $(rUU')'=r(U'^2+k^2U^2)$ gives
$\int_a^S r(U'^2+k^2U^2)\dd r=S\tau(k,S,m)$, since $U'(a)=0$
and $U(S)=1$. For another profile with the same outer value,
subtract $U$. The cross term in the energy of the difference is
$2[rU'(r)(u(r)-U(r))]_a^S=0$. Therefore the difference of the
two energies is $\int_a^S r((u-U)'{}^2+k^2(u-U)^2)\dd r\ge0$.
This proves the fixed-boundary-value formula
\begin{equation}\label{eq:terminal-screen-energy}
 Z(z)=\sqrt{z+m}\,\tau(k,\sqrt{z+m},m)
 =\min_{\substack{v\in H^1(0,m/2)\\ v(m/2)=1}}
 \int_0^{m/2}\big[(z+2x)|v'|^2+k^2v^2\big]\dd x .
\end{equation}
For fixed $v$ the energy is affine in $z$. Taking the minimum
therefore gives a concave function $Z$.

We need to locate the largest $\tau$, rather than the largest $Z$.
Write $v=1+\varphi$ and give
$\mathcal H=\{\varphi\in H^1(0,m/2): \varphi(m/2)=0\}$ the inner product
$\langle \varphi,\psi\rangle_{\mathcal H}=\int_0^{m/2}\varphi'\psi'\dd x$.
Define the bounded self-adjoint operator $\mathcal T$ by
\[
 \langle\mathcal T\varphi,\psi\rangle_{\mathcal H}
     =\int_0^{m/2}\big(2x\,\varphi'\psi'+k^2\varphi\psi\big)\dd x.
\]
The mixed Poincar\'e inequality on $[0,m/2]$ gives
$\int\varphi^2\dd x\le (m/\pi)^2\int|\varphi'|^2\dd x$.
Thus $0\le\mathcal T\le MI$ for $M=m+k^2m^2/\pi^2$, where $I$ is the
identity. Let $e(x)=m^2/8-x^2/2$. Because $e'(0)=0$,
$e(m/2)=0$, and $e''=-1$, integration by parts gives
$\langle e,\psi\rangle_{\mathcal H}=\int_0^{m/2}\psi\dd x$.
The energy at $1+\varphi$ is now
\[
 k^2m/2+2k^2\langle e,\varphi\rangle_{\mathcal H}
       +\langle (zI+\mathcal T)\varphi,\varphi\rangle_{\mathcal H}.
\]
The minimizing $\varphi$ is $-k^2(zI+\mathcal T)^{-1}e$ for $z>0$.
For $P=(zI+\mathcal T)^{-1}$, substitution and differentiation give
\[
 \begin{aligned}
  Z&=k^2m/2-k^4\langle Pe,e\rangle_{\mathcal H},\\
  Z'&=k^4\|Pe\|_{\mathcal H}^2>0,\\
  Z''&=-2k^4\langle P(Pe),Pe\rangle_{\mathcal H}
       \le-\frac{2Z'}{z+M}.
 \end{aligned}
\]
The last bound uses $P\ge (z+M)^{-1}I$.

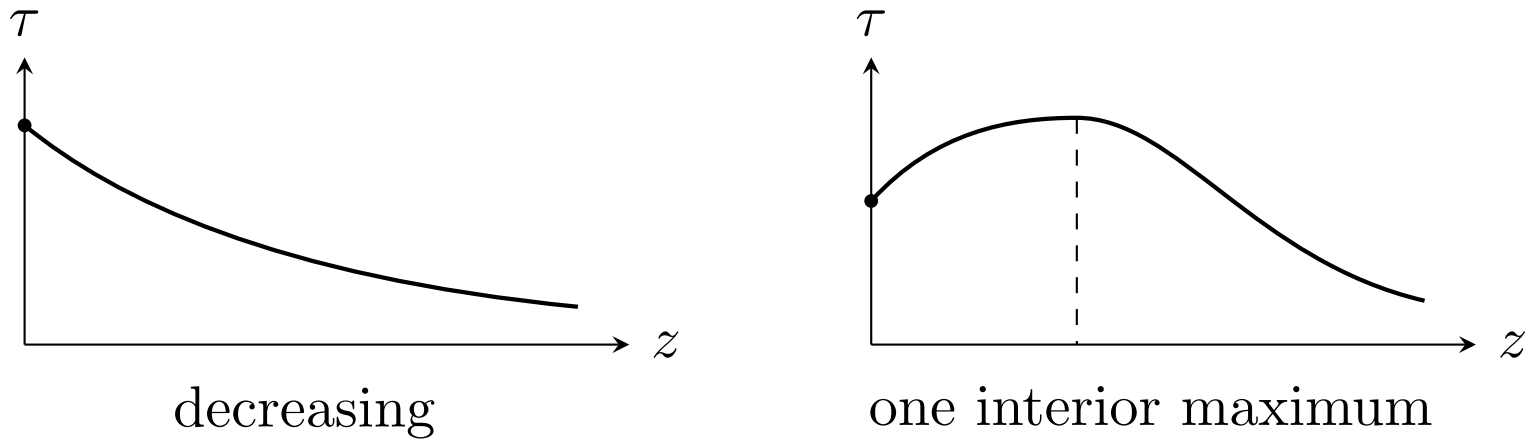
\begin{figure}[!htbp]
\centering
\begin{tikzpicture}[>=stealth,font=\small]
 \begin{scope}
  \draw[->] (0,0)--(4,0) node[right] {$z$};
  \draw[->] (0,0)--(0,1.9) node[above] {$\tau$};
  \fill (0,1.45) circle (1.3pt);
  \draw[thick] (0,1.45) .. controls (0.6,0.96) and (1.65,0.45) .. (3.66,0.25);
  \node[below] at (1.85,-0.13) {decreasing};
 \end{scope}
 \begin{scope}[xshift=5.6cm]
  \draw[->] (0,0)--(4,0) node[right] {$z$};
  \draw[->] (0,0)--(0,1.9) node[above] {$\tau$};
  \fill (0,0.95) circle (1.3pt);
  \draw[thick] (0,0.95) .. controls (0.42,1.41) and (0.91,1.5) .. (1.36,1.5)
   .. controls (2.02,1.5) and (2.54,0.55) .. (3.66,0.29);
  \draw[dashed] (1.36,1.5)--(1.36,0);
  \node[below] at (1.85,-0.13) {one interior maximum};
 \end{scope}
\end{tikzpicture}
\caption{Possible shapes of the mixed-layer slope
$\tau(k,\sqrt{z+m},m)$ versus the squared inner radius $z$ for
$mk^2<3\pi^2$. The starting value in each sketch is the slope
of the disk of area $\pi m$.}
\label{fig:mixed-slope-shape}
\end{figure}

The derivative of $\tau(k,\sqrt{z+m},m)=Z(z)/\sqrt{z+m}$ has the
sign of $N(z)=2(z+m)Z'(z)-Z(z)$. The preceding bound gives
\[
 N'(z)=Z'(z)+2(z+m)Z''(z)
 \le Z'(z)\,\frac{M-4m-3z}{z+M}<0
 \quad\text{if } mk^2<3\pi^2 .
\]
Here $M<4m$ under the stated condition. Since $\|P\|\le 1/z$,
we also have $Z=k^2m/2+O(1/z)$ and $Z'=O(1/z^2)$.
Thus $N(z)\to-k^2m/2$ as $z\to+\infty$. The slope either decreases
everywhere or increases to a unique maximum and then decreases.
At the left endpoint the slope tends to that of the disk of radius
$\sqrt m$. In the radial formula \eqref{eq:kernel-radial-slope},
the coefficient $R(a)=O(a^2)$ of the logarithmic solution tends
to zero as $a\downarrow0$, including after multiplication by
$\log(S/a)$. The remaining regular solution is a multiple of $I_0(kr)$.
At the other endpoint $\tau\to0$ since $Z$ is bounded.
Figure~\ref{fig:mixed-slope-shape} illustrates the two cases.

\paragraph{Bounds obtained from one outer and one inner layer.}
For each listed parameter $\beta_0$, choose a hole-area cutoff $h_0$,
a layer fraction $m\in(0,1)$, and a rational wave number $k_+$
with $\beta_D(k_+)>\beta_0$.
We check an outer layer of area $\pi m$ and an inner layer of area
$\pi(1-m)$. When the sum of the two required areas is strictly
larger than $\pi$, the maximum of the two distance profiles
constructed in Section~\ref{sec:critical-near} has strictly negative
shifted energy. We verify both comparisons below.

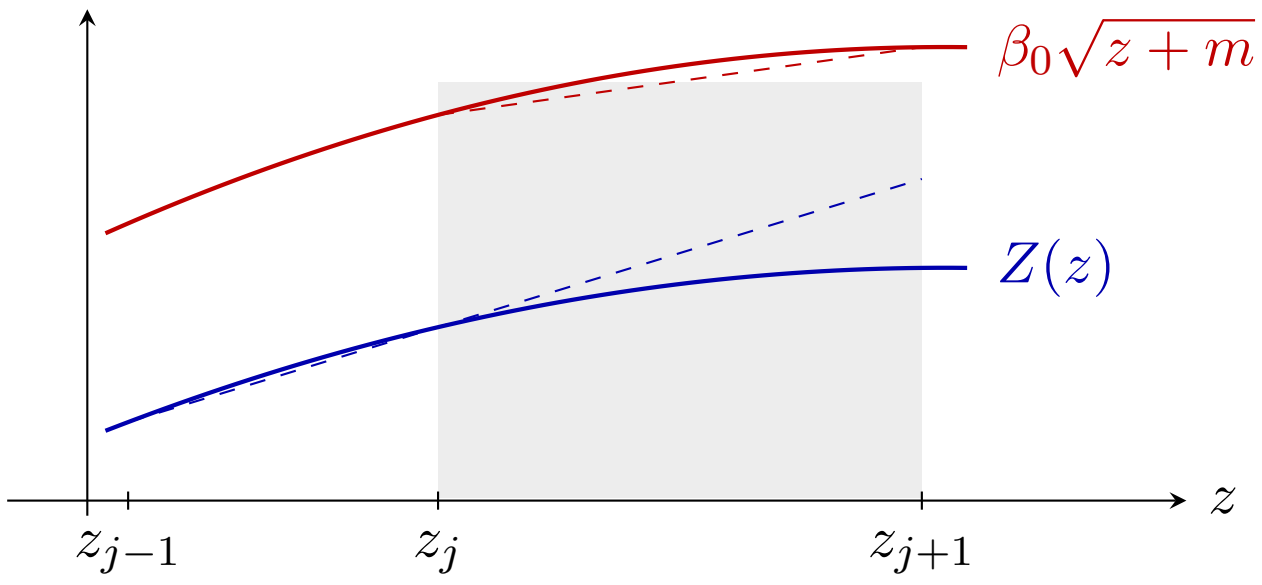
\begin{figure}[htbp]
\centering
\begin{tikzpicture}[>=stealth,font=\small]
\draw[->] (-.2,0)--(7.6,0) node[right] {$z$};
\draw[->] (.33,-.1)--(.33,3.25);
\fill[black!7] (2.65,.02) rectangle (5.85,2.77);
\draw[thick,blue!68!black,domain=.45:6.15,samples=60] plot (\x,{1.54-.035*(\x-6)^2});
\draw[thick,red!75!black,domain=.45:6.15,samples=60] plot (\x,{3-.04*(\x-6)^2});
\draw[dashed,blue!68!black] (.60,.5194)--(5.85,2.1276);
\draw[dashed,red!75!black] (2.65,2.5511)--(5.85,2.9991);
\draw (.60,.06)--(.60,-.06) node[below] {$z_{j-1}$};
\draw (2.65,.06)--(2.65,-.06) node[below] {$z_j$};
\draw (5.85,.06)--(5.85,-.06) node[below] {$z_{j+1}$};
\node[right,blue!68!black] at (6.2,1.54) {$Z(z)$};
\node[right,red!75!black] at (6.2,3) {$\beta_0\sqrt{z+m}$};
\end{tikzpicture}
\caption{A concavity test on one radius cell (shaded).
The preceding secant of $Z$ extends to an upper bound on the cell,
and the chord of $\beta_0\sqrt{z+m}$ gives a lower bound.
It suffices to compare the two lines at the endpoints of the cell.}
\label{fig:layer-secant-test}
\end{figure}

For the outer layer, start by locating the maximum of
$\tau(k_+,S,m)$ using three radii $S_-<S_m<S_+$.
Next use $z_j=S_-^2-m+j\Delta$ with
$\Delta=(S_+^2-S_-^2)/32$ and $-1\le j\le32$.
For $z\in[z_j,z_{j+1}]$, put $\lambda=(z-z_j)/\Delta\in[0,1]$.
Concavity makes the secant slope to the right of $z_j$ at most
the slope from $z_{j-1}$ to $z_j$. Thus
\[
 Z(z)\le Z(z_j)+\lambda\,[Z(z_j)-Z(z_{j-1})].
\]
The function $\beta_0\sqrt{z+m}$ is also concave. Between
$z_j$ and $z_{j+1}$ it is bounded below by the chord
\[
 (1-\lambda)\beta_0\sqrt{z_j+m}+\lambda\beta_0\sqrt{z_{j+1}+m}.
\]
The difference of the upper and lower affine bounds is affine
in $\lambda$. If the two endpoint values
\[
 Z(z_j)-\beta_0\sqrt{z_j+m},\qquad
 2Z(z_j)-Z(z_{j-1})-\beta_0\sqrt{z_{j+1}+m}
\]
are strictly negative, then $\tau(k_+,\sqrt{z+m},m)<\beta_0$
on the whole cell. Figure~\ref{fig:layer-secant-test} shows the two
lines used in the comparison.

For the arithmetic, evaluate \eqref{eq:kernel-radial-slope} using
the terms of the four radial sums through index $30$. Write
$t_j=(k_+^2r^2/4)^j/(j!)^2$ for the basic Bessel term.
Each sum has a positive tail bounded by $2000t_{31}$ as in the
paragraph following \eqref{eq:kernel-radial-slope}. With $0<a<S$ put
$v=(S^2-a^2)/(S^2+a^2)$. For the logarithm the code uses
\[
 0\le\log(S/a)-\sum_{j=0}^{199}\frac{v^{2j+1}}{2j+1}
 \le\frac{v^{401}}{401(1-v^2)}.
\]
The range $v<0.91$ also gives the simpler upper bound $2v^{401}$.
The script checks positive denominators and rounds interval endpoints
outward on the $10^{-30}$ grid.

In the first table, the column labelled ``outer'' bounds the maximum
of these two expressions. The column labelled ``inner'' bounds
\(rU'\left(r\right)\) for
\(a^2=h_0,\ r^2=h_0+1-m,\ \xi=-\beta_0\). The third column encloses
\(10^{15}\left(k_+I_1\left(k_+\right)/I_0\left(k_+\right)-\beta_0\right)\).
The outer and inner bounds are multiplied by \(10^{10}\).
Their negative signs give the layer comparisons used below.
\begin{center}
\small
\setlength{\tabcolsep}{4pt}
\begin{tabular}{c|c|c|c|r|r}
\hline
\(\beta_0\) & \(k_+\) & \(\text{Bessel pair}\) & \(m,\ h_0\) & \(\text{outer}\) & \(\text{inner}\)\\\hline
\(3.8\) & \(4.340616975516\) & \(\left(1572,1573\right)\) & \(0.89444771,\ 0.0429217\) & \(-13344\) & \(-30365\)\\
\(4\) & \(4.538036419557\) & \(\left(1961,1962\right)\) & \(0.87880784,\ 0.0585120\) & \(-13728\) & \(-28609\)\\
\(4.1\) & \(4.636858804770\) & \(\left(1255,1256\right)\) & \(0.87097165,\ 0.0674453\) & \(-13883\) & \(-27361\)\\
\(4.111531\) & \(4.648258483647\) & \(\left(1541,1542\right)\) & \(0.87006848,\ 0.0685253\) & \(-13913\) & \(-29483\)\\
\hline
\end{tabular}
\end{center}

The next table locates the maximum of the outer slope for the same
four choices of $\beta_0$. In each row, the last three intervals contain
$10^{10}\left(\tau\left(k_+,S,m\right)-\beta_0\right)$ at
$S=S_-,S_m,S_+$, in that order. The middle interval lies above
the two endpoint intervals. Together with the one-maximum property
proved above, these comparisons place the maximum between $S_-$
and $S_+$.
{\par\small
\begin{center}
\small
\setlength{\tabcolsep}{4pt}
\begin{tabular}{c|c|ccc}
\hline
\(\beta_0\) & \(S_-,S_m,S_+\) & \multicolumn{3}{c}{\(\tau-\beta_0\)}\\\hline
\(3.8\) & \(1.0854,1.0863,1.0872\) & \(\left(-25384,-25383\right)\) & \(\left(-12483,-12482\right)\) & \(\left(-24047,-24046\right)\)\\
\(4\) & \(1.0899,1.0908,1.0917\) & \(\left(-25693,-25692\right)\) & \(\left(-12800,-12799\right)\) & \(\left(-23715,-23714\right)\)\\
\(4.1\) & \(1.0920,1.0929,1.0938\) & \(\left(-24416,-24415\right)\) & \(\left(-12904,-12903\right)\) & \(\left(-24911,-24910\right)\)\\
\(4.111531\) & \(1.0922,1.0931,1.0940\) & \(\left(-25174,-25173\right)\) & \(\left(-12930,-12929\right)\) & \(\left(-24175,-24174\right)\)\\
\hline
\end{tabular}
\end{center}
}

For example, in the $\beta_0=3.8$ row the middle slope difference,
multiplied by $10^{10}$, is in $(-12483,-12482)$, while both endpoint
intervals are below $-24046$. The unique maximum is between
$1.0854$ and $1.0872$. The preceding affine test bounds the entire
maximum search interval, with scaled upper bound $-13344$ on
$10^{10}(Z-\beta_0S)$. Dividing by $S>0$, and using the position
of the maximum, gives $\tau(k_+,S,m)<\beta_0$ for every $S\ge1$.

For the inner computation set $a=\sqrt{h_0}$ and
$R=\sqrt{h_0+1-m}$. Let $U$ solve $(rU')'=k_+^2rU$ on $[a,R]$,
with $U(a)=1$ and $U'(a)=-\beta_0$. On the interval before a
possible first zero, $rU'(r)\ge-\beta_0 a$ by integration of the
equation, so
\[
 U(r)\ge 1-\beta_0 a\log(r/a)\ge 1-\beta_0(R-a)>0 .
\]
For the four rows one has $R-a<0.178$ and $\beta_0<4.112$, so the
bound excludes a first zero. The table certifies $RU'(R)<0$.
For comparison let $V$ be the positive mixed-layer solution with
$V(a)=1$ and $V'(R)=0$. The derivatives of $U,V$ satisfy
$(r(U'V-UV'))'=0$, since both solve the same radial equation.
Consequently
\[
 a[-\beta_0-V'(a)]=R\,U'(R)V(R)<0
 \quad\Longrightarrow\quad -V'(a)<\beta_0 .
\]
Thus neither test layer reaches slope $\beta_0$ at its Robin edge
at $k=k_+$. At fixed radii the slope is increasing in $k$ by
\eqref{eq:layer-dtn}, so both strict signs persist at the true
disk wave number $\beta_D^{-1}(\beta_0)$.

For the outer layer at $S\ge1$, its width
$m/(S+\sqrt{S^2-m})$ is less than $1$.
The inner test width $R-a$ is also less than $1$.
The fixed-layer part of the proof of Lemma~\ref{lem:crossing}
gives a positive derivative of $\beta_{\mathrm{lay}}-\beta_D$
at every positive zero for either layer with these widths.
A strict negative value at $\beta_0$ therefore remains negative
at each smaller positive disk parameter. In fact a last zero
before a negative value would have a negative or zero derivative
from its right.

At fixed Robin radius the mixed slope increases with the tested
layer width. This follows by restricting the minimizing profile
for a larger layer to the smaller one in the fixed-value energy:
the discarded integral is strictly positive.
The required outer area is therefore greater than $\pi m$ for
each perimeter radius $s\ge1$. By the increase of
$T_{\mathrm{in}}(a)$ in $a$ used in \eqref{eq:terminal-inner-superadd},
the required inner area is greater than $\pi(1-m)$ for every
$h\ge h_0$. Adding the strict bounds and using the trial energy
comparison of Section~\ref{sec:critical-near} proves
\begin{equation}\label{eq:hole-area-screens}
 0<\beta\le \beta_0\quad\Longrightarrow\quad h<h_0
 \qquad\text{for every candidate}.
\end{equation}
The largest cutoff in the table is $0.0685253$.

\paragraph{The terminal flux radius.}
Two further layer comparisons give the bounds on \(W\) used in
the terminal contact estimates. The table lists the outer radius
\(S\), the layer area divided by \(\pi\), denoted by \(m\), and
an interval containing the outer slope. Both rows use
\(k_+=4.648257863\).
\begin{center}
\small
\setlength{\tabcolsep}{4pt}
\begin{tabular}{c|c|c}
\hline
\(S\) & \(m\) & \(\tau\left(k_+,S,m\right)\)\\\hline
\(1.004\) & \(0.960\) & \(\left(4.11147413,4.11147415\right)\)\\
\(1.44\) & \(1\) & \(\left(4.11053681,4.11053682\right)\)\\
\hline
\end{tabular}
\end{center}
The script \texttt{verify\_layer\_screen.cjs} checks the two slope
intervals and all of the preceding hole-area screens.
At $\beta_c$, each table test has slope less than the disk value:
$k_+=4.648257863$ is an upper bound on the critical wave number
and the interval upper endpoints are less than $\beta_c$.
The fixed-layer argument above extends both inequalities to smaller
positive $\beta$.

Suppose $W\ge1.44$. At $m=1$ the slope at the left limit $S=1$
is exactly the unit-disk slope $\beta$. The tested slope at
$1.44$ is strictly less than $\beta$. Therefore $1.44$ lies on the
decreasing part of the slope curve, and $\tau(k,W,1)<\beta$.
The reference layer of outer radius $W$ and slope $\beta$
must then have area greater than $\pi$. On the other hand,
\eqref{eq:kernel-terminal-area} with $L=0$ bounds that reference area
above by the active area $\pi(a(1)-c)$ in the domain. The latter
is at most $\pi(1+h-c)\le\pi$ by $c\ge h$. Hence
\begin{equation}\label{eq:flux-radius-upper}
 W<1.44.
\end{equation}

For the narrower range $4.1\le\beta\le\beta_c$, suppose $W\le S_0:=1.004$. Write $\psi$ for the solution
of \eqref{eq:reference-radius-flow} with terminal value $S_0$, and
$b_0=\psi(0)$. The comparison at terminal value $W$ and the increase
of the reference radius in its terminal value, as proved in
Section~\ref{sec:kernel-cert}, give $w(x)\le\psi(x)$ for $0<x<1$.
If $W\le1$, use the disk reference with terminal value $1$ first.
The reference area satisfies $S_0^2-b_0^2>0.960$ by the first
slope test in the table.
Set $I_\psi=4\beta\int_0^1x^2\psi(x)/B(x)^2\dd x$.
The flux identity \eqref{eq:gradient-terminal-flux} on the radial
layer reads
\[
 S_0^2-b_0^2=\frac{2S_0}{1+\eta}-I_\psi .
\]
Substitute the domain version of the same identity into the
perimeter bound \eqref{eq:gradient-base-perimeter}.
The terms involving $W$ cancel. Then replace $w$ by $\psi$ in the
nonnegative integral and apply the displayed reference identity:
\begin{equation}\label{eq:terminal-flux-small-W}
 \begin{aligned}
 s&\le \frac{1+\eta}{2}
       \left(1+h-c+4\beta\int_0^1\frac{x^2w(x)}{B(x)^2}\dd x\right)\\
  &\le S_0+\frac{1+\eta}{2}\big(1+h-c-(S_0^2-b_0^2)\big)
   < S_0+0.040\,\frac{1+\eta}{2}
   \le 1.02692 .
 \end{aligned}
\end{equation}
The strict step uses $c\ge h$. At the lower parameter endpoint
$\beta=4.1$, the first table bounds the disk wave number above by
$4.636858804770$. Thus
\[
 \eta(4.1)\le\frac{4.636858804770^2-4.1^2-4.1}{4.1}<0.146 .
\]
The decrease of $\eta$ in \eqref{eq:kernel-parameter-derivatives}
gives $(1+\eta)/2\le0.573$ for $4.1\le\beta\le\beta_c$.
If $d\ge0.055$, we also have
$s\ge \sqrt{1.055(1+h)}\ge\sqrt{1.055}>1.02692$.
The contradiction gives $1.004<W<1.44$ in that band and deficit range.

\paragraph{Strict comparison and equality.}
\begin{proof}[Completion of the proof of Proposition~\ref{prop:small-deficit}]
For candidates, the hole-area screens \eqref{eq:hole-area-screens}
in Section~\ref{sec:terminal-screen} give
\[
\begin{array}{c|cccc}
 \text{upper bound on }\beta &3.8&4&4.1&\beta_c\\ \hline
 \text{strict upper bound on }h&0.0429217&0.0585120&0.0674453&0.0685253 .
\end{array}
\]
The first bound in particular holds for $\beta\le3.5$.
Table~\ref{tab:terminal-near-cover} in Section~\ref{sec:near-checks}
uses corresponding upper endpoints for $R_O=\sqrt{1+h}$
to cover every candidate with $1.66\le\beta\le\beta_c$.
For $d>0$, the accepted cells give either
\eqref{eq:terminal-V} or a strict excess of the layer-area sum
at the perimeter radius $s$. Each provides a trial with
$Q_\Omega(V)<0$, in contradiction to \eqref{eq:shifted-trial-form}.

If $d=0$, the Fourier calculation gives $R_\gamma=1$ and $w=0$.
Then $O$ is a disk and $r=1$, $c_\nu=1$ on its normalized
boundary. Thus $E_{\mathrm{out}}=0$ since $f'(1)=\beta_O f(1)$.
For equality, \eqref{eq:terminal-outer-energy} requires
$\rho=\sigma$ and equality in \eqref{eq:terminal-inner-superadd}.
By \eqref{eq:terminal-layer-area}, a nondisk equality case has
$\beta=\beta_c$, $h=a_c^2$, and a single circular hole.

To rule out a displaced critical hole, let $e$ be the distance
between the centers and take the ray from the outer center
through the hole center. If $e>0$, then $e+a_c<R_O$ since the
hole lies strictly inside $O$. On this ray the outer trial
is greater than $1$ for $\sigma<r<R_O$. On the part of the ray
beyond the hole, the radius about the hole center is $r-e$.
The inner trial is greater than $1$ when $a_c<r-e<\sigma$,
because $\rho=\sigma$ in the critical annulus. Combining the
conditions gives
\[
 \max\{\sigma,e+a_c\}<r<\min\{R_O,e+\sigma\}.
\]
Indeed $\sigma<R_O$ and $\sigma<e+\sigma$, and also
$e+a_c<R_O$ and $e+a_c<e+\sigma$. Thus the interval is nonempty.
At each point strictly inside it, both profiles exceed $1$
on a neighborhood of positive area. On that neighborhood
both excess densities are positive, so the excess of the
maximum is strictly less than their sum almost everywhere.
The estimate \eqref{eq:terminal-outer-energy} is then strict.
This excludes $e>0$ in an equality case.
Figure~\ref{fig:eccentric-overlap} illustrates the interval.

\begin{center}
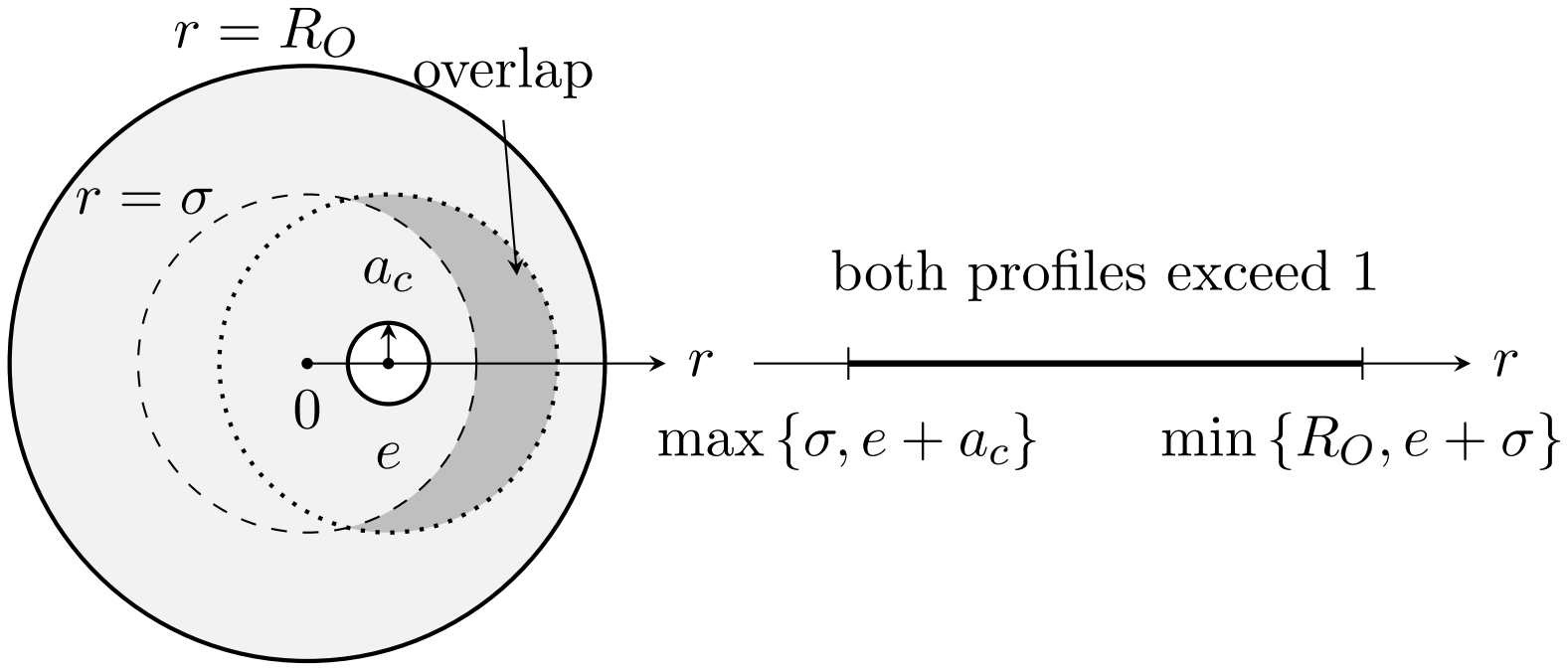

\begin{minipage}{\linewidth}
\centering
\begin{tikzpicture}[>=stealth,font=\small,scale=0.9]
\fill[black!5] (0,0) circle (2.2);
\begin{scope}
\clip (0.6,0) circle (1.25);
\fill[black!25,even odd rule] (0,0) circle (2.2) (0,0) circle (1.25);
\end{scope}
\draw[thick] (0,0) circle (2.2);
\draw[dashed] (0,0) circle (1.25);
\draw[dotted,thick] (0.6,0) circle (1.25);
\filldraw[fill=white,thick] (0.6,0) circle (0.3);
\draw[->] (0,0)--(2.65,0) node[right] {$r$};
\fill (0,0) circle (1.2pt);
\fill (0.6,0) circle (1.2pt);
\node[below] at (0,-0.04) {$0$};
\node[below] at (0.6,-0.43) {$e$};
\draw[->] (0.6,0)--(0.6,0.3);
\node[above] at (0.6,0.37) {$a_c$};
\node at (-0.3,2.45) {$r=R_O$};
\node at (-1.2,1.2) {$r=\sigma$};
\draw[->] (1.45,1.8)--(1.55,0.65);
\node[above] at (1.45,1.8) {overlap};
\begin{scope}[xshift=3.3cm]
\draw[->] (0,0)--(5.3,0) node[right] {$r$};
\draw[very thick] (0.7,0)--(4.5,0);
\draw (0.7,-0.12)--(0.7,0.12);
\draw (4.5,-0.12)--(4.5,0.12);
\node[below] at (0.7,-0.2) {$\max\left\{\sigma,e+a_c\right\}$};
\node[below] at (4.5,-0.2) {$\min\left\{R_O,e+\sigma\right\}$};
\node[above] at (2.6,0.3) {both profiles exceed $1$};
\end{scope}
\end{tikzpicture}
\captionsetup{hypcap=false}
\captionof{figure}{Displacing the hole of the critical annulus creates overlap
between the two active layers. Here \(e\) is the distance between the
centers and \(a_c<\sigma<R_O=\sqrt{1+a_c^2}\).
The dashed circle is centered at the outer center and the
dotted circle at the hole center, both with radius \(\sigma\).
The shaded part lies outside the dashed circle and inside the dotted circle.
On the displayed ray the overlap contains the interval on the right,
which is nonempty whenever \(0<e<R_O-a_c\). The two panels use separate scales.}
\label{fig:eccentric-overlap}
\end{minipage}
\end{center}

The critical concentric annulus attains the disk value by
Theorem~\ref{thm:annulus}.
\end{proof}

\subsection{A torsion correction for small holes}\label{sec:micro-shell}

For $3.8\le\beta\le\beta_c$, the small-deficit comparison reaches
$d=0.025$. The contact tests at the smallest hole areas start at
$d=0.055$. We join the two ranges for $h\le0.00125$ by modifying the
radial trial. The modification improves the integral over the domain
without changing the radial dependence of the boundary value.
We first derive the energy estimate for one choice of the trial
coefficients. We then explain how the six choices in
Appendix~\ref{data:trials} give a negative bound for every admissible
boundary.

Put $R_O=\sqrt{1+h}$ and $\widetilde O=O/R_O$. Thus
$|\widetilde O|=\pi$ and $\Per(\widetilde O)=2\pi\ell$ with
$\ell=\sqrt{1+d}$. Choose the origin at the arclength mean of
$\partial\widetilde O$. For $x\in\widetilde O$ set $r=|x|$ and
$\delta=r-1$. The parameters satisfy
$\beta=\beta_D(k)$ and $g=k^2-\beta^2-\beta$.
If $p$ is a function on the boundary, write
\[
 \langle p\rangle=\frac{1}{2\pi\ell}\int_{\partial\widetilde O}p\dd s
 =\frac{1}{2\pi}\int_0^{2\pi}p(\gamma(t))\dd t ,
\]
where $\gamma:[0,2\pi]\to\partial\widetilde O$ is the positive
constant-speed parametrization with $|\gamma'(t)|=\ell$.
The signed radial moment is $q=\langle r^2-1\rangle/d$.
Each of the six overlapping moment intervals in Appendix~\ref{data:trials}
prescribes a set of coefficients for this $q$. The radius and moment
tests below justify using those intervals and give $r_-<r<r_+$ on the
boundary in a chosen row.

Let $F_{\widetilde O}\in H^1(\widetilde O)$ be the weak solution
of
\[
 (-\Delta+k^2)F_{\widetilde O}=0\quad\text{in }\widetilde O,\qquad
 F_{\widetilde O}=1\quad\text{on }\partial\widetilde O .
\]
The trial on $\widetilde O$ is $u(x)=f(|x|)+cF_{\widetilde O}(x)$
with $c>0$ from the selected row. In this subsection $c$ is a trial
coefficient. The boundary trace of $u$ is simply $f(r)+c$.

The radial profile is
\begin{equation}\label{eq:torsion-trial-profile}
 f\left(r\right)=\begin{cases} I_0\left(kr\right)/I_0\left(k\right),&r\le1,\\
                  \exp\left(\beta\delta+\zeta\delta^2\right),&r\ge1.
      \end{cases}
\end{equation}
At $r=1$, each piece has value $1$ and derivative
$\beta=kI_1(k)/I_0(k)$. For $r<1$ the Bessel equation gives
$\Delta f=k^2f$. On the outer piece set $p(r)=\beta+2\zeta(r-1)$,
so that $f'=pf$. Then
\[
 \frac{\Delta f}{f}=p^2+2\zeta+\frac p r,\qquad
 \frac{\mathrm d}{\mathrm dr}\left(p^2+2\zeta+\frac p r\right)
    =4\zeta p+\frac{2\zeta}{r}-\frac p{r^2}<0 .
\]
The last inequality holds because $-0.01250\le\zeta<0$ and
$p\ge3.8-2(0.01250)(0.33)>3.79$ on $1\le r\le1.33$.
In particular $p^2+2\zeta>0$. The value at $r=1$ is
$\beta^2+\beta+2\zeta<k^2$ since $g>0.5900$.
The radius tests give $r_+<1.33$, and $|x|$ attains its maximum
on the boundary. Thus $0\le\Delta f\le k^2 f$ throughout
$\widetilde O$ in the weak sense.

Put $J(r)=A\delta+B\delta^2+G\delta^3$ and $C=3.79109$.
Here $A,B,G,\nu_{\mathrm{tr}},\omega$ are the polynomial and
flux coefficients listed in Appendix~\ref{data:trials}.
We will compare the energy of $u$ with a boundary integral
involving $J$. The polynomial $J$ is used in that bound.

\paragraph{The boundary flux and the two pointwise tests.}
Define $H=\left(f+2c\right)f'$ for $r\le1$. For $r\ge1$ define it instead by
\[
 rH\left(r\right)=\beta\left(1+2c\right)+\int_1^r t\left\{f'^2\left(t\right)+k^2 f^2\left(t\right)+2ck^2f\left(t\right)\right\}\dd t.
\]
To see why this choice is useful, consider the radial vector
field $H(r)x/r$. Its divergence for $r>0$ is $(rH)'/r$.
On $0<r<1$ the equation $(rf')'=k^2rf$ gives
\[
 (r(f+2c)f')'=rf'^2+(f+2c)(rf')'
              =r\big[f'^2+k^2(f^2+2cf)\big].
\]
For $r>1$ the integral formula gives the same derivative.
Both values of $H(1)$ are $\beta(1+2c)$, so the divergence
has no jump term at $r=1$. At the origin $H(r)=O(r)$,
which gives zero flux in the limit on a small circle.
Thus the divergence is $f'^2+k^2(f^2+2cf)$ on the whole domain.

Put $S_0\left(r\right)=2\left[H-\beta\left(f+c\right)^2+\beta c^2-\left(1+2c\right)g\delta\right]$, with the quotient
$S_0/\delta^2$ evaluated on each side by the removable one-sided limit of the quotient.
The subtractions in $S_0$ remove the constant and linear terms
at $r=1$. In fact, $f(1)=1$, $f'(1)=\beta$ and
$H(1)=\beta(1+2c)$ give $S_0(1)=0$. Also
\[
 H'(1)=\beta^2+(1+2c)k^2-H(1),\qquad
 H'(1)-2\beta^2(1+c)=(1+2c)g,
\]
which gives $S_0'(1)=0$. Each piece is smooth up to $r=1$,
so $S_0/\delta^2$ has a finite limit on each side.
The two residuals used in the boundary estimate are
\begin{equation}\label{eq:band38-potential-first}
 H-\nu_{\mathrm{tr}} r-\omega(r-r^{-1})-(J')^2>0.
\end{equation}
\begin{equation}\label{eq:band38-potential}
 C(A+B\delta+G\delta^2)^2+(1+2c)g-\nu_{\mathrm{tr}}
       -2\omega(1+r^{-1})-S_0(r)/\delta^2>0.
\end{equation}
These inequalities are used only on the listed radius intervals.

Use the Fourier expansion $\gamma(t)=\sum_n\gamma_ne^{int}$ of
the centered boundary curve. Here
$\gamma_n=(2\pi)^{-1}\int_0^{2\pi}\gamma(t)e^{-int}\dd t$. Its first Fourier coefficient can be
chosen real and positive. Use the normalized Fourier weights
$z_n=n\left(n-1\right)|\gamma_n|^2/d$ for $n\ne0,1$. Then
$\sum z_n=1$, $q=-\sum z_n/n$, and
$R_\gamma^2=|\gamma_1|^2=1-d\sum z_n/\left(n-1\right)$.

\paragraph{The energy saved by the correction.}
We first estimate the energy in the normalized filled domain.
The torsion correction affects the interior but keeps the
boundary value $f+c$.
Use the shifted form
\begin{equation}\label{eq:torsion-shifted-form}
 Q_{\widetilde O}(v)=\int_{\widetilde O}(|\nabla v|^2+k^2v^2)\dd x
                  -\beta\int_{\partial \widetilde O}v^2\dd s.
\end{equation}
For the torsion energy calculation write
\[
 E_{\mathrm{out}}=\int_{\partial \widetilde O}
       \left[Hc_\nu-\beta(f+c)^2+\beta c^2\right]\dd s.
\]
Here \(c_\nu=(x/r)\cdot\boldsymbol n\) is the radial component of the
outward normal, and the constant \(\beta c^2\) is included to keep the
remaining constant term separate. We claim the energy estimate
\begin{equation}\label{eq:shell-energy}
 \frac{Q_{\widetilde O}(f+cF_{\widetilde O})}{\pi d}
 \le\frac{E_{\mathrm{out}}}{\pi d}
       +c^2\left(g-\frac{k^2}{I_0^2(k)}+\frac{\beta d}{(1+\ell)^2}\right).
\end{equation}

We also claim the boundary estimate from the pointwise residuals
\begin{equation}\label{eq:shell-energy-boundary}
 \frac{E_{\mathrm{out}}}{\pi d}
 \le-\frac{2\nu_{\mathrm{tr}}}{1+\ell}+\ell q[(1+2c)g-\nu_{\mathrm{tr}}-2\omega]
       +\frac{C\ell^2|J_0|^2+2(C\ell^2-1)|J_1|^2}{\ell d}.
\end{equation}
Here \(J_j=\langle J(r)e^{-ijt}\rangle\) on the centered
constant-speed boundary parametrization.

Let $w_{\widetilde O}\in H_0^1(\widetilde O)$ solve
$(-\Delta+k^2)w_{\widetilde O}=1$. The maximum principle yields
$w_{\widetilde O}\ge0$. Testing the equation with $w_{\widetilde O}$
gives $\int(|\nabla w_{\widetilde O}|^2+k^2w_{\widetilde O}^2)
=\int w_{\widetilde O}$. The function $1-k^2w_{\widetilde O}$ solves
the equation for $F_{\widetilde O}$ and has trace $1$, so
$u=f+c-ck^2w_{\widetilde O}$. For clarity, write $w=w_{\widetilde O}$
in the next calculation. The difference of energies has no boundary
term because $w$ vanishes there. Its interior cross term is
\[
 -2ck^2\!\int_{\widetilde O}
       \big[\nabla w\cdot\nabla f+k^2w(f+c)\big]\dd x
 =-2ck^2\!\int_{\widetilde O}w(-\Delta+k^2)f\dd x
       -2c^2k^4\!\int_{\widetilde O}w\dd x.
\]
The square of $ck^2w$ contributes $c^2k^4\int w$ by the torsion
identity. Adding both contributions gives
\begin{equation}\label{eq:torsion-saving}
\begin{aligned}
 Q_{\widetilde O}(f+cF_{\widetilde O})
 &=Q_{\widetilde O}(f+c)-2ck^2\int_{\widetilde O}w_{\widetilde O}(-\Delta+k^2)f\dd x
                  -c^2k^4\int_{\widetilde O}w_{\widetilde O}\dd x\\
 &\le Q_{\widetilde O}(f+c)-c^2k^4\int_{\widetilde O}w_{\widetilde O}\dd x.
\end{aligned}
\end{equation}
The inequality in \eqref{eq:torsion-saving} uses \(w_{\widetilde O}\ge0\) and
\((-\Delta+k^2)f\ge0\). The pieces of \(f\) have matching first
derivatives, so the distributional Laplacian of the profile has no interface mass.

The definition of \(H\) and the divergence theorem also give
\[
 Q_{\widetilde O}(f+c)=E_{\mathrm{out}}+c^2(k^2|\widetilde O|-\beta\Per(\widetilde O)).
\]
It remains to estimate \(\int_{\widetilde O}w_{\widetilde O}\dd x\) and then to bound
the boundary term.

Take as model the annulus $\sqrt d<r<\ell$. Its area is $\pi$
because $\ell^2-d=1$. Let $v$ solve $(rv')'=k^2rv$ on the radial
interval $[\sqrt d,\ell]$, with $v'(\sqrt d)=0$ and $v(\ell)=1$,
and put $\mathcal R=\ell v'(\ell)$. The model torsion profile
in inward distance $t=\ell-r$ is
\[
 t_0=\ell-\sqrt d,\qquad
 \widehat w(t)=
 \begin{cases}
  (1-v(\ell-t))/k^2,&0\le t\le t_0,\\
  (1-v(\sqrt d))/k^2,&t\ge t_0.
 \end{cases}
\]
Use $\widehat w$ composed with inward distance as a competitor
for $w_{\widetilde O}$. The competitor vanishes at $t=0$. Define
\[
 j\left(t\right)=\widehat w'^2\left(t\right)+k^2\widehat w^2\left(t\right)-2\widehat w\left(t\right),
 \qquad j_0=j\left(t_0\right).
\]
For $r=\ell-t$ in the model annulus, integrate the equation from
$\sqrt d$ to $r$. The solution is positive and increasing there, so
\[
 \frac{\widehat w'(t)}{\ell-t}
   =\frac{v'(r)}{k^2r}
   =\frac{1}{r^2}\int_{\sqrt d}^{r}s v(s)\dd s
   \le \frac{v(r)(r^2-d)}{2r^2}
   \le\frac{1-k^2\widehat w(t)}2 .
\]
Furthermore $\widehat w''=-(1-k^2\widehat w)+\widehat w'/(\ell-t)$.
Differentiating the energy density now gives
\[
 j'\left(t\right)=2\widehat w'\left(t\right)
 \left(-2\left(1-k^2\widehat w\left(t\right)\right)
              +\frac{\widehat w'\left(t\right)}{\ell-t}\right)\le0.
\]

For $x\in\widetilde O$ let
$\delta_{\widetilde O}(x)=\operatorname{dist}(x,\partial\widetilde O)$.
For almost every $t>0$ let
$L_{\widetilde O}(t)=\mathcal H^1(\{x\in\widetilde O:
\delta_{\widetilde O}(x)=t\})$ be the length of the distance level. For the
variational functional
\[
 \mathcal J_{\widetilde O}\left(z\right)=\int_{\widetilde O}
 \left(|\nabla z|^2+k^2z^2-2z\right)\dd x,
\]
coarea, \(|\widetilde O|=\pi\), and \(L_{\widetilde O}\left(t\right)\le2\pi\left(\ell-t\right)\)
on the active layer yield
\begin{align*}
 \mathcal J_{\widetilde O}\left(\widehat w\circ\delta_{\widetilde O}\right)
 &=\pi j_0+\int_0^{t_0}\left(j\left(t\right)-j_0\right)L_{\widetilde O}\left(t\right)\dd t\\
 &\le\pi j_0+2\pi\int_0^{t_0}
              \left(j\left(t\right)-j_0\right)\left(\ell-t\right)\dd t\\
 &=-\frac{\pi}{k^2}+\frac{2\pi\mathcal R}{k^4}.
\end{align*}
Here $j(t)-j_0\ge0$, and
$2\pi\int_0^{t_0}(\ell-t)\dd t=\pi$ cancels the added constant
$\pi j_0$ in the model. To evaluate the remaining model integral,
write $r=\ell-t$ and expand:
\[
 j(t)=\frac{v'(r)^2+k^2v(r)^2}{k^4}-\frac1{k^2}.
\]
The integral of $r(v'{}^2+k^2v^2)$ has boundary values
$[rvv']_{\sqrt d}^{\ell}=\mathcal R$, which gives the last equality.
Since \(w_{\widetilde O}\) minimizes \(\mathcal J_{\widetilde O}\) over \(H^1_0\left(\widetilde O\right)\) and
\(\mathcal J_{\widetilde O}\left(w_{\widetilde O}\right)=-\int_{\widetilde O}w_{\widetilde O}\dd x\), this proves
\(k^2\int_{\widetilde O}w_{\widetilde O}\dd x\ge\pi-2\pi\mathcal R/k^2\).

To bound the torsion term in \eqref{eq:torsion-saving}, use the same
fixed-trace comparison as in \eqref{eq:terminal-screen-energy}.
For the model annulus, put \(x=(r^2-d)/2\), so that
\(0<x<1/2\). Its normalized Dirichlet-to-Neumann energy is
\begin{equation}\label{eq:torsion-model-energy}
 \mathcal R=\min_{g(1/2)=1}
       \int_0^{1/2}\bigl((d+2x)|g'|^2+k^2|g|^2\bigr)\dd x.
\end{equation}
In \eqref{eq:torsion-model-energy}, take the competitor
$p_D(x)=u_D(\sqrt{2x})$, where $u_D(r)=I_0(kr)/I_0(k)$
is the disk profile on $[0,1]$. By integration by parts the
disk part has value $[r u_Du_D']_0^1=\beta$. The remaining
integral is $d\int|p_D'|^2\dd x=d\int_0^1u_D'{}^2/r\dd r$
because $\dd x=r\dd r$ and $p_D'=u_D'/r$.
The disk equation gives
$(k^2u_D^2-u_D'{}^2)'=2u_D'{}^2/r$.
Use $u_D(1)=1$, $u_D'(1)=\beta$, $u_D'(0)=0$, and
$u_D(0)=1/I_0(k)$ to obtain
\[
 \mathcal R\le \beta+d\int_0^1\frac{\left[\partial_r\left(I_0\left(kr\right)/I_0\left(k\right)\right)\right]^2}{r}\dd r
 =\beta+\frac d2\left(k^2-\beta^2-\frac{k^2}{I_0^2\left(k\right)}\right).
\]

Combining the preceding two bounds, \(|\widetilde O|=\pi\), and
\(\Per(\widetilde O)=2\pi\ell\), the coefficient of \(c^2\) is at most
\[
\begin{aligned}
 k^2\pi-2\pi \beta\ell-k^4\int_{\widetilde O}w_{\widetilde O}\dd x
 &\le2\pi\mathcal R-2\pi \beta\ell\\
 &\le\pi d\left(k^2-\beta^2-\frac{k^2}{I_0^2(k)}
                             -\frac{2\beta}{1+\ell}\right)\\
 &=\pi d\left(g-\frac{k^2}{I_0^2(k)}
                             +\frac{\beta d}{(1+\ell)^2}\right).
\end{aligned}
\]
For the last equality use
$1-2/(1+\ell)=(\ell-1)/(1+\ell)=d/(1+\ell)^2$.
This proves \eqref{eq:shell-energy}.

\paragraph{The boundary part of the energy.}
To prove \eqref{eq:shell-energy-boundary}, put $V=\nu_{\mathrm{tr}} r+\omega(r-r^{-1})$ and
\(c_\nu=(x/r)\cdot\boldsymbol n\). The integrand defining \(E_{\mathrm{out}}\)
has the exact decomposition
\[
\begin{aligned}
 Hc_\nu-\beta(f+c)^2+\beta c^2
 &=[H-\beta(f+c)^2+\beta c^2-V]\\
 &\quad-(H-V)(1-c_\nu)+Vc_\nu.
\end{aligned}
\]
The radial field with magnitude \(V\) has total flux
\[
 \int_{\partial \widetilde O}Vc_\nu\dd s
 =2\nu_{\mathrm{tr}}|\widetilde O|+\omega(2|\widetilde O|-2\pi)=2\pi\nu_{\mathrm{tr}}.
\]
Here the field $x$ has divergence $2$. The field $x/r^2$
has divergence $0$ off the origin and outward flux $2\pi$
on a small circle centered at the origin. The winding argument
below puts the origin inside $\widetilde O$, so the outer flux of
$x/r^2$ is also $2\pi$. Because $r_t=(x/r)\cdot\gamma'$,
$r_t^2/\ell^2=1-c_\nu^2\le2(1-c_\nu)$. The first residual \eqref{eq:band38-potential-first} and
\(1-c_\nu\ge r_t^2/(2\ell^2)\) give
\[
 -(H-V)(1-c_\nu)\le-\frac{|J_t|^2}{2\ell^2}.
\]

For the other term, the definition of \(S_0\) and the second
residual \eqref{eq:band38-potential} give
\[
\begin{aligned}
 H-\beta(f+c)^2+\beta c^2-V
 &\le(1+2c)g\delta+\frac{\delta^2}{2}
       [(1+2c)g-\nu_{\mathrm{tr}}-2\omega(1+r^{-1})]-V+\frac C2J^2\\
 &=-\nu_{\mathrm{tr}}+\frac{(1+2c)g-\nu_{\mathrm{tr}}-2\omega}{2}(r^2-1)
       +\frac C2J^2.
\end{aligned}
\]
The equality follows from
\(2\delta+\delta^2=r^2-1\) and
\((r-r^{-1})+\delta^2(1+r^{-1})=r^2-1\).
Integrate over \(\partial \widetilde O\), use \(\dd s=\ell\dd t\),
\(\langle r^2-1\rangle=dq\), and \(\ell-1=d/(1+\ell)\).
We obtain
\[
\begin{aligned}
 E_{\mathrm{out}}
 &\le-2\pi\nu_{\mathrm{tr}}(\ell-1)
   +\pi\ell dq[(1+2c)g-\nu_{\mathrm{tr}}-2\omega]\\
 &\quad+\frac1{2\ell}\int_0^{2\pi}
                   (C\ell^2J^2-|J_t|^2)\dd t.
\end{aligned}
\]

Parseval evaluates the remaining quadratic term:
\[
\begin{aligned}
 \frac{1}{2\ell}\int_0^{2\pi}
       (C\ell^2J^2-|J_t|^2)\dd t
 &=\frac{\pi}{\ell}\sum_{n\in\mathbb Z}
             (C\ell^2-n^2)|J_n|^2\\
 &\le\frac{\pi}{\ell}
       \left[C\ell^2|J_0|^2+2(C\ell^2-1)|J_1|^2\right].
\end{aligned}
\]
The terms with \(|n|\ge2\) are nonpositive because
\(C\ell^2\le C(1+0.055)<4\), and \(J\) is real, so the
two first-frequency terms have equal moduli. This proves
\eqref{eq:shell-energy-boundary}.

\paragraph{An energy bound uniform over the six trials.}
The two wave-number intervals checked below overlap and cover
$3.8\le\beta\le\beta_c$.
Throughout them \(k\le4.648259\) and \(0.5900<g<0.6020\), by
the monotonicity obtained from \eqref{eq:kernel-parameter-derivatives}.
The same six rows give the small-hole comparison over this whole range.

To include the cubic term in the support, use
\[
 \|\delta\|_\infty<0.34,\qquad
 \frac{\left\langle\delta^2\right\rangle}{d}\le
 \frac{1+s_0}{6}+\sqrt{\left(\frac{1+s_0}{12}\right)^2+\frac{\left(1-s_0\right)^2}{48}}
 +\frac{0.055}{\left(1+\sqrt{0.945}\right)^2}<0.39,
\]
where $s_0=1-1/1.32954$.
For the variance estimate write $e^{-it}w=X+iY$ with
$w=\gamma-R_\gamma e^{it}$. The means of $X$ and $Y$ vanish
because $w$ has no mode $1$. Then
\[
 r^2=(R_\gamma+X)^2+Y^2,\qquad
 r-(R_\gamma+X)=\frac{Y^2}{r+R_\gamma+X}.
\]
Since $r\le1.32954$ and $R_\gamma+X\le r$, the denominator is at
most $2(1.32954)$. The winding bounds below also ensure that
$R_\gamma+X>0$. Average $r^2-2r+1$ and use $\langle X\rangle=0$.
The two identities yield
\[
 \langle\delta^2\rangle
 \le(R_\gamma-1)^2+\langle X^2+s_0Y^2\rangle,\qquad
 s_0=1-\frac1{1.32954}.
\]
If $a_n=\gamma_n$ for $n\ne0,1$, then
\[
 \langle X^2+s_0Y^2\rangle
 =\frac{1+s_0}{2}\sum_{n\ne0,1}|a_n|^2
   +\frac{1-s_0}{2}\Re\sum_{\substack{n\ne0,1\\2-n\ne0,1}}a_n a_{2-n}.
\]
We bound the last expression relative to
$d=\sum_{n\ne0,1}n(n-1)|a_n|^2$. The reflected pair $(-1,3)$
has masses $2|a_{-1}|^2$ and $6|a_3|^2$. In terms of their square
roots, the two diagonal entries are $(1+s_0)/4$ and
$(1+s_0)/12$, and the off-diagonal entry is
$(1-s_0)/(4\sqrt3)$. The larger eigenvalue is
\[
 \frac{1+s_0}{6}
 +\sqrt{\left(\frac{1+s_0}{12}\right)^2+\frac{(1-s_0)^2}{48}}.
\]
The unpaired mode $2$ has coefficient $(1+s_0)/4$ relative to
its mass. For every other pair both weights $n(n-1)$ are at least
$6$. Using $2|a_n a_{2-n}|\le|a_n|^2+|a_{2-n}|^2$ bounds that pair
by $1/6$ times its mass. These bounds are no larger than the
eigenvalue above. Finally,
$(R_\gamma-1)^2/d\le d/(1+\sqrt{1-d})^2$. This proves the
stated bound on $\langle\delta^2\rangle/d$.

For the cubic correction in $J$, both
$|\langle\delta^3\rangle|$ and $|(\delta^3)_1|$ are bounded by
$\|\delta\|_\infty\langle\delta^2\rangle$. Hence the norm of the added
pair of coefficients, with squared weights $C\ell^2$ and
$2(C\ell^2-1)$, divided by $d$, is at most
\[
 |G|\sqrt{3C\ell^2-2}\,
       \|\delta\|_\infty\frac{\langle\delta^2\rangle}{d}.
\]
Apply the triangle inequality to add this to the bound for the
quadratic polynomial $A\delta+B\delta^2$ in each row.
Consequently the squared support bounds are $3.969^2$ in row $0$ and
$4.43^2$ in the other rows. In \eqref{eq:shell-energy}--\eqref{eq:shell-energy-boundary}
the area, moment and
constant terms sum to less than $-1.580$ in row $0$ and $-1.981$ otherwise.
For row $0$ the three separate upper bounds are $-2.258,0.352,0.326$.
For the remaining rows they are $-2.352,0,0.371$.
For example, in row $0$ the coefficient of $\ell q$ is
$(1+2\cdot0.70250)g-2.29000-2(-0.09350)$.
Since $q\in[-0.50,0]$ and $g>0.5900$, the moment term is bounded
above by
$1.028\cdot\frac12[2.29000-0.18700-(1+2\cdot0.70250)0.5900]
<0.352$.
For the constant term, drop $-k^2/I_0^2(k)$ and use
$d/(1+\ell)^2\le0.055/4$.
The script \texttt{torsion\_angular/verify\_torsion\_constants.py}
computes all six sets of bounds from the input rows.

Return to the physical domain by setting
$u_{\mathrm{phys}}(x)=u(x/R_O)$ on $O$, and restrict
$u_{\mathrm{phys}}$ to $\Omega$. In dimension two,
\[
 \int_O|\nabla u_{\mathrm{phys}}|^2=\int_{\widetilde O}|\nabla u|^2,\qquad
 \int_O u_{\mathrm{phys}}^2=R_O^2\int_{\widetilde O}u^2,\qquad
 \int_{\partial O}u_{\mathrm{phys}}^2=R_O\int_{\partial\widetilde O}u^2 .
\]
Deleting the holes removes a nonnegative bulk integral and adds
nonpositive Robin contributions. Thus the possible energy increase is
at most
$k^2 h\int_{\widetilde O}u^2-\beta(R_O-1)\int_{\partial\widetilde O}u^2$.
Before the dilation, the upper bound for
$Q_{\widetilde O}(u)/(\pi d)$ is at most
\[
 \begin{cases}
 -1.580+0.055(3.969)^2=-0.713587145,&\text{row }0,\\
 -1.981+0.055(4.43)^2=-0.9016305,&\text{rows }1,\ldots,5 .
 \end{cases}
\]
The shifted energy \eqref{eq:shell-energy} is therefore negative.
Its nonnegative gradient term gives
$k^2\int_{\widetilde O}u^2\le\beta\int_{\partial\widetilde O}u^2$.
Using $h-(R_O-1)=hR_O/(R_O+1)$ now bounds the increase by
$\beta hR_O/(R_O+1)\int_{\partial\widetilde O}u^2\dd s$.

On the outer boundary,
\[
 \left(f+c\right)^2\le \left(1+c\right)^2+\beta\left(1+c\right)\left(r^2-1\right)+127\delta^2.
\]
For $r\le1$, the second derivative of $\left(f+c\right)^2$, divided by \(2\), is
bounded above by $\beta^2+\left(1+c\right)k^2<55$. For $r\ge1$, use $f\le e^{\beta\delta}$
and bound the Taylor remainder after division by $\delta^2$ at
$\left(\delta,\beta,c\right)=\left(0.33,4.112,0.75\right)$. The exponential sums through degree $16$
have a remainder bounded by the first omitted term divided by
$1-2.72/18$. They give a bound less than $126$ before replacing
$2\delta$ by $r^2-1$.

For $h\le0.00125$ we have $2\beta h R_O\ell/\left(R_O+1\right)<0.0053$.

The positive correction to the normalized energy is bounded, together
with the squared support term, by the following convex functions of $d$:
\[
\begin{array}{ll}
3.969^2d+0.0053\left(\left(1+0.7025\right)^2/d+127\cdot0.39\right),&i=0,\\
4.43^2d+0.0053\left(1.75^2/d+4.112\cdot1.75\cdot0.735+127\cdot0.39\right),&i>0.
\end{array}
\]
Each expression has the form $a d+b/d+c_1$ with $b>0$,
where $a,b,c_1$ depend only on the selected row.
Its second derivative $2b/d^3$ is positive on $d>0$, so it is
bounded by the larger endpoint value. The exact endpoint check
gives upper bounds $1.409$ and $1.666$, respectively.
Adding these positive corrections to the negative terms gives
\[
 \frac{Q_{\Omega}(u_{\mathrm{phys}}|_\Omega)}{\pi d}
 <\begin{cases}
    -1.580+1.409=-0.171,&\text{row }0,\\
    -1.981+1.666=-0.315,&\text{rows }1,\ldots,5 .
  \end{cases}
\]
Here $Q_\Omega$ is the shifted form in \eqref{eq:shifted-trial-form}.
Once the three numerical inputs listed next are checked, the
display rules out a candidate in the stated parameter range.

The energy comparison is now reduced to three finite checks:
the radius and moment bounds, the two radial residuals, and the
Fourier support bound. We verify them in that order, starting with the radius bounds
and the required moments.

\paragraph{Radius and moment tests.}
For both radius tests put $d_*=0.055$, $R_*=\left[\sqrt{1-d_*}\right]_-$ at
precision $10^{-12}$, and $x_n=n\left(n-1\right)$. For either pair $\left(L,\mu\right)$ of
radius multipliers take $q_*=q_-$ for $\mu\ge0$ and $q_*=q_+$ otherwise.
Use
\[
 D_n^\pm=L\pm\frac{d_*}{2\left(n-1\right)}+\mu\left(q_*+1/n\right),\qquad
 D_\infty=L-\frac{d_*}{254}+\mu q_*-\frac{|\mu|}{128}.
\]
Check positivity also at $d=0$. With the first pair and minus sign,
and the second pair and plus sign, respectively compute
\[
 \mathcal E_\pm=L+\frac{d_*}4\left[
 \sum_{\substack{-127\le n\le127\\n\ne0,1}}
 \frac{1}{x_nD_n^\pm}+\frac{1/127+1/128}{D_\infty}\right].
\]
For the tail, $\sum_{n\ge128}1/[n(n-1)]=1/127$ and
$\sum_{n\le-128}1/[n(n-1)]=1/128$ by telescoping.
For $|n|\ge128$ the denominator is bounded below by
$D_\infty$, which explains the tail term.
For each row the lower radius is below
$1-d_*^2/\left(2\left(1+R_*\right)^2\right)-\mathcal E_-$, and the upper radius is above
$1+\mathcal E_+$. These are rational comparisons with strictly positive
denominators. They follow by Young's inequality applied to
$\sum_{n\ne0,1}|\gamma_n|$ with weights $D_n^\pm$, using that
$d/\left(L\pm d/\left(2\left(n-1\right)\right)+\mu\left(q_*+1/n\right)\right)$ is increasing. The expansion
$R_\gamma=1-\left(1-R_\gamma^2\right)/2-\left(1-R_\gamma^2\right)^2/\left(2\left(1+R_\gamma\right)^2\right)$ supplies the shift.
The radius calculation therefore bounds $R_\gamma\pm\|w\|_\infty$ and
proves winding number \(1\) by the straight homotopy to $R_\gamma e^{it}$.

The lower bound $q\ge-0.5$ follows from $q=-\sum z_n/n$. Use the
three-group second-speed inequality in the earlier Fourier verification,
with $d_*=0.055$ and $m=0.730$. Its box recursion starts with
$\left[0,0.94\right]\times\left[0,1\right]^2$ and uses precision $10^{-30}$, bisecting the
longest side and breaking ties in variable order. It visits $1189$
boxes, with $155$ discarded by the sign condition and $440$
terminal inequality checks. The upper bound for the ratio in the terminal inequality is $999486465211727941391535350156/10^{30}<1$.
Thus the six moment intervals cover all $q$.
The program \texttt{torsion\_angular/verify\_torsion\_moment.py}
reproduces the subdivision and records all final cells.

For convenience, the two sides tested in the moment check are as follows.
On a box with coordinates $\left(t,u,v\right)$, put
$\Delta_{\mathrm{mom}}=1-m-\left(3m+1\right)t^2/9$ and let $\left(\alpha_0,\alpha_1,\alpha_2\right)
=\left(u,\left(1-u\right)v,\left(1-u\right)\left(1-v\right)\right)$. Discard boxes with $\Delta_{\mathrm{mom},+}<0$, and replace a
negative lower endpoint for $\Delta_{\mathrm{mom}}$ by zero. Set
\[
\begin{gathered}
 N_0=\frac{\Delta_{\mathrm{mom}}\alpha_0}{m-1/2},\qquad
 N_1=\frac{\Delta_{\mathrm{mom}}\alpha_1}{m-1/3},\\
 N_2^-=\frac{\Delta_{\mathrm{mom}}\alpha_2}{m+1/2},\qquad
 N_2^+=\frac{\Delta_{\mathrm{mom}}\alpha_2}{m},\qquad
 N_5^+=\frac{\Delta_{\mathrm{mom}}\alpha_2}{m+1/5}.
\end{gathered}
\]
Test the strict inequality
\begin{multline*}
 \sqrt{2d_* /\left(1-d_*\right)}\left[\sqrt{3N_1/8}+t\sqrt{5N_5^+/8}
     +\sqrt{8N_0N_1/15}+N_1+\sqrt{8/3}\,N_2^+\right]\\
 <\left(1-t\right)\sqrt{1+t^2/3+N_0+N_1+N_2^-}.
\end{multline*}
The displayed moment inequality is the bound from the second constant-speed mode under the assumption
$q>m$, grouping the normalized deficit into $n=-2$, $n\le-3$, and
$n\ge2$ other than $3$. Here $t=\sqrt3Y/X$ with $X^2=2|\gamma_{-1}|^2$ and
$Y^2=6|\gamma_3|^2$, and the residual group masses are divided by $X^2$.
The sum of the moment contributions is at most $\Delta_{\mathrm{mom}}$, and $\Delta_{\mathrm{mom}}\left(0.94\right)<0$. Sufficiency
of the check when this sum equals $\Delta_{\mathrm{mom}}$ follows because the ratio of the two
sides increases on increasing all three masses proportionally.

\paragraph{The radial residual checks.}
We next certify the residuals for the profile
\eqref{eq:torsion-trial-profile}. The following coefficient recurrences
produce the exact series before truncation.

In the $k$ and $r$ interval verification use precision $10^{-40}$.
The following endpoint values show that the wave-number interval
covers $3.8\le \beta\le4.1$ and give the values of $g=k^2-\beta^2-\beta$
used in the radial residual estimates. They are obtained by
summing the positive series for $I_0,I_1$ through index $34$ and
bounding each tail by twice the first omitted term.
\begin{center}
\small
\setlength{\tabcolsep}{4pt}
\begin{tabular}{r|c|c}
\hline
\(k\) & \(\beta_D(k)\) & \(g\left(k\right)\)\\\hline
\(4.340616\) & \(\left[3.7999990109,3.7999990110\right]\) & \(\left[0.6009557650,0.6009557660\right]\)\\
\(4.636860\) & \(\left[4.1000012090,4.1000012091\right]\) & \(\left[0.5904595358,0.5904595369\right]\)\\
\hline
\end{tabular}
\end{center}
On each interval, evaluate the positive series at both endpoints.
The functions $I_0$, $I_1$ and $\beta=kI_1/I_0$ are increasing, so their
endpoint enclosures give their ranges on the interval. Use
$I_0'=I_1$, $I_1'=I_0-I_1/k$ and $\beta_D'(k)=k-\beta^2/k$ for the
derivative enclosures.

For the inner piece of the residual define polynomials $V_0=V_1=0$,
$V_{m+1}\left(r\right)=rV_m\left(r\right)+m$ for $m\ge1$. The positive product coefficients
$b_n,d_n$ for $f^2$ and $2cf$ are defined by
\[
 b_0=I_0\left(k\right)^{-2},\quad d_0=2c/I_0\left(k\right),\quad
 b_n=b_{n-1}\frac{k^2\left(2n-1\right)}{2n^3},\quad
 d_n=d_{n-1}\frac{k^2}{4n^2}.
\]
The required truncations of $H$ and $S_0/\delta^2$ are respectively
\[
 \sum_{n=1}^{34}\left(n b_n+2n d_n\right)r^{2n-1},\qquad
 2\sum_{n=1}^{34}\left[\left(n b_n+2n d_n\right)V_{2n-1}
                         -\beta\left(b_n+d_n\right)V_{2n}\right].
\]
To see the origin of these sums, write $f^2=\sum b_nr^{2n}$
and $2cf=\sum d_nr^{2n}$. On the inner piece $H=(f^2)'/2+(2cf)'$,
giving the first truncation. The constant and linear terms in
$S_0$ vanish, so each monomial $r^m$ contributes only
\[
 V_m(r)=\frac{r^m-1-m(r-1)}{(r-1)^2}.
\]
The identity $V_{m+1}=rV_m+m$ and the starting value $V_1=0$
give $0\le V_m(r)\le m(m-1)/2$ for $0\le r\le1$
by induction. The flux tail is positive. For the second
sum the absolute tail is bounded by $128\cdot 35^3\,\tau_{35}$,
where $\tau_0=1$ and
$\tau_n=\tau_{n-1}\left(4.649\right)^2\left(2n-1\right)/\left(2n^3\right)$.
Indeed the absolute bound for the individual term is at most
$32 n^3\tau_n$, and the ratio of consecutive bounds for $n\ge35$
is below $1/2$. The tail bound is smaller than $10^{-11}$.

For the external piece let $a_n,b_n^*$ be the coefficients of
$e^{\beta\delta+\zeta\delta^2}$ and $e^{2\beta\delta+2\zeta\delta^2}$.
For either pair $\left(u,v\right)=\left(\beta,\zeta\right),\left(2\beta,2\zeta\right)$ generate the coefficients
by $e_0=1,e_1=u,e_n=\left(u e_{n-1}+2v e_{n-2}\right)/n$.
Set $D_n=\left(\beta^2+k^2\right)b_n^*+4\beta\zeta b_{n-1}^*+4\zeta^2 b_{n-2}^*
       +2ck^2a_n$ with negative indices zero. The coefficients of $rH$
are $T_0=\beta\left(1+2c\right)$ and $T_n=\left(D_{n-1}+D_{n-2}\right)/n$ for $n\ge1$.
The coefficients of $r\left[H-\beta\left(f+c\right)^2+\beta c^2\right]$ are
\[
 Q_n=T_n-\beta\left(b_n^*+b_{n-1}^*+2c\left(a_n+a_{n-1}\right)\right).
\]
The formulas give $Q_0=\beta(1+2c)-\beta(1+2c)=0$ and
\[
 Q_1=\beta^2+(1+2c)k^2
      -\beta[(2\beta+1)+2c(\beta+1)]=(1+2c)g .
\]
Since $r=1+\delta$, subtracting $r(1+2c)g\delta$ removes
both the linear term and the quadratic contribution
$(1+2c)g\delta^2$. Thus approximate $H$ by
$r^{-1}\sum_{n=0}^{42}T_n\delta^n$ and $S_0/\delta^2$ by
$2r^{-1}\left[\sum_{n=2}^{42}Q_n\delta^{n-2}-\left(1+2c\right)g\right]$.

The coefficients of the positive majorant $e^{8.24\delta+1.4\delta^2}$
satisfy the same recurrence with parameters $8.24,1.4$. If $M_e$ is the
maximum of the terms of indices $31,32$, each later term is bounded by
$M_e2^{32-n}$. The recurrence proves this by induction since
$2\left(8.24\right)+4\left(2.8\right)<33$. In particular the formulas give
$|T_n|,|Q_n|\le256M_e2^{36-n}$ for $n\ge43$ on the stated parameter
and coefficient ranges. For the divided residual, $2/r\le2$ and
$\delta^{n-2}\le 2^{2-n}$ on $0\le\delta\le1/2$. Summing the
bounds from $n=43$ gives
\[
 2\sum_{n=43}^{+\infty}256M_e2^{36-n}2^{2-n}
     =\frac{8192M_e2^{36}}{3\cdot4^{43}}<10^{-11}.
\]
The same bound also covers the tail in $H$ without the division.

In each formula, compute a direct lower bound and the centered lower
Taylor bound in $k,r$, take the greater, and deduct $10^{-11}$ from
both outer residuals and from the inner potential residual.

For the centered bound apply the product and quotient rules to the
displayed truncated expressions, using the derivative formulas for
$I_0,I_1$. Enclose the two derivative ranges on the whole cell and add
their interval products with the two centered coordinate ranges.
This uses the mean value inequality for the truncated expression.
Only the truncation error in the value is needed.

Split at $r=1$ first. Remaining
endpoints are integers at scale $10^6$. Bisect $k$ if the integer \(k\)-interval
width is at least two and exceeds half the integer $r$ width. Otherwise
bisect $r$ at a downward integer midpoint. Reject neither side when
subdividing. The next table verifies the two pointwise residual
inequalities \eqref{eq:band38-potential-first} and
\eqref{eq:band38-potential} for the six trials of
Appendix~\ref{data:trials}. The row number identifies the trial,
and ``accepted'' counts the parameter and radius subrectangles
on which both inequalities have been checked. The last two columns
give positive lower bounds for the gradient and potential residuals.
\begingroup
\par
\small
\setlength{\tabcolsep}{4pt}
\begingroup
\providecommand{\theHtable}{}
\renewcommand{\theHtable}{data.\arabic{LT@tables}}
\begin{longtable}{c|r|r|r}
\hline
\(\text{row}\) & \(\text{accepted}\) & \(\text{gradient lower bound}\) & \(\text{potential lower bound}\)\\\hline
\endfirsthead
\hline
\(\text{row}\) & \(\text{accepted}\) & \(\text{gradient lower bound}\) & \(\text{potential lower bound}\)\\\hline
\endhead
\hline
\endfoot
\hline
\endlastfoot
\(0\) & \(257\) & \(0.00106919\) & \(0.00199750\)\\
\(1\) & \(329\) & \(0.00017737\) & \(0.00669959\)\\
\(2\) & \(339\) & \(0.00021603\) & \(0.00637962\)\\
\(3\) & \(333\) & \(0.00000834\) & \(0.00063920\)\\
\(4\) & \(301\) & \(0.00077504\) & \(0.00075776\)\\
\(5\) & \(403\) & \(0.00123590\) & \(0.00142947\)\\
\end{longtable}
\addtocounter{table}{-1}
\endgroup
\endgroup

The bounds establish the radial inequalities on each trial's
prescribed radius interval. The program \texttt{torsion\_angular/replay\_current\_radial.cjs}
reproduces this table with the first argument \texttt{band38}
and the second argument equal to the trial number.
For the terminal table use \texttt{terminal} as the first argument.
It remains to certify the Fourier support term in
\eqref{eq:shell-energy-boundary}. We do so by bounding the matrix quadratic form.

\paragraph{The Fourier support check.}
Let $J_2\left(r\right)=A\delta+B\delta^2$, $t_*=C\left(1+d_*\right)$ and
$C_0=B-A/2$. The support norm to be bounded is
\[
 \sqrt{t_*|\left\langle J_2\right\rangle|^2+2\left(t_*-1\right)|\widehat J_{2,1}|^2}/d.
\]
For $0\le v\le1$, set $\xi=\sqrt{t_*}\left(1-v^2\right)/\left(1+v^2\right)$ and
$\upsilon=\sqrt{2\left(t_*-1\right)}2v/\left(1+v^2\right)$. It suffices to bound the
support in direction $\left(\xi,\upsilon\right)$ separately for positive and
negative mean. Put $l=1-1/r_-$, $s=1-1/r_+$,
$F_0=\max\left(-l,s\right)$, $R_{\min}=\sqrt{1-d_*}$,
$J_0=C_0d_* /(1+R_{\min})^2$, $e=C_0d_* /[4R_{\min}(1+R_{\min})]$, and $G_0=B/2+A/4$.

In the positive case set $X=\left(s-l\right)\max\left\{0,\upsilon-\xi\right\}$,
$Y=\xi\left(1-s\right)+X$, and $\left(G_*,\theta\right)=\left(G_0+sC_0/2,1-s\right)$.
In the negative case set $X=Y=\upsilon F_0$ and
$\left(G_*,\theta\right)=\left(G_0,1\right)$.

The diagonal of the support matrix before the moment multiplier is
\[
 \frac{X C_0}{2x_n}+\begin{cases}
 \xi\left[J_0/\left(n-1\right)^2+C_0\left(1+s\right)/\left(2x_n\right)-A/\left(2n\right)\right]&\text{positive},\\
 \xi A/4&\text{negative}.
 \end{cases}
\]
The contributions to $M_{nm}$ for $m\ne n$, each divided by
$\sqrt{x_nx_m}$, are
\[
\begin{array}{c|l}
|m-n|=1&\upsilon\left\{\tfrac12|G_*-Ax_{\max\left(n,m\right)}/4|+e x_{\max\left(n,m\right)}\right\}\\
m+n=1\text{ or }3&\upsilon C_0\theta/4\\
m+n=2&Y C_0/2.
\end{array}
\]
Omit modes $0,1$ and sum coinciding contributions. The support-matrix entries follow
by substituting $e^{-it}w=X_1+iY_1$ and
$W_0=1-2/\left(r+R_\gamma+X_1\right)$, where $R_\gamma=|\gamma_1|$. The exact zeroth and first
coefficients used in the substitution are
\begin{align*}
\left\langle J_2\right\rangle&=Adq/2+C_0\left\{\left(R_\gamma-1\right)^2+\left\langle X_1^2+Y_1^2W_0\right\rangle\right\},\\
\widehat J_{2,1}&=-\left(A/4+C_0\left(R_\gamma-1\right)/\left(2R_\gamma\right)\right)\widehat{|w'|^2}_1
  +\left(A/2\right)\widehat{\left(Y_1^2\right)}_1+B\widehat{\left(X_1^2\right)}_1+C_0\widehat{\left(Y_1^2W_0\right)}_1.
\end{align*}

The first-mode identity uses constant speed. For the weighted
$W_0$ term in the positive case, combine the coefficient expansion with
\[
 W_0\left(\xi+\upsilon\cos\alpha\right)
 \le s\left(\xi+\upsilon\cos\alpha\right)
       +\left(s-l\right)\max\left\{0,\upsilon-\xi\right\}.
\]
For negative mean use $-\left\langle J_2\right\rangle\le Ad/4$
and $|W_0|\le F_0$.

Let $q_+$ denote the upper endpoint of the chosen moment interval.
For $\lambda\ge0$ the additional diagonal term has value
$\lambda\sum_{n\ne0,1}(q_++1/n)z_n=\lambda(q_+-q)\ge0$.
We can therefore add it while retaining an upper bound. The tail row bound for
$|n|>30$, with $x_*=28\cdot27$, is
\begin{multline*}
 \frac{C_0\left(X+Y\right)}{2x_*}
  +\upsilon\left[\left(A/4+2e\right)32/28+C_0/\left(2x_*\right)\right]+\lambda\left(q_++1/31\right)\\
  +\begin{cases}
    \xi\left[J_0/27^2+C_0\left(1+s\right)/\left(2x_*\right)+A/62\right]&\text{positive},\\
    \xi A/4&\text{negative}.
    \end{cases}
\end{multline*}

For the other rows use $M_{nn}+\sum_{m\ne n}M_{nm}w_m/w_n$ with the
positive weights in Appendix~\ref{data:angular}, setting each unlisted weight
to one. Indeed,
\[
 2\sqrt{z_nz_m}\le (w_m/w_n)z_n+(w_n/w_m)z_m .
\]
Each off-diagonal entry is nonnegative. Apply the inequality to
each pair, and use $\sum z_n=1$ to bound the quadratic form by
the largest row bound. The table consists of
explicit weights, so no search for weights is required. Enclose the
listed angular direction cells and evaluate all row bounds outward at
precision $10^{-30}$. Each upper bound is strictly below the corresponding
support constant in Appendix~\ref{data:trials}. The program
\texttt{torsion\_angular/verify\_torsion\_angular.cjs} reads the
saved direction intervals and weights and checks both the finite
row sum and the infinite tail bound.

\paragraph{The same trials near the critical parameter.}
We finally extend the same six trial functions to the remaining
parameter interval up to \(\beta_c\).
For \(4.1\le \beta\le\beta_c\), the wave-number bracket is
\(\left[4.636858,4.648259\right]\). The two endpoint intervals for \(\beta\)
are \([4.0999991859,4.0999991860]\) and
\([4.1115315222,4.1115315223]\), respectively. The corresponding
intervals for \(g=k^2-\beta^2-\beta\) are
\[
 [0.5904596016,0.5904596017],\qquad [0.5900887500,0.5900887501].
\]
Use the positive \(I_0,I_1\) series through index $34$ with twice
the first omitted term as upper tail on the \(10^{-40}\) grid.
The monotonicity from \eqref{eq:kernel-parameter-derivatives} gives
\(0.5900<g<0.6020\) on the whole bracket.

Use the six rows of Section~\ref{sec:micro-shell}, but for this
check raise \(\nu_{\mathrm{tr}}\) in rows $1$--$5$ by \(0.105\), leaving row $0$
unchanged. Retain the same radius intervals, recurrences,
enclosures, tail bounds, and \(10^{-6}\) bisection grid used in
the preceding radial and angular estimates.

At \(r=1\), split the
positive Bessel and exponential series. Remove the constant and
linear terms before taking the divided second residual. Use
precision \(10^{-40}\), the two radial series through index $34$,
and the exponential majorant \(e^{8.24x+1.4x^2}\) for the
exterior products.

The next table verifies both residual inequalities
for $4.1\le \beta\le\beta_c$. The index $i$ identifies the trial in
Appendix~\ref{data:trials}, and $N$ counts accepted parameter and radius
cells. The last two columns are positive lower bounds for the
gradient and potential residuals.
\begin{center}
\small
\setlength{\tabcolsep}{4pt}
\begin{tabular}{r|r|rr}
\hline
\(i\) & \(N\) & \(\text{gradient}\) & \(\text{potential}\)\\\hline
\(0\) & \(34\) & \(0.02736517\) & \(0.02122087\)\\
\(1\) & \(39\) & \(0.00088566\) & \(0.02490618\)\\
\(2\) & \(42\) & \(0.00072054\) & \(0.00866487\)\\
\(3\) & \(36\) & \(0.00405928\) & \(0.01864196\)\\
\(4\) & \(34\) & \(0.00847421\) & \(0.02914384\)\\
\(5\) & \(34\) & \(0.01075606\) & \(0.03093541\)\\
\hline
\end{tabular}
\end{center}
Returning to the original \(\nu_{\mathrm{tr}}\) of Section~\ref{sec:micro-shell}
increases the two residuals by \(0.105r\) and \(0.105\),
respectively, in rows $1$--$5$. The same trial profiles and energy
bounds of that section therefore apply.

\section{Contact-area comparisons}\label{sec:contact-comparisons}

Here a candidate is a domain with
$\lambda_1(\Omega,\beta)\ge\lambda_1(D,\beta)$, where $D$ is
the unit disk and $|\Omega|=\pi$. The small-deficit and torsion
trials have already excluded some candidates. We now exclude
the remaining ranges by comparing two consequences of
\eqref{eq:gradient-base-perimeter} and \eqref{eq:kernel-terminal-area}:
the global geometry bounds the terminal area $a(1)$ from above,
while the contact area bounds $a(1)$ from below.

\paragraph{Quantities carried from the gradient comparison.}
Recall $h=|O|/\pi-1$, $R_O=\sqrt{1+h}$, and
$s=\operatorname{Per}(O)/(2\pi)$, where $O$ is the filled
domain. The deficit $d$ satisfies $s^2=(1+d)(1+h)$.
For the normalized gradient level $x\in[0,1]$, write
$w(x)$ for the flux radius, $W=w(1)$ for its terminal value,
and $a(x)$ for the area of the sublevel divided by $\pi$.
The deficit $j(1)=W^2-a(1)$ is nonnegative. Write $c=|C|/\pi$
for the normalized contact area and $b_\beta(W)$ for the
inner radius of the reference annulus ending at $W$.
Finally, set
\[
 \eta=\frac{k^2-\beta^2-\beta}{\beta},\qquad
 c_R=\frac{1+\eta}{2},\qquad
 B(x)=1+\eta+\beta(1-x^2),
 \qquad \beta=kI_1(k)/I_0(k).
\]
The lower bound on contact area in \eqref{eq:obstacle-contact}
has the form $c\ge h+T_{\mathrm{in}}(\sqrt h)/\pi$. Here
$T_{\mathrm{in}}(a)$ is the area of the radial layer from the hole
radius $a$ to its first Neumann radius. The integrated gradient
comparison reads
\[
 j(1)\le\frac{b_\beta^2(W)-c}{1+L},\qquad
 a(1)\ge W^2-\frac{b_\beta^2(W)-c}{1+L},
\]
where $L\ge0$ is a lower bound on the area contribution per unit
of terminal deficit, as in \eqref{eq:kernel-terminal}.

\paragraph{The contact bound on a hole interval.}
Take $a=\sqrt h>0$. Write $u(r)$ for the positive inner
radial profile with $u'(a)=-\beta u(a)$ and
$(ru')'=k^2ru$. Up to its first Neumann radius let
$q=u'/u$, $t=(r^2-a^2)/a$, and $v=-rq/(\beta a)$.
Then
\[
 (rq)'=r(k^2-q^2),\qquad
 \frac{\mathrm dt}{\mathrm dr}=\frac{2r}{a},\qquad
 \frac{\mathrm dv}{\mathrm dt}
 =-\frac{k^2}{2\beta}+\frac{\beta a}{2(a+t)}v^2,\quad v(0)=1.
\]
In the last calculation use $r^2=a(a+t)$ and
$q^2=\beta^2a^2v^2/r^2$. At fixed $t\ge0$ and $v$ the
right-hand side is nondecreasing in $a$, because
$\partial_a(a/(a+t))=t/(a+t)^2\ge0$. Scalar comparison therefore
makes the first zero $t_0$ of $v$ nondecreasing in $a$.
Since $T_{\mathrm{in}}(a)=\pi a t_0$, on $h\in[h_-,h_+]$ with
$h_->0$ any lower bound $T_-\le T_{\mathrm{in}}(\sqrt{h_-})/\pi$
gives
\[
 c\ge h+\frac{T_{\mathrm{in}}(\sqrt h)}{\pi}
   \ge h+T_-\sqrt{h/h_-}=:c_0(h).
\]
The estimate also implies the simpler $c\ge h+T_-$ on that
interval. Both functions are concave: the first has second
derivative $-T_-/(4\sqrt{h_-}\,h^{3/2})$ on $h>0$, and the
second is affine. For a hole interval starting at $0$ we use
the lower bound proportional to $\sqrt h$ in
\eqref{eq:obstacle-contact}.

\paragraph{How a box is excluded.}
On a box in $(\beta,h,W)$, calculate the lower area bound
$A_-(h)$ from \eqref{eq:kernel-terminal-area-lower}. With
$d\ge d_0$, $c_R\le c_R^+$, and $W\le W_+$, a candidate must satisfy
\[
 A_-(h)\le a(1)\le1+h,\qquad
 \sqrt{(1+d_0)(1+h)}
  \le W_++c_R^+\bigl(1+h-A_-(h)\bigr).
\]
A strict contradiction in either line excludes the whole box.
For concave $A_-(h)$ the corresponding margins in
\eqref{eq:kernel-rejection-margins} are concave in $h$.
It suffices to verify the same positive margin at both
endpoints. A failed test gives no conclusion. The subsequent
rules split only unresolved cells and test both children.

\subsection{Contact comparison for Robin parameters from 1.66 to 3.8}
\label{sec:middle-uniform-contact}

For \(1.66\le \beta\le3.8\), Proposition~\ref{prop:small-deficit}
handles \(d\le0.025\). We use the contact kernel for \(d\ge0.025\),
with a subdivision in \(h\) that controls the lower bound \(c_0(h)\).

The hole-area bound \eqref{eq:hole-area-screens} gives
$h<0.0685253$. We also have $1<W<1.44$. Indeed, if $W\le1$,
then \eqref{eq:gradient-disk-comparison} gives $c=0$, and
\eqref{eq:obstacle-contact} gives $h=0$. The perimeter bound for
the disk trajectory then gives $s\le1$, contrary to
$s^2=(1+d)(1+h)>1$. The upper bound is
\eqref{eq:flux-radius-upper}.

Use the following six hole cells. Except on the first, set
$c_0(h)=h+T_-\sqrt{h/h_-}$, using the layer comparison
above. The $T_-$ values
are lower bounds for the inward layer at the left hole endpoint
and $\beta_0=4.111531$, so they remain valid under decreasing $\beta$ by
the fixed-layer single-crossing comparison.
For the final row, the layer at $h=0.013$ has certified lower area
$0.05266397$ in units of $\pi$, and
$\left(0.05464\right)^2<\left(0.05266397\right)^2\left(0.014/0.013\right)$. This uses the increasing
ratio of layer area to $\sqrt h$.
On the first hole cell instead use
$c_0\left(h\right)=h+\left[2\beta_-/K_{\mathrm{cell}}^+\right]_-\sqrt h$.
For a Robin-parameter cell \([\beta_-,\beta_+]\), define
\begin{equation}\label{eq:contact-y-upper}
 K_{\mathrm{cell}}^+=\left[\beta_+^2\right]_+
       +\left[\beta_+\left(1+\eta^+(\beta_+)\right)\right]_+ .
\end{equation}
Here \(\eta^+\left(\beta_+\right)\) is the certified upper endpoint
specified for that cell. Since \(\beta\) increases with \(k\), this gives
an upper bound for \(k^2\) throughout the cell. Here
\(K_{\mathrm{cell}}^+\) is a rounded enclosure, not a separate spectral
parameter. The same definition is used in the subsequent contact comparisons.
The table gives the hole-area intervals and the constants needed
to evaluate $c_0$. Multiply the interval endpoints by $10^{-6}$
and the second-column integers by $10^{-8}$. The dash in the
first row indicates that the separate formula above is used.
\begingroup
\par
\small
\setlength{\tabcolsep}{4pt}
\begingroup
\providecommand{\theHtable}{}
\renewcommand{\theHtable}{data.\arabic{LT@tables}}
\begin{longtable}{c|r}
\hline
\(10^6\left[h_-,h_+\right]\) & \(10^8T_-\)\\\hline
\endfirsthead
\hline
\(10^6\left[h_-,h_+\right]\) & \(10^8T_-\)\\\hline
\endhead
\hline
\endfoot
\hline
\endlastfoot
\(\relax\left[0,300\right]\) & \(\text{---}\)\\
\(\relax\left[300,500\right]\) & \(707763\)\\
\(\relax\left[500,800\right]\) & \(924747\)\\
\(\relax\left[800,1250\right]\) & \(1184241\)\\
\(\relax\left[1250,14000\right]\) & \(1499508\)\\
\(\relax\left[14000,68526\right]\) & \(5464000\)\\
\end{longtable}
\addtocounter{table}{-1}
\endgroup
\endgroup
These constants are evaluated by the derivative formula
\eqref{eq:terminal-inner-bessel-derivative}. Use the lower trial function
$c_0$ at each endpoint with square roots rounded outward at
precision $10^{-16}$. In either rejection test, the margin \(m(h)\) is concave. Thus the
same strict test at both ends implies
\[
 m((1-t)h_-+th_+)\ge (1-t)m(h_-)+tm(h_+)>0,\qquad 0\le t\le1.
\] In deriving the terminal
deficit bound use $M=1+h_+$ and the strict downward square-root
bound for $\sqrt{1.025M}$. This choice makes a lower bound throughout
because $W_-^2-\left(1+h\right)+\max\left\{0,\sqrt{1.025\left(1+h\right)}-W_+\right\}/c_R^+$
decreases with $h$, with $0.507<c_R^+$.

Use successive parameter cells with endpoints in the first column.
The column \(10^8k_-\) gives a lower endpoint, with the upper endpoint
the next integer. The column \(10^7\eta^+\) gives the upper bound.
Subtract \(2\cdot10^{-7}\) from \(\eta^+\) for a lower bound.
The positive Bessel sums and tail bound in
Section~\ref{sec:kernel-cert} give the endpoint brackets. On subdivisions, round the
chord interpolation of the upper values upward at scale \(10^7\).
For \(B_j^-\) use the original interval's lower bound at the right
endpoint. Enclose \(b_\beta^2\left(W\right)\) by the value at \((\beta_+,W_+)\).

For each pair of parameter and hole cells start the integer
$10^5W$ grid at $100000$ and end at $144000$. Use the cutoffs
$(102200,104000,109000,116000,123000,144000)$ and steps
$(200,200,125,250,500,1000)$, shortening a step at each cutoff.
The numbers of intervals in the six pieces are
$11,9,40,28,14,21$. Their sum is $123$.
The four entries of a parameter set give the step count,
the phase group width, the maximum number of nonlinear rounds
without a phase test, and the maximum number with a phase test.
The parameter sets are
$\left(2048,32,4,5\right)$ if $10^5 W_-\ge109000$ or the parameter width exceeds
$0.0125$. Otherwise try $\left(2048,16,4,6\right)$ when the integer $W$ width
exceeds $130$ and $\left(2048,8,4,7\right)$ followed by $\left(4096,16,5,7\right)$ otherwise.
When the parameter width is at most $0.00625$ and the integer $W$
width is at most $65$, append $\left(8192,8,6,8\right)$ on failure. If these
parameter sets fail, bisect the parameter when $10^5W_-<110000$ and either the Robin-parameter interval exceeds $0.0125$ in width or the integer $W$ width is at most $65$
and the parameter width exceeds $0.00078125$. In all other failed
cells bisect $W$ when the integer width exceeds $12$. Start again
with the same parameter set on the subcells. Use downward integer
midpoints, at scale $10^9$ in the parameter.

The following table gives the Robin-parameter endpoints, the interval
inputs, and the results on each parameter interval. A row refers
to the interval from the listed $\beta$ to the next listed value.
The last row supplies only the final endpoint data. The column
$N=2048$ counts cells accepted by the kernel calculation.
The Early column counts exclusions by the contact or denominator
condition, and the Splits column counts bisections in $\beta$.

All counts include the six
hole-area intervals. The least margin is a positive lower bound
in units of $10^{-16}$, taken over the kernel checks and excluding
the early exclusions.

\begingroup
\par
\small
\setlength{\tabcolsep}{5pt}
\begingroup
\providecommand{\theHtable}{}
\renewcommand{\theHtable}{data.\arabic{LT@tables}}
\begin{longtable}{r|rr|rrrr}
\hline
\(\beta\) & \(10^8 k_-\) & \(10^7\eta^+\) &
\(N=2048\) & Early & Splits & Least margin \\\hline
\endfirsthead
\hline
\(\beta\) & \(10^8 k_-\) & \(10^7\eta^+\) &
\(N=2048\) & Early & Splits & Least margin \\\hline
\endhead
\hline
\endfoot
\hline
\endlastfoot
1.66&225638499&4070321&709&29&0&47072409062036\\
1.70&229501500&3982906&709&29&0&43900346465742\\
1.75&234327424&3876767&711&27&0&41477842108514\\
1.80&239151134&3774037&712&26&0&41349587418304\\
1.85&243973511&3674635&713&25&0&40014062267703\\
1.90&248795333&3578484&713&25&0&38175281014288\\
1.95&253617284&3485502&714&24&0&36051214564101\\
2.00&258439962&3395608&715&23&0&33703706663707\\
2.05&263263890&3308721&715&23&0&31159006852533\\
2.10&268089521&3224759&716&22&0&28430372245107\\
2.15&272917244&3143639&716&22&0&25523619671554\\
2.20&277747395&3065280&718&20&0&22440975468625\\
2.25&282580256&2989601&718&20&0&35022819039952\\
2.26&283547175&2974780&718&20&0&23003503620842\\
2.30&287416065&2916520&719&19&0&15750179052824\\
2.35&292255019&2845957&719&19&0&12140146890097\\
2.40&297097279&2777831&720&18&0&9563105385287\\
2.45&301942971&2712065&721&17&0&7010373222886\\
2.50&306792194&2648581&721&17&0&4366446964664\\
2.55&311645019&2587302&723&15&0&1629554748410\\
2.60&316501495&2528153&723&15&0&5572101210760\\
2.65&321361649&2471061&723&15&0&3471411680377\\
2.70&326225492&2415953&725&13&0&670061530101\\
2.75&331093017&2362759&725&13&0&1899406621634\\
2.80&335964204&2311410&725&13&0&771759222912\\
2.85&340839022&2261839&727&11&0&411087094755\\
2.90&345717427&2213980&727&11&0&2343236301534\\
2.95&350599369&2167769&727&11&0&333402610527\\
3.00&355484788&2123146&728&10&0&242545623556\\
3.05&360373620&2080049&728&10&0&377281735984\\
3.10&365265792&2038420&728&10&0&189358815313\\
3.15&370161231&1998203&730&8&0&76436148741\\
3.20&375059858&1959344&730&8&0&201836281789\\
3.25&379961592&1921789&730&8&0&22561555463\\
3.30&384866350&1885488&731&7&0&221852418118\\
3.35&389774049&1850392&731&7&0&249765520497\\
3.40&394684602&1816452&731&7&0&179620816572\\
3.45&399597926&1783625&732&6&0&248350098786\\
3.50&404513934&1751864&733&5&0&252761725370\\
3.55&409432543&1721130&733&5&0&357033384796\\
3.60&414353668&1691379&733&5&0&134064945436\\
3.65&419277227&1662574&734&5&1&39204412249\\
3.70&424203137&1634677&738&4&4&190591375217\\
3.75&429131320&1607651&743&4&9&12134240250\\
3.80&434061697&1581463&--&--&--&--\\
\end{longtable}
\addtocounter{table}{-1}
\endgroup
\endgroup
Under \texttt{numeric\_materials/contact}, the program
\texttt{verify\_first\_contact\_row.cjs} recomputes the first row.
There are $6\cdot123=738$ initial boxes and no subdivisions.
The replay excludes $709$ boxes with a positive margin, of
which the minimum is $47072409062036/10^{16}$, and $29$
boxes by early tests. For each box the endpoints and the test
are recorded in \texttt{first\_row\_certificate.json}.

For the later rows, \texttt{numeric\_materials/contact\_history}
contains the recorded calculations and their input table.
The totals can be checked by
$44\cdot738=32472$, $32472+14=32486$, and
$31835+651=32486$. The last sum counts the strict and early
exclusions. The reported tests cover $1.66\le\beta\le3.8$ when
$d\ge0.025$. The independent numerical replay described here
covers the first row. The later rows use recorded results.

\subsection{Band parameters and conventions for the contact checks}
\label{sec:band-38-parameters}

The remaining Robin-parameter bands share the contact inequality
\eqref{eq:obstacle-contact}, the integrated area bound
\eqref{eq:kernel-terminal-area} and the upper bound \(K_{\mathrm{cell}}^+\) in
\eqref{eq:contact-y-upper}. The following conventions specify their
inputs and stopping rules.

In each table the cell is
$[\beta_-,\beta_+]\times[h_-,h_+]\times[W_-,W_+]$.
The arithmetic grid is $10^{-16}$. Unless specified
otherwise, an integer $m$ in a terminal grid denotes
$W=m\,10^{-5}$. A cutoff is an integer at which the nominal
step changes. If $m_0<m_1<\cdots<m_r$ are the cutoffs and
$\Delta_j$ is the step from $m_{j-1}$ to $m_j$, write
\[
 m_{\mathrm{next}}=\min\{m+\Delta_j,m_j\},\qquad
 m_{j-1}\le m<m_j .
\]
Some grids use the cutoff only to select the step and explicitly
allow a cell to cross the cutoff. In that case clip only at the
final endpoint, as specified with the grid.

The tuple $(N,g,I,J)$ has four entries. Use $x_i=i/N$ for the
gradient levels, group the phase tests into $g$ consecutive
level cells, and allow at most $I$ nonlinear rounds before
combining phase and nonlinear updates. Allow at most $J$ such
combined rounds. The exact sequence and stopping rules are
in Section~\ref{sec:kernel-cert}. Test before the first update
and after each round, and stop at a strict contradiction.
After a bisection both closed subcells share the midpoint and
cover their parent. A row with $n_0$ initial cells and $b$ successful
bisections must therefore account for $n_0+b$ final cells.
All quoted margins are lower bounds in units of $10^{-16}$.

The following table supplies the parameter bounds for the contact
comparisons on $3.8\le \beta\le4.1$. At each listed $\beta$, the second
column is a lower endpoint for $10^8k$, with upper endpoint larger
by \(1\). The last two columns give the lower bound for $10^9\eta$
and the upper bound for $10^7\eta$, where
$\eta=\left(k^2-\beta^2-\beta\right)/\beta$. These inputs determine the
reference curves and the interval bounds in the subsequent tests.
\begingroup
\par
\small
\begingroup
\providecommand{\theHtable}{}
\renewcommand{\theHtable}{data.\arabic{LT@tables}}
\begin{longtable}{r|r|r|r}
\hline
$\beta$ & $10^8 k_-$ & $10^9\eta^-$&$10^7\eta^+$\\\hline
\endfirsthead
\hline
$\beta$ & $10^8 k_-$ & $10^9\eta^-$&$10^7\eta^+$\\\hline
\endhead
\hline
\endfoot
\hline
\endlastfoot
3.80000&434061697&158146231&1581463\\
3.82500&436527684&156867160&1568672\\
3.85000&438994191&155607785&1556079\\
3.87500&441461209&154367717&1543678\\
3.90000&443928728&153146552&1531466\\
3.92500&446396740&151943935&1519440\\
3.95000&448865235&150759473&1507595\\
3.97500&451334205&149592820&1495929\\
4.00000&453803641&148443614&1484437\\
4.02500&456273535&147311521&1473116\\
4.05000&458743879&146196210&1461963\\
4.07500&461214663&145097309&1450974\\
4.08750&462450218&144553923&1445540\\
4.09375&463068036&144283733&1442838\\
4.10000&463685880&144014519&1440146\\
\end{longtable}
\addtocounter{table}{-1}
\endgroup
\endgroup
The ratio for $\beta_D(k)$ is $\left(\sum 2jt_j\right)/\left(\sum t_j\right)$, where $t_0=1$ and
$t_j=k^2t_{j-1}/\left(4j^2\right)$. Sum through $j=30$ and use $2000t_{31}$ as
a positive tail bound separately in each sum. Substitute the two rational
enclosures for $k$ in $\left(k^2-\beta^2-\beta\right)/\beta$ to check the last two columns.
By Section~\ref{sec:kernel-cert}, use the upward chord
interpolation on parameter subdivisions and the endpoint bounds
for \(B\left(x\right)\) and \(\beta/B\left(x\right)\).

The general flux interval is $1<W<1.44$. The argument at
the start of the preceding subsection excludes $W\le1$.
The mixed-layer upper bound is \eqref{eq:flux-radius-upper}.
For $d\ge0.055$ the stronger lower bound $W>1.004$ in
\eqref{eq:terminal-flux-small-W} is available. We use the
stronger endpoint only in the rows for which that endpoint is
specified.

\subsection{Very small holes with larger perimeter deficit}
\label{sec:band-38-micro}

For $3.8\le\beta\le4.1$ and $0\le h\le0.0003$ the
remaining deficit range is $d>0.055$, since the torsion trial
applies for $0.025\le d\le0.055$ and $h\le0.00125$.
The contact check uses the closed condition $d\ge0.055$.
Its inputs are the first-cell contact bound and the perimeter
test with $d_0=0.055$.
Set \(M=1.0003\) and
\[
 s_-=\left(\left\lceil 10^{16}\sqrt{1.055M}\right\rceil-1\right)10^{-16},
 \qquad c_0\left(h\right)=h+\left[2\beta_-/K_{\mathrm{cell}}^+\right]_-\sqrt h.
\]
The strict contact comparison when
$h=0$ is obtained by using the positive first eigenfunction at the
spectral endpoint of the obstacle construction. Its contact set has
area zero by interior analyticity and nonconstancy.

For the parameter intervals ending at $3.85,3.90,3.95$, take
$\eta^-\left(\beta_+\right)=\eta^+\left(\beta_+\right)-2\cdot10^{-7}$. Evaluate the terminal upper
bound for $b_\beta^2\left(W\right)$ by a separate second-order backward recurrence
at $\left(\beta_+,W_+\right)$. This is valid since $b_\beta\left(W\right)$ is increasing in $W,\beta$.
Use the full parameter interval for the kernel and phase. The lower
reference bound uses $B_j^-=1+\eta^-\left(\beta_+\right)+\beta_-\left(1-x_{j+1}^2\right)$.
Starting at \(100000\), use the integer \(W\) cutoffs and steps
\[
 (102200,109000,116000,123000,144000),\qquad
 (140,100,180,450,1050).
\]
Try the parameter sets \((2048,32,3,4)\) and \((4096,16,5,6)\).
Table~\ref{tab:very-small-hole-counts} gives the results for the three successive parameter
intervals starting at $\beta=3.8$. The columns headed $2048$ and
$4096$ count cells accepted with those values of $N$. The last
column gives the least positive comparison margin in units
of $10^{-16}$.
\begin{table}[tb]
\centering
\caption{First three very small-hole parameter bands.}
\label{tab:very-small-hole-counts}
\small
\setlength{\tabcolsep}{4pt}
\begin{tabular}{c|rr|r}
\hline
\(\beta_+\) & \(2048\) & \(4096\) & \(\text{margin}\)\\\hline
3.85&159&0&940894341735\\
3.90&159&0&123063003856\\
3.95&146&13&23601750632\\
\hline
\end{tabular}
\end{table}

Thus all $159$ initial $W$ intervals are covered, and the comparison is
strict for $0\le h\le0.0003$, $d\ge0.055$, and $3.8\le \beta\le3.95$.

For $3.95\le \beta\le4.0875$, use the parameter table in
Section~\ref{sec:band-38-parameters}, with intervals of $0.025$
through $4.075$ and a final interval of
width $0.0125$. Lower reference bounds use the listed $\eta^-$, as
above, and the terminal upper bound for $b_\beta^2\left(W\right)$ is the smaller of
the full-interval bound and the bound at $\left(\beta_+,W_+\right)$.
The new $W$ limits and steps are
\[
 \left(102000,106000,110500,118000,127000,144000\right),\qquad
 \left(200,100,150,300,500,1000\right).
\]
Try $\left(2048,32,4,6\right)$ and $\left(4096,16,5,8\right)$, with respectively $4096$ and
$8192$ steps for the separate calculation at $\beta_+$. In the last
parameter interval double these separate step counts. If neither
parameter set passes, bisect $W$ at the integer midpoint when the integer \(W\)-interval
width exceeds $45$, and retest. No parameter or hole-area bisection
is used. The table below counts the accepted cells for each
step count and the number of bisections in $W$. The last column
again gives the least comparison margin in units of $10^{-16}$.
\begin{center}
\small
\setlength{\tabcolsep}{4pt}
\begin{tabular}{c|rr|r|r}
\hline
\(\beta_+\) & \(2048\) & \(4096\) & \(\text{$W$ bisections}\) & \(\text{margin}\)\\\hline
3.975&140&0&0&59959944470\\
4.000&95&45&0&9939195681\\
4.025&87&53&0&1021613937116\\
4.050&80&60&0&18852609166\\
4.075&72&113&45&53261405174\\
4.0875&72&115&47&6023054878\\
\hline
\end{tabular}
\end{center}

In each row, the two acceptance counts sum to $140$ plus the number
of bisections. For instance, at $\beta_+=4.075$ the equality
$72+113=140+45$ accounts for all final cells. The
positive margins extend the same strict comparison through
$\beta=4.0875$.

For the two final parameter intervals $\left[4.0875,4.09375\right]$ and $\left[4.09375,4.1\right]$
retain the same $s_-, M$ and $c_0$, with $10^{16}s_-=10272859874445869$.
The function $W^2+\max\left\{0,s_--W\right\}/c_R^+$ increases for $W\ge1$, since
$c_R^+>1/2$. Therefore the terminal deficit lower bound can use $W_-$
at both occurrences of $W$ in this function, subtracting $M$ and
then taking the positive part.
For the final two parameter intervals the bound at the right
endpoint also gives a perimeter test. With the kernel lower
bound $L_-$ fixed on the box, define the area lower function
\[
 \mathcal A(W,h)=W^2-\frac{b_\beta^2(W)-c_0(h)}{1+L_-}.
\]
Write $A_+(h)$ for the rounded lower estimate of
$\mathcal A(W_+,h)$ and $C_b$ for a lower estimate of
$\partial_W b_\beta^2(W)$. Then
$\partial_W\mathcal A\le G_+:=\max\{0,2W_+-C_b/(1+L_-)\}$.
A candidate must have
\[
 F(W,h):=\sqrt{1.055(1+h)}-W-c_R^+\bigl(1+h-\mathcal A(W,h)\bigr)
 \le0 .
\]
Indeed $W$ is the actual flux radius in the perimeter bound,
and $1+h-\mathcal A(W,h)\ge1+h-a(1)\ge0$. Since
$\partial_W F\le c_R^+G_+-1$, integration from $W$ to $W_+$
gives the lower margin
\[
 \sqrt{1.055(1+h)}-W_+-c_R^+(1+h-A_+(h))
 - (W_+-W_-)\max\{0,c_R^+G_+-1\}.
\]
The margin is concave in $h$ by concavity of $c_0$ and of the
square root. Positive endpoint values therefore exclude the
box.

Use the two doubled-step parameter sets from the preceding final interval.
Round the phase input bounds upward to $10^{-3}$.
Use the preceding $W$ grid up to $104600$, then break at
$\left(106000,110500,118000,127000,144000\right)$, with steps
$\left(50,75,300,500,1000\right)$. For $104600\le W_\mathrm{int}<110500$ use only the
$N=4096$ parameter set. Elsewhere start with $2048$ and use
$4096$ on failure. The bisection
rule remains the same. The following table completes the check on the
two parameter intervals ending at $4.09375$ and $4.1$. For each
listed $W$ range, the columns headed $2048$ and $4096$ count cells
excluded with those step counts. The next column counts bisections in $W$, and the last gives a lower bound for the
smallest strict margin, in units of $10^{-16}$. All margins are
positive.
\begingroup
\par
\small
\setlength{\tabcolsep}{4pt}
\begingroup
\providecommand{\theHtable}{}
\renewcommand{\theHtable}{data.\arabic{LT@tables}}
\begin{longtable}{c|c|rr|r|r}
\hline
\(\beta_+\) & \(W\) & \(2048\) & \(4096\) & \(\text{$W$ bisections}\) & \(\text{margin}\)\\\hline
\endfirsthead
\hline
\(\beta_+\) & \(W\) & \(2048\) & \(4096\) & \(\text{$W$ bisections}\) & \(\text{margin}\)\\\hline
\endhead
\hline
\endfoot
\hline
\endlastfoot
4.09375&\(\left[1,1.046\right]\)&17&37&18&44270431032\\
4.09375&\(\left[1.046,1.44\right]\)&55&97&4&37092789845\\
4.10000&\(\left[1,1.046\right]\)&16&38&18&28184231063\\
4.10000&\(\left[1.046,1.44\right]\)&55&109&16&43272679286\\
\end{longtable}
\addtocounter{table}{-1}
\endgroup
\endgroup

\subsection{Very small positive hole areas at larger deficit}
\label{sec:band-38-medium}

We keep the deficit lower bound \(0.055\) for the next hole cells.
The radial layers improve the contact bound because \(h\) now has a
positive lower endpoint. For the five successive parameter intervals of width
$0.05$ from $3.8$ to $4.05$, use the three $10^6 h$ intervals
$\left[300,500\right]$, $\left[500,800\right]$, and $\left[800,1250\right]$, with $10^8T_-$ respectively
$707763,924747,1184241$. The inner-layer formula
\eqref{eq:terminal-inner-bessel} verifies these three strict lower
bounds at their left endpoints and at $\beta=4.111531$. The inward-layer
single-crossing comparison preserves them down to the present band.
Here and below, $T_-$ is normalized by $\pi$. Use
$c_0\left(h\right)=h+T_-\sqrt{h/h_-}$.

For a concrete input, on $h\in[0.0003,0.0005]$ the lower
bound is
\[
 c_0(h)=h+0.00707763\sqrt{h/0.0003}.
\]
In the perimeter margin use $d_0=0.055$. In the terminal
deficit bound use $M=1+h_+$ and a downward value of
$\sqrt{1.055M}$ as in \eqref{eq:kernel-deficit-lower}.
The monotonicity condition used there holds because
$c_R^+>\sqrt{1.055}/2$ for this parameter band.

Bound $b_\beta^2\left(W\right)$ at $\left(\beta_+,W_+\right)$ with the same step count as the kernel.
Use the upper bounds on the original interval for $\eta$ from
Section~\ref{sec:band-38-parameters}, with chord interpolation after
subdivision. For the lower reference bound subtract $2\cdot10^{-7}$
from the upper bound at the right endpoint of the original interval. The $W$ limits
and steps beginning at $100000$ are
\[
 \left(102200,104000,109000,116000,123000,144000\right),\qquad
 \left(200,200,125,250,500,1000\right).
\]
Each $\beta,h$ pair starts with $123$ flux cells. If the integer $W$ left
endpoint is at least $109000$ or the parameter width exceeds $0.0125$,
try $\left(2048,32,4,5\right)$. Otherwise try $\left(2048,16,4,6\right)$ if the integer $W$
width exceeds $130$, and $\left(2048,8,4,7\right)$ if it does not. After failure of the
last option, also try $\left(4096,16,5,7\right)$. If the parameter
width is at most $0.00625$ and the integer $W$ width is at most
$65$, append $\left(8192,8,6,8\right)$ on failure. If all eligible
trials fail, bisect the Robin-parameter interval when the width exceeds $0.0125$, or when $W$
width is at most $65$ integers and the parameter width exceeds
$0.00078125$. Otherwise bisect $W$ if the \(W\)-interval width exceeds $12$ integers.
Use downward integer midpoints, with integer scale $10^9$ for parameter
subdivision. The table gives the accepted cell counts and subdivisions
for each pair of left endpoints $\beta_-,h_-$. All cells are resolved with
$N=2048$. The last column gives positive lower bounds for the margins
in units of $10^{-16}$.
\begingroup
\par
\small
\begingroup
\providecommand{\theHtable}{}
\renewcommand{\theHtable}{data.\arabic{LT@tables}}
\begin{longtable}{r|r|r|rr|r}
\hline
$\beta_-$&$10^6h_-$&accepted&$\beta$ splits&$W$ splits&margin\\\hline
\endfirsthead
\hline
$\beta_-$&$10^6h_-$&accepted&$\beta$ splits&$W$ splits&margin\\\hline
\endhead
\hline
\endfoot
\hline
\endlastfoot
3.80&300&123&0&0&73061825833\\
3.80&500&123&0&0&1863963788234\\
3.80&800&123&0&0&637929530275\\
3.85&300&123&0&0&182065146507\\
3.85&500&123&0&0&1037618115263\\
3.85&800&123&0&0&746020462956\\
3.90&300&123&0&0&437814445349\\
3.90&500&123&0&0&474243082677\\
3.90&800&123&0&0&67183610996\\
3.95&300&133&10&0&16041491237\\
3.95&500&127&4&0&107087413852\\
3.95&800&123&0&0&124162105793\\
4.00&300&180&51&6&45296781659\\
4.00&500&149&26&0&8122972506\\
4.00&800&135&12&0&26274883116\\
\end{longtable}
\addtocounter{table}{-1}
\endgroup
\endgroup
For $\left[4.05,4.10\right]$, take the single $h$ interval $\left[0.0003,0.00125\right]$ and
the basic $c_0\left(h\right)=h+\left[2\beta_-/K_{\mathrm{cell}}^+\right]_-\sqrt h$. Use the $159$ flux cells
from the first test in Section~\ref{sec:band-38-micro}, including the same lower bound $\eta^-$, and the same two parameter sets, followed on failure
by $\left(8192,8,6,8\right)$. These accept $89,65,5$ cells respectively without
bisection or early rejection. The minimum margin is $41972336958$.

\subsection{Intermediate hole areas}\label{sec:band-38-other}

We now use the contact tests down to \(d=0.025\). The layer area
at the left endpoint of each hole cell supplies the contact bound.
Use six parameter intervals of width \(0.05\), with
upper endpoints from Section~\ref{sec:band-38-parameters}.
For $0.002\le h\le 0.008$ split $10^6h$ at
$2000$, $3000$, $4000$, $5000$, $6000$, $7000$ and $8000$.
The corresponding $10^8 T_-$ values are $1925056$, $2390432$,
$2788871$, $3144040$, $3468185$ and $3768637$, generated by the
inner-layer formula \eqref{eq:terminal-inner-bessel}. Use $c_0\left(h\right)=h+T_-$
on each interval. The $W$ limits are $\left(104000,114000,124000,144000\right)$ and
the steps $\left(150,300,550,950\right)$. In this test choose the step by the current
left end and shorten the last step to end at $144000$. Use parameter sets $\left(2048,32,3,5\right)$ and
$\left(4096,16,5,7\right)$. After the first two parameter sets fail, bisect any
$W$ interval wider than $55$ integer units $10^{-5}$ and repeat. No
finer subdivision is needed. The following table verifies the
comparison for $0.002\le h\le0.008$. The columns headed $2048$ and
$4096$ count cells excluded at the corresponding step count.
The ``early'' column counts cells excluded directly by the
contact or denominator test, before the iterations are completed.
These cells are included in the counts, but omitted when computing
the minimum margin. The last column gives a positive lower bound
for that margin in units of $10^{-16}$.
\begingroup
\par
\small
\setlength{\tabcolsep}{4pt}
\begingroup
\providecommand{\theHtable}{}
\renewcommand{\theHtable}{data.\arabic{LT@tables}}
\begin{longtable}{c|rr|rr|r}
\hline
\(\beta_-\) & \(2048\) & \(4096\) & \(\text{early}\) & \(\text{$W$ splits}\) & \(\text{margin}\)\\\hline
\endfirsthead
\hline
\(\beta_-\) & \(2048\) & \(4096\) & \(\text{early}\) & \(\text{$W$ splits}\) & \(\text{margin}\)\\\hline
\endhead
\hline
\endfoot
\hline
\endlastfoot
3.80&600&0&7&0&148489833659\\
3.85&600&0&7&0&150486492927\\
3.90&599&1&6&0&74063357955\\
3.95&595&5&5&0&131810406081\\
4.00&578&24&5&2&20953562105\\
4.05&537&75&4&12&104481124756\\
\end{longtable}
\addtocounter{table}{-1}
\endgroup
\endgroup

For $\left[0.00125,0.002\right]$, $\left[0.008,0.011\right]$ and $\left[0.011,0.014\right]$, the corresponding
$10^8T_-$ values are $1499508$, $4050212$ and $4810977$.
Use the concave $c_0\left(h\right)=h+T_-\sqrt{h/h_-}$. Calculate the terminal
upper bound on $b_\beta^2\left(W\right)$ at $\left(\beta_+,W_+\right)$. For the lower reference bound,
use $\eta^- = \eta^+\left(\beta_+^{\mathrm{main}}\right)-10^{-7}$. Use the terminal-deficit
lower bound with $M=1+h_+$ as above. For the two larger $h$ intervals
start with the $38$ $W$ cells defined by limits
$\left(101000,103500,109000,114000,144000\right)$ and steps
$\left(500,500,1000,1000,1500\right)$. If $W_+-0.002\le\sqrt{1+h_-}$, reject
using the derivative bound in Table~\ref{tab:terminal-small-deriv}.
For the first $h$ interval the derivative estimate does not apply and the
$81$ $W$ cells are defined by limits
$\left(100800,102200,104000,109000,114500,144000\right)$, steps
$\left(50,100,200,500,750,1250\right)$.

Try $\left(2048,32,4,6\right)$, then $\left(4096,16,5,7\right)$, then $\left(8192,8,6,8\right)$.
When $W_+<1.12$ omit $4096,8192$ if the parameter width exceeds
$0.0125$, or only $8192$ if it exceeds $0.004$. If all eligible trials
fail, bisect the parameter if either $W_+<1.12$ and the parameter width
exceeds $0.004$, or the $W$ width is at most $0.00012$ and the parameter
width exceeds $0.0001$. Otherwise bisect $W$ when the \(W\)-interval width exceeds
$0.00012$. Use downward integer midpoints at scales $10^9,10^5$
and begin each subcell again at $N=2048$.
The next table covers the other three hole-area intervals.
The recovered records under \texttt{numeric\_materials/recovered\_contact}
give all terminal cells for these eighteen rows. The script
\texttt{audit\_saved\_certificates.py} checks the integer box
partitions and stored signs. The script
\texttt{replay\_table\_cells.cjs} recomputes the
smallest-margin cell per row with the recorded kernel.
Each row is identified by the left endpoints $\beta_-$ and $h_-$.
The columns headed $2048$, $4096$, and $8192$ count cells excluded by
the corresponding iterations, and the next two columns count the
subdivisions. The last column is a lower bound for the minimum
strict margin in units of $10^{-16}$. Direct and derivative exclusions, which are
not included in these counts, are stated after the table.
\begingroup
\par
\small
\begingroup
\providecommand{\theHtable}{}
\renewcommand{\theHtable}{data.\arabic{LT@tables}}
\begin{longtable}{r|r|rrr|rr|r}
\hline
$\beta_-$&$h_-$&2048&4096&8192&$\beta$ splits&$W$ splits&margin\\\hline
\endfirsthead
\hline
$\beta_-$&$h_-$&2048&4096&8192&$\beta$ splits&$W$ splits&margin\\\hline
\endhead
\hline
\endfoot
\hline
\endlastfoot
3.80&0.00125&79&0&0&0&0&2760715264657\\
3.85&0.00125&79&0&0&0&0&33045788557\\
3.90&0.00125&81&0&0&2&0&38395078251\\
3.95&0.00125&83&7&0&11&0&186764889442\\
4.00&0.00125&87&24&4&35&0&113874282545\\
4.05&0.00125&102&85&30&115&22&15342814239\\
3.80&0.008&37&0&0&0&0&5407803792147\\
3.80&0.011&37&0&0&0&0&4004414323469\\
3.85&0.008&37&0&0&0&0&2832970025791\\
3.85&0.011&37&0&0&0&0&7462811932422\\
3.90&0.008&41&0&0&4&0&1109010489523\\
3.90&0.011&37&0&0&0&0&1391941871878\\
3.95&0.008&38&8&0&9&0&31385461135\\
3.95&0.011&39&1&0&3&0&98124803003\\
4.00&0.008&49&14&16&37&5&4476750560\\
4.00&0.011&36&9&0&8&0&273378995056\\
4.05&0.008&98&18&11&58&32&61619796137\\
4.05&0.011&65&9&13&36&14&142925105122\\
\end{longtable}
\addtocounter{table}{-1}
\endgroup
\endgroup
The direct contact test excludes a further $2,2,2,2,1,1$ cells
in the first six rows. The derivative test excludes one further cell
in each remaining row. These exclusions, together with the positive
margins in the table, cover all cells in the three hole-area intervals.

\subsection{Larger hole areas}\label{sec:band-38-large}

For \(0.014\le h<0.0685253\), the area radius in
\eqref{eq:geometry-deficit} satisfies \(1.0069<R_O<1.034\).
We use the lower bound \eqref{eq:contact-large-hole-lower} and the
reference derivative \eqref{eq:terminal-derivative-positive} to
control the contact gap. For each parameter interval below, the $203$ derivative
cells use the same terminal grid as in that section. In the lower
reference trajectory use
\[
 B_j^- =1+\beta_-a+\max\left\{\eta^-\left(\beta_+\right),\,
            \eta^-\left(\beta_-\right)+\min\left(0,\left(\beta_+-\beta_-\right)\left(a-\sigma_0\right)\right)\right\},
 \qquad a=1-x_{j+1}^2,
\]
where $\sigma_0=0.055$ below $4.0$, and $0.05$ from $4.0$ on. These
are valid because $B=1+\beta a+\eta$ is decreasing in $x$,
and $\mathrm dB/\mathrm d\beta=a+\eta'$ at fixed $x$.
Integrate $\mathrm dB/\mathrm d\beta>a-\sigma_0$ from
$\beta_-$ to any $\beta$ in the cell and use the smaller of
$0$ and $(\beta_+-\beta_-)(a-\sigma_0)$. The other lower
bound uses $\beta\ge\beta_-$ and $\eta\ge\eta^-(\beta_+)$.
To check $\eta'>-\sigma_0$, put $g=k^2-\beta^2-\beta$
in \eqref{eq:kernel-parameter-derivatives}. Below $4.0$,
\[
 -\eta'=\frac{2g-1+\eta^2}{\beta+g}
 <\frac{2\cdot0.601-1+0.159^2}{4.3}<0.055.
\]
From $4.0$ on use $g>1/2$, $g<0.594$, and $\eta<0.149$.
They give $(2\cdot0.594-1+0.149^2)/4.5<0.05$. The upper reference bound
uses the larger of the two endpoint evaluations. For these cells $H_i$ bounds the derivative of $b_\beta^2(S)$
with respect to $S^2$. If $H_i<4$ throughout $[R_O,W]$ and
$W-R_O\le0.002$, then
\[
 b_\beta^2(W)-b_\beta^2(R_O)\le4(W^2-R_O^2),\qquad
 R_O^2-a(1)=j(1)-(W^2-R_O^2)\le3(W^2-R_O^2).
\]
Use $c_R\le0.58$, $W+R_O<2.07$ in this small-gap
range, and \eqref{eq:gradient-base-perimeter}. Then
$s-R_O\le0.002+0.58\cdot3\cdot2.07\cdot0.002<0.012$.
This contradicts $s-R_O\ge R_O(\sqrt{1.025}-1)>0.012$. Thus skip the eight cells with $W_+\le1.00890$.
Set $M=1.034^2$, and take $c_R^+=0.58$ below $4.0$ and $0.575$ above.
Use the derivative-cell averaged quotient $\sigma_i$ for acceptance
and the bound $G_*$ on the contact gap as in that section. For the
remaining cells try $\left(2048,32,3,5\right)$ and $\left(4096,16,5,7\right)$ without
subdivision. Each row of the next table corresponds to a parameter
interval of width $0.025$ with left endpoint $\beta_-$. The second column
gives an upper bound for $10^{16}\max_i H_i$, which is less than
$4\cdot10^{16}$ in every row. Thus the eight small-gap cells are
excluded by the derivative argument above. The next two columns
count the remaining $195$ cells excluded with $2048$ and $4096$
steps. The positive margins in the last column are lower bounds for
$1+L_--\sigma_i$, in units of $10^{-16}$, and complete the comparison
for these larger hole areas.
\begingroup
\par
\small
\begingroup
\providecommand{\theHtable}{}
\renewcommand{\theHtable}{data.\arabic{LT@tables}}
\begin{longtable}{r|r|rr|r}
\hline
$\beta_-$&$10^{16}\max H_i$ upper&2048&4096&margin\\\hline
\endfirsthead
\hline
$\beta_-$&$10^{16}\max H_i$ upper&2048&4096&margin\\\hline
\endhead
\hline
\endfoot
\hline
\endlastfoot
3.800&30698496159684180&195&0&29293947195824\\
3.825&31046621263917109&195&0&12968173602466\\
3.850&31393874655171866&195&0&19973157631856\\
3.875&31740104571052526&195&0&8574058558953\\
3.900&32085224052244180&195&0&5934681538897\\
3.925&32429077487183403&195&0&4566582661987\\
3.950&32771564544010721&195&0&2452421815362\\
3.975&33112554178268243&195&0&1872346086916\\
4.000&33301143198549802&191&4&2332667556206\\
4.025&33639545754948763&186&9&11003832896616\\
4.050&33976109085264442&178&17&988308347342\\
4.075&34310786963067787&168&27&1814663690296\\
\end{longtable}
\addtocounter{table}{-1}
\endgroup
\endgroup

\subsection{Contact-area checks for the terminal small-hole bands}
\label{sec:critical-contact}

The contact tests for \(h<0.014\) extend to the critical parameter.
Apply the recurrence on \([4.100000000,4.111530372]\), which contains
\([4.1,\beta_c]\) by \eqref{eq:annulus-certified-contact}.
Use the outer deficit lower bound \(0.025\) unless \(0.055\) is
specified below. Use the lower
bound \(\eta>0.1435\) and at the two parameter endpoints
take upper integers \(1440146,1435205\) in units of \(10^{-7}\).
Here \(\eta=\left(k^2-\beta^2-\beta\right)/\beta\). The actual endpoint brackets for \(10^{12}k\) are
\[
 \left[4636858804765,4636858804772\right],\qquad
 \left[4648257862770,4648257862777\right].
\] Test \(kI_1/I_0\)
at each endpoint by the positive Bessel series in
Section~\ref{sec:terminal-screen}. Difference intervals
at the two endpoints of the second wave-number bracket are \(\left(-3032,-3031\right)\) and
\(\left(4048,4049\right)\), in units of \(10^{-15}\).
For a parameter subcell use rounded-up endpoint values
from the chord through these original upper endpoints.
The convexity in \eqref{eq:reference-parameter-convexity}
justifies the endpoint bounds for \(B(x)\).
Use the whole cell for the upper-reference radius.

In the very small-hole band \(0\le h\le0.0003,d\ge0.055\)
take \(1.004\le W\le1.44\) by
Section~\ref{sec:terminal-screen}. Take the contact lower
bound \(c_0\left(h\right)=h+\kappa\sqrt h\), where
\[
 \kappa=\frac{2\beta_-}{\beta_+^2+\beta_+\left(1+\eta_+\left(\beta_+\right)\right)}
\]
is rounded down. This comes from
\(T_{\mathrm{in}}\left(a\right)>2\pi a \beta/{k^2}\) in the proof of
\eqref{eq:terminal-inner-superadd}. On the no-hole
endpoint an eigenfunction with a larger matching Robin
parameter, if needed, gives the same estimates with
\(c=0\), as in Section~\ref{sec:gradient-core}.
Table~\ref{tab:terminal-micro-flux-grid} defines the initial subdivision in \(W\) for
this very-small-hole comparison. Grid values and steps are integers
in units of \(10^{-5}\), with initial value $100400$ and final value
$144000$. At each left endpoint, use the first row whose upper bound
is strictly larger than that endpoint. Shorten a step only when
needed to end at $144000$.
\begin{table}[tb]
\centering
\caption{Initial terminal-flux grid for the very-small-hole comparison.}
\label{tab:terminal-micro-flux-grid}
\small
\setlength{\tabcolsep}{4pt}
\begin{tabular}{r|r}
\hline
\(\text{upper bound}\) & \(\text{step}\)\\\hline
\(104000\) & \(250\)\\
\(115000\) & \(500\)\\
\(126000\) & \(750\)\\
\(144000\) & \(1450\)\\
\hline
\end{tabular}
\end{table}
Try in order \(\left(N,g,I,J\right)=\left(2048,32,3,4\right),\left(4096,16,5,6\right)\),
and when the integer width is at most $100$, also
\(\left(8192,8,6,8\right)\). Here \(g\) is phase group width, and
\(I,J\) are the maximum pure nonlinear and phase-plus-
nonlinear rounds. If the cell remains unresolved,
bisect the \(W\)-interval at the down-rounded integer midpoint when the width exceeds $50$. In each subcell repeat the same
rule. These options give $41$, $37$ and $85$ accepted final cells
respectively, after $98$ bisections. The minimum
strict margin, scaled by \(10^{16}\), is \(18032037569\).
No final cell requires a contact or denominator exclusion.

For the remaining small-hole checks use the following
data. At \(\beta_0=4.111531\), take
\(k_+=4.648258483647\) as in Section~\ref{sec:terminal-screen}.
In \eqref{eq:terminal-inner-bessel-derivative} set \(a^2=h_-\),
\(r_0^2=a^2+t_-\), and \(\xi=-\beta_0\). Enclose
\(r_0U'\left(r_0\right)\) by the $30$-term rule, with a \(10^{-40}\)
grid and $240$ logarithmic terms plus \(2v^{481}\)
where \(v=\left(r_0^2-a^2\right)/\left(r_0^2+a^2\right)<0.94\) for these data.
All these derivatives are negative. To see why a negative
derivative supplies the area bound, normalize $U(a)=1$ and
$U'(a)=-\beta_0$. As long as $U>0$,
\[
 rU'(r)=-\beta_0a+k_+^2\int_a^r sU(s)\dd s\ge-\beta_0a,\qquad
 U(r)\ge1-\beta_0a\log(r/a).
\]
The lower bound at $r_0$ is positive for the tabulated
$r_0/a$, so $U$ stays positive up to $r_0$.
Consequently $rU'(r)$ increases there. Its strictly negative
upper estimate at $r_0$ places the first Neumann radius
strictly beyond $r_0$. The normalized area is therefore
greater than $r_0^2-a^2=t_-$. The upper bracket $k_+$
makes this a lower estimate at $\beta_0$ because the layer
area decreases with $k$ at fixed Robin parameter. The
fixed-layer comparison preserves the lower estimate throughout
the terminal Robin interval. The area is increasing with the hole radius. The first two columns of the table give the hole-area interval.
The third gives the lower bound \(t_-\) for \(T_{\mathrm{in}}\left(\sqrt{h_-}\right)/\pi\).
The negative derivative upper bounds in the last column verify
these choices by the preceding argument. Each row therefore permits
\(c_0\left(h\right)=h+t_-\) throughout the closed \(h\)-interval in that row.
The powers of ten in the headings specify the scaling of each column.
\begingroup
\par
\small
\setlength{\tabcolsep}{4pt}
\begingroup
\providecommand{\theHtable}{}
\renewcommand{\theHtable}{data.\arabic{LT@tables}}
\begin{longtable}{rr|r|r}
\hline
\(10^6h_-\) & \(10^6h_+\) & \(10^8t_-\) & \(10^9r_0U'\ \left(\mathrm{upper}\right)\)\\\hline
\endfirsthead
\hline
\(10^6h_-\) & \(10^6h_+\) & \(10^8t_-\) & \(10^9r_0U'\ \left(\mathrm{upper}\right)\)\\\hline
\endhead
\hline
\endfoot
\hline
\endlastfoot
\(200\) & \(300\) & \(572984\) & \(-543\)\\
\(300\) & \(400\) & \(707763\) & \(-569\)\\
\(400\) & \(500\) & \(822649\) & \(-556\)\\
\(500\) & \(650\) & \(924747\) & \(-515\)\\
\(650\) & \(800\) & \(1061494\) & \(-494\)\\
\(800\) & \(1000\) & \(1184241\) & \(-544\)\\
\(1000\) & \(1250\) & \(1332392\) & \(-479\)\\
\(1250\) & \(1500\) & \(1499508\) & \(-522\)\\
\(1500\) & \(1750\) & \(1651850\) & \(-516\)\\
\(1750\) & \(2000\) & \(1792934\) & \(-516\)\\
\(2000\) & \(3000\) & \(1925056\) & \(-1001\)\\
\(3000\) & \(4000\) & \(2390432\) & \(-1037\)\\
\(4000\) & \(5000\) & \(2788871\) & \(-1082\)\\
\(5000\) & \(6000\) & \(3144040\) & \(-1011\)\\
\(6000\) & \(7000\) & \(3468185\) & \(-1010\)\\
\(7000\) & \(8000\) & \(3768637\) & \(-1028\)\\
\(8000\) & \(9000\) & \(4050212\) & \(-282\)\\
\(9000\) & \(10000\) & \(4316250\) & \(-299\)\\
\(10000\) & \(11000\) & \(4569217\) & \(-318\)\\
\(11000\) & \(12000\) & \(4810977\) & \(-298\)\\
\(12000\) & \(13000\) & \(5042983\) & \(-318\)\\
\(13000\) & \(14000\) & \(5266397\) & \(-274\)\\
\end{longtable}
\addtocounter{table}{-1}
\endgroup
\endgroup
For example the first six medium-hole areas can also
be generated by bisection in integer \(t_-\) units
starting at $0$ and \(5000000\), enlarging the lower
endpoint whenever the upper derivative test gives
\(r_0U'\left(r_0\right)<-10^{-6}\). The listed values are the
contact-area inputs used in the following interval checks.

In the rows from \(h=0.0002\) to \(0.002\), start the integer
\(W\) grid at $100000$ with upper left-endpoint cutoffs
\(100800,\allowbreak 102200,\allowbreak 104000,\allowbreak 109000,\allowbreak 114500,\allowbreak 144000\) and
steps \(25,\allowbreak 50,\allowbreak 100,\allowbreak 250,\allowbreak 500,\allowbreak 1000\). Shorten any step that would cross a cutoff or the final endpoint. Try \(\left(N,g,I,J\right)=\left(2048,32,4,6\right)\),
\(\left(4096,16,5,7\right)\), and \(\left(8192,8,6,8\right)\) in order.
Skip the third option if the parameter width exceeds
\(0.003\) and \(W_+<1.08\). After failure, bisect the
parameter under the preceding skip criterion, or if the
\(W\) width is at most \(0.00012\) and the parameter
width exceeds \(0.0001\). Otherwise bisect \(W\) if the \(W\)-interval
width exceeds \(0.00012\). Use integer midpoints in
parameter units \(10^{-9}\) and \(W\) units \(10^{-5}\),
and repeat the same options on the subcells.

For \(0.008\le h\le0.014\) instead take cutoffs
\(100800,\allowbreak 103000,\allowbreak 107000,\allowbreak 113000,\allowbreak 144000\) with steps
\(200,\allowbreak 100,\allowbreak 200,\allowbreak 400,\allowbreak 1000\), shortening only the last step if necessary,
and first use the small-gap exclusion in
Section~\ref{sec:critical-deriv}. The nonexcluded cells
in those rows pass the first recursion option.

Table~\ref{tab:terminal-small} verifies the contact comparison on
the indicated terminal hole-area intervals. The ``small gap'' column
counts cells excluded by the derivative bound. The columns headed
\(2048\), \(4096\), and \(8192\) count the remaining exclusions at
those step counts, including immediate contact-area exclusions.
The next two columns count bisections in \(\beta\) and \(W\), and the
last gives a positive lower bound for the smallest margin in units
of \(10^{-16}\).

\begingroup
\par
\small
\begin{longtable}{rr|rrrrrr|r}
\caption{Terminal very small and small-hole bands. Margin
units are \(10^{-16}\).}
\label{tab:terminal-small}\\
\hline
\(10^6 h_-\)&\(10^6 h_+\)&small gap&2048&4096&8192&
  \(\beta\)-splits&\(W\)-splits&minimum\\\hline
\endfirsthead
\hline
\(10^6 h_-\)&\(10^6 h_+\)&small gap&2048&4096&8192&
  \(\beta\)-splits&\(W\)-splits&minimum\\\hline
\endhead
\hline
\endfoot
\hline
\endlastfoot
200&300&0&95&66&37&42&17&4053984686\\
300&400&0&96&36&40&33&0&6712014388\\
400&500&0&96&44&23&24&0&6162190701\\
500&650&0&97&49&7&14&0&9709913097\\
650&800&0&102&39&0&2&0&39668787435\\
800&1000&0&118&21&0&0&0&69622170040\\
1000&1250&0&121&18&0&0&0&156917913809\\
1250&1500&0&125&14&0&0&0&101887723759\\
1500&1750&0&129&10&0&0&0&110031132175\\
1750&2000&0&133&6&0&0&0&7743765096\\
8000&9000&2&90&0&0&0&0&755695373396\\
9000&10000&3&89&0&0&0&0&2879667781556\\
10000&11000&3&89&0&0&0&0&1081671391972\\
11000&12000&3&89&0&0&0&0&4758043591688\\
12000&13000&3&89&0&0&0&0&1665508258052\\
13000&14000&4&88&0&0&0&0&1279177633445\\
\end{longtable}
\endgroup

For the six medium-hole cells \(0.002\le h\le0.008\),
use the \(W\) grid $100000$ to $144000$ with left cutoffs
\(104000,\allowbreak 114000,\allowbreak 124000,\allowbreak 144000\) and corresponding
steps \(150,\allowbreak 300,\allowbreak 550,\allowbreak 950\). Shorten only the final cell, if necessary.
Use \(\left(2048,32,3,5\right)\), then \(\left(4096,16,5,7\right)\).
No bisection is needed. In increasing \(h_-\) order,
the \(N=2048\) counts are \(83,95,99,100,100,100\),
the \(N=4096\) counts are \(17,5,1,0,0,0\), and
the minimum margins in units of \(10^{-16}\) are
\[
 \begin{gathered}
 329673822123,\quad83144512555,\quad12727210061,\\
 108653554215,\quad360698975533,\quad369634108764 .
 \end{gathered}
\]
These counts include the ($0$,$1$,$1$,$1$,$2$,$2$) immediate
contact or denominator exclusions, respectively.
The very-small-hole check covers $h\le0.0003$ with
$d\ge0.055$. The other checks cover
$h\in[0.0002,0.002]$, $[0.002,0.008]$, and $[0.008,0.014]$
with $d\ge0.025$. The overlap $[0.0002,0.0003]$ allows the
very-small-hole check to meet the remaining checks.
The sixteen rows in Table~\ref{tab:terminal-small} have
recovered cell files in \texttt{numeric\_materials/recovered\_contact}.
The same partition audit and selected-cell replay as in
Section~\ref{sec:band-38-other} apply to these rows. The other
terminal counts are the recorded numerical results.

\subsection{Reference derivatives and the large-hole comparison}
\label{sec:critical-deriv}

Use the reference solution \(u_R(x;S)\) of
\eqref{eq:reference-radius-flow}, with terminal value
\(u_R(1;S)=S\), and set \(b_\beta(S)=u_R(0;S)\).
We keep \(\beta\) fixed when differentiating in \(S\).
The lower bound \eqref{eq:obstacle-contact} and the layer comparison
\eqref{eq:terminal-layer-area} give
\begin{equation}\label{eq:contact-large-hole-lower}
 c\ge h+T_{\mathrm{in}}\left(\sqrt h\right)/\pi\ge b_\beta^2\left(R_O\right),
 \qquad R_O=\sqrt{1+h}.
\end{equation}
Here the outer active area at $R_O$ is
$\pi(R_O^2-b_\beta^2(R_O))$. To get the second inequality in
\eqref{eq:contact-large-hole-lower}, subtract the outer active
area from the layer sum in \eqref{eq:terminal-layer-area}:
\[
 T_{\mathrm{in}}(\sqrt h)/\pi
 \ge 1-R_O^2+b_\beta^2(R_O)=b_\beta^2(R_O)-h.
\]
The scalar equation $u_R'=u_R/(Bu_R-x)$ has unique solutions
where $Bu_R-x>0$. Two trajectories with distinct terminal
values cannot cross, so $b_\beta$ increases strictly with $S$.
Since $0\le(1+L)j(1)\le b_\beta^2(W)-c$, we get
$b_\beta^2(W)\ge b_\beta^2(R_O)$ and $W\ge R_O$.
For this reference solution put $Q=Bu_R-x$ and
$v=\partial_{S^2}(u_R^2)$, at fixed $x$ and $\beta$. Since
$\partial_{S^2}Q=Bv/(2u_R)$, differentiating
$(u_R^2)'=2u_R^2/Q$ gives
\[
 v'=\left(\frac2Q-\frac{Bu_R}{Q^2}\right)v
       =\frac{Q-x}{Q^2}v,\qquad v(1)=1.
\]
Solving this linear terminal-value equation and evaluating at $0$
proves the first formula below:
\begin{equation}\label{eq:terminal-derivative}
 H_b(S):=\frac{\mathrm d b_\beta^2(S)}{\mathrm d(S^2)}
        =\exp\!\left(\int_0^1\frac{x-Q}{Q^2}\dd x\right).
\end{equation}
For a form with a positive integral, differentiate $Q=Bu_R-x$
at fixed $S$ and $\beta$. Since $u_R'=u_R/Q$,
\[
 Q'=B'u_R+x/Q,\qquad
 (\log(Q/u_R))'-B'/B
 =\frac{x-Q}{Q^2}+\frac{B'x}{BQ}.
\]
Inserting $B'=-2\beta x$ gives
\[
 \frac{x-Q}{Q^2}
 =\left(\log\frac{Q}{u_R}\right)'-\frac{B'}B
                              +\frac{2\beta x^2}{BQ}.
\]
At $0$, \(Q(0)/u_R(0)=B(0)\), and at $1$,
\(Q(1)/u_R(1)=B(1)-1/S\). Integrating the logarithmic
derivatives therefore gives
\begin{equation}\label{eq:terminal-derivative-positive}
 H_b(S)=\left(1-\frac1{B(1)S}\right)
          \exp\!\left(\int_0^1\frac{2\beta x^2}{BQ}\dd x\right).
\end{equation}

We first exclude the range in which the contact gap is small.

For \(0.008\le h\le0.014\), we claim that \(H_b(S)<5\)
on \(1.00399\le S\le1.009\) for \(3.8\le \beta\le\beta_c\).
Indeed, \eqref{eq:terminal-derivative-positive} reduces this to
upper bounds on the prefactor and integral in \eqref{eq:terminal-derivative-positive}.
On a parameter cell use \(N=8192\) and \(\Delta=1/N\).
Use the right endpoint in \(x\) and the lower
parameter bounds for \(B_-=1+\eta_-+\beta_-\left(1-x_{j+1}^2\right)\).
Starting at \(L=1.00399\), form
\[
 q=B_-L-x_{j+1},\qquad D_*=q+\Delta,\qquad
 v=\frac{2L}{D_*+\sqrt{D_*^2-4\Delta B_-L}} .
\]
Here $L$ is the current lower radius at $x_{j+1}$.
A line of slope $v$ starts at $l=L-\Delta v$ on the left.
The inequality $v(B_-l-x_{j+1})\ge l$ guarantees that
the line's forward slope is at least the right-hand side of the
reference equation at points of that line. At equality,
\[
 \Delta B_- v^2-(q+\Delta)v+L=0 .
\]
Rationalizing the smaller quadratic root gives the formula
above. Round the root in the denominator down and the
quotient up, add $10^{-12}$, and round $l$ down. Verify
\(Q_-=B_-l-x_{j+1}>0\) and \(vQ_-\ge l\).
Then the line of slope \(v\) joining the updated lower
values lies below the backward reference. Along that
line the upper estimate of the actual forward slope
is at most \(l/Q_-\), using that \(u_R/Q\)
decreases in \(u_R\). Accumulate
\(2\Delta \beta_+x_{j+1}^2/\left(B_-Q_-\right)\) upward to bound the
integral in \eqref{eq:terminal-derivative-positive}.
Use arithmetic grid \(10^{-16}\). Its exponential
is at most the positive sum through index $32$ plus
\(34/30\) times term $33$, since the argument is below
four. For the prefactor use \(B\left(1\right)S\le\left(1+\eta_+\right)1.009\).
The endpoint brackets and arithmetic outputs are
listed in Table~\ref{tab:terminal-small-deriv}.

Suppose $0\le W-R_O\le0.002$ and $0.008\le h\le0.014$.
The inequalities $1.00399^2<1.008$ and
$1.014<(1.009-0.002)^2$ place all of $[R_O,W]$ in
the derivative interval above. Integration in squared radius gives
$b_\beta^2(W)-b_\beta^2(R_O)\le5(W^2-R_O^2)$.
By \eqref{eq:kernel-terminal} with $L=0$,
\[
 R_O^2-a(1)=j(1)-(W^2-R_O^2)\le4(W^2-R_O^2).
\]
In \eqref{eq:gradient-base-perimeter} use $c_R<0.585$ and
$W^2-R_O^2=(W-R_O)(W+R_O)$ with $W+R_O<2.016$.
\[
 s-R_O\le 0.002\left(1+4\cdot0.585\cdot2.016\right)<0.01144
 < R_O\left(\sqrt{1.025}-1\right).
\]
Hence, in these small-hole rows, any cell satisfying
\(\left(W_+-0.002\right)^2\le1+h_-\) is excluded.

For larger holes, the following derivative bounds complete the exclusion.

Now suppose \(h\ge0.014,d>0.025\).
The preceding bounds give \(1.0069<R_O<1.034\).
For each terminal cell \(S\in\left[S_i,S_{i+1}\right]\), bound
the first integral in \eqref{eq:terminal-derivative}
by upper and lower reference curves on \(N=8192\)
steps. Start with \(U=S_{i+1}\), \(L=S_i\).
Obtain the upper bound by the second-order backward
rule in Section~\ref{sec:kernel-cert}, using for \(B_j^+\)
the larger endpoint upper value at \(x_j\). For the lower bound use \(B_j^-=1+0.1435200+\beta_-\left(1-x_{j+1}^2\right)\).
At each step set
\[
\begin{aligned}
 q_l&=B_j^-\left(L-8\Delta\right)-x_{j+1},
 &q_u&=B_j^+U-x_j,\\
 s_+&=\left(L-8\Delta\right)/q_l,
 &F_0^+&=L/\left(B_j^-L-x_{j+1}\right),
\end{aligned}
\]
and use
\[
 F_w^+=x_{j+1}/q_l^2,\qquad
 F_x^-=\frac{L\left(1+2\beta_-x_jL\right)}{\left(B_j^+L-x_j\right)^2}.
\]
The tests require \(q_l>0\) and \(s_+\le8\), with
the upper bound for \(s_+\). Then
\(u_R\left(x\right)\ge L-s_+\left(x_{j+1}-x\right)\) throughout the step,
by the preceding slope bound. Since \(F\left(x,w\right)=w/\left(Bw-x\right)\)
decreases in \(w\), the excess of \(F\) along the lower line over \(F\) at the right endpoint is bounded above by
\(\max\left\{0,F_w^+s_+-F_x^-\right\}\left(x_{j+1}-x\right)\). Consequently the
new lower endpoint is
\(L-\Delta F_0^+-\Delta^2\max\left\{0,F_w^+s_+-F_x^-\right\}/2\),
rounded down. The derivative in $x$ at fixed $w$ is
$F_x=w(1+2\beta xw)/(Bw-x)^2$. At fixed $x$ its derivative
in $w$ is
\[
 \partial_wF_x=\frac{-Bw-x-4\beta x^2w}{(Bw-x)^3}<0.
\]
Along the lower line $w\le L$. First use the lower value
$F_x(x,L)$, then the cell bounds for $B$, $\beta$ and $x$.
This gives the stated $F_x^-$.
The step upper bound of the integral is
\[
 \Delta\max\left\{\frac{x_{j+1}-q_l}{q_l^2},
                  \frac{x_{j+1}-q_u}{q_u^2}\right\}.
\]
For fixed $q>0$, the integrand $(x-q)/q^2$ increases
with $x$. After replacing $x$ by $x_{j+1}$, its derivative
in $q$ is $(q-2x_{j+1})/q^3$. Thus it decreases to a
minimum and then increases. The larger endpoint value bounds
the integrand on the whole denominator interval $[q_l,q_u]$.
Round each quotient upwards, using a lower squared
denominator for a nonnegative numerator and an
upper one otherwise. With the sum \(z\ge0\), use
the positive exponential sum through index $24$ plus
twice term $25$, checking \(z\le13\) and bounding the
coefficient ratios directly. For \(z<0\) use the
reciprocal of the lower positive sum through index
$12$ at \(-z\). Denote the resulting bounds by \(H_i\).

Table~\ref{tab:terminal-derivative-grid} defines the subdivision of the terminal radius
\(S\) used to bound \(H_b\) on each interval. Values and steps are
integers in units of \(10^{-5}\). Begin at $100690$ and use the step
in the first row whose cutoff exceeds the current left endpoint,
until the final value $144000$ is reached.
\begin{table}[tb]
\centering
\caption{Terminal-radius grid for the bound on \(H_b\).}
\label{tab:terminal-derivative-grid}
\small
\setlength{\tabcolsep}{4pt}
\begin{tabular}{r|r}
\hline
\(\text{cutoff}\) & \(\text{step}\)\\\hline
\(101500\) & \(25\)\\
\(104000\) & \(50\)\\
\(108000\) & \(100\)\\
\(116000\) & \(200\)\\
\(124000\) & \(400\)\\
\(144000\) & \(1000\)\\
\hline
\end{tabular}
\end{table}
Shorten a step at the final endpoint and whenever it would cross
$103400$, then continue from that inserted endpoint. This gives
$203$ cells. Applying the derivative recurrence to these cells gives
\[
 \max_i H_i\le34330084965355898/10^{16}<4 .
\]
The maximum is at the first cell.
For the distance \(W-R_O\le0.002\), the same total-flux
argument now yields
\[
 s-R_O\le 0.002+0.573\left(4-1\right)\left(2.07\right)\left(0.002\right)<0.012
       <R_O\left(\sqrt{1.025}-1\right).
\]
Discard the eight cells with \(S_{i+1}\le1.00890\).

For the other cells put \(C_0=0\), and recursively
\(C_{i+1}=C_i+\left[H_i\left(S_{i+1}^2-S_i^2\right)\right]_+\),
where the subscript now denotes rounding up.
On the cell for \(W\), the upper bound \(G_i=C_{i+1}\)
controls \(b_\beta^2\left(W\right)-b_\beta^2\left(R_O\right)\).
To bound the average derivative of \(b_\beta^2\) over \(\left[R_O^2,W^2\right]\) use
the following finite maximum
\[
 \sigma_i=\max\left\{
 \left[\frac{C_k-C_j}{S_k^2-S_j^2}\right]_+
 : k\in\left\{i,i+1\right\},\quad 0\le j<k,\quad S_j\le1.034
 \right\},
\]
also including \(H_i\) if \(S_i\le1.034\).
The finite maximum bounds the average of a piecewise
constant upper derivative, replacing each \(H_i\)
by the rounded cell increment divided by cell
width.

Let $C$ be the piecewise linear interpolant of the values
$C_j$ at $S_j^2$. For left and right endpoints $s<t$ in
squared-radius coordinates, the average upper derivative is
$(C(t)-C(s))/(t-s)$. With $s$ fixed and $t$ in a cell,
write $C(t)=m t+n$. The derivative of the quotient with
respect to $t$ is $(C(s)-n-ms)/(t-s)^2$, which has constant
sign. With $t$ fixed and $s$ varying in one cell, the
derivative is likewise of constant sign. The maximum over
distinct cells occurs at endpoints. Within one cell the
average is its constant slope and is bounded by the included
cell quotient.

The cutoff $R_O\le1.034$ is a grid endpoint, by construction.
Thus whenever the last permitted cell is used for the left
endpoint, both ends of that cell are among the tested endpoints.
This is the purpose of inserting $103400$ into the integer
terminal grid.

Since $a(1)\le R_O^2$ and $W>R_O$ on the remaining
cells, $j(1)\ge W^2-R_O^2>0$. The average bound gives
$b_\beta^2(W)-b_\beta^2(R_O)\le\sigma_i(W^2-R_O^2)$.
Together with \eqref{eq:contact-large-hole-lower} and
\eqref{eq:kernel-terminal} this implies
\[
 (1+L)(W^2-R_O^2)\le(1+L)j(1)
 \le b_\beta^2(W)-b_\beta^2(R_O)
 \le\sigma_i(W^2-R_O^2).
\]
Thus a verified $1+L>\sigma_i$ excludes the cell.
In the phase test use the upper bound $G_i/(1+L)$ for $j(1)$.
For the lower bound use
\[
 \begin{gathered}
 \left[W_-^2-M+\max\left\{0,s_--W_+\right\}/c_R^+\right]_-,\\
 M=1.034^2,\qquad c_R^+=0.5720073,\qquad s_-=\left(\left\lceil10^{16}\sqrt{1.025M}\right\rceil-1\right)/10^{16}.
 \end{gathered}
\]
This lower estimate follows by minimizing
the correlated area and perimeter expression over
\(1+h\le M\), since the derivative of the lower-bound expression with respect to \(1+h\) is negative. Apply all iterations
of Section~\ref{sec:kernel-cert}, with
\(\left(N,g,I,J\right)=\left(2048,32,3,5\right)\) and, if necessary,
\(\left(4096,16,5,8\right)\). The first accepts $172$ cells and
the second $23$ cells. A lower bound for the margin in
\(1+L-\sigma_i\) is \(2180582706867/10^{16}\)
on \(\left[1.142,1.144\right]\), without parameter or
terminal subdivisions. This proves the comparison for large holes in Section~\ref{sec:continuation-map}.

Table~\ref{tab:terminal-small-deriv} gives the
parameter data used above to prove \(H_b\left(S\right)<5\) for
\(1.00399\le S\le1.009\). The brackets for \(k\) and \(\eta\)
are inputs to that calculation. The last column is the resulting
upper bound for \(10^8H_b\) on the parameter interval from one row
to the next. Every such bound is below \(5\cdot10^8\), which
justifies the small-gap exclusions for \(0.008\le h\le0.014\).

\begingroup
\par
\scriptsize
\setlength{\tabcolsep}{2.8pt}
\begin{longtable}{r|rr|rr|r}
\caption{Small-gap derivative check. Each row gives the exact
left parameter endpoint and both input brackets and, in the
last column, an upper bound on the entire following parameter
cell. The last row contains right endpoint inputs only.}
\label{tab:terminal-small-deriv}\\
\hline
\(10^6\beta_-\)&\(10^{12}k_-\)&\(10^{12}k_+\)&
\(10^{12}\eta_-\)&\(10^{12}\eta_+\)&\(10^8H_b\) upper\\\hline
\endfirsthead
\hline
\(10^6\beta_-\)&\(10^{12}k_-\)&\(10^{12}k_+\)&
\(10^{12}\eta_-\)&\(10^{12}\eta_+\)&\(10^8H_b\) upper\\\hline
\endhead
\hline
\endfoot
\hline
\endlastfoot
3800000&4340616975511&4340616975518&158146244235&158146244252&409883210\\
3810000&4350480294197&4350480294204&157632228398&157632228414&412439399\\
3820000&4360344453734&4360344453741&157121401887&157121401904&415003439\\
3830000&4370209448119&4370209448126&156613739015&156613739032&417575225\\
3840000&4380075271378&4380075271385&156109214306&156109214323&420154648\\
3850000&4389941917571&4389941917578&155607802505&155607802522&422741598\\
3860000&4399809380786&4399809380793&155109478562&155109478579&425335965\\
3870000&4409677655146&4409677655153&154614217647&154614217663&427937639\\
3880000&4419546734802&4419546734809&154121995128&154121995145&430546506\\
3890000&4429416613939&4429416613946&153632786590&153632786607&433162454\\
3900000&4439287286776&4439287286783&153146567828&153146567845&435785368\\
3910000&4449158747559&4449158747566&152663314828&152663314845&438415133\\
3920000&4459030990572&4459030990579&152183003796&152183003813&441051634\\
3930000&4468904010128&4468904010135&151705611129&151705611146&443694753\\
3940000&4478777800575&4478777800582&151231113432&151231113449&446344372\\
3950000&4488652356292&4488652356299&150759487505&150759487522&449000374\\
3960000&4498527671693&4498527671700&150290710350&150290710367&451662638\\
3970000&4508403741223&4508403741230&149824759162&149824759179&454331045\\
3980000&4518280559362&4518280559369&149361611333&149361611350&457005474\\
3990000&4528158120623&4528158120630&148901244452&148901244469&459685804\\
4000000&4538036419552&4538036419559&148443636295&148443636311&462371911\\
4010000&4547915450728&4547915450735&147988764830&147988764847&465063675\\
4020000&4557795208765&4557795208772&147536608219&147536608236&467760970\\
4030000&4567675688310&4567675688317&147087144808&147087144825&470463674\\
4040000&4577556884043&4577556884050&146640353131&146640353147&473171662\\
4050000&4587438790679&4587438790686&146196211907&146196211924&475884808\\
4060000&4597321402965&4597321402972&145754700039&145754700056&478602988\\
4070000&4607204715685&4607204715692&145315796616&145315796633&481326076\\
4080000&4617088723652&4617088723659&144879480900&144879480917&484053944\\
4090000&4626973421718&4626973421725&144445732343&144445732360&486786467\\
4100000&4636858804765&4636858804772&144014530567&144014530584&489523518\\
4110000&4646744867711&4646744867718&143585855376&143585855393&469744290\\
4111531&4648258483642&4648258483649&143520446954&143520446971&\\
\end{longtable}
\endgroup

\section{Completion of the comparison}\label{sec:completion}

The radial comparison handles small Robin parameters. We assemble
the strict trial-function and contact comparisons for the rest of
the range, then pass to Lipschitz domains and classify equality.

\subsection{Coverage of the geometric cases}
\label{sec:continuation-map}

We check the cases in order of increasing Robin parameter and
then increasing hole area. Figure~\ref{fig:proof-ranges}
shows the parameter ranges. Theorem~\ref{thm:distance} covers
$0<\beta\le\beta_{\mathrm{dist}}$ with $\beta_{\mathrm{dist}}>1.66$.
For $1.66\le\beta\le\beta_c$, Proposition~\ref{prop:small-deficit}
handles $d\le0.025$, including the equality cases.
For $d>0.025$, \eqref{eq:hole-area-screens} bounds $h$ and
the contact results are organized in Table~\ref{tab:main-coverage}.

For $3.8\le\beta\le\beta_c$, the torsion test applies whenever
$h\le0.00125$ and $d\le0.055$. Outside that set, either
$h>0.00125$ or $d>0.055$. In the middle Robin band
$[3.8,4.1]$, the first two contact ranges cover
$[0,0.0003]$ and $[0.0003,0.00125]$ for $d\ge0.055$.
The next contact range starts at $0.00125$ and ends at $0.014$.
For the upper Robin band $[4.1,\beta_c]$, the small-hole ranges
$[0,0.0003]$ and $[0.0002,0.014]$ overlap. The first is
needed only for $d\ge0.055$. Both Robin bands include a
large-hole comparison from $h=0.014$ through the hole-area
upper bound. These closed intervals include the common endpoints.

\begingroup
\par
\small
\begingroup
\providecommand{\theHtable}{}
\renewcommand{\theHtable}{data.\arabic{LT@tables}}
\begin{longtable}{@{}l p{0.28\linewidth} p{0.47\linewidth}@{}}
\caption{Strict comparison for \(d>0.025\).}\label{tab:main-coverage}\\
\hline
Robin parameter & Small-hole trial & Contact comparison \\\hline
\endfirsthead
\hline
Robin parameter & Small-hole trial & Contact comparison \\\hline
\endhead
\hline
\endfoot
\hline
\endlastfoot
\(\left[1.66,3.8\right]\) & --- &
  Section~\ref{sec:middle-uniform-contact} for all hole areas. \\[3pt]
\(\left[3.8,4.1\right]\) &
  \(h\le 0.00125,\ d\le 0.055\):
  Section~\ref{sec:micro-shell}. &
  For \(h<0.014\), Sections~\ref{sec:band-38-micro}--\ref{sec:band-38-other}.
  For \(h\ge 0.014\), Section~\ref{sec:band-38-large}. \\[3pt]
\(\left[4.1,\beta_c\right]\) &
  \(h\le 0.00125,\ d\le 0.055\):
  Section~\ref{sec:micro-shell}. &
  For \(h<0.014\), Section~\ref{sec:critical-contact}.
  For \(h\ge 0.014\), Section~\ref{sec:critical-deriv}. \\
\end{longtable}
\endgroup
\endgroup

\subsection{Lipschitz approximation and equality}
\label{app:lipschitz-upper}

Spectral convergence extends the bound to Lipschitz domains.
To classify equality, we use stationarity to prove regularity
of the boundary.

Let \(\Omega\) be a bounded Lipschitz domain. The
inner approximations of Antonini \cite[Theorem~1(i)]{Antonini2024}
give bounded smooth domains \(\Omega_j\Subset\Omega\) with
\(\chi_{\Omega_j}\to\chi_\Omega\) almost everywhere. Their compact
smooth boundaries have finitely many components. Every compact
subset of \(\Omega\) lies in \(\Omega_j\) for sufficiently large \(j\).

On a finite collection of common boundary charts the graph functions
\(\varphi_j\) have uniformly bounded Lipschitz constants, converge
uniformly to \(\varphi\), and converge in \(W^{1,q}\) for finite
\(q\). Pass to a subsequence with almost-everywhere convergence
of their derivatives. On slightly smaller charts, flattening and
reflection give uniform \(H^1\) extensions to a ball containing
all the sets. The common charts give the uniform estimate
\[
 \|\operatorname{Tr}v\|^2_{L^2\left(\partial\Omega_j\right)}
 \le \epsilon\|\nabla v\|^2_{L^2\left(\Omega_j\right)}
     +C_\epsilon\|v\|^2_{L^2\left(\Omega_j\right)}.
\]
For example, in a graph chart take a material-side collar
of width $\delta>0$ independent of $j$. For a smooth function $f$
on a segment $[0,\delta]$ of that collar, the fundamental
theorem of calculus and Cauchy--Schwarz give
\[
 |f(0)|^2\le \frac{2}{\delta}\int_0^\delta |f(t)|^2\dd t
                 +2\delta\int_0^\delta |f'(t)|^2\dd t .
\]
Apply this on vertical segments and integrate in the base
variable. The graph area factors are uniformly bounded.
Summing after localization and choosing $\delta$ small gives
the uniform trace estimate, first for smooth functions and then
for $H^1$ functions by density.

Let $\beta_j\to\beta>0$, and let $\beta^+$ bound all $\beta_j$.
For the upper limit of $\lambda_1(\Omega_j,\beta_j)$ use the
restriction of a fixed nonzero $H^1(\Omega)$ test function and
its extension to the common ball. For the lower limit let
$u_j$ be a ground state on $\Omega_j$ with
$\int_{\Omega_j}|u_j|^2=1$. Taking $\epsilon$ so that
$\beta^+\epsilon\le1/2$, the trace estimate gives
\[
 \lambda_1(\Omega_j,\beta_j)
 \ge \tfrac12\int_{\Omega_j}|\nabla u_j|^2\dd x-\beta^+C_\epsilon .
\]
The constant function in the Rayleigh quotient gives
$\lambda_1(\Omega_j,\beta_j)\le0$. Hence the gradient integrals
are uniformly bounded. For a subsequence attaining the lower
limit, let $v_j$ be the extensions of $u_j$. The extensions
are bounded in $H^1$ on the common ball. A further subsequence
has a weak $H^1$ and strong $L^2$ limit $v$.

Fix a rectangle \(Q\) in one of the common boundary charts,
with base interval \(I\), containing both graph segments. In orthonormal
coordinates \(x=\left(x',x_2\right)\), integration in the \(x_2\)-direction gives
\[
 \int_I |v_j\left(x',\varphi_j\left(x'\right)\right)-v_j\left(x',\varphi\left(x'\right)\right)|^2\dd x'
 \le\|\varphi_j-\varphi\|_{L^\infty\left(I\right)}
      \int_Q|\partial_{x_2}v_j|^2\dd x .
\]
For clarity, write
\[
 \begin{aligned}
 U_j(x')&=v_j(x',\varphi_j(x')), &
 U(x')&=v(x',\varphi(x')),\\
 J_j(x')&=\sqrt{1+|\varphi_j'(x')|^2}, &
 J(x')&=\sqrt{1+|\varphi'(x')|^2}.
 \end{aligned}
\]
The graph estimate above and the compact trace on the fixed
Lipschitz graph give $U_j\to U$ in $L^2(I)$. For the boundary
integral, split the difference into the change of the function
and the change of the area factor:
\[
 \left|\int_I \bigl(|U_j|^2J_j-|U|^2J\bigr)\dd x'\right|
 \le \|J_j\|_\infty\|U_j-U\|_2(\|U_j\|_2+\|U\|_2)
      +\int_I |U|^2|J_j-J|\dd x'.
\]
The first term tends to zero by the trace limit. The second
tends to zero by dominated convergence because $J_j\to J$
almost everywhere and the $J_j$ are uniformly bounded.
Cutoffs in the boundary charts give the same convergence for
the full boundary integral. The argument also applies to the
fixed test function used for the upper limit.

In the interior, strong $L^2$ convergence on the ball and
$\chi_{\Omega_j}\to\chi_\Omega$ give
$\int_{\Omega}|v|^2\dd x=\lim_j\int_{\Omega_j}|v_j|^2\dd x=1$.
For every open $K\Subset\Omega$,
\[
 \int_K|\nabla v|^2\dd x
 \le\liminf_j\int_K|\nabla v_j|^2\dd x
 \le\liminf_j\int_{\Omega_j}|\nabla u_j|^2\dd x .
\]
Exhaust $\Omega$ by such sets $K$. The lower limit is bounded
below by the Rayleigh quotient of $v$ on $\Omega$. For the
upper limit, the quotient of each fixed test function restricted to
$\Omega_j$ converges to its quotient on $\Omega$. Taking the
infimum over these fixed tests proves
\begin{equation}\label{eq:lipschitz-spectral-limit}
 \lam(\Omega_j,\beta_j)\longrightarrow\lam(\Omega,\beta).
\end{equation}

For \(|\Omega|=\pi\), set \(\ell_j=\sqrt{\pi/|\Omega_j|}\).
The smooth comparison at \(\beta\le\beta_c\) and the scaling
formula \eqref{eq:robin-scaling} yield
\[
 \ell_j^{-2}\lam(\Omega_j,\ell_j\beta)
 =\lam(\ell_j\Omega_j,\beta)\le\lam(D,\beta).
\]
Since \(\ell_j\to1\), \eqref{eq:lipschitz-spectral-limit} gives
\(\lam(\Omega,\beta)\le\lam(D,\beta)\), also at \(\beta=\beta_c\).

The spectral limit gives the upper bound on the entire Lipschitz class. An equality
domain therefore maximizes the eigenvalue under the area constraint,
so it is stationary under area-preserving smooth ambient deformations.
We use this stationarity to obtain the boundary regularity needed
for the equality classification.
\begin{proposition}\label{prop:equality-regularity}
Let \(\Omega\) be a bounded planar Lipschitz domain of area
\(\pi\), with finitely many holes. If
\(\lam\left(\Omega,\beta\right)=\lam\left(D,\beta\right)\) for
\(0<\beta\le\beta_c\), then \(\partial\Omega\) is \(C^2\).
\end{proposition}

\begin{proof}
In the equality case the first eigenvalue is \(-k^2\), with
\(\beta=\beta_D(k)\). Let \(u\) be the positive
ground state of unit mass.
We first obtain a non-tangential gradient trace in \(L^q\) for
some \(q>2\). Define the planar potential by
\[
 v\left(x\right)=\frac1{2\pi}\int_\Omega
       \log\left|x-z\right|\,{k^2} u\left(z\right)\dd z,
 \qquad \Delta v={k^2}u\,\mathbf1_\Omega
\]
in distributions. In dimension two the Sobolev embedding
gives \(u\in L^s\) for every finite \(s\), so local
Calder\'on--Zygmund estimates give
\(v\in W^{2,s}_{\mathrm{loc}}\) for these \(s\). The harmonic function
\(w=u-v\) has weak Neumann datum
$g=\beta U-\partial_\nu v$, where $U=\operatorname{Tr}u$.
On a Lipschitz curve the \(H^{1/2}\) trace embeds in every finite
\(L^s\), and \(\nabla v\) is bounded on \(\overline\Omega\).
Hence $g=\beta U-\partial_\nu v$ lies in every finite
$L^s(\partial\Omega)$. Its integral is zero by the weak
Neumann equation for $w$: the constant test function gives
$\int_{\partial\Omega}g\dd s=\int_\Omega\nabla w\cdot\nabla1\dd x=0$.

To apply the Neumann theorem of Dahlberg and Kenig
\cite{DahlbergKenig1987}, consider the three-dimensional Lipschitz
domain \(\Omega\times\left(0,1\right)\). Its boundary is connected, since
both ends are connected and each side is attached to the ends.
The side--end intersections are Lipschitz graphs. In local
coordinates, the two inequalities \(x_2>\varphi\left(x_1\right)\) and
\(z>0\), after a \(45\)-degree rotation in \(\left(x_2,z\right)\), define
the region above the maximum of two Lipschitz graphs.

Set $\widetilde w(x,z)=w(x)$ and give the product Neumann
datum $\widetilde g(x,z)=g(x)$ on the side
$\partial\Omega\times(0,1)$, with $\widetilde g=0$ on the
two ends. Integration in $z$ in the weak equation for $w$
proves the weak equation for $\widetilde w$. The cited theorem gives a
harmonic solution with non-tangential gradient maximal function
in \(L^q\) for some \(q>2\) and with the stated Neumann trace.
The harmonic solution belongs to the weak energy class by integration of the
maximal function in boundary columns. Energy uniqueness identifies it with
the weak extension of \(w\), up to a constant. Planar
non-tangential approach regions lift to the product at heights
in \(\left(1/4,3/4\right)\) near the side. Integrating in height yields the
claimed planar result for \(w\), hence for \(u\).

In detail, local vertical graph offsets approach
non-tangentially, with an aperture bounded in terms of the
Lipschitz constant. Integration in these columns gives
\(\nabla u\in L^q\left(\Omega\right)\). Hence \(u\) is H\"older continuous
on the closure by extension and Sobolev embedding.
On a chart \(\gamma\left(x\right)=\left(x,\varphi\left(x\right)\right)\), let
\(U=u\circ\gamma\). The derivatives of
\(u\left(x,\varphi\left(x\right)+\epsilon\right)\) on the material side converge in
\(L^q\) to the scalar product of the non-tangential gradient trace with
\(\gamma'\), by dominated convergence with the maximal gradient.
The trace limit proves \(U\in W^{1,q}\).

We need a positive lower bound for the trace in order to
divide by its square. In a chart where the material side is
$x_2>\varphi(x)$, flatten the graph by
$\Phi(x,t)=(x,\varphi(x)+t)$. For $t>0$ put
$U_f(x,t)=u(\Phi(x,t))$. The Jacobian determinant is $1$
and the gradient form has matrix
\[
 A(x)=
 \begin{pmatrix}1&-\varphi'(x)\\-\varphi'(x)&1+\varphi'(x)^2\end{pmatrix}.
\]
Extend $U_f$ evenly in $t$. On $t<0$ use matrix $J A(x) J$,
where $J=\operatorname{diag}(1,-1)$. Changing the sign of
$t$ in the integral for the weak equation shows that the
boundary terms from both sides add. Thus for a nonnegative
test function $\psi$ supported in the flattened chart the extended
solution satisfies
\[
 \int\bigl(A_{\mathrm{ext}}\nabla U_f\cdot\nabla\psi+
           k^2 U_f\psi\bigr)\dd x\dd t
 =2\beta\int U_f(x,0)\psi(x,0)\sqrt{1+\varphi'(x)^2}\dd x
 \ge0 .
\]
The matrices are uniformly elliptic because $\varphi'$ is
bounded. The extended solution is a nonnegative supersolution,
and it is positive on the material side. The weak Harnack
inequality \cite[Chapter~8]{GilbargTrudinger2001} bounds its
infimum on a smaller ball below by a positive multiple of its
positive $L^p$ average on a larger ball. By continuity the
trace $U=U_f(\,\cdot\,,0)$ is therefore bounded away from zero
on smaller charts.

We now turn stationarity under area-preserving deformations into regularity of the boundary tangent.

Let $V$ be a compactly supported smooth vector field, with
flow $\Phi_t$. Put $J_t=\det D\Phi_t$ and
$J_{\tau,t}=|D\Phi_t\,\tau|$, where $\tau$ is the unit tangent.
Pulling the Robin form and the mass back from $\Phi_t(\Omega)$
to $\Omega$ gives
\[
 \begin{aligned}
 A_t[u]&=\int_\Omega |D\Phi_t^{-T}\nabla u|^2J_t\dd x
               -\beta\int_{\partial\Omega} u^2J_{\tau,t}\dd s,\\
 M_t[u]&=\int_\Omega u^2 J_t\dd x .
 \end{aligned}
\]
At $t=0$, the derivatives of $J_t$ and $J_{\tau,t}$ are
$\operatorname{div}V$ and $\tau\cdot(DV)\tau$.
The inverse transpose has derivative $-(DV)^T$.
Because the first eigenvalue is simple and
$M_0[u]=1$, its differential is
$\dot A_0[u]-\lambda_1(\Omega,\beta)\dot M_0[u]$.
Using $\lambda_1(\Omega,\beta)=-k^2$ gives the tensor
\[
 \mathsf S=(|\nabla u|^2+k^2u^2)I-2\nabla u\otimes\nabla u,
 \qquad
 \dot\lambda_1=\int_\Omega\mathsf S:DV\dd x
       -\beta\int_{\partial\Omega}u^2\,\tau\cdot(DV)\tau\dd s .
\]
The area differential is $\int_{\partial\Omega}V\cdot\nu\dd s$.
Choose an auxiliary flow with nonzero area differential and
use the implicit function theorem to enforce the area
constraint. Since the eigenvalue differential vanishes
for area-preserving deformations, it equals $m$ times the
area differential for a scalar multiplier $m$.

The tensor has zero divergence in the material interior:
\[
 (\operatorname{div}\mathsf S)_i
 =\partial_i(|\nabla u|^2+k^2u^2)
       -2\sum_j\partial_j(u_i u_j)
 =2(k^2u-\Delta u)u_i=0 .
\]
Integrate first over interior graph offsets. Their normal
vector is the graph normal, and the non-tangential gradient
bound permits passage to the boundary in $L^{q/2}$.
This changes the bulk term into
$\int_{\partial\Omega}(\mathsf S\nu)\cdot V\dd s$.
In a graph chart orient $\tau=(1,\varphi')/\sqrt{1+\varphi'^2}$.
Take $V=\psi(x)$ near the boundary, where $\psi$ is a smooth
vector-valued function of the graph base with compact support.
Then $\tau\cdot(DV)\tau=(\tau\cdot\psi')/
\sqrt{1+\varphi'^2}$, so the boundary Jacobian cancels in
the tangential term. The area multiplier identity is
\[
 -\beta\int U^2\tau\cdot\psi'\dd x
 =\int\sqrt{1+\varphi'^2}\bigl((mI-\mathsf S)\nu\bigr)
                    \cdot\psi\dd x .
\]
In distributions this says
$\beta\,\partial_x(U^2\tau)=\sqrt{1+\varphi'^2}(mI-\mathsf S)\nu$,
with right-hand side in $L^{q/2}$.

To spell out the resulting regularity, denote the right-hand
side by \(H\in L^{q/2}\). Since \(U\in W^{1,q}\) is locally
bounded away from zero, the product rule in distributions gives
\[
 \tau'=\frac{H}{\beta U^2}-2\frac{U'}{U}\tau\in L^{q/2}.
\]
Thus \(\tau\in W^{1,q/2}\), and the one-dimensional Sobolev
embedding, with \(q/2>1\), gives a H\"older representative with
exponent \(\alpha=1-2/q>0\). Orient the graph tangent with
positive first component. Its first component satisfies
\[
 \tau_1\ge\left(1+\operatorname{Lip}\left(\varphi\right)^2\right)^{-1/2}>0.
\]
The quotient \(\varphi'=\tau_2/\tau_1\) is consequently H\"older,
so \(\varphi\in C^{1,\alpha}\).

On the \(C^{1,\alpha}\) boundary the harmonic remainder \(w\)
has H\"older Neumann datum
\(\beta U-\partial_\nu v\). Local boundary Schauder regularity
then gives \(\nabla w\), hence \(\nabla u\), H\"older up to the
arc, with a possibly smaller positive exponent
\cite[Theorem~A.2 and its local boundary estimate]{DeRosaLatoccaStefani2023}.

For localization one may multiply \(w\) by a smooth cutoff
supported on the arc and use a simply connected \(C^{1,\alpha}\)
subdomain sharing that arc. The new interior source is the
divergence of a H\"older field, since
\(\Delta\left(\chi w\right)=\operatorname{div}\left(2w\nabla\chi\right)-w\Delta\chi\).
Subtract a Newtonian potential for the scalar cutoff term
$-w\Delta\chi$. Its gradient is H\"older by the same local
elliptic estimate as for $v$. Thus the boundary Schauder
estimate gives a H\"older gradient for $u$ on the smaller arc.
Then $U'= \nabla u\cdot(1,\varphi')$ and the distributional
tangent equation have H\"older right-hand sides. In the formula
for $\tau'$ above, both $U$ and $U^2$ have positive lower bounds.
Thus $\tau'\in C^{0,\alpha'}$ and $\varphi'=\tau_2/\tau_1\in
C^{1,\alpha'}$, proving the claimed $C^2$ regularity.
\end{proof}
The smooth equality classification therefore applies to \(\Omega\).

\subsection{Proof of the main theorem}

The coverage in Table~\ref{tab:main-coverage} and the spectral limit
\eqref{eq:lipschitz-spectral-limit} now give the upper bound on the
full parameter interval. The equality classification uses
Proposition~\ref{prop:equality-regularity}.

\begin{proof}[Proof of Theorem~\ref{thm:main}]
First assume that the boundary is \(C^2\).
Theorem~\ref{thm:distance} covers \(0<\beta\le\beta_{\mathrm{dist}}\),
where \(\beta_{\mathrm{dist}}>1.66\). The continuation in
Section~\ref{sec:continuation-map} covers \(\left[1.66,\beta_c\right]\).
Within the continuation range, equality can occur only for
$d=0$. Indeed, Proposition~\ref{prop:small-deficit} is strict for
$0<d\le0.025$, while the torsion or contact comparisons
are strict for $d>0.025$. With $d=0$ the same proposition
identifies the disk and the critical concentric annulus.
Below the continuation range the equality statement in
Theorem~\ref{thm:distance} gives the disk.
The uniqueness and the explicit enclosure of the critical annulus
are established in Section~\ref{sec:annuli}. The unique
crossing for this fixed annulus implies the strict counterexample
at every larger parameter by Theorem~\ref{thm:annulus}.

Section~\ref{app:lipschitz-upper} transfers the upper bound to Lipschitz
domains, and Proposition~\ref{prop:equality-regularity} gives \(C^2\)
regularity of every equality domain. This completes the classification.
Equation~\eqref{eq:robin-scaling} gives the stated Robin
parameter for area \(A\).
\end{proof}

\begin{remark*}[Unbounded domains of finite area]
For an unbounded planar domain \(\Omega\) of finite area
with locally Lipschitz boundary, define the variational infimum by
taking the quotient in \eqref{eq:rayleigh} over restrictions to
\(\Omega\) of functions in \(C_c^\infty(\mathbb R^2)\) of positive
\(L^2(\Omega)\) norm. The ambient test class gives the usual infimum on
bounded Lipschitz domains by Sobolev extension and density.

Translate an interior point of \(\Omega\) to the origin. The image
of the domain under \(x\mapsto |x|\) is an interval containing \(0\)
and unbounded above, hence is \([0,+\infty)\). Thus every circle \(\partial B_t\) of radius
\(t>0\) meets \(\Omega\). If that circle does not meet \(\partial\Omega\),
it is wholly contained in \(\Omega\). Write
\(\varepsilon_R=|\Omega\setminus B_R|\) and put
\[
 E_R=\{t\in[R+1,R+2]:\partial B_t\subset\Omega\}.
\]
In polar coordinates, every radius $t$ in $E_R$ contributes
a full circle of length $2\pi t$. Therefore
\[
 \varepsilon_R\ge\int_{E_R}2\pi t\dd t
                  \ge2\pi(R+1)\mathcal L^1(E_R).
\]

Choose \(0\le\chi\le1\) in \(C_c^\infty(0,3)\) with \(\chi=1\) on
\([1,2]\), and put \(v_R(x)=\chi(|x|-R)\). On the annulus
where \(v_R=1\), the coarea formula on the boundary and
\(|\nabla_\tau |x||\le1\) give
\[
 \int_{\partial\Omega}v_R^2\,\dd s
 \ge \int_{R+1}^{R+2}
     \mathcal H^0(\partial\Omega\cap\partial B_t)\,\dd t
 \ge 1-\frac{\varepsilon_R}{2\pi(R+1)} ,
\]
where $\mathcal H^0$ counts points. Every radius outside $E_R$
in $[R+1,R+2]$ meets the boundary, so it contributes at least
one point. The gradient is supported in $\{|x|>R\}$, with
$|\nabla v_R|\le\|\chi'\|_\infty$. Hence its squared integral
is at most $\|\chi'\|_\infty^2\varepsilon_R$.
The mass is at most $\varepsilon_R$ since $0\le v_R\le1$.
The set where $v_R=1$ contains an interior point of $\Omega$
with radius $R+3/2$, and therefore has positive area.

Since $|\Omega|<+\infty$, $\varepsilon_R\to0$. The numerator
of the quotient is bounded above by
\[
 -\beta+
 \left(\|\chi'\|_\infty^2+\frac{\beta}{2\pi(R+1)}\right)\varepsilon_R,
\]
which is at most $-\beta/2$ for large $R$. The positive mass is
at most $\varepsilon_R$. The negative sign in the numerator
then gives
\begin{equation}\label{eq:unbounded-robin-infimum}
 \frac{\int_\Omega|\nabla v_R|^2\,\dd x
             -\beta\int_{\partial\Omega}v_R^2\,\dd s}
      {\int_\Omega v_R^2\,\dd x}
 \le -\frac{\beta}{2\varepsilon_R}\longrightarrow-\infty .
\end{equation}
Thus every unbounded domain lies strictly below the disk at every
positive Robin parameter. Theorem~\ref{thm:main} gives the disk's optimality
range and the equality cases also in the extended finite-area class.
\end{remark*}

\appendix
\section{Exact inputs for the small-hole trial functions}
\label{data:trials}\label{data:angular}

To evaluate the torsion-trial energy in
\eqref{eq:shell-energy}--\eqref{eq:shell-energy-boundary}, use the
rational parameters and angular weights below. The row index
identifies the trial in Section~\ref{sec:micro-shell}.

The first table specifies the six trial functions. Its first column
is the trial number, and the \(q\) interval determines which trial
to use. The columns \(r_-,r_+\) bound the boundary radius for that
trial. The remaining columns give the coefficients used in the
trial function, the polynomial \(J\), and the two residual
inequalities in Section~\ref{sec:micro-shell}. Radius entries are
in units of $10^{-6}$, and coefficient entries in units of
$10^{-5}$. Use the $q$ interval as printed. For example, if
$q=-0.20$, row $0$ gives
\[
 \begin{aligned}
 r_-&=0.662266,& r_+&=1.321711,\\
 A&=2.47819,& B&=3.59000,\\
 \nu_{\mathrm{tr}}&=2.29000,&\omega&=-0.09350,\\
 G&=0.30562,& c&=0.70250 .
 \end{aligned}
\]
Use these coefficients in $J(r)=A(r-1)+B(r-1)^2+G(r-1)^3$
and in the trial $u=f+cF_{\widetilde O}$.

\begingroup
\setlength{\tabcolsep}{3pt}
\par
\scriptsize
\begingroup
\providecommand{\theHtable}{}
\renewcommand{\theHtable}{data.\arabic{LT@tables}}
\begin{longtable}{c|c|r r|rrrrrr}
\hline
& $q$ & \multicolumn{2}{c|}{$r_-,r_+$} & $A$ & $B$ & $\nu_{\mathrm{tr}}$ & $\omega$ & $G$ & $c$\\\hline
\endfirsthead
\hline
& $q$ & \multicolumn{2}{c|}{$r_-,r_+$} & $A$ & $B$ & $\nu_{\mathrm{tr}}$ & $\omega$ & $G$ & $c$\\\hline
\endhead
\hline
\endfoot
\hline
\endlastfoot
0&$\left[-0.50,0\right]$&662266&1321711&247819&359000&229000&-9350&30562&70250\\
1&$\left[0,0.25\right]$&661843&1329540&255075&356500&238500&6700&57375&75000\\
2&$\left[0.25,0.45\right]$&667330&1329498&254738&357500&241500&7600&58750&75000\\
3&$\left[0.45,0.55\right]$&681456&1324314&254019&357750&245500&9750&50188&74750\\
4&$\left[0.55,0.65\right]$&691573&1317850&252500&360000&253500&7800&49500&75000\\
5&$\left[0.65,0.735\right]$&703905&1308309&251025&356000&257500&10750&40875&75000\\
\end{longtable}
\addtocounter{table}{-1}
\endgroup

\endgroup

The next table gives the remaining inputs for the same trial numbers.
The coefficient \(\zeta\) is in units of \(10^{-5}\). The four
radius multipliers, in units of \(10^{-3}\), form two pairs
\(\left(L,\mu\right)\): the first is used for the lower radius bound
and the second for the upper bound. The last column gives the
unscaled upper bound for the support norm of the zeroth and first
Fourier coefficients of \(A\delta+B\delta^2\), as defined in
Section~\ref{sec:micro-shell}. For row $0$ this gives
$\zeta=-0.00313$ in the outer profile of \eqref{eq:torsion-trial-profile}.
The lower radius uses $(L,\mu)=(0.172,-0.012)$,
the upper radius uses $(0.162,-0.068)$, and the quadratic
Fourier norm divided by $d$ is bounded by $3.84$.

\begingroup
\setlength{\tabcolsep}{3pt}
\par
\scriptsize
\begingroup
\providecommand{\theHtable}{}
\renewcommand{\theHtable}{data.\arabic{LT@tables}}
\begin{longtable}{c|r|rrrr|c}
\hline
& $10^5\zeta$ & \multicolumn{4}{c|}{radius multipliers} & support for $A\delta+B\delta^2$\\\hline
\endfirsthead
\hline
& $10^5\zeta$ & \multicolumn{4}{c|}{radius multipliers} & support for $A\delta+B\delta^2$\\\hline
\endhead
\hline
\endfoot
\hline
\endlastfoot
0&-313 &172&-12&162&-68&3.84\\
1&-313 &172&4&164&-4&4.00\\
2&-313 &168&52&164&4&4.04\\
3&-313 &162&100&164&52&4.08\\
4&-1250&162&132&162&76&4.12\\
5&-313 &162&172&162&116&4.18\\
\end{longtable}
\addtocounter{table}{-1}
\endgroup
\endgroup

The final table gives positive weights for the matrix estimates
that prove the support bounds in the preceding table. Trial numbers
refer to the same six trials. The sign distinguishes a positive
from a negative mean of \(J_2=A\delta+B\delta^2\), and ``Left'' and
``Right'' specify the endpoints of the direction parameter \(v\)
in units of \(1/4096\). The multiplier column gives \(100\lambda\).
An entry \(\left(n,N\right)\) specifies \(w_n=N/10^9\), and every
unlisted weight equals \(1\). For each trial and sign, the rows cover the whole
direction interval \(0\le v\le1\). Substitution in the finite-row
and tail estimates of Section~\ref{sec:micro-shell} gives the
corresponding support bound. In the first row, the direction interval
is $[0,2048/4096]=[0,1/2]$, the multiplier is $135/100=1.35$,
and the weight at $n=-2$ is $1112196272/10^9$.
The remaining entries in that row are read in the same units.
The script \texttt{torsion\_angular/verify\_torsion\_angular.cjs}
checks all direction rows together with the infinite tail estimate.
\begingroup
\setlength{\tabcolsep}{3pt}
\par
\scriptsize
\begingroup
\providecommand{\theHtable}{}
\renewcommand{\theHtable}{data.\arabic{LT@tables}}
\begin{longtable}{c c rr r >{\raggedright\arraybackslash}p{0.64\linewidth}}
\hline
Trial & Sign & Left & Right & $100\lambda$ & Exceptional weights \\\hline
\endfirsthead
\hline
Trial & Sign & Left & Right & $100\lambda$ & Exceptional weights \\\hline
\endhead
\hline
\endfoot
\hline
\endlastfoot
0&$+$&0&2048&135&$\left(-2,1112196272\right)$, $\left(-1,3754535760\right)$, $\left(2,1129178495\right)$, $\left(3,1340743687\right)$\\
0&$+$&2048&3072&115&$\left(-1,1590516427\right)$\\
0&$+$&3072&4096&115&$\left(-1,1050184755\right)$\\
0&$-$&0&2048&115&$\left(3,1008040992\right)$, $\left(4,1012488848\right)$\\
0&$-$&2048&3072&115&all 1\\
0&$-$&3072&4096&115&all 1\\
1&$+$&0&2048&175&$\left(-2,1039636122\right)$, $\left(-1,3284076811\right)$, $\left(2,1235572271\right)$, $\left(3,1391416212\right)$\\
1&$+$&2048&3072&115&$\left(-1,1720776015\right)$, $\left(3,1049108301\right)$\\
1&$+$&3072&4096&115&$\left(-1,1071516025\right)$\\
1&$-$&0&2048&115&$\left(2,1263070054\right)$, $\left(3,1316678270\right)$, $\left(4,1263967520\right)$, $\left(5,1064602590\right)$\\
1&$-$&2048&3072&115&$\left(2,1070638742\right)$, $\left(3,1144522054\right)$, $\left(4,1130200428\right)$\\
1&$-$&3072&4096&115&all 1\\
2&$+$&0&1024&115&$\left(-1,1691161392\right)$\\
2&$+$&1024&2048&115&$\left(-1,2945252535\right)$, $\left(3,1074526442\right)$\\
2&$+$&2048&3072&115&$\left(-1,2342206860\right)$, $\left(2,1257953386\right)$, $\left(3,1370419204\right)$, $\left(4,1057354355\right)$\\
2&$+$&3072&4096&115&$\left(-1,1188125500\right)$, $\left(3,1075267071\right)$\\
2&$-$&0&2048&115&$\left(-1,1464388738\right)$, $\left(2,2551255074\right)$, $\left(3,2564694886\right)$, $\left(4,2365282840\right)$, $\left(5,1821453482\right)$, $\left(6,1366997116\right)$, $\left(7,1082538017\right)$\\
2&$-$&2048&3072&115&$\left(2,1381745938\right)$, $\left(3,1487586090\right)$, $\left(4,1451593985\right)$, $\left(5,1201708227\right)$, $\left(6,1016881946\right)$\\
2&$-$&3072&4096&115&$\left(3,1073229579\right)$, $\left(4,1082777075\right)$\\
3&$+$&0&1024&115&$\left(-1,1891635557\right)$\\
3&$+$&1024&2048&115&$\left(-2,1037662407\right)$, $\left(-1,3311324739\right)$, $\left(3,1173915717\right)$\\
3&$+$&2048&3072&115&$\left(-2,1046342201\right)$, $\left(-1,2641910934\right)$, $\left(2,1449040057\right)$, $\left(3,1543374814\right)$, $\left(4,1158440649\right)$\\
3&$+$&3072&4096&115&$\left(-1,1185526440\right)$, $\left(3,1080597080\right)$\\
3&$-$&0&2048&100&$\left(2,1441237183\right)$, $\left(3,1567158377\right)$, $\left(4,1547926045\right)$, $\left(5,1287618732\right)$, $\left(6,1070901753\right)$\\
3&$-$&2048&4096&0&$\left(-2,1500180865\right)$, $\left(-1,2975413824\right)$, $\left(2,2550907332\right)$, $\left(3,2681885960\right)$, $\left(4,2542627341\right)$, $\left(5,1871104594\right)$, $\left(6,1371638811\right)$, $\left(7,1085347394\right)$\\
4&$+$&0&1024&115&$\left(-1,2191927334\right)$\\
4&$+$&1024&1536&115&$\left(-1,1561124670\right)$\\
4&$+$&1536&2048&115&$\left(-1,1539684067\right)$\\
4&$+$&2048&3072&100&$\left(-2,1542835764\right)$, $\left(-1,4143289465\right)$, $\left(2,2087972537\right)$, $\left(3,2193737934\right)$, $\left(4,1501341340\right)$\\
4&$+$&3072&4096&115&$\left(-1,1271359541\right)$, $\left(2,1057609724\right)$, $\left(3,1157035767\right)$, $\left(4,1053216093\right)$\\
4&$-$&0&2048&100&$\left(-1,1074515788\right)$, $\left(2,1626817297\right)$, $\left(3,1762263441\right)$, $\left(4,1745667790\right)$, $\left(5,1439831157\right)$, $\left(6,1158704473\right)$\\
4&$-$&2048&4096&10&$\left(-2,1181410729\right)$, $\left(-1,2230720061\right)$, $\left(2,1980791403\right)$, $\left(3,2105539825\right)$, $\left(4,2064076488\right)$, $\left(5,1592575761\right)$, $\left(6,1232920399\right)$, $\left(7,1030105886\right)$\\
5&$+$&0&1024&115&$\left(-1,2155679072\right)$\\
5&$+$&1024&2048&115&$\left(-2,1612765957\right)$, $\left(-1,5442231238\right)$, $\left(2,1663950905\right)$, $\left(3,1846940677\right)$, $\left(4,1174591517\right)$\\
5&$+$&2048&3072&115&$\left(-2,1168287268\right)$, $\left(-1,2936713074\right)$, $\left(2,1651963823\right)$, $\left(3,1723506343\right)$, $\left(4,1279116103\right)$\\
5&$+$&3072&4096&115&$\left(-1,1158875493\right)$, $\left(3,1077161992\right)$, $\left(4,1014015074\right)$\\
5&$-$&0&2048&100&$\left(2,1454733415\right)$, $\left(3,1616000648\right)$, $\left(4,1634270041\right)$, $\left(5,1375645611\right)$, $\left(6,1130021777\right)$\\
5&$-$&2048&4096&30&$\left(-2,1317230777\right)$, $\left(-1,2427799093\right)$, $\left(2,2382455438\right)$, $\left(3,2586907617\right)$, $\left(4,2582124563\right)$, $\left(5,2031895636\right)$, $\left(6,1553797383\right)$, $\left(7,1218210939\right)$, $\left(8,1030487379\right)$\\
\end{longtable}
\addtocounter{table}{-1}
\endgroup
\endgroup

\par\bigskip\noindent
\noindent \textbf{AI assistance.}
ChatGPT (OpenAI) assisted with the presentation of
Theorem~\ref{thm:distance}, the annular crossing in
Section~\ref{sec:annuli}, the derivation of \eqref{eq:obstacle-contact},
and the proof of Lemma~\ref{lem:gradient-area}. It also assisted with
the presentation of the numerical estimates in
Sections~\ref{sec:gradient-core}--\ref{sec:contact-comparisons} and
the appendix.

AI assistance was used to prepare the verification
programs and rational certificates in \texttt{numeric\_materials},
including the weak-parameter endpoint, the upper bound for the first
annular crossing, the elimination of rectangles, the local contraction
and the partition checks.
AI also helped prepare the TikZ drawing and caption of
Figure~\ref{fig:equivalent-layer} and revise the captions of
Figures~\ref{fig:geometries}, \ref{fig:radial-minimum} and
\ref{fig:filled}--\ref{fig:layers}.

\par\medskip\noindent
\noindent \textbf{Data availability.}
The directory \texttt{numeric\_materials} contains the verification
programs for Section~\ref{sec:radial-comparisons}, including the
full rectangle partition for the global annular exclusion and the
local contraction bounds. It also contains executable checks of
the phase interpolation table in Section~\ref{sec:gradient-core},
the radial moment, direction weights and small-deficit replay
outputs in Section~\ref{sec:near-checks},
and the Bessel endpoint
tables in Sections~\ref{sec:middle-uniform-contact}
and~\ref{sec:band-38-parameters}.

Additional files give the layer
screens in Section~\ref{sec:terminal-screen}, the angular weights of
the torsion trials, and saved partitions and margin bounds for
Sections~\ref{sec:band-38-other} and~\ref{sec:critical-contact}.
The \texttt{README.txt} lists the
commands and identifies the checks covered by the directory.
The file \texttt{SHA256SUMS.txt} lists the file hashes.

\par\medskip\noindent
\noindent \textbf{Conflict of interest.}
The authors declare that they have no conflicts of interest.

\begingroup
\linespread{1.1}\selectfont

\endgroup


\begin{thebibliography}{99}
\setlength{\itemsep}{4pt}
\setlength{\parsep}{0pt}

\bibitem{Antonini2024}
C.~A. Antonini, \emph{Smooth approximation of Lipschitz domains, weak
curvatures and isocapacitary estimates}, Calc. Var. Partial Differential
Equations \textbf{63} (2024), article 91.

\bibitem{AntunesFreitasKrejcirik2017}
P.~R.~S. Antunes, P.~Freitas, and D.~Krej\v{c}i\v{r}\'{\i}k,
\emph{Bounds and extremal domains for Robin eigenvalues with
negative boundary parameter}, Adv. Calc. Var. \textbf{10}
(2017), 357--379.

\bibitem{Bareket1977}
M.~Bareket, \emph{On an isoperimetric inequality for the first
eigenvalue of a boundary value problem}, SIAM J. Math. Anal.
\textbf{8} (1977), 280--287.

\bibitem{BareketRulf1975}
M.~Bareket and B.~Rulf, \emph{An eigenvalue problem related to sound
propagation in elastic tubes}, J. Sound Vib. \textbf{38} (1975),
437--449.

\bibitem{Bochner1946}
S.~Bochner, \emph{Vector fields and Ricci curvature},
Bull. Amer. Math. Soc. \textbf{52} (1946), 776--797.

\bibitem{Bossel1986}
M.-H.~Bossel, \emph{Membranes \'elastiquement li\'ees: extension du
th\'eor\`eme de Rayleigh--Faber--Krahn et de l'in\'egalit\'e de Cheeger},
C. R. Acad. Sci. Paris S\'er. I Math. \textbf{302} (1986), 47--50.

\bibitem{BrascoDePhilippisVelichkov2015}
L.~Brasco, G.~De Philippis, and B.~Velichkov,
\emph{Faber--Krahn inequalities in sharp quantitative form},
Duke Math. J. \textbf{164} (2015), 1777--1831.

\bibitem{BucurCito2020}
D.~Bucur and S.~Cito, \emph{Geometric control of the Robin Laplacian
eigenvalues: the case of negative boundary parameter},
J. Geom. Anal. \textbf{30} (2020), 4356--4385.

\bibitem{BucurFeroneNitschTrombetti2018}
D.~Bucur, V.~Ferone, C.~Nitsch, and C.~Trombetti,
\emph{The quantitative Faber--Krahn inequality for the Robin Laplacian},
J. Differential Equations \textbf{264} (2018), 4488--4503.

\bibitem{BucurFeroneNitschTrombetti2019}
D.~Bucur, V.~Ferone, C.~Nitsch, and C.~Trombetti,
\emph{A sharp estimate for the first Robin--Laplacian eigenvalue
with negative boundary parameter}, Rend. Lincei Mat. Appl.
\textbf{30} (2019), 665--676.

\bibitem{CitoLaManna2021}
S.~Cito and D.~A. La Manna, \emph{A quantitative reverse Faber--Krahn
inequality for the first Robin eigenvalue with negative boundary
parameter}, ESAIM Control Optim. Calc. Var. \textbf{27} (2021),
suppl., article S23.

\bibitem{Colding2005}
T.~H. Colding, \emph{Lecture Two: The Gradient Estimate},
Proposition~1.1, lecture notes for 18.152 Introduction to Partial
Differential Equations, MIT OpenCourseWare, Fall 2005.

\bibitem{DahlbergKenig1987}
B.~E. Dahlberg and C.~E. Kenig, \emph{Hardy spaces and the Neumann
problem in \(L^p\) for Laplace's equation in Lipschitz domains},
Ann. of Math. \textbf{125} (1987), 437--465.

\bibitem{Daners2006}
D.~Daners, \emph{A Faber--Krahn inequality for Robin problems in
any space dimension}, Math. Ann. \textbf{335} (2006), 767--785.

\bibitem{Daners2011}
D.~Daners, \emph{Krahn's proof of the Rayleigh conjecture revisited},
Arch. Math. (Basel) \textbf{96} (2011), 187--199.

\bibitem{Daners2013}
D.~Daners, \emph{Principal eigenvalues for generalised indefinite
Robin problems}, Potential Anal. \textbf{38} (2013), 1047--1069.

\bibitem{DeRosaLatoccaStefani2023}
L.~De Rosa, M.~Latocca, and G.~Stefani, \emph{On double H\"older regularity of the hydrodynamic pressure in bounded domains},
Calc. Var. Partial Differential Equations \textbf{62} (2023), article 85.

\bibitem{EvansGariepy2015}
L.~C. Evans and R.~F. Gariepy, \emph{Measure Theory and Fine Properties
of Functions}, revised edition, CRC Press, Boca Raton, 2015.

\bibitem{EvenPieranski1999}
C.~Even and P.~Pieranski, \emph{On ``hearing the shape of drums'':
An experimental study using vibrating smectic films}, Europhys. Lett.
\textbf{47} (1999), 531--537.

\bibitem{Faber1923}
G.~Faber, \emph{Beweis, dass unter allen homogenen Membranen von
gleicher Fl\"ache und gleicher Spannung die kreisf\"ormige den
tiefsten Grundton gibt}, Sitzungsber. Bayer. Akad. Wiss. M\"unchen
Math.-Phys. Kl. (1923), 169--172.

\bibitem{FeroneNitschTrombetti2015}
V.~Ferone, C.~Nitsch, and C.~Trombetti, \emph{On a conjectured reverse
Faber--Krahn inequality for a Steklov-type Laplacian eigenvalue},
Commun. Pure Appl. Anal. \textbf{14} (2015), 63--82.

\bibitem{FreitasKrejcirik2015}
P.~Freitas and D.~Krej\v{c}i\v{r}\'{\i}k,
\emph{The first Robin eigenvalue with negative boundary parameter},
Adv. Math. \textbf{280} (2015), 322--339.

\bibitem{GavitoneKrejcirikPaoli2026}
N.~Gavitone, D.~Krej\v{c}i\v{r}\'{\i}k, and G.~Paoli,
\emph{A reverse Faber--Krahn inequality for the Robin Laplacian with
negative boundary parameter: small coupling in all dimensions},
preprint, arXiv:2606.24341 (2026).

\bibitem{GilbargTrudinger2001}
D.~Gilbarg and N.~S. Trudinger, \emph{Elliptic Partial Differential
Equations of Second Order}, Classics in Mathematics, Springer,
Berlin, 2001.

\bibitem{GordonHerbrichWebb2021}
C.~Gordon, P.~Herbrich, and D.~Webb, \emph{Steklov and Robin
isospectral manifolds}, J. Spectr. Theory \textbf{11} (2021), 39--61.

\bibitem{GordonWebbWolpert1992}
C.~Gordon, D.~Webb, and S.~Wolpert, \emph{Isospectral plane domains
and surfaces via Riemannian orbifolds}, Invent. Math. \textbf{110}
(1992), 1--22.

\bibitem{Milnor1997}
J.~W. Milnor, \emph{Topology from the Differentiable Viewpoint},
revised edition, Princeton University Press, Princeton, NJ, 1997.

\bibitem{doCarmo1976}
M.~P. do Carmo, \emph{Differential Geometry of Curves and Surfaces},
Prentice-Hall, Englewood Cliffs, NJ, 1976.

\bibitem{HardyLittlewoodPolya1952}
G.~H. Hardy, J.~E. Littlewood, and G.~P\'olya,
\emph{Inequalities}, second edition, Cambridge University Press, 1952.

\bibitem{Kac1966}
M.~Kac, \emph{Can one hear the shape of a drum?},
Amer. Math. Monthly \textbf{73} (1966), no.~4, part~II, 1--23.

\bibitem{Krahn1925}
E.~Krahn, \emph{\"Uber eine von Rayleigh formulierte
Minimaleigenschaft des Kreises}, Math. Ann. \textbf{94} (1925), 97--100.

\bibitem{MotzkinStraus1965}
T.~S. Motzkin and E.~G. Straus, \emph{Maxima for graphs and a new
proof of a theorem of Tur\'an}, Canad. J. Math. \textbf{17}
(1965), 533--540.

\bibitem{DLMF}
F.~W.~J. Olver et al., eds., \emph{NIST Digital Library of Mathematical
Functions}, National Institute of Standards and Technology,
Chapters~5, 10 and~24.

\bibitem{Pankrashkin2013}
K.~Pankrashkin, \emph{On the asymptotics of the principal eigenvalue
for a Robin problem with a large parameter in planar domains},
Nanosystems Phys. Chem. Math. \textbf{4} (2013), 474--483.

\bibitem{PankrashkinPopoff2015}
K.~Pankrashkin and N.~Popoff, \emph{Mean curvature bounds and
eigenvalues of Robin Laplacians}, Calc. Var. Partial Differential
Equations \textbf{54} (2015), 1947--1961.

\bibitem{PaoliPiscitelliTrani2020}
G.~Paoli, G.~Piscitelli, and L.~Trani, \emph{Sharp estimates for the
first \(p\)-Laplacian eigenvalue and for the \(p\)-torsional rigidity
on convex sets with holes}, ESAIM Control Optim. Calc. Var.
\textbf{26} (2020), article 111.

\bibitem{PayneWeinberger1961}
L.~E. Payne and H.~F. Weinberger, \emph{Some isoperimetric inequalities
for membrane frequencies and torsional rigidity}, J. Math. Anal. Appl.
\textbf{2} (1961), 210--216.

\bibitem{Rayleigh1894}
Lord Rayleigh, \emph{The Theory of Sound}, vol.~I, second edition,
Macmillan, London, 1894.

\bibitem{Rump2010}
S.~M. Rump, \emph{Verification methods: rigorous results using
floating-point arithmetic}, Acta Numer. \textbf{19} (2010), 287--449.

\bibitem{SridharKudrolli1994}
S.~Sridhar and A.~Kudrolli, \emph{Experiments on not ``hearing the
shape'' of drums}, Phys. Rev. Lett. \textbf{72} (1994), 2175--2178.

\bibitem{Nagy1959}
B.~Sz.-Nagy, \emph{\"Uber Parallelmengen nichtkonvexer ebener
Bereiche}, Acta Sci. Math. (Szeged) \textbf{20} (1959), 36--47.

\end{thebibliography}
\end{document}